\documentclass[a4paper,
]{amsart}

\usepackage{hyperref}
\usepackage[all]{xy}
\usepackage{tikz-cd}
\usepackage{microtype}
\usepackage{todonotes}

\hypersetup{urlcolor=blue, citecolor=blue, linkcolor=blue, colorlinks=true}

\usepackage[shortlabels]{enumitem}
\usepackage{array}
\usepackage{amssymb}
\usepackage{mathtools}
\mathtoolsset{showonlyrefs=true}
\usepackage{amsthm}
\usepackage{thmtools}
\usepackage{faktor}
\usepackage{multicol}
\usepackage{xcolor}
\usepackage{tikz}
\usetikzlibrary{arrows}
\usetikzlibrary{decorations.pathmorphing}
\tikzset{snake it/.style={decorate, decoration=snake}}
\usepackage{tikz-cd}
\usepackage{tcolorbox}
\tcbuselibrary{listings,breakable}
\usepackage[capitalise,nameinlink]{cleveref}
\usepackage[utf8]{inputenc}
\usepackage{csquotes}
\usepackage[english]{babel}

\DeclareMathAlphabet{\mathpzc}{OT1}{pzc}{m}{it}

\usepackage[style=alphabetic,maxnames=5,maxalphanames=5,doi=true,backend=bibtex,isbn=false,url=false]{biblatex}
\bibliography{literature.bib}
  
\renewbibmacro{in:}{}
\renewbibmacro*{issue+date}{%
  \ifboolexpr{not test {\iffieldundef{year}} or not test {\iffieldundef{issue}}}
    {\printtext[parens]{%
       \iffieldundef{issue}
         {\usebibmacro{date}}
         {\printfield{issue}%
          \setunit*{\addspace}%
          \usebibmacro{date}}}}
    {}%
  \newunit}

\let\oldtocsection=\tocsection
\let\oldtocsubsection=\tocsubsection
\let\oldtocsubsubsection=\tocsubsubsection
\renewcommand{\tocsection}[2]{\hspace{0em}\oldtocsection{#1}{#2}}
\renewcommand{\tocsubsection}[2]{\hspace{1em}\oldtocsubsection{#1}{#2}}
\renewcommand{\tocsubsubsection}[2]{\hspace{2em}\oldtocsubsubsection{#1}{#2}}
\newtheorem{bigthm}{Theorem}

\newtheorem{bigconjecture}[bigthm]{Conjecture}
\newtheorem{thm}{Theorem}[section]
\newtheorem*{thm*}{Theorem A (ii)'}
\newtheorem*{cthm}{Conditional Theorem}
\newtheorem{lemma}[thm]{Lemma}

\newtheorem{prop}[thm]{Proposition}
\newtheorem{cor}[thm]{Corollary}

\theoremstyle{definition}
\newtheorem{defn}[thm]{Definition}

\theoremstyle{remark}
\newtheorem{example}[thm]{Example}

\newtheorem{remark}[thm]{Remark}

\numberwithin{equation}{section}

\newcommand{\old}[1]{
}
\newcommand{\nothingold}[1]{

}

\setenumerate[1]{leftmargin=*,labelindent=0pt,label=(\roman*),}

\newcommand{\aut}{\ensuremath{\operatorname{Aut}}}
\newcommand{\pathcat}{\ensuremath{\operatorname{Path}}}
\newcommand{\id}{\ensuremath{\operatorname{id}}}
\newcommand{\im}{\ensuremath{\operatorname{im}}}
\newcommand{\Spin}{{\ensuremath{\operatorname{Spin}}}}
\newcommand{\so}{{\ensuremath{\operatorname{SO}}}}
\newcommand{\ort}{{\ensuremath{\operatorname{O}}}}

\newcommand{\bo}{B\ort}
\newcommand{\bso}{B\so}
\newcommand{\bspin}{B\Spin}

\renewcommand{\int}{\mathrm{int}}

\newcommand{\diff}{\ensuremath{\operatorname{Diff}}}
\newcommand{\Diff}{\ensuremath{\operatorname{Diff}}}

\newcommand{\Cob}{\ensuremath{\calC\mathrm{ob}}}

\newcommand{\err}{{\ensuremath{\operatorname{err}}}}
\newcommand{\scal}{\ensuremath{\operatorname{scal}}}

\newcommand{\colim}{\ensuremath{\operatorname{colim}}}

\newcommand{\too}{\longrightarrow}

\newcommand{\res}{\mathrm{res}}
\newcommand{\pr}{\mathrm{pr}}

\newcommand{\fib}{\mathrm{fib}}

\newcommand{\mtt}{\mathrm{MT}\theta}
\newcommand{\mt}{\mathrm{M}\theta}
\newcommand{\mtspin}{\mathrm{MTSpin}}
\newcommand{\mtso}{\mathrm{MTSO}}
\newcommand{\mspin}{\mathrm{MSpin}}
\newcommand{\mso}{\mathrm{MSO}}

\newcommand{\st}{\mathrm{st}}

\newcommand{\rst}{\mathrm{rst}}

\newcommand{\nerve}{\mathrm{N}}

\newcommand{\orient}{\mathrm{or}}
\newcommand{\congarrow}{\overset{\cong}\longrightarrow}
\newcommand{\simarrow}{\overset{\simeq}\longrightarrow}
\newcommand{\embeds}{\hookrightarrow}
\newcommand{\actson}{\curvearrowright}

\DeclareMathOperator{\abs}{\mathrm{ABS}}
\DeclareMathOperator{\hofib}{\mathrm{hofib}}
\DeclareMathOperator{\susp}{\mathrm{susp}}
\DeclarePairedDelimiter{\scpr}{\langle}{\rangle}

\newcommand{\eps}{\varepsilon}

\newcommand{\tub}{\mathrm{tub}}

\newcommand{\bord}{\mathrm{Bord}}
\newcommand{\set}{\mathrm{Set}}
\newcommand{\concind}[1]{\widetilde{\mathcal{R}^+_{#1}}}
\newcommand{\conc}{\widetilde{\mathcal{R}^+}}

\newcommand{\haut}{\ensuremath{\operatorname{hAut}}}

\newcommand{\calR}{\mathcal{R}}

\newcommand{\calC}{\mathcal{C}}
\newcommand{\calD}{\mathcal{D}}

\newcommand{\calP}{\mathcal{P}}
\newcommand{\calS}{\mathcal{S}}

\newcommand{\calE}{\mathcal{E}}

\newcommand{\calH}{\mathcal{H}}

\newcommand{\calV}{\mathcal{V}}

\newcommand{\bbN}{\mathbb{N}}

\newcommand{\bbZ}{\mathbb{Z}}
\newcommand{\bbQ}{\mathbb{Q}}
\newcommand{\bbR}{\mathbb{R}}

\newcommand{\bfA}{\mathbf{A}}
\newcommand{\bfB}{\mathbf{B}}
\newcommand{\bfX}{\mathbf{X}}
\newcommand{\bfY}{\mathbf{Y}}
\newcommand{\horn}{\sqcap}
\newcommand{\ev}{\mathrm{ev}}

\newcommand{\cp}{\mathbb{CP}}
\newcommand{\rp}{\mathbb{RP}}
\newcommand{\torus}{\mathrm{T}}

\newcommand{\op}{{\mathrm{op}}}

\newcommand{\KO}{{\mathrm{KO}}}
\newcommand{\ko}{{\mathrm{ko}}}
\newcommand{\pt}{{\mathrm{pt}}}

\newcommand{\dt}{\mathrm{dt}}
\newcommand{\ds}{\mathrm{ds}}
\newcommand{\dx}{\mathrm{dx}}

\newcommand{\eucl}{\mathrm{eucl}}

\newcommand{\pos}{\mathrm{Pos}}

\newcommand{\obj}{\mathrm{Ob}}
\newcommand{\morph}{\mathrm{Mor}}

\newcommand{\placeholder}{\, \mathrm{-}\, }

\newcommand{\slow}{\mathrm{slow}}
\newcommand{\SingularSet}{\mathrm{S}}
\newcommand{\vertical}{\mathrm{vert}}

\newcommand{\Gr}{\mathrm{Gr}}
\newcommand{\Th}{\mathrm{Th}}
\newcommand{\ext}{\mathrm{ext}}
\newcommand{\interval}{\mathrm{I}}

\begin{document}

\author[Georg Frenck]{Georg Frenck}
    \email{\href{mailto:georg.frenck@math.uni-augsburg.de}{georg.frenck@math.uni-augsburg.de}}
    \email{\href{mailto:math@frenck.net}{math@frenck.net}}
    \urladdr{\href{http://frenck.net/Math}{Frenck.net/Math}}
    \address{Universität Augsburg, Universitätsstr.~14, 86159 Augsburg, Germany}
    
    \author[Thorsten Hertl]{Thorsten Hertl}
    \email{\href{mailto:}{thorsten.hertl@unimelb.edu.au}}
    \urladdr{\href{https://thorsten-hertl.github.io/}{thorsten-hertl.github.io}}
    \address{The University of Melbourne, Parkville, VIC, 3010, Australia }

\subjclass[2010]{}
\keywords{}

\thanks{G.~F. is supported by the SPP-2026 \enquote{Geometry at Infinity}, and by the SFB-1785 \enquote{Generalised Motivic Methods in Geometry}.}
\thanks{T.~H. is supported by the Simons Foundation, Grant Number 488617, and by the Australian Research Council Discovery Project DP220102163}

\title[The concordance space of psc metrics]{The concordance space of positive scalar curvature metrics}

\begin{abstract} 
  We study the space of positive scalar curvature metrics (psc) on a given manifold by comparing it to a cubical approximation, called the \emph{concordance space of psc metrics}.
  In addition to providing new proofs of earlier detection results concerning the homotopy groups of the space of psc metrics on a compact manifold, we give the first systematic treatment of these spaces when the underlying manifold does not admit a spin structure.
  The proof works by constructing a comparison map from the positive scalar curvature cobordism category introduced by Ebert--Randal-Williams to a fibration of Quinn's cubical bordism sets, which we enrich with positive scalar curvature metrics.
  We also show that the long exact sequence assoticated with this fibration is isomorphic to Stolz’s exact sequence for positive scalar curvature.
\end{abstract}

\maketitle

\tableofcontents

\section{Introduction}\label{sec:introduction}
For a closed smooth manifold $M$, let $\calR^+(M)$ be the space of all metrics of positive scalar curvature equipped with the $C^\infty$-topology.
While this space is contractible if $M$ is $2$- or $3$-dimensional by \cite{Weyl_Uber-die-Bestimmung-einer-geschlossenen-konvexen-Flache-durch-ihr-Linienelement,Rosenberg-Stolz_Metrics-of-positive-scalar-curvature-and-connections-with-surgery,bamler-kleiner_Ricci-flow-and-contractibility-of-spaces-of-metrics}, its higher-dimensional analogues exhibit many topological features like nontrivial homotopy or homology groups; see \cite{Ruberman_positive-scalar-curvature-diffeomorphisms-and-the-seiberg-witten-invariants, HSS, berw,erw_psc2,Konno_positive-scalar-curvature-and-higher-dimensional-families-of-seiberg-witten-equations,erw_psc3,botvinnik-ebert_positive-scalar-curvature-and-homotopy-theory,Frenck_Spaces-of-positive-scalar-curvature-metrics-on-totally-nonspin-manifolds-with-spin-boundary}.

\medskip

In this article, we develop a general method for detecting nontrivial homotopy groups of $\calR^+(M)$ for high-dimensional manifolds.
Our approach directly uses obstructions to the existence of positive scalar curvature on closed manifolds to detect nontrivial elements in these homotopy groups.
In particular, unlike index-theoretic methods used in previous work, our approach does not require the underlying manifold to be spin.
The following theorem illustrates this principle and is a first consequence of our main result given in \cref{main:general-result} below.

\begin{bigthm}\label{main:split-surjection-to-zn}
  Let $k,m\ge0$, let $M$ be a connected, closed, orientable manifold of dimension $d\ge6$ and let $g$ be a psc metric on $M$.
  Assume that there is a split-surjection $\pi_1(M)\twoheadrightarrow \bbZ^m$.
  Then $\pi_k(\calR^+(M),g)$ contains a free abelian subgroup of rank $\binom{m}{d+k+1}$.
\end{bigthm}

To the best of our knowledge, \cref{main:split-surjection-to-zn} is the first result concerning nontriviality of higher homotopy groups of the space $\calR^+(M)$ if the underlying manifold $M$ is high-dimensional and nonspin.
The proof relies on the fact that if a closed oriented $(d+k+1)$-manifold $X$ admits a map $X\to \torus^{d+k+1}$ of nonzero degree, then $X$ does not carry a metric of positive scalar curvature, see \cite[Theorem A]{bi-zhu_positive-scalar-curvature-obstructions-via-singular-dimension-descent}.

\subsection{Strategy of proof and a generalisation}

\cref{main:split-surjection-to-zn} follows from the more general \cref{main:general-result} stated below.
The underlying proof strategy consists of giving a \emph{construction map} from a space $\bfA$ into $\calR^+(M)$ and a \emph{detection map} from $\calR^+(M)$ into a space $\bfB$, such that the composition
\[\bfA\too\calR^+(M)\too \bfB\]
induces a nontrivial map $\pi_k(\bfA)\to\pi_k(\bfB)$ on homotopy groups.
This strategy was previously employed in \cite{berw,erw_psc2,erw_psc3,bantje-thesis}.
While for every closed manifold $M$ of dimension at least $6$ there exists a construction map\footnote{See \cite[Theorem C]{erw_psc3}} $\bfA\to\calR^+(M)$, the previously studied detection maps $\calR^+(M)\to \bfB$ crucially rely on the existence of a spin structure on the underlying manifold $M$, as their definitions involve the spin Dirac operator.
\medskip

In this article, we consider a more geometrical detection map.
More precisely, we construct for every psc manifold $M$ a cubical approximation $\conc(M)$ of $\calR^+(M)$, called the \emph{concordance space of psc metrics}, together with a comparison map 
\[\calR^+(M)\too \conc(M),\]
building on ideas from the second-named author's PhD-thesis \cite{hertl-thesis}.
An element in the homotopy groups of $\conc(M)$ is represented by the concordance class of a single metric rather than a family of metrics.
Therefore, its homotopy groups are much more tractable than the ones of $\calR^+(M)$.

\medskip

The statement of our main result involves the notion of the \emph{structured cobordism category}.
In order to define it, recall that a \emph{tangential structure} is a fibration $\theta(d)\colon B(d)\to \bo(d)$.
Given such a tangential structure $\theta(d)$, a $\theta(d)$-structure on a manifold $M$ of dimension $q\le d$ is a lift of the classifying map of the stabilised tangent bundle $TM\oplus\underline\bbR^{d-q}$ along this fibration.
One simple case to have in mind is the twofold cover $\bso(d)\to\bo(d)$, where a $\theta(d)$-structure specifies and is specified by an orientation on $TM\oplus\underline\bbR^{d-q}$.
We say that $\theta(d)$ is the \emph{tangential $2$-type of $M$} if $M$ admits a $2$-connected $\theta(d)$-structure and the map $\theta(d)$ is $2$-coconnected.\footnote{Recall that a map $X\to Y$ is called $k$-coconnected, if $\pi_k(X)\to\pi_k(Y)$ is injective and $\pi_q(X)\to\pi_q(Y)$ is bijective for all $q>k$.}
Now, the objects of the \emph{cobordism category} $\Cob_{d}^{\theta}$ are closed $(d-1)$-manifolds and its morphisms are given by $d$-dimensional cobordisms, both equipped with $\theta(d)$-structures.
The $k$-th homotopy group of the twofold loop space $\Omega^2 B\Cob_{d}^\theta$ of its classifying space is given by the cobordism group $\Omega^{\theta,d}_{d+k+1}$ of closed $(d+k+1)$-manifolds $X$ such that the tangent bundle admits a splitting $TX\oplus\underline\bbR^{p}\cong V\oplus \underline\bbR^{p+k+1}$ for some $p\ge0$, where $V$ is a vector bundle of rank $d$ equipped with a $\theta(d)$-structure.
If $\theta(d)$ is weakly equivalent to the pullback of a stable tangential structure $\theta\colon B\to\bo$ along the stabilisation map $\bo(d)\to\bo$, then there is a forgetful map
\begin{equation}\label{eq:forgetful-map-of-bordism-groups} 
  \Omega^{\theta,d}_{d+k+1}\too\Omega^{\theta}_{d+k+1}
\end{equation}
into the ordinary $\theta$-cobordism group $\Omega^{\theta}_{d+k+1}$.
The following is the most general form of our main result.

\begin{bigthm}\label{main:general-result}
  Let $N^{d-1}$ be a compact manifold of dimension $d-1\ge5$ and let $\theta$ be its stable tangential $2$-type.
  Then, there exists a space $\bfX$ such that for all psc metrics $h_0, h_1$ on $N$ for which the space $\calR^+(N\times[0,1])_{h_0,h_1}$ of psc metrics on $N\times[0,1]$ restricting to $h_i+\dt^2$ near $N\times\{i\}$ is nonempty, there is a homotopy commutative diagram
  \begin{equation}
    \begin{tikzcd}
        \Omega^2 B\Cob_{d}^{\theta} \arrow[rr] \arrow[d]
          & & \bfX \arrow[d] \\
        \calR^+(N^{d-1}\times[0,1])_{h_0,h_1} \arrow[rr]
          & & \conc(N^{d-1}\times[0,1])_{h_0,h_1}
    \end{tikzcd}\ 
    \label{eq:homotopy-commutative-diagram-main-theorem}
  \end{equation}
  with the following properties:
  \begin{enumerate}
    \item $\pi_k(\bfX)\cong \Omega^{\theta}_{d+k+1}$.
    \item The map $\Omega^2 B\Cob^{\theta}_{d}\to \bfX$ induces the forgetful map \eqref{eq:forgetful-map-of-bordism-groups} on homotopy groups.
    \item An element $x\in\pi_k(\bfX)\cong\Omega^{\theta}_{d+k+1}$ is mapped to the trivial element in $\pi_k(\conc(N\times[0,1])_{h_0,h_1})$ if and only if the class of $x$ in $\Omega^{\theta}_{d+k+1}$ can be represented by a manifold admitting a psc metric.
  \end{enumerate}
\end{bigthm}

\begin{remark}
  The space $\bfX$ will be constructed as the loop space of a cubical version of Quinn's bordism space constructed in \cite{Quinn1970Thesis} and \cite{Quinn1995Assembly}, see \cref{def:bordism-set-unstructured}.
\end{remark}

We now explain how to derive \cref{main:split-surjection-to-zn} from \cref{main:general-result}; a detailed proof is given in \cref{subsec:split-surjection-on-pi-1}.
We start by noting that for every closed  $d$-manifold $M$, there exists a $(d-1)$-manifold $N$ with the same stable tangential $2$-type as $M$ and two psc metrics $h_0$ and $h_1$ on $N$ such that there is a weak equivalence 
\[ \calR^+(N\times[0,1])_{h_0,h_1}\simarrow \calR^+(M).\]
This follows from \cite[Theorem D]{erw_psc2}, see also \cite[Remark 2.11]{ebertwiemeler}.
For $\theta$ the stable tangential $2$-type of $N$, the split of $\pi_1(M)\twoheadrightarrow \bbZ^m$ yields a $\theta$-structure on every $(d+k+1)$-dimensional coordinate subtorus of $T^m$.
The collection of these subtori generates a subgroup $\bbZ^{\binom{m}{d+k+1}}\subset \Omega^{\theta}_{d+k+1}$ and we show that every representative of a nonzero class in this subgroup admits a map of nonzero degree to $\torus^{d+k+1}$.
Hence, no such representative can admit a psc metric by \cite[Theorem A]{bi-zhu_positive-scalar-curvature-obstructions-via-singular-dimension-descent}.
By property (iii) of \cref{main:general-result}, the composition 
\[\bbZ^{\binom{m}{d+k+1}}\embeds\pi_k(\bfX)\to\pi_k(\conc(M))\]
is therefore injective.
Finally, the subgroup $\bbZ^{\binom{m}{d+k+1}}\subset \Omega^{\theta}_{d+k+1}$ is contained in the image of the forgetful map \eqref{eq:forgetful-map-of-bordism-groups}, which follows from the fact that the torus is parallelizable.
Therefore, by commutativity of the diagram \eqref{eq:homotopy-commutative-diagram-main-theorem}, the nontrivial elements in the image of $\pi_k(\bfX)\to\pi_k(\conc(M))$ are also in the image of the map 
\[\pi_k(\Omega^2 B\Cob_{d}^{\theta})\too\pi_k(\calR^+(M))\too\pi_k(\conc(M)),\]
so $\pi_k(\calR^+(M))$ must contain a free abelian subgroup of rank $\binom{m}{d+k+1}$.

\medskip 

Many existing methods for detecting nontrivial elements in homotopy groups of the space $\calR^+(M)$ for high-dimensional compact manifolds ultimately rely on obstructions to the existence of positive scalar curvature.
Our main result provides a common geometric framework for such detection arguments.

\subsection{Further applications of \cref{main:general-result}}

We give two further applications illustrating our main results.
Both of these are derived in a manner similar to \cref{main:split-surjection-to-zn}.
The first provides rational computations if the underlying manifold is spin or totally nonspin, extending results previously obtained by index-theoretic methods.
The second illustrates how an arbitrary obstruction to positive scalar curvature can be transformed into a secondary obstruction for studying $\calR^+(M)$.

\subsubsection*{Rational computations}
For $G$ a finitely presented group, the Atiyah--Bott--Shapiro orientation for spin manifolds induces a map from the spin cobordism group of $BG$ to the connective real $K$-homology of $BG$:
\begin{align*}
  \abs\colon\Omega^\Spin_{m}(BG)\too \ko_{m}(BG)
\end{align*}
If $m\ge5$, then by results of Führing and Stolz \cite{Fuhring_A-smooth-variation-of-BaasSullivan-theory-and-positive-scalar-curvature, stolz_simplyconnected}, there exists a subgroup $\ko^+_m(BG)\subset\ko_m(BG)$ such that each closed $m$-dimensional spin manifold $X$ with fundamental group $G$ admits a psc metric if and only if $\abs(X)\in \ko^+_m(BG)$.
There is an analogous subgroup $H^+_m(BG)\subset H_m(BG)$ with the same property for closed oriented manifolds with fundamental group $G$ whose universal cover does not admit a spin structure.

\begin{bigthm}\label{main:spin-totally-nonspin-application}
  Let $k\ge0$ and let $M$ be a closed manifold of dimension $d\ge6$ admitting a psc metric $g$.
  \begin{enumerate}
    \item If $M$ admits a spin structure, then there is a surjection
    \[\pi_k(\calR^+(M),g)\otimes\bbQ\twoheadrightarrow \left(\faktor{\ko_{k+d+1}(BG)\ }{\ \ko^+_{k+d+1}(BG)}\right)\otimes\bbQ.\]
    \item If $M$ is orientable and the universal cover of $M$ does not admit a spin structure, then there is a surjection
    \[\pi_k(\calR^+(M),g)\otimes\bbQ\twoheadrightarrow \left(\faktor{H_{k+d+1}(BG)\ }{\ H^+_{k+d+1}(BG)}\right)\otimes\bbQ.\]
  \end{enumerate}
\end{bigthm}
We note that both maps only exist upon rationalisation of homotopy groups; in particular, they are not induced by a map of spaces.
\begin{remark}
  Part (i) of \cref{main:spin-totally-nonspin-application} yields a generalisation of \cite[Theorems B and C]{erw_psc2}; see \cref{rem:compare-to-elements-from-erw_psc2}.
  In \cite{erw_psc2}, it is shown that the composition of the ABS-orientation from above with the periodisation map and the Baum--Connes assembly map factors through the space $\calR^+(M)$, giving the following diagram on homotopy groups.
  \[
  \begin{tikzcd}
    \pi_k(\Omega^2 B\Cob_{d}^{\theta})\otimes\bbQ \ar[r]\ar[d] & {\ko_{k+d+1}(BG)}\otimes\bbQ\ar[r] & \KO_{k+d+1}(BG)\otimes\bbQ\ar[d]\\
    \pi_k(\calR^+(M))\otimes\bbQ\ar[rr,->,"\mathrm{inddiff}_g^G"] & & \KO_{k+d+1}(C^*G)\otimes\bbQ
  \end{tikzcd}
  \]
  The upper composition is surjective, provided that $G$ satisfies the rational Baum--Connes conjecture, is torsion-free, and its homological dimension is small compared to $k$, thus proving surjectivity of the lower horizontal map.
  There are no assumptions on $G$ in \cref{main:spin-totally-nonspin-application} (i), and we note that the group $\ko^+_{k+d+1}(BG)$ is always contained in the kernel of the last two maps.

  \medskip

  To the best of our knowledge, part (ii) of \cref{main:spin-totally-nonspin-application} has no analogue in the literature, besides some sporadic results about path components like \cite{kastenholz_reinhold}.
\end{remark}

\subsubsection*{From primary obstructions}
To emphasize the passage from primary to secondary obstructions described above, we present the following application.
Here, we translate an arbitrary obstruction to the existence of positive scalar curvature into a nontrivial element in a homotopy group of $\conc(M)$ and $\calR^+(M)$ for suitable $M$.

\begin{bigthm}\label{main:from-primary-obstructions}
  Let $X$ be a closed manifold of dimension $m\ge7$ that does not admit a psc metric and let $d\in\{6,\dots, m-1\}$.
  Then, for every closed psc  manifold $M$ of dimension $d$ that has the same stable tangential $2$-type as $X$, the manifold $X$ yields a nonvanishing element $0 \neq x \in \pi_{m-d-1}(\conc(M))$.
  If, additionally, there exists a vector bundle $V\to X$ of rank $d$ such that for some $q\ge0$ we have $TX \oplus\bbR^{q}\cong V\oplus\bbR^{m-d+q}$, then $x$ lifts to a nonvanishing element $0 \neq \hat{x} \in \pi_{m-d-1}(\calR^+(M))$.
\end{bigthm}

\subsection{Outline of the proof}

To explain the proof of \cref{main:general-result}, we begin by recalling some results from \cite{erw_psc3}.
There, the authors define the \emph{positive scalar curvature cobordism category} $\Cob^{\theta,+}_{d}$, an analogue of the cobordism category, where the objects and morphisms carry psc metrics and the psc metrics on morphisms are collared.
This has an obvious forgetful functor to the ordinary cobordism category.
By \cite[Theorem C]{erw_psc3}, after passing to certain subcategories $\Cob^{\theta,+,2,1,\rst}_{d}\subset\Cob^{\theta,+}_{d}$ and $\Cob^{\theta,2,1}_{d}\subset\Cob^{\theta}_{d}$, the loop space of the homotopy fiber of the forgetful functor is weakly equivalent to a union of path components $\calR^+(N\times[0,1])_{h_0,h_0}^{\rst}\subset\calR^+(N\times[0,1])_{h_0,h_0}$, that is 
\[\calR^+(N\times[0,1])_{h_0,h_0}^{\rst}\simeq\Omega\hofib\left(B\Cob^{\theta,+,2,1,\rst}_{d}\to B\Cob^{\theta,2,1}_{d}\right).\]
Note that the inclusion functor induces a weak equivalence $B\Cob^{\theta,2,1}_{d}\simeq B\Cob^{\theta}_{d}$ by results of Galatius--Randal-Williams \cite[Theorems 3.1 \& 4.1]{grw_stable_moduli_spaces}.
Using the fiber transport we thus obtain the following composition
\begin{equation*}
  \Omega^2 B\Cob^{\theta}_{d}\simarrow \Omega^2 B\Cob^{\theta,2,1}_{d}\too \calR^+(N\times[0,1])_{h_0,h_0}^{\rst}\embeds\calR^+(N\times[0,1])_{h_0,h_0}.
\end{equation*}
This is precisely the left-hand vertical map in \eqref{eq:homotopy-commutative-diagram-main-theorem}.

\medskip

In order to construct the space $\bfX$ and the remaining maps from \eqref{eq:homotopy-commutative-diagram-main-theorem}, we construct cubical cobordism sets $\bord_\bullet^{\theta}(d-1)$ and analogues $\bord_\bullet^{\theta,+}(d-1)$ involving psc metrics.
Similar cobordism spaces have been introduced and studied by Quinn; see \cite{Quinn1970Thesis} and \cite{Quinn1995Assembly}.
Roughly speaking, an $n$-cube in $\bord_\bullet^{\theta}(d-1)$ is given by an $(n+d-1)$-manifold $W$ with corners with a combinatorial structure on the (topological) boundary mimicking the combinatorial structure of the boundary of an $n$-cube; see \cref{def:bordism-set-unstructured} and \cref{def:cubical-bordism-set-with-tangential-structures} for the precise definition.
Its psc analogue $\bord_\bullet^{\theta,+}(d-1)$ is given similarly, but enriched with psc metrics that are collared near all boundaries and corners; see \cref{def:bord-plus}.
The space $\bfX$ is then defined to be the twofold loop space of the geometric realisation of $\bord_\bullet^{\theta}(d-1)$.
The main step in the proof of \cref{main:general-result} is the construction of a (homotopy) commutative diagram
\begin{equation}\label{eq:commutative-diagram-from-cob-to-bord}  
  \begin{tikzcd}
    B\Cob^{\theta,+,2,1,\rst}_{d}
    \arrow[rr]
    \arrow[d]
    && B\Cob_{d}^{\theta,2,1}
    \arrow[d]
    \\
    {\bigl|\bord_\bullet^{\theta,+}(d-1)\bigl|}
    \arrow[rr]
    && {\bigl|\bord_\bullet^{\theta}(d-1)\bigl|}.
  \end{tikzcd}
\end{equation}
In order to construct this square, we begin by replacing the involved (psc) cobordism spaces $\bord_\bullet^\theta(d-1)$ and $\bord_\bullet^{\theta,+}(d-1)$ by the corresponding \emph{cubical path categories}; see \cref{def:pathcat-for-bord} and \cref{def:pathcat-for-bord+}.
Likewise, we replace cobordism categories $\Cob_{d}^{\theta}$ and $\Cob_{d}^{\theta,+}$ by cubical approximations in \cref{defn - cubical cobordism category}.
At the level of ordinary cobordism categories, there is an evident functor between these approximations.
However,  for the positive scalar curvature analogue we need an additional \emph{speed constraint} on the psc cobordism category; see \cref{def: slow psc cob cat}.
In this way, we can ensure that a family $(g_{\bf x})_{{\bf x} = (x_1,\dots,x_n)\in\bbR^n}$ of psc metrics on a manifold $M$ induces a psc metric $g_{\bf x}+\sum\dx_i^2$ on $M\times\bbR^n$.

\medskip

Once \eqref{eq:commutative-diagram-from-cob-to-bord} is established, we show that after taking loop spaces, the homotopy fiber of the bottom horizontal map is weakly equivalent to the concordance space $\conc(N\times[0,1])_{h_0,h_0}\cong \Omega_{h_0}\conc(N)$, for $N$ a $(d-1)$-manifold of tangential $2$-type $\theta$ and $h_0$ a psc metric on $N$.
This is shown by replacing the spaces in the bottom row by weakly equivalent ones and thus turning the bottom horizontal map into the realisation of a Kan fibration
\begin{equation}
  {\bigl|\bord_\bullet^{\theta,2,+}(d-1)\bigr|}\too {\bigl|\bord_\bullet^{\theta,2}(d-1)\bigr|}.
  \label{eq:forgetful-fibration-of-cubical-bordism-sets}
\end{equation}
whose fiber over the base point $N$ is given by the concordance space $\conc(N)$.
The respective fiber transports of the horizontal maps from \eqref{eq:commutative-diagram-from-cob-to-bord} give the vertical maps from \eqref{eq:homotopy-commutative-diagram-main-theorem}.
In order to pass from $\calR^+(N\times[0,1])_{h_0,h_0}$ to $\calR^+(N\times[0,1])_{h_0,h_1}$, that is, to allow for different boundary metrics, we prove an analogue of the additivity theorem for the index-difference from \cite[Theorem 3.16]{berw}.
This requires a careful analysis of the construction of \eqref{eq:commutative-diagram-from-cob-to-bord} and of the induced map on (homotopy) fibers.

\medskip

Finally, we verify the three claimed properties from \cref{main:general-result}.
Property (i) follows from a cut-and-paste argument for cobordism groups (see \cref{prop:homotopy-groups-of-bord}), whereas (ii) follows from the long exact sequence of homotopy groups associated to the fibration from \eqref{eq:forgetful-fibration-of-cubical-bordism-sets}.
Finally, in \cref{sec:mtt-to-mt-on-homotopy-groups}, we analyze the comparison map $B\Cob^\theta_{d}\to\bigl|\bord_\bullet^\theta(d-1)\bigr|$ by comparing the respective Pontryagin--Thom constructions.
This proves property (iii) and completes the proof of \cref{main:general-result}.

\subsection{A space-level Stolz exact sequence}

Given a stable tangential structure $\theta\colon B\to\bo$, Stolz constructs in an unpublished preprint \cite{stolz_concordance} certain cobordism groups\footnote{Stolz employs the notion of supergroups rather than tangential structures.
As he points out, these notions are equivalent and we thus choose to adhere to tangential structures for consistency.} $R_m(\theta)$ together with a long exact sequence
\[
\begin{tikzcd}
    \ldots \arrow[r]
        & \Omega^{\theta}_{m} \arrow[r]
            & \pos_{m}(\theta) \arrow[r]
                \arrow[d, phantom, ""{coordinate, name=Z}]
              &  R_{m}(\theta) \arrow[dll,
                 "{\partial}",
                 swap,
                 rounded corners,
                 to path={ -- ([xshift=2ex]\tikztostart.east)
                 |- (Z) [near end]\tikztonodes
                 -| ([xshift=-2ex]\tikztotarget.west)
                 -- (\tikztotarget)}] \\
            & \Omega^{\theta}_{m-1} \arrow[r]
              & \pos_{m-1}(\theta) \arrow[r]
                & R_{m-1}(\theta) \arrow[r]
                  & \ldots
\end{tikzcd}
\]
where $\Omega^\theta_m$ is the cobordism group of closed $\theta$-manifolds, $\pos_m(\theta)$ is the cobordism group of $\theta$-manifolds with psc metrics up to psc cobordisms.
He goes on to show that the group $R_{d+1}(\theta)$ acts freely and transitively on $\pi_0(\conc(M^d))$ for every closed $d$-manifold $M^d$ with tangential $2$-type $\theta$.
Since Stolz's preprint is currently not publicly available, we give a detailed account of the groups $R_m(\theta)$ and the associated long exact sequence, without claiming originality for these constructions.
Furthermore, we show that there is an isomorphism of long exact sequences comparing Stolz's exact sequence and the long exact sequence of homotopy groups of the fibration from \eqref{eq:forgetful-fibration-of-cubical-bordism-sets}:
\begin{align*}
  \begin{tikzcd}[ampersand replacement=\&]
    \vdots \ar[d] \& \vdots\ar[d]\\
    \Omega_{k+d}^\theta \arrow[r]\arrow[d]
    \& \pi_{k+1}(\bigl|\bord^{\theta,2}_\bullet(d-1)\bigl|) \arrow[d]\\
    R_{k+d}(\theta) \arrow[r]\arrow[d]
    \&\pi_{k}(\conc(M)) \arrow[d]\\
    \pos_{k+d-1}(\theta)\arrow[r]\arrow[d]
    \&\pi_k(\bigl|\bord^{\theta,2,+}_\bullet(d-1)\bigl|)\arrow[d]\\
    \Omega_{k+d-1}^\theta\arrow[r]\arrow[d]
    \& \pi_k(\bigl|\bord^{\theta,2}_\bullet(d-1)\bigl|) \arrow[d]\\
    \vdots \& \vdots
  \end{tikzcd}
\end{align*}
Thus, we obtain a space-level version of the Stolz exact sequence for positive scalar curvature.

\subsection{Outline of the paper}
In \cref{sec:cubical-bordisms-and-psc}, we introduce the concordance space of psc metrics as well as the cobordism sets enriched with tangential structures and positive scalar curvature metrics.
We also verify various Kan properties and identify the concordance space as the fiber of the Kan fibration from \eqref{eq:forgetful-fibration-of-cubical-bordism-sets}.
In  \cref{sec:comparison-to-cobordism-categories}, we construct the comparison map between the classifying space $B\Cob^\theta_{d}$ of the cobordism category and the cubical cobordism set $|\bord_\bullet^{\theta}(d-1)|$ as well as its positive scalar curvature analogue.
This is the main ingredient in the proof of \cref{main:general-result}.
In \cref{sec:action}, we present computational applications leading to the proofs of \cref{main:spin-totally-nonspin-application}, \cref{main:split-surjection-to-zn} and \cref{main:from-primary-obstructions}.
\cref{sec:stolz-exact-sequence} contains the analysis of the induced maps on homotopy groups of the fibration \eqref{eq:forgetful-fibration-of-cubical-bordism-sets} and the comparison to Stolz's exact sequence for positive scalar curvature.
In the appendix, we give an overview of cubical sets (\cref{sec:cubical-sets} and \cref{sec:cubical-categories}).

\medskip

\noindent\textbf{Acknowledgements.} 
The authors would like to thank Johannes Ebert, Wolfgang Steimle, Thomas Schick, and Diarmuid Crowley for their interest and valuable discussions.

\medskip

\noindent\textbf{AI disclosure} The authors used AI to improve the presentation in the introduction, for proofreading and for computational assistance.

\section{Cubical bordism sets and positive scalar curvature}\label{sec:cubical-psc-bordism-sets}
\noindent In this section, we introduce the concordance space of positive scalar curvature metrics on a given compact manifold $M$ as well as cubical bordism sets with and without positive scalar curvature.
We use the notion of cubical sets, which are analogues of simplicial sets modeled on cubes rather than simplices.
For convenience, we give an extended account of cubical sets in \cref{sec:cubical-sets} and restrict ourselves to the basic definition here.
A \emph{cubical set} $\bfX_\bullet$ is a collection of sets $(X_n)_{n\in\bbN}$ together with face maps $\partial_{i}^\eps\colon X_n\to X_{n-1}$ and degeneracy maps $\sigma_i\colon X_{n-1}\to X_{n}$ for $i\in\{1,\dots,n\}$ and $\eps = \pm1$, which satisfy the cubical identities as listed in \eqref{eq:cubical-identities}.
For $\interval=[-1,1]$, consider the projection $p_i\colon \interval^n\to\interval^{n-1}$ omitting the $i$-th coordinate and the inclusion $\delta_i^\eps\colon\interval^{n-1}\to\interval^n$ setting the $i$-th coordinate equal to $\eps$.
The \emph{geometric realization} of a cubical set $\bfX_\bullet$ is defined as
\begin{equation*}
    |\bfX_\bullet| = \faktor{\bigl(\amalg_{n\ge0}X_n\times \interval^n\bigr)\ }{\ \sim}, \qquad 
\end{equation*}
where the equivalence relation is generated by
\begin{equation*}
    (\partial_i^\eps x, t) \sim ( x, \delta_i^\eps t) \quad \text{ and } \quad (\sigma_jx,t) \sim (x,p_jt).
\end{equation*}

\subsection{The concordance space}
\begin{defn}\label{def:concordance-space}
  Let $M$ be a compact manifold.
  We define the cubical set $\concind{\bullet}(M)$ to consist of the following sets:
  \[
    \concind{n}(M) = \left\{g\text{ psc metric on }M \times\bbR^n\colon\begin{matrix}
      \exists\ \rho>0\text{ such that, for all }\\
      (i,\eps)\in  \{1,\dots,n\} \times \bbZ_2\\
      g|_{\{\eps\cdot x_i> \rho\}} = g_{i,\eps} + \dx_i^2\\
      \text{for some } g_{i,\eps}\in \concind{{n-1}}(M)
    \end{matrix}\right\}
  \]
  with face- and degeneracy maps given by
  \begin{align*}
    &\partial_{i}^\eps\colon g \mapsto g_{i,\eps}\\
    &\sigma_i\colon g \mapsto p_i^\ast g + \mathrm{d} x_{i}^2,
  \end{align*}
  where $p_i \colon \bbR^{n} \rightarrow \bbR^{n-1}$, $(x_1,\dots,x_{n}) \mapsto (x_1,\dots, \hat{x}_i,\dots,x_{n})$ is the projection.
  If $\partial M\not=\varnothing$, we additionally require every psc metric to be cylindrical in a collar neighborhood of $\partial M\times\bbR^n$, with respect to the collar coordinate.
  We write
  \[\conc(M)\coloneqq \bigl|\concind{\bullet}(M)\bigr|\]
  for its geometric realization, and we call this realization the \emph{concordance space of psc metrics on $M$}.
\end{defn}
If $M$ does not admit a psc metric, then $\conc(M)=\varnothing$.
To work efficiently with the concordance space, we make use of the fact that it is a \emph{Kan set}.
This has been shown in the second-named author's PhD thesis \cite[Theorem A]{hertl-thesis} for closed manifolds.
We provide an alternative proof for all compact manifolds in \cref{sec:cubical-bordisms-and-psc}.
\begin{prop}\label{cor:pscbord is kan}
  If $M$ is compact, then $\concind{\bullet}(M)$ is a  Kan set.
\end{prop}
We refer to \cref{def: Kan Set} for the definition of a Kan set.
The important point for us is that the homotopy groups of the geometric realization of a Kan set admit a combinatorial description.
That is, an element in the $k$-th homotopy group of a Kan set $\bfX_\bullet$ is represented by an element in $X_k$ whose faces are equal to degenerations of the base point:
\[\pi_k(X_\bullet,x_0) = \faktor{\{x\in X_k\ |\ \partial_{i}^\eps x =x_0 \text{ for all }(i,\eps)\}}{\sim},\]
where we use the short notation $x_0 = \sigma_{k-1}\circ\dots\sigma_0(x_0)\in X_{k-1}$ and the equivalence relation is given by:
\[
  x\sim y :\iff \exists z\in X_{k+1}\quad\text{with}\quad\partial_1^+ z = x,\ \partial_1^- z = y\text{ and }\partial_i^\eps z = x_0 \text{ for all }i\ge 2.
\]

\begin{remark}
  The combinatorial description of homotopy groups explained above yields the following:
  \begin{itemize}
    \item[-] $\pi_0(\concind{\bullet}(M))$ is the set of concordance classes of positive scalar curvature metrics on $M$.
    This set was studied in \cite{stolz_concordance}, where it was denoted by $\widetilde\pi_0(\calR^+(M))$.
    \item[-] $\pi_n(\concind{\bullet}(M),g_0) = \{g \in \concind{n}(M) \, : \, \partial_j^\omega g = g_0 + \sum\dx_i^2 \} / \sim$ is the set of relative concordance classes of metrics that are given by $g_0 + \sum\dx_i^2$ outside the product of $M$ with a large enough cube.
  \end{itemize}
\end{remark}

Let $M$ be a compact manifold with boundary $\partial M$ and let $\iota\colon \partial M\embeds M$ be the inclusion.
Then we obtain a collection of maps
\[
  \res_n\colon\concind{n}(M)\too\concind{n}(\partial M),\qquad g\mapsto (\iota\times\id_{\bbR^n})^*g
\]
which are well-defined because we assumed that all psc metrics in $\concind{n}(M)$ are cylindrical with respect to the collar coordinate.
Since these maps commute with all face and degeneracy maps, they assemble to a cubical map
\[\res_\bullet\colon \concind{\bullet}(M)\too\concind{\bullet}(\partial M).\]
The analogous map $\calR^+(M)\to\calR^+(\partial M)$ for the space of psc metrics is a Serre-fibration, see \cite{Chernysh_A-quasifibration-of-spaces-of-positive-scalar-curvature-metrics,Ebert-Frenck_The-GromovLawsonChernysh-surgery-theorem}.

\begin{prop}\label{prop:res-is-a-kan-fibration}
  The map $\res_\bullet$ is a Kan-fibration.
\end{prop}

This implies that the geometric realization of $\res_\bullet$ fits into a long exact sequence consisting of the  homotopy groups of $\conc(M)$, $\conc(\partial M)$ and the fiber of $\res_\bullet$, see \cref{lem:long-exact-sequence}.
We again postpone the proof to \cref{sec:cubical-bordisms-and-psc}.

\subsection{Cubical bordism sets and tangential structures}
\begin{figure}[ht]
  \begin{tikzpicture}
    \node at (0,0) {\includegraphics[width=.8\textwidth]{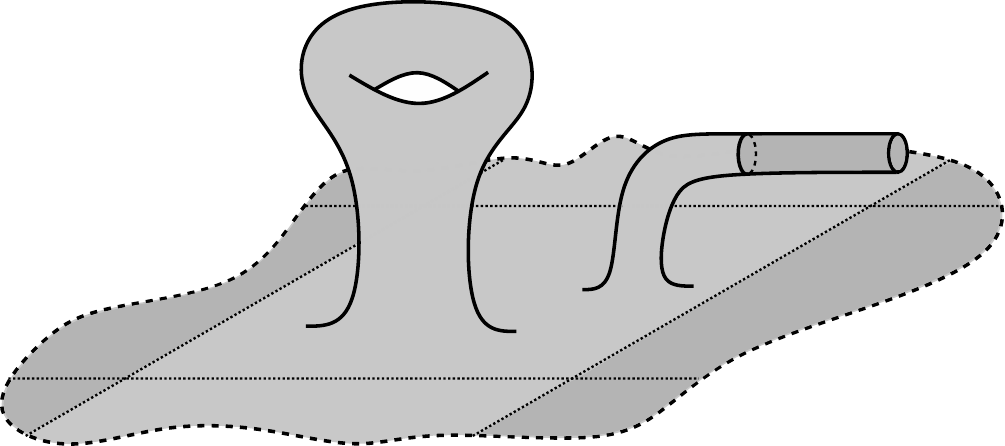}};
    \node at (-3,1.8) {$W$};
    \node at (5,-1.2) {\color{darkgray}$W_{i}^+\times[R,\infty)$};
    \node at (-4.4,0) {\color{darkgray}$W_{i}^-\times(-\infty,-R]$};

    \node (0) at (3,-2.2) {$\{x_i=R\}$};
    \draw[-stealth, bend left=20] (0.west) to (0.5,-1.8);
    \node (1) at (-2,-2.6) {$\{x_i=-R\}$};
    \draw[-stealth, bend left=20] (1.west) to (-4.2,-2);  
  \end{tikzpicture}
  \caption{An element in $\bord_n(d-1)$ for $n=2$ and $d=0$.}\label{fig:element-in-bord}
\end{figure}

\begin{defn}\label{def:bordism-set-unstructured}
  Let $d-1\ge0$.
  We define the \emph{cubical bordism set of $(d-1)$-manifolds} $\bord_\bullet(d-1)$ as follows:
  $\bord_n(d-1)$ is the set of $(n+d-1)$-dimensional manifolds $W$ in $\bbR^\infty\times\bbR^n$ for which there exists an $R\in\bbR_{>0}$ such that $W \cap (\bbR^\infty \times R \cdot \interval^n)$ is compact and such that for all $i\in\{1,\dots,n\}$ there exist $W_{i}^{\pm1}\in\bord_{n-1}(d-1)$ such that
  \begin{align*}
    W\cap\underbrace{(\bbR^\infty\times\bbR^{i-1}\times [R,\infty)\times \bbR^{n-i})}_{\eqqcolon B^+(R,i)} &= W_{i}^{+1}\times[R,\infty),\\
    W\cap\underbrace{(\bbR^\infty\times\bbR^{i-1}\times (-\infty,-R]\times \bbR^{n-i})}_{\eqqcolon B^-(R,i)} &= W_{i}^{-1}\times(-\infty,-R].
  \end{align*}
  See \cref{fig:element-in-bord} for a visualisation.
  The face maps $\partial_i^\eps\colon\bord_n(d-1)\to \bord_{n-1}(d-1)$ are given by $W\mapsto W_{i}^\eps$.
  To define the degeneracy maps $\sigma_i\colon \bord_{n-1}(d-1)\to \bord_n(d-1)$ consider for $i\in\{1,\dots,n\}$ the linear map 
  \[
    A_i\colon\bbR^n\to\bbR^n,\quad e_j\mapsto\begin{cases}
      e_j   &\text{ if } j<i\\
      e_{j+1} &\text{ if } i\le j<n\\
      e_i   &\text{ if } j=n
    \end{cases}
  \]
  which rearranges the coordinates.
  We define the map $\sigma_i$ by $W\mapsto(\id_{\bbR^\infty}\times A_i)(W\times\bbR)$, that is $\sigma_i(W)$ is the infinite cylinder over $W$ in the $i$-th direction.
  We call $W\in \bord_n(d-1)$ a \emph{cubical cobordism of dimension $(n+d-1)$ with faces $\partial_i^\eps W$}.
\end{defn}

\begin{prop}\label{prop:Bord Kan set}
  $\bord_\bullet(d-1)$ is a Kan set.
\end{prop}

\begin{figure}[ht]
  \begin{tikzpicture}
    \node at (0,0) {\includegraphics[width=.8\textwidth]{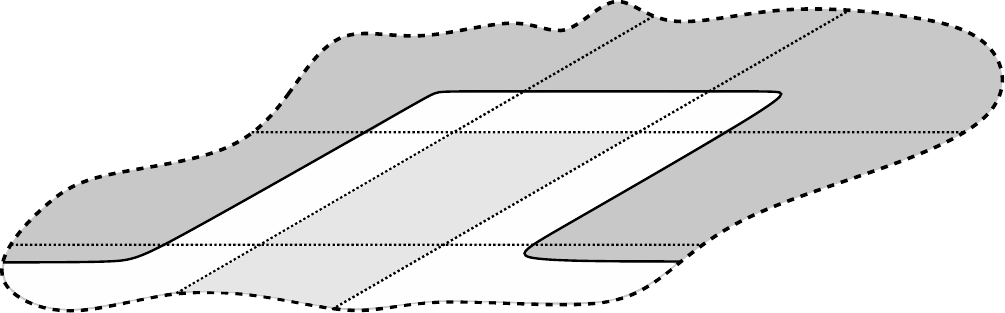}};
    \node at (0.7,0.45) {$V$};
    \node at (3.5,1) {$W'$};
    \node at (-.8,-.5) {$C_{i,-1}(R)$};
  \end{tikzpicture}
  \caption{Constructing the fill-in for $\bord_\bullet(d-1)$}\label{fig:fill-in-for-bord}
\end{figure}

\begin{proof}
  Let $\horn_{i,\eps}^n \to \bord_\bullet(d-1)$ be a cubical horn for which we need to find a filler.
  We will use the criterion from \cref{lem:kan-criterion-element-wise}, which gives an element-wise description of cubical $n$-horns.
  To this end, let $n\in\bbN$, $i\in\{1,\dots,n\}$ and $\eps\in\{\pm1\}$ be given.
  A collection $x_{j,\omega}$ as in \cref{lem:kan-criterion-element-wise} assembles to a manifold with acute and obtuse corners
  \[W\subset (\bbR^\infty\times\bbR^n)\setminus (\bbR^\infty\times C_{i,\eps}(R))\]
  for $C_{i,-1}(R) = [-R,R]^{i-1}\times (-\infty,R]\times[-R,R]^{n-i}$ and $C_{i,+1}(R) = [-R,R]^{i-1}\times [-R,\infty)\times[-R,R]^{n-i}$,, see \cref{fig:fill-in-for-bord}.
  By smoothing the corners, we obtain a manifold $W'$ homeomorphic to $W$ and which agrees with $W$ outside of a large enough cube.
  Its boundary is given by
  \[V^{n+d-2}\subset(\bbR^\infty\times\bbR^n)\setminus (\bbR^\infty\times C_{i,\eps}(R)),\]
  see \cref{fig:fill-in-for-bord}.
  Extending the collar of $W'$, we get an extension of $W'$ to a submanifold of $\bbR^\infty\times\bbR^n$, which is the desired fill-in.
\end{proof}

Next, we define versions of $\bord_\bullet(d-1)$ incorporating tangential structures.
For $m\ge0$ let $\bo(m)$ denote the classifying space for vector bundles of rank $m$ and let $U_m\to \bo(m)$ denote the universal vector bundle of rank $m$.
Furthermore, let $\bo$ be the colimit of the stabilization maps $\bo(m)\to\bo(m+1)$.
\begin{defn}\label{def:tangential-structure}
  \emph{A tangential structure} is a fibration $\theta(m)\colon B(m)\to\bo(m)$, and a \emph{stable tangential structure} is a fibration $\theta\colon B\to \bo$.
\end{defn}

Note that a stable tangential structure $\theta\colon B\to \bo$ yields a family of tangential structures via $\theta(m)\colon B(m)\coloneqq \theta^{-1}(\bo(m))\to \bo(m)$. 

\medskip

Given a tangential structure $\theta(m)\colon B(m)\to\bo(m)$ and a vector bundle $V\to X$ of rank $q\le m$, we define a $\theta(m)$-structure on $V$ to be a lift $\ell\colon X\to B(d)$ of the classifying map $\tau\colon X\to\bo(m)$ of the bundle $V \oplus\underline\bbR^{m-q}$.
The definition for a stable tangential structure is analogous.
We next define an enrichment $\bord_\bullet^{\theta}(d-1)$ of the cubical sets $\bord_\bullet(d-1)$ incorporating $\theta$-structures.
\begin{defn}\label{def:cubical-bordism-set-with-tangential-structures}
  Let $\theta\colon B\to\bo$ be a stable tangential structure.
  We define
  \[
    \bord_n^{\theta}(d-1)\coloneqq \left\{(W,\ell_W)\ \left| \begin{matrix}
        W\in\bord_n(d-1)\text{ and } \\
        \ell_W \text{ is a collared $\theta$-structure on $TW$}
      \end{matrix} 
      \right.\right\}, 
  \]
  where a $\theta$-structure $\ell_W$ is called \emph{collared} if it satisfies the following:
  there exists an $R>0$ such that for all $(i,\eps)$, we have 
  \[TW\cong TW^{\eps}_i\oplus\underline{\bbR}\text{ when restricted to }W\cap(\bbR^\infty\times B^\eps(R,i))\]
  and the $\theta$-structure of $\ell_W$ over this region is independent of the $\bbR$-coordinate, that is, it is given by the stabilization of a $\theta$-structure on $W_{i}^\eps$.
\end{defn}
The additional requirement ensures well-definedness of the face maps which are induced by the assignment $\ell_W\mapsto \ell_{W_i^\eps}$, whereas the degeneracy maps are given by stabilization.
Note that, for $\theta=\id\colon\bo\to\bo$, we have $\bord_\bullet^\theta(d-1) \simeq \bord_\bullet(d-1)$ since the classifying map of the tangent bundle is unique up to homotopy.

\medskip

We also need the following cubical subset of $\bord_\bullet^\theta(d-1)$ defined by a connectivity condition on $\theta$-structures.

\begin{defn}
  We define the cubical set $\bord_\bullet^{\theta,k}(d-1)\subset\bord_\bullet^\theta(d-1)$ by the condition that all $\theta$-structures $\ell_W\colon W\to B$, including the ones induced on the faces, in \cref{def:cubical-bordism-set-with-tangential-structures} are $k$-connected.
\end{defn}

\begin{lemma}\label{prop:BordismSpaceKan}
  $\bord^{\theta,k}_\bullet(d-1)$ is a Kan set.
\end{lemma}
\begin{proof}
  We use the same filling as before and we note that the inclusion of $V$ into the prolonged collar is a homotopy equivalence.
  Therefore, the induced $\theta$-structure on $V$ can be extended to this collar and it remains to verify that $V$ satisfies the right connectivity assumption on the $\theta$-structure.
  
  \medskip

  To do so, we first observe the following: If $X,X'\subset A$ are open and $f\colon X\to Y$, $f'\colon X'\to Y$ and $f|_{X\cap X'}=f'|_{X\cap X'}$ are all $k$-connected, then $f\cup f'\colon X\cup X'\to Y$ is $k$-connected.
  We start by observing that surjectivity of the composition $\pi_k(X)\to \pi_k(X\cup X')\to \pi_k(Y)$ implies surjectivity of the second map.
  Therefore, it suffices that $\pi_p(X\cup X')\to\pi_p(Y)$ is an isomorphism for $p<k$.
  For $k=1$ and hence $p=0$, this follows trivially, so we may assume that $k\ge2$.
  Since the maps $f$, $f'$ and $f|_{X\cap X'}$ induce isomorphisms on $\pi_p$, the inclusions $X\cap X'\embeds X,X'$ also induce isomorphisms on $\pi_p$.
  Therefore, both inclusions $X\cap X'\embeds X$ and $X\cap X'\embeds X'$ are $(k-1)$-connected.
  By the theorem of Blakers--Massey \cite[Theorem 4.23]{Hatcher_Algebraic-topology}, this implies that the inclusion $X\embeds X\cup X'$ is $(k-1)$-connected, too.
  In particular, the first map in the factorisation $f\colon X\embeds X\cup X'\to Y$ of $f$ induces an epimorphism on $\pi_p$ for $p<k$.
  If $a\in\ker(\pi_p(X\cup X')\to \pi_p(Y))$, then there exists a preimage $b\in\pi_p(X)$ which is in the kernel of $\pi_1(X)\to\pi_1(Y)$, too.
  By injectivity of the latter map, it follows that $b=0$ and hence $a=0$.

  \medskip

  The proof of \cref{prop:BordismSpaceKan} is now finished by the observation that $V$ is given as the union of manifolds along their faces, all of which satisfy the correct connectivity assumption.
  By a slight thickening, we may assume that these are union of open sets.
  Hence, both $V$ and the prolonging of $W'$ from the proof of \cref{prop:Bord Kan set} satisfy the same connectivity assumption by the above observation.
\end{proof}

In order to compare $\bord^{\theta,k}_\bullet(d-1)$ and $\bord^{\theta}_\bullet(d-1)$, recall that a space $A$ is said to be \emph{of type $F_k$}, if it is weakly homotopy equivalent to a $CW$-complex with finite $k$-skeleton.

\begin{lemma}\label{lem:bord-connectivity-equivalence}
  The inclusion $\bord^{\theta,k}_\bullet(d-1)\to\bord^{\theta}_\bullet(d-1)$ is a weak homotopy equivalence if $k<\frac {d-1}2$ and $B$ is of type $F_k$.
\end{lemma}

\begin{proof}
  Since both cubical sets satisfy the Kan condition and weak homotopy equivalences can be recognized on (combinatorial) homotopy groups, it suffices to construct a lift of the following diagram (up to homotopy of the bottom horizontal map):
  \begin{equation*}
    \begin{tikzcd}
        \partial\Box^n \arrow[rr] \arrow[d]
          & & \bord^{\theta,k}_\bullet(d-1) \arrow[d] \\
        \Box^n \arrow[rr]\arrow[urr, dashed]
          & & \bord^\theta_\bullet(d-1)
    \end{tikzcd}
  \end{equation*}
  This amounts to showing the following:
  Given an element $W\in\bord_n^\theta(d-1)$, such that the restriction of the $\theta$-structure to $\partial_i^\eps W$ is $k$-connected for every pair $(i,\eps)$, there exists a $V\in\bord_n^{\theta,k}(d-1)$ and a cubical cobordism $X\in\bord^\theta_{n+1}(d-1)$ with $\partial_{n+1}^-X = W$, $\partial_{n+1}^+X = V$ and $\partial_i^\eps X = \partial_i^\eps W\times\bbR$ for all $i\le n$ and $\eps=\pm1$.
  The strategy in constructing $X$, and hence $V$ is to perform $\theta$-surgeries on $W$ away from the boundary to inductively increase the connectivity of the structure map $\ell_W$ of $W$.
  The traces of these surgeries will yield the cubical cobordism $X$.

  \medskip

  Let us thus assume that $\ell_W$ is $p$-connected for some $-1\le p<k$ and assume we are given a commutative diagram of the following form:
  \begin{equation}\label{eq:lifting-diagram-for-connctivity-of-theta-structures}
    \begin{tikzcd}
      S^p \arrow[rr,"\alpha"] \arrow[d]
      & & W \arrow[d, "\ell_W"] \\
      D^{p+1} \arrow[rr, "A"]
      & & B.
    \end{tikzcd}
  \end{equation}
  First, by the dimension assumption, $\alpha$ may be chosen to be an embedding by general position, and we may assume that $\alpha$ does not meet a small enough collar of any boundary of $W$ but rather maps into its interior, otherwise it can be pushed into the interior of $W$ by an isotopy.
  Furthermore, $[\alpha]$ is in the kernel of $\pi_p(\ell_W)$ and so the composition $\theta\circ\ell_W\circ\alpha$ is homotopic to a constant map.
  Since this composition is the classifying map for the restriction of the stable tangent bundle to $\alpha(S^p)$, we obtain for some $q\ge0$ that the normal bundle $\nu$ of $\alpha$ in $W$ satisfies,
  \[\underline{\bbR}^{n+d-1+q}\cong TW|_{\alpha(S^p)}\oplus\underline{\bbR}^q\cong TS^p\oplus\nu\oplus\underline{\bbR}^q\cong \nu\oplus\underline{\bbR}^{p+q}.\]
  Therefore, $\nu$ is stably trivial.
  Since $\nu$ is of rank $n+d-1-p> p$ and the inclusion $\bo(n+d-1-p)\embeds\bo$ is $p$-connected, the stably trivial bundle $\nu$ is actually trivial.
  Hence, we may extend $\alpha$ to an embedding $\alpha_\ext\colon S^p\times D^{n+d-1-p}\embeds W$.
  We perform surgery on $W$ along $\alpha_\ext$ to obtain $W'$ and we note that the class represented by $\alpha$ is trivial in $\pi_p(W')$, hence it is killed by surgery.
  As the framing of the normal bundle is determined by the nullhomotopy of $\ell_W\circ\alpha$ as specialised by \eqref{eq:lifting-diagram-for-connctivity-of-theta-structures}, we also can extend this trivial framing of the normal bundle over the disk $D^{p+1}$.
  Furthermore, this surgery does not create a new class in $\pi_p(W')$, again by the assumption $p<k<\tfrac{d-1}{2}$.
  The $\theta$-structure on $\alpha_\ext(S^p\times D^{n+d-1-p})$ can be extended to $D^{p+1}\times D^{n+d-1-p}$, 
  Hence, we obtain a $\theta$-structure on the trace of $\alpha_\ext$.
  Since all surgeries took place in the interior, this trace gives a $\theta$-cobordism that is trivial in a neighborhood of the boundary.
  
  \medskip

  As $B$ is of type $F_k$, the relative homotopy group $\pi_{p+1}(B,W)$ is a finitely generated $\pi_1(W)$-module by \cite[Lemma 4.4]{lueck-macko_surgery-theory}.
  Choosing a set of generators, we observe that the generators are represented by diagrams of the form \eqref{eq:lifting-diagram-for-connctivity-of-theta-structures}, which can be chosen disjoint by general position.
  We perform the above procedure along all these generators.
  This increases the connectivity of the structure map of $W$ by one and changes $W$ up to $\theta$-cobordism relative to the boundary as desired.
\end{proof}

Finally, let us investigate the homotopy groups of the cubical sets $\bord_\bullet^{\theta}(d-1)$, which, by \cref{lem:bord-connectivity-equivalence}, are isomorphic to the homotopy groups of $\bord_\bullet^{\theta,k}(d-1)$ for $k<\frac {d-1}2$.
To this end, let $\Omega_{m}^\theta$ denote the bordism group of $m$-dimensional $\theta$-manifolds.
It follows immediately from the definition and the Kan property of $\bord_\bullet^\theta(d-1)$ that the set $\pi_0(\bord_\bullet^{\theta}(d-1))$ of path components is isomorphic to $\Omega_{d-1}^\theta$.
More generally, we have the following proposition.

\begin{prop}\label{prop:homotopy-groups-of-bord}
  For $k\ge1$ and any $(M,\ell)\in \bord_0^\theta(d-1)$, the map
  \[
    \Omega^\theta_{d-1+k}\congarrow\pi_k\bigl(|\bord_\bullet^\theta(d-1)|,(M,\ell)\bigr)
  \]
  given by taking the disjoint union with $M\times\bbR^k$ equipped with the $\theta$-structure obtained from stabilizing $\ell$ is an isomorphism of groups.
  Its inverse is given as follows:
  Given $W\in \pi_k\bigl(\bord_\bullet^\theta(d-1),(M,\ell)\bigr)$, choose $\rho>0$ and restrict $W$ to the $\rho$-ball to obtain $W_\rho\coloneqq W\cap(\bbR^\infty\times B_\rho(0))$.
  If $\rho$ is sufficiently large, so that $W$ is cylindrical over the complement of $B_\rho(0)$, then 
  \[\partial W_\rho = W\cap(\bbR^\infty\times \partial B_\rho(0)) = M\times \partial B_\rho(0)\]
  and we glue in $(M\times B_\rho(0))^\op$ equipped with the $\theta$-structure given the $\theta$-structure $\ell^{\st,\op}$ opposite to the stabilisation of $\ell$.
\end{prop}

\begin{remark}
  The opposite $\theta$-structure is given as follows: Since the inclusion $W\embeds W\times[0,1]$ admits a retract, there is a $\theta$-structure on the cylinder over $W$ and it induces a $\theta$-structure $\ell^\op$ on the outgoing boundary.
  With this $\theta$-structure, the double $W\cup W^\op$ is $\theta$-bordant to the cylinder of the boundary of $W$, see \cite[Proposition 3.25]{Frenck_The-action-of-the-mapping-class-group-on-metrics-of-positive-scalar-curvature}.
\end{remark}

\begin{proof}
  For $k\ge1$, elements in $\pi_{k}(\bord_\bullet^\theta(d-1),(M,\ell))$ are represented by (not necessarily compact) $(d-1+k)$-dimensional $\theta$-manifolds $W\subset\bbR^\infty\times\bbR^{k}$ for which there exists an $R>0$ such that $W|_{B^+(R,i)} = M\times \bbR^{k-1}\times [R,\infty)$ and $W|_{B^-(R,i)} = M\times \bbR^{k-1}\times (-\infty,-R]$ for all $i\in\{1,\dots,k\}$.\footnote{See \cref{def:bordism-set-unstructured} for the definition of $B^\eps(R,i)$}
  Two such elements are in relation if there is a bordism $X\in\bbR^\infty\times\bbR^{k+1}$ satisfying the $\partial_{i}^\eps X = \partial_i^\eps W\times\bbR = M\times\bbR^k$ for all $i=1,\dots,k$ and all $\eps=\pm1$.
  The addition $W+W'$ is given by translating $W$ and $W'$ in a coordinate direction and identifying their common product regions in this direction.
  It is thus obvious that disjoint union with $M\times\bbR^k$ induces a homomorphism.

  \medskip

  To see that gluing in $M\times B_\rho(0)$ along the boundary gives a two-sided inverse, we first observe that $M\times S^k \coloneqq M\times B_\rho(0)\cup_\partial M\times B_\rho(0)$, which is the double of the $\theta$-manifold $M\times B_\rho(0)$, is $\theta$-nullbordant in $\Omega^\theta_{d-1+k}$.
  Thus, the composition
  \[
  \Omega^\theta_{d-1+k}\too\pi_k\bigl(\bord_\bullet^\theta(d-1),(M,\ell)\bigr)\too\Omega^\theta_{d-1+k}
  \]
  is the identity.
  For the other composition, note that 
  \[(M\times B_\rho(0))^\op\amalg M\times B_\rho(0)\]
  is again the double of a $\theta$-manifold, namely of $(M\times B_\rho(0))^\op$.
  Therefore, it is $\theta$-bordant to $M\times\partial B_\rho(0)\times[-1,1]$ relative to the boundary, as indicated in \cref{fig:bordism-of-cubes} (see \cite[Prop. 3.25]{Frenck_The-action-of-the-mapping-class-group-on-metrics-of-positive-scalar-curvature} for a proof).
  Since an element in the image of the composition
  \[
  \pi_k\bigl(\bord_\bullet^\theta(d-1),(M,\ell)\bigr)\too\Omega^\theta_{d-1+k}\too\pi_k\bigl(\bord_\bullet^\theta(d-1),(M,\ell)\bigr)
  \]
  is given by closing up the manifold $W_\rho$ and taking the disjoint union with $M\times\bbR^k$, we can remove $M\times B_\rho(0)$ inside the manifold obtained by closing up as well as the embedded $M\times B_\rho(0)\subset M\times\bbR^k$ and replace them with a cylinder over $M\times \partial B_{\rho}(0) = \partial W_\rho$.
  The resulting manifold is diffeomorphic to $W$, which finishes the proof.
  \begin{figure}[ht]
    \begin{tikzpicture}
      \node at (0,0) {\includegraphics[width=.9\textwidth]{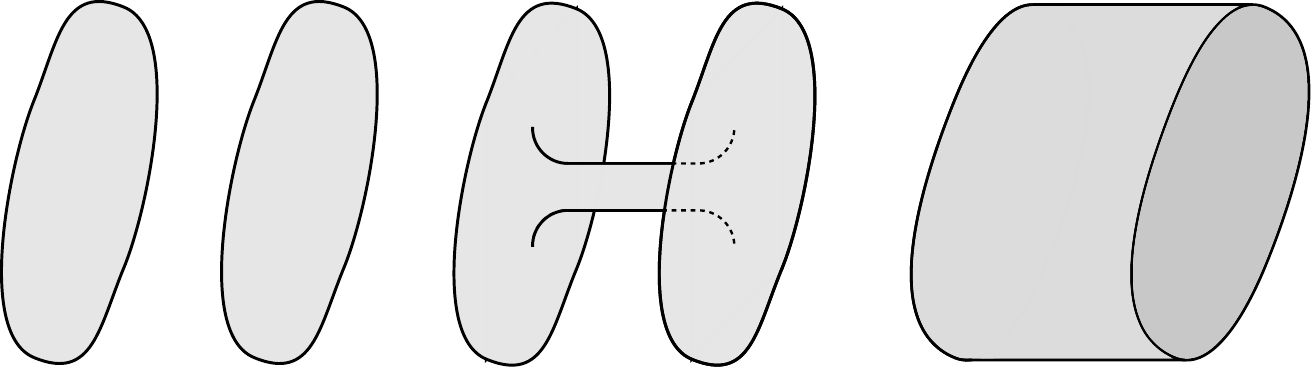}};
      \node at (2,0) {$\sim$};
      \node at (-2.2,0) {$\sim$};
      \node at (-4.8,-2.2) {$B_\rho(0)\amalg B_\rho(0)$};
      \node at (4.3,-2.2) {$[-1,1]\times\partial B_\rho$};
    \end{tikzpicture}
    \caption{The surgery from $B_\rho(0)\amalg B_\rho(0)$ to $[-1,1]\times\partial B_\rho(0)$}\label{fig:bordism-of-cubes}
  \end{figure}
\end{proof}

\begin{remark}
  For $\pi_1$ this was already observed in \cite[Prop. 3.26 and Cor. 3.28]{Frenck_The-action-of-the-mapping-class-group-on-metrics-of-positive-scalar-curvature} in a slightly more general form.
\end{remark}

\subsection{Cubical bordism sets and positive scalar curvature}\label{sec:cubical-bordisms-and-psc}
In this subsection we define the cubical bordism set enriched by metrics of positive scalar curvature and its analogue incorporating tangential structures.
\begin{defn}\label{def:bord-plus}
  Let $\bord_\bullet^{\theta,k,+}(d-1)$ be the cubical set defined as follows:
  \[
    \bord_n^{\theta,k,+}(d-1) = \left\{(W,\ell_W,g)\ \left|\ \begin{matrix}
      (W,\ell_W)\in \bord_n^{\theta,k}(d-1),\\
      g\text{ collared psc metric on }W 
    \end{matrix}
    \right.\right\},
  \]
  where we call a psc metric on $W$ \emph{collared}, if there exists an $R>0$ such that for all $(i,\eps)$ we have  $g|_{W\cap B^\eps(R,i)}=g_{i,\eps}+\dx_i^2$, where $B^\eps(R,i)$ is defined in \cref{def:bordism-set-unstructured}.
  The face- and degeneracy maps are given by the ones of $\bord_\bullet^{\theta,k}(d-1)$ combined with the assignments $g\mapsto g_{i,\eps}$ and $g\mapsto g+\dx_{n}^2$.
  We write 
  \begin{align*}
    \bord_\bullet^{\theta,+}(d-1) ={} \bord_\bullet^{\theta,-1,+}(d-1) \qquad \text{and} \qquad 
    \bord_\bullet^+(d-1) ={} \bord_\bullet^{\id,+}(d-1).
  \end{align*}
\end{defn}

Many proofs in this section and in this article rely on the (bordism formulation of the) Gromov--Lawson Schoen--Yau surgery theorem for positive scalar curvature and its cobordism formulation, so we recall this theorem.

\begin{thm}[{\cite{Gromov-Lawson_The-classification-of-simply-connected-manifolds-of-positive-scalar-curvature},\cite{schoenyau_classical}}]\label{thm:cobordism-theorem-for-psc}
  Let $M_0,M_1$ be compact manifolds of dimension at least $5$, possibly with boundary and corners and let $g_0$ be a psc metric on $M_0$.
  \begin{enumerate}
    \item If $M_1$ is obtained from $M_0$ by performing surgeries in the interior of codimension at least $3$, which happens away from the boundary, then $M_1$ carries a psc metric $g_1$, which equals $g_0$ near the common boundary of $M_0$ and $M_1$.
  \end{enumerate}
  Let furthermore $W\colon M_0\leadsto M_1$ be a cobordism from $M_0$ to $M_1$ which is trivial over the boundary and the corners of $M_0$ and $M_1$.
  \begin{enumerate}
    \item[(ii)] If the tangential $2$-type $\theta$ of $M_1$ extends to $W$, then $M_1$ admits a psc metric $g_1$.
    \item[(iii)] If the inclusion $M_1\embeds W$ is $2$-connected, then $W$ admits a psc metric which extends $g_0$ on $M_0$ and is of product form near both boundaries.
  \end{enumerate}
\end{thm}
Regarding (ii), we note that it is always possible to make the embedding $M_1\embeds W$ $2$-connected by performing surgeries on the interior of $W$, see \cite[Appendix B]{HebestreitJoachim_twisted-spin-cobordism-and-positive-scalar-curvature} or \cite[Proposition 6.3]{Ebert-Frenck_The-GromovLawsonChernysh-surgery-theorem}.
For the proof of part (ii), see \cite[Theorem 1.5]{Ebert-Frenck_The-GromovLawsonChernysh-surgery-theorem} and a proof of part (iii) can be found in \cite{gajer} or \cite[Proposition B.1]{Frenck_The-doubling-conjecture-for-positive-scalar-curvature}.

\medskip

If $k< d-3$, then $d-1-p\ge d-1-k\ge3$ and hence all surgeries performed in the proof of \cref{lem:bord-connectivity-equivalence} are of codimension at least $3$, we observe that an application of \cref{thm:cobordism-theorem-for-psc} (iii) gives an extension of a given psc metric onto the traces of those surgeries.
Thus, given a psc metric on the manifold $W$, the cobordism $X$ constructed in that proof carries a psc metric extending the given one. 
Since $\bord^{\theta,+}_\bullet(d-1)$ and $\bord^{\theta,k,+}_\bullet(d-1)$ are also Kan sets as shown below in \cref{lem:bord-+-is-kan}, the same proof gives the following.
\begin{lemma}\label{lem:bord-connectivity-equivalence-with-psc}
  The inclusion $\bord^{\theta,k,+}_\bullet(d-1)\to\bord^{\theta,+}_\bullet(d-1)$ is a weak homotopy equivalence if $k<\min(d-3,\tfrac {d-1}2)$ and $B$ is of type $F_k$.
\end{lemma}
There is a similar description of the homotopy groups of $\bord^{\theta,+}_{\bullet}(d-1)$, but the proof is more involved and less direct than the one given in \cref{prop:homotopy-groups-of-bord}.
It will be given in \cref{sec:stolz-exact-sequence}.

\medskip

The following is our first major technical result.
\begin{prop}\label{lem:psc kan-fibration}
  For $d\ge6$, the forgetful cubical map 
  \begin{equation}\label{eq:forgetful-kan-fibration}
    \pi\colon\bord^{\theta,2,+}_\bullet(d-1)\to \bord^{\theta,2}_\bullet(d-1)
  \end{equation} 
  is a Kan-fibration.
\end{prop}
We remark that the map $\pi$ need not be surjective, but rather its image consists of a collection of path components. 
This is similar to the case of a Serre fibration.

\begin{remark}
  \begin{enumerate}
    \item 
    \cref{lem:psc kan-fibration} fails if the connectivity assumption is dropped.
    Without this assumption, for $\theta\colon\bspin\to\bo$ the proposition would imply that the fiber over the empty manifold, which is the terminal cubical set and whose realisation is contractible, would be homotopy equivalent to the fiber over the sphere.
    It would follow that every psc metric on the sphere is concordant to the round metric.
    This is known to be false in dimensions above 5 and concgruent to $0$, $1$, $3$ or $7\mod 8$.
    \item We give an explicit description of the induced long exact sequence of homotopy groups in \cref{lem:fiber-transport-identification}.
  \end{enumerate}
\end{remark}

Before proving \cref{lem:psc kan-fibration}, we present a minor application.
Given a Kan-fibration $p\colon E_\bullet\to B_\bullet$ where $B_\bullet$ is Kan, the total space $E_\bullet$ and the fiber $F_\bullet = p^{-1}(b_0)$ are Kan, too, see \cref{lem:kan-fibration-Kan sets}.
The fiber of the forgetful map $\bord^{\theta,2,+}_\bullet(d-1)\to \bord^{\theta,2}_\bullet(d-1)$ over a manifold $(M,\ell)$ (with a $2$-connected structure map $\ell$) is canonically homeomorphic to the concordance space $\concind{\bullet}(M)$.

Given a manifold $M$, the second stage of the Moore--Postnikov tower for the classifying map of the stable tangent bundle defines a the stable tangential $2$-type of $M$.
Thus, the Kan-property of $\bord^{\theta,2,+}_\bullet(d-1)$ and more importantly of $\concind{\bullet}(M)$ follows immediately from \cref{lem:psc kan-fibration}, at least for $\dim(M)\ge5$ and if $M$ is closed.
We remark that this does not prove \cref{cor:pscbord is kan} in full generality.

\begin{cor}\label{cor:homotopy-type-of-concordance-space-bordism-class}
  For a closed manifold $M$ of dimension $d-1\ge5$, the cubical set $\concind{\bullet}(M)$ is Kan and its (weak) homotopy type only depends on the $\theta$-bordism class of $M$.
\end{cor}

The second half of \cref{cor:homotopy-type-of-concordance-space-bordism-class} follows from \cref{prop:homotopy-groups-of-bord} and the observation that over a path component of the base of a Kan-fibration all fibers are weakly homotopy equivalent.

\begin{remark}
  \cref{cor:homotopy-type-of-concordance-space-bordism-class} can be seen as an analogue of the parametrized bordism theorem for positive scalar curvature due to Chernysh, see \cite{Chernysh_On-the-homotopy-type-of-the-space-mathcalRM,Ebert-Frenck_The-GromovLawsonChernysh-surgery-theorem}.
  Ebert--Wiemeler have shown that the homotopy type of the space $\calR^+(M)$ is independent of the $\theta$-bordism class in the cases $B=\bspin$ and $B=\bso$.
  There are some extensions of the spin-case to $B=\bspin\times BG$ for free and free abelian groups \cite[Theorem 4.5]{ebertwiemeler} and to cyclic groups \cite[Theorem A]{Mantione_on-r-+-M-for-spin-manifolds-with-cyclic-fundamental-group}.
  In \cite[Conjecture C]{ebertwiemeler} it has been conjectured that the same is true in general, namely that the homotopy type of the space $\calR^+(M)$ only depends on the tangential $2$-type of $M$.
  In \cite[Section 9]{erw_psc3}, it is observed that this conjecture would be implied by a positive resolution of the \emph{concordance-implies-isotopy}-conjecture.
  Since the analogue of this conjecture is true by definition, it seems likely that \cref{cor:homotopy-type-of-concordance-space-bordism-class} can be strengthened to give the analogue of  \cite[Conjecture C]{ebertwiemeler} for the concordance space.
\end{remark}

\begin{proof}[Proof of \cref{lem:psc kan-fibration}]
  Consider the following lifting commutative outer square for which we wish to find a dashed lift:
  \begin{equation}\label{diag:lifting-diagram-for-kan-fibration-of-bordism-sets}
      \begin{tikzcd}
          \horn_{i,\eps}^n \arrow[r] \arrow[d] 
            & \bord_\bullet^{\theta,2,+}(d-1) \arrow[d] \\
          \Box^n \arrow[r]\ar[ru, dashed]
            & \bord_\bullet^{\theta,2}(d-1).
      \end{tikzcd}
  \end{equation}
  That is, we are given a $\theta$-manifold $W\subset\bbR^\infty\times\bbR^{n}$ of dimension $d-1+n$ such that there exists an $R>0$ such that $W|_{B^+(R,i)} = W_i^{+1}\times [R,\infty)$ and $W|_{B^-(R,i)} = W_i^{-1}\times (-\infty,-R]$\footnote{See \cref{def:bordism-set-unstructured} for the definition of $B^\eps(R,i)$} and such that $W \cap \bbR^\infty \times R \interval^n$ is compact.
  Furthermore, we have a $2$-connected $\theta$-structure on $W$ and the restriction of the structure map to any face of $W$ is $2$-connected as well.
  Finally, there is a psc metric $g$ on the union of all restrictions $W|_{B^\pm(\rho,j)}$ for every $(j,\omega)\not=(i,\eps)$, which is collared near infinity in all coordinate directions.

  \medskip

  We need to find an $\tilde R\ge R$ and an extension $\tilde g$ of the restriction of $g$ to the union of $W|_{B^{\rho}(\tilde R,j)}$ to a psc metric on all of $W$.
  Note that it suffices to have this $\tilde g$ equal to $g$ at infinity in all coordinate directions, so we may change $g$ in the collared region before extending it.
  The key step for the proof is the following lemma.
  It guarantees the existence of a hypersurface $H\subset W$ and an extension of the restriction of the metric $g$ to the complement of a large enough cube, to one which is collared near $H$.
  Its proof is inspired by the proof of the corner rounding theorem from \cite[Theorem 2.6.1]{erw_psc2}.

  \begin{lemma}\label{lem:hypersurface-exists}
    Let $i$, $\eps$, $R$, $W$ and $g$ be as above.
    Then, there exists a $\rho>0$ and a hypersurface 
    \[H\subset\{x\in\bbR^n\colon -\eps\cdot x_i\ge \rho \text{ or } |x_j|\ge \rho \text{ for some }j\not=i\}\subset\bbR^n\setminus \rho\cdot I^n\]
    which divides $\bbR^n$ into two components $U\cup_H V$, such that
    \[(0,\dots,0,-4\eps\rho,0,\dots,0)\in U\] and a Riemannian metric $\tilde g$ on $W\cap(\bbR^\infty\times U)$ such that the following hold:
    \begin{enumerate}
        \item $H\setminus 3\rho\cdot \interval^n = \{\eps\cdot x_i=2\rho\}\setminus 3\rho\cdot \interval^n $.
        \item $\tilde g = g$ on $W\cap(\bbR^\infty \times \bbR^n\setminus(U\cap4\rho\cdot \interval^n))$ and $\tilde g$ is collared near $H_W\coloneqq W\cap(\bbR^\infty\times H)$, that is $\tilde g = h+\dt^2$ for $h$ a psc metric on $H_W$.
        \item $\scal(\tilde g)>0$.
    \end{enumerate}
  \end{lemma}
  \begin{figure}[ht]
    \begin{tikzpicture}
      \node at (0,0) {\includegraphics[width=.8\textwidth]{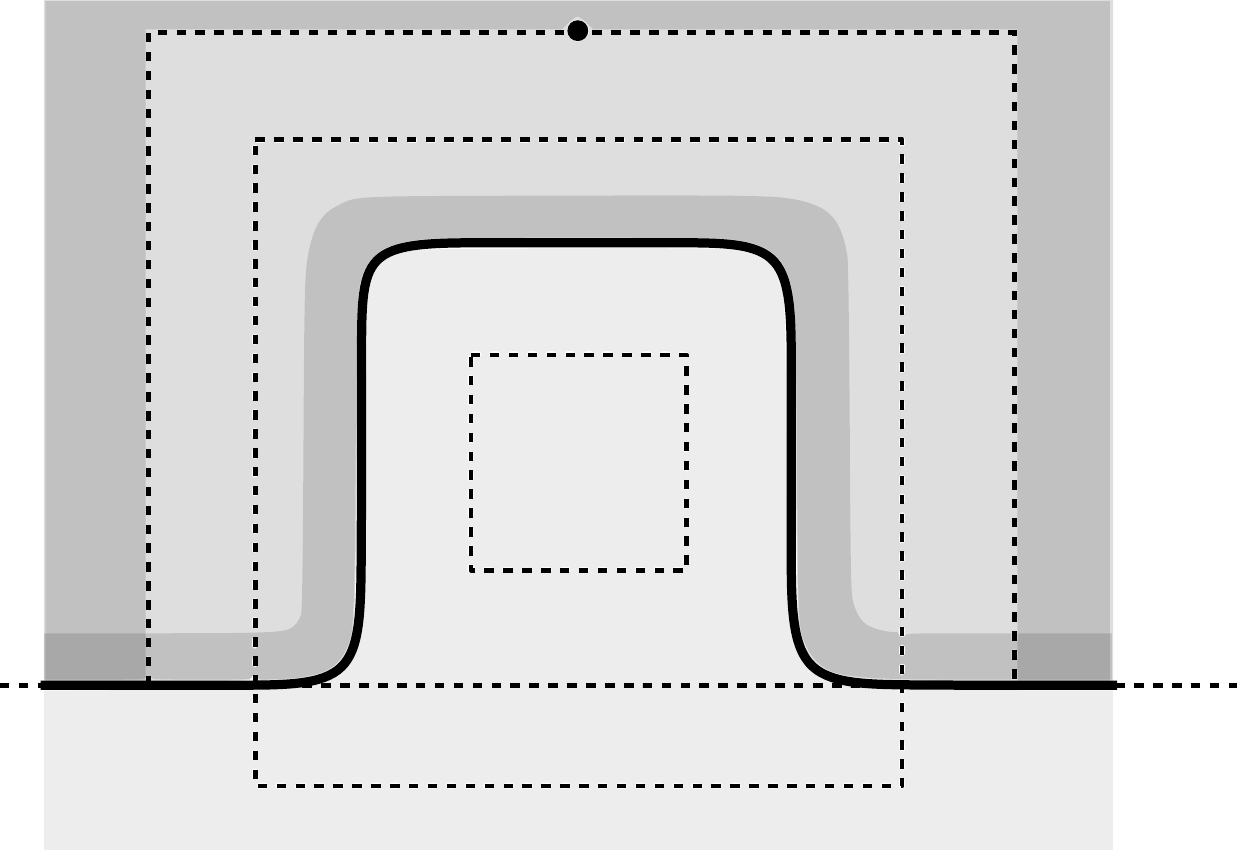}};
      \node at (2.9,2) {$U$};
      \node at (-.3,3.8) {$(0,\dots,0,-4\eps\rho,0,\dots,0)$};
      \node at (2.9,-3) {$V$};
      \node at (-1.8,-1.5) {$H$};

      \node at (-.3,-.9) {$\rho\cdot I^n$};
      \node at (-.3,-2.6) {$3\rho\cdot I^n$};
      \node at (5,-2.5) {$\{\eps\cdot x_i = 2\rho\}$};

      \node[rotate=90] at (-4.5,1) {$\tilde g = g$};
      \node[rotate=90] at (-2.4,0) {$\tilde g = h+\dt^2$};
    \end{tikzpicture}
    \caption{The hypersurface $H\subset\bbR^n\setminus \rho\cdot I^n$.}
    \label{fig:hypersurface-lemma}
  \end{figure}

  Assuming \cref{lem:hypersurface-exists} for now, we can finish the proof of \cref{lem:psc kan-fibration}.
  We start observing that the manifold $W$ can be interpreted as a cobordism from $H_W$ to $W_{i}^{\eps} = W\cap \{x_i=\eps\cdot 4\rho\}$ relative to their common boundaries and corners, which are given by the restrictions of $\partial_{j}^\omega$ for $j\not=i$ and $\omega=\pm1$.
  We further note that this bordism as well as its outgoing boundary admit a $2$-connected $\theta$-structure by assumption, see \cref{fig:bordism-in-kan-fibration-proof}.
  \begin{figure}[ht]
    \begin{tikzpicture}
      \node at (0,0) {\includegraphics[width=.7\textwidth]{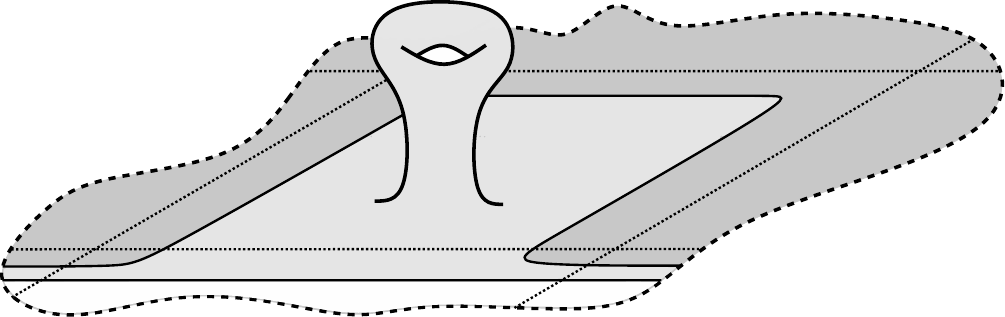}};
      \node at (2.9,0.6) {$H_W$};
      \node  at (-1.9,-.5) {$W$};
      \node (2) at (-2.3,-1.8) {$W_{1}^{-1}$};
      \draw[-stealth, bend right=40] (2.east) to (-1,-1.2);
      \node (0) at (-5.7,-1) {$\partial W_{2}^{-1}$};
      \draw[-stealth, bend right=10] (0.east) to (-4.2,-1.05);
      \node (1) at (2.8,-1) {$\partial W_{2}^{+1}$};
      \draw[-stealth, bend left=10] (1.west) to (0.7,-1.05);
    \end{tikzpicture}
    \caption{Interpreting $W$ as a relative cobordism.}\label{fig:bordism-in-kan-fibration-proof}
  \end{figure}

  We can thus perform $2$-surgeries on the interior of the cobordism portion of $W$ to make the inclusion of outgoing boundary $W_i^\eps$ into $W$ $2$-connected as explained in \cite[Appendix B]{HebestreitJoachim_twisted-spin-cobordism-and-positive-scalar-curvature} or \cite[Proposition 6.3]{Ebert-Frenck_The-GromovLawsonChernysh-surgery-theorem}.
  This yields a modified manifold $W'$ which can be interpreted as a cobordism from $H_W$ to $W_i^\eps$ which is trivial near the boundary and corners.
  Furthermore, the inclusion of the outgoing boundary $W_i^\eps \embeds W'$ is $2$-connected and an application of \cref{thm:cobordism-theorem-for-psc} (iii) then delivers a psc metric $G$ on $W'$ extending $h$.

  \medskip

  Finally, in order to get a psc metric on $W$, we simply observe that the reverse of a $2$-surgery is a $(d-1+n-3)$-surgery on a $(d-1+n)$-manifold, so its codimension is given by $3$.
  Therefore, since $W'$ admits a psc metric, so does $W$ by \cref{thm:cobordism-theorem-for-psc} (i) and this new psc metrics agrees with $G$ away from the cobordism portion of $W$.
  This finishes the proof up to constructing the hypersurface $H$ and the metric $\tilde g$ from \cref{lem:hypersurface-exists}.
\end{proof}

\begin{proof}[Proof of \cref{lem:hypersurface-exists}]
  Consider the subspace $\{\eps x_i \geq 4R\} \cup 4R\cdot \interval^n$ of $\bbR^n$, given by a cube glued onto the half-plane bounded by $\{\eps x_i= 4R\}$.
  Its boundary $H_0$ is a manifold with corners.
  We choose a smoothing $H_1\subset\bbR^n$ of $H_0$, such that for all $j\in\{1,\dots,n\}$ we have 
  \[\{|x_{k}|\le3R\text{ for all }k\not=j\} \cap H_1 = \{|x_{k}| \le 3R \text{ for all }k\not=j\}\cap H_0,\]
  that is $H_1=H_0$ over the cylindrical elongations of the cube $3R\cdot I^n$ in every coordinate direction.
  We also require that for every $j\in\{1,\dots,n\}$ we have 
  \[H_1\cap \{|x_j|\le 3R\} = (H_1 \cap\{x_j = 0\})\times [-3R,3R] \]
  and
  \[H_1\cap \bbR^n\setminus6R\cdot \interval^n = H_0\cap \bbR^n\setminus6R\cdot \interval^n = \{\eps x_i = 4R = \mathrm{const}\}.\]
  That is, the smoothing only happens inside 
  \[6R\cdot I^n\setminus \bigcup_{j=1}^n\{|x_{k}| <3R \text{ for all }k\not=j\}\]
  and is cylindrical in the strip $\{|x_j|\le 3R\}$, see \cref{fig:hypersurface-construction-for-filling-constructions} for a visualisation.
  Note, that $H_1$ bounds a submanifold $U_1$ of $\bbR^n$ which contains the point $(0,\dots,0,-8\eps R,0,\dots,0)$.
  \begin{figure}[ht]
      \begin{tikzpicture}
          \node at (0,0) {\includegraphics[width=.7\textwidth]{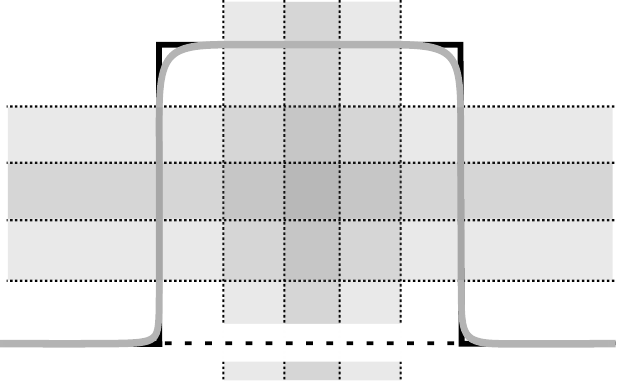}};
          \node(0) at (4,-2.9) {$\{\eps x_i = 4R\}$};
          \draw[-stealth, bend left=30] (0.west) to (1.8,-2.4);
          \node at (-3.5,0) {$\{|x_i| <R\}$};
          \node at (-3.5,0.8) {$\{|x_i| <3R\}$};
          \node(1) at (2.5,3) {$\{|x_j| <R\}$};
          \node(2) at (-2.5,3) {$\{|x_j| <3R\}$};
          \draw[-stealth, bend right=40] (1.west) to (0,2.5);
          \draw[-stealth, bend left=40] (2.east) to (-0.7,2.5);
          \node at (3,2) {$H_0$};
          \node at (4,-1.8) {\color{gray}$H_1$};
          \node at (-2.8,2.3) {$U_1$};
      \end{tikzpicture}
      \caption{The smoothing $H_1$ of the hypersurface $H_0$.}\label{fig:hypersurface-construction-for-filling-constructions}
  \end{figure}

  \medskip
  
  Let $g_H$ be the metric on the smooth hypersurface $H_1$ induced by $g_\eucl$.
  If $(e_j)_{j=1,\dots,n}$ denotes the standard basis of $\bbR^n$, then for every subset $J\subset \{1,\dots,n\}$, we will construct a metric $h_J$ on 
  \[U_1\cap \underbrace{\bigoplus_{j\in J}\ \bbR\cdot e_j}_{\bbR^J\coloneqq},\] such that 
    \begin{enumerate}
    \item[1.] $h_J$ is collared near $H_1$:
      If $g_{H,J}$ is the metric on $H_1\cap\bbR^J$ induced by $g_H$, then $h_J= g_{H,J}+\dt^2$ in a neighborhood of $H_1\cap\bbR^J$,
    \item[2.] $h_J$ is euclidean at infinity:
      $h_J = g_{\eucl}$ outside $U_1\cap[-8R,8R]^n$, and
    \item[3.] $h_J$ is \enquote{inductive}:
      $h_J|_{\{|x_j|\le 2R\}} = h_{J\setminus \{j\}}+\dx_j^2$ for every $j\in J$, where we adopt the convention that $h_\varnothing$ is the unique metric on $\varnothing$.
  \end{enumerate}
  We will construct these metrics by induction on $|J|$.
  For $J=\{j\}$, we simply choose the metric $h_{\{j\}} = \dx_j^2$ on $U_1\cap\bbR\cdot e_j$.  
  For the induction step let $J\subset\{1,\dots,n\}$ be given and assume that $h_I$ is constructed for every set $I\subset\{1,\dots,n\}$ with $|J|>|I|$.
  We partially define the metric $h_{J}$ as follows:
  \begin{itemize}
    \item [-] $h_J\coloneqq g_{H,J}+\dt^2$ near $H_1\cap\bbR^J$.
    \item [-] $h_J\coloneqq g_{\eucl}$ outside of $[-8R,8R]^J$.
    \item [-] For $j\in J$, we define $h_{J} \coloneqq h_{J\setminus\{j\}}+\dx_j^2$ on $U_1\cap(\bbR^{J\setminus\{j\}}\oplus [-2R,2R]\cdot e_j)$
  \end{itemize}
  By 2. and 3. from the induction hypothesis, these metrics agree on the intersections of their domains, thus giving a well-defined metric.
  We extend this metric arbitrarily to all of $U_1\cap\bbR^{J}$, giving the desired family of metrics, see \cref{fig:hypersurface_metric-construction} for a visualisation of the induction start and the (first) induction step.
  We note that this extension is over a compact region, so its curvature is uniformly bounded by some possibly negative constant.
   
  \begin{figure}[ht]
    \begin{tikzpicture}
      \node at (-3.2,0) {\includegraphics[width=.43\textwidth]{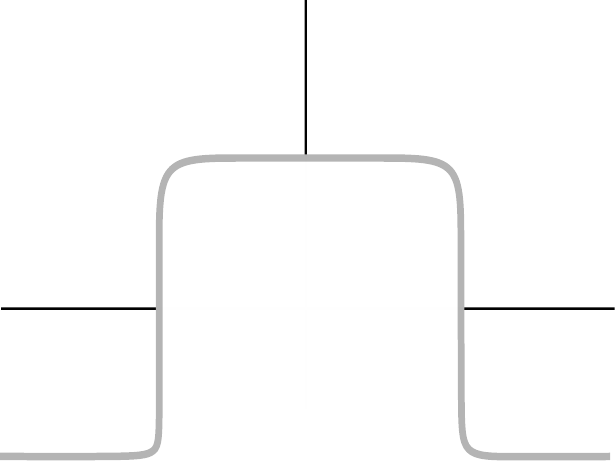}};
      \node at (-5.5,-.3) {$U_1\cap\bbR\cdot e_2$};
      \node at (-5.5,-1) {$h_2 = \dx_2^2$};
      \node at (-4.3,1.7) {$U_1\cap\bbR\cdot e_1$};
      \node at (-4.3,1.2) {$h_1 = \dx_1^2$};
      \node at (-4,-2) {\color{gray}{$H_1$}};

      \node at (3.2,0) {\includegraphics[width=.43\textwidth]{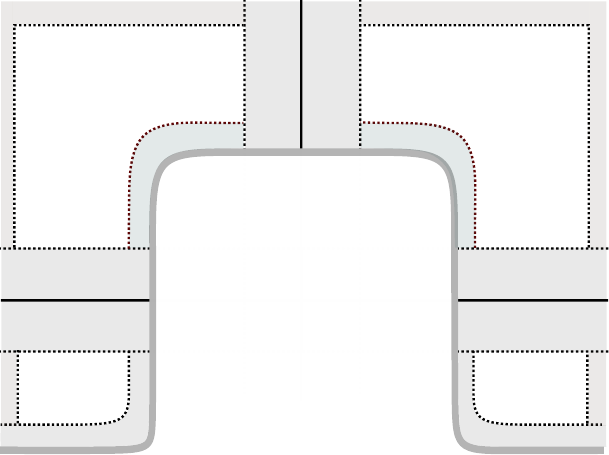}};
      \node at (2,3){$U_1\cap(\bbR\cdot e_1\oplus [-2R,2R]\cdot e_2)$};
      \node(0) at (2,2.6){$h_{\{1,2\}} = h_{\{1\}} + \dx_2^2$};
      \draw[-stealth, bend left = 15] (0) to (3,1.5);
      \node(1) at (1,-2.6){$U_1\cap(\bbR\cdot e_2\oplus [-2R,2R]\cdot e_1)$};
      \node at (1,-3.1){$h_{\{2,1\}} = h_{\{2\}} + \dx_1^2$};
      \draw[-stealth, bend left = 15] (1) to (1,-1);
      \node(3) at (5.3,2.5) {$g_\eucl$};
      \draw[-stealth, bend left=15] (3) to (5,1.9);
      \node(2) at (4.5,-2.8) {$\begin{matrix}
        \text{induced}\\ \text{by }g_H+\dt^2
      \end{matrix}$
      };
      \draw[-stealth, bend left=15] (2) to (5,-1.9);
    \end{tikzpicture}
    \caption{The inductive construction of the metric $\tilde g_1$ for $n=2$, $i=1$ and $\eps=-1$.}
    \label{fig:hypersurface_metric-construction}
  \end{figure}

  \medskip

  For $a>0$, let $S_a\colon \bbR^n\to\bbR^n$, $x\mapsto \tfrac{1}{a}x$ and consider $\tilde g_a\coloneqq a^2S_a^*h_{\{1,\dots,n\}}$.
  Note that for every $J\subset\{1,\dots,n\}$ we have
  \[
    \sum_{j\in J}a^2S_a^*\dx_j^2 = \sum_{j\in J}\dx_j^2.
  \]
  Therefore, if $\iota\colon \bbR^J\embeds \bbR^n$ and $\hat\iota\colon\bbR^{I}\embeds \bbR^J$ are inclusions as coordinate subspaces, then the identity $(\iota\circ\hat\iota)^*\tilde g_a + \sum_{j\in J\setminus I}\dx_j^2 = \iota^*\tilde g_a$ holds.
  Furthermore, if $g_{H_a}$ denotes the metric on $a\cdot H_1$ induced by $g_{\eucl}$, then for every $a>0$, the metric $\tilde g_a$ equals $g_\eucl$ outside of $8aR \interval^n$ and restricts to $g_{H_a}+\dt^2$ near the scaled hypersurface $H_a\coloneqq a\cdot H_1$.
  The hypersurface $H_a$ bounds the scaled submanifold $U_a\coloneqq a\cdot U_1$ of $\bbR^n$.

  \medskip

  We can now construct the desired modification $g_a$ of the metric $g$ on $W$ as follows:
  First, we consider the region \[W\cap(\bbR^\infty \times (U_a\cap\{|x_j|\ge 2aR\text{ for all }j\})),\]
  where all coordinates are large and hence the metric is collared in every coordinate direction.
  Therefore, $g = g_0 + g_{\eucl}$ over each component of $\bbR^\infty \times (U_a\cap\{|x_j|\ge 2aR\text{ for all }j\})$ for some psc metric $g_0$ which may depend on the component.
  We define $g_a\coloneqq g_0 + \tilde g_a$ over this component.
  For $j\in\{1,\dots, n\}$ the metric $g$ decomposes over the region $\bbR^\infty \times(U_a\cap \{|x_{k}|\ge 2aR \text{ for all }k\not=j\})$ as 
  \[g = g_{0,j} + \sum_{k\not=j} \dx_{k}^2,\]
  for a psc metric $g_{0,j}$ that satisfies $g_{0,j} = g_0 + \dx_{j}^2$ near $\{|x_{j}| = 2aR\}$.
  We consider the inclusion $\iota\colon \bbR^{n-1}\embeds \bbR^n$ that sets the $j$-th coordinate to $0$ and we extend $g_a$ over the region $\bbR^\infty \times (U_a\cap \{|x_k|\ge 2aR \text{ for all }k\not=j\})$ via
  \[g_a\coloneqq g_{0,j} + \iota^* \tilde g_a.\]
  By the inductivity property\footnote{See property 3. of $h_{\{1,\dots,n\}}$.} of $\tilde g_a$, we obtain the equality
  \[
  g_{0,j} + \iota^* \tilde g_a = g_0 + \dx_{j}^2 + \iota^* \tilde g_a =  g_0 + \tilde g_a,
  \]
  over a neighborhood of $\bbR^\infty\times \{|x_{j}| = 2aR\}$.
  Therefore, this definition gives a well-defined and smooth metric.
  Inductively replacing the euclidean portion of the metric $g$ by the appropriate pull-back of $\tilde g_a$ along embeddings of coordinate planes gives the desired metric $g_a$.
  We observe that $g_a$ is collared in a neighborhood of $W\cap \bbR^\infty\times H_a$ and that the restriction of $g_a$ to the region $\{|x_{j}|\ge8aR \text{ for some }j\}$ is equal to $g$ by the construction of $\tilde g_1$.
  Thus, $g_a$ defines a filler of $g$.

  \medskip
  
  Let us now estimate the scalar curvature of $g_a$.
  We first observe that for every non-trivial multi-index $\varnothing\not=J\subset\{1,\dots,n\}$ and the inclusion of $\iota\colon\bbR^{|J|}\embeds\bbR^n$ setting all coordinates not in $J$ to $0$, the metric $g_a$ decomposes over $A_J\coloneqq \{|x_j|\ge 2aR\text{ for }j\in J\}\cap\{|x_j|\le 2aR\text{ for }j\not\in J\}$ as follows:
  \[g_a = g_{0,J} + \iota^*\tilde g_a\]
  where $g_{0,J}$ is a psc metric on $W\cap (a\cdot U_1\cap(\bbR^\infty\times\bbR^{\{1,\dots,n\}\setminus J}))$ independent of $a$ and has uniformly positive scalar curvature.
  Since $\scal(\iota^*\tilde g_a) = \frac1{a^2}\scal(\iota^*h_{\{1,\dots,n\}})$, the scalar curvature of $g_a$ is given by 
  \[\scal(g_a) = \scal(g_{0,J}) + \scal\left(\iota^*\tilde g_a\right) = \scal(g_{0,J}) + \frac1{a^2}\scal\left(\iota^*h_{\{1,\dots,n\}}\right)\]
  over $A_J$.
  Since $h_{\{1,\dots,n\}}$ equals $g_\eucl$ outside a compact set, the scalar curvature function $\scal(\iota^*h_{\{1,\dots,n\}})$ is uniformly bounded, independent of the coordinate embedding $\iota$.
  Thus, the final summand converges to $0$ for $a\to\infty$, and hence the scalar curvature of $g_a$ is uniformly positive over this region for $a$ large enough.
  Since $U_a$ is contained in $\bbR^n\setminus (-2aR, 2aR)^n$, it is covered by the sets $A_J$ for $\varnothing\not= J\subset\{1,\dots,n\}$.
  For $a$ sufficiently large, the scalar curvature of $g_a$ is therefore uniformly positive everywhere.
  Choosing such a large $a$ and defining $\rho = 2aR$, $U = U_a$ and $\tilde g = g_a$  finishes the proof.
\end{proof}

With a slight modification, the same proof can be used to show the following lemma which we will use in \cref{sec:stolz-exact-sequence}.

\begin{lemma}\label{lem:another-hypersurface-exists}
  Let $g$ be a psc metric determined by a cubical map $\partial \Box^n\to\conc(M)$, that is $g$ is a psc metric on $M\times(\bbR^n\setminus[-R,R]^n)$ which is collared near infinity in every coordinate direction.
  Then, there exists a $\rho>0$ and a hypersurface
  \[H\subset\bbR^n\setminus[-\rho,\rho]^n\]
  which divides $\bbR^n$ into two components $U\cup_H V$, where $V$ contains the origin, and a Riemannian metric $\tilde g$ on $M\times U$ such that the following hold:
  \begin{enumerate}
      \item $\tilde g = g$ on $M\times(U\setminus [-2\rho,2\rho]^n)$ and $\tilde g$ is collared near $M\times H$.
      \item $\scal(\tilde g)>0$.
  \end{enumerate}
\end{lemma}

\begin{figure}[ht]
  \begin{tikzpicture}
    \node at (0,0) {\includegraphics[width=.6\textwidth]{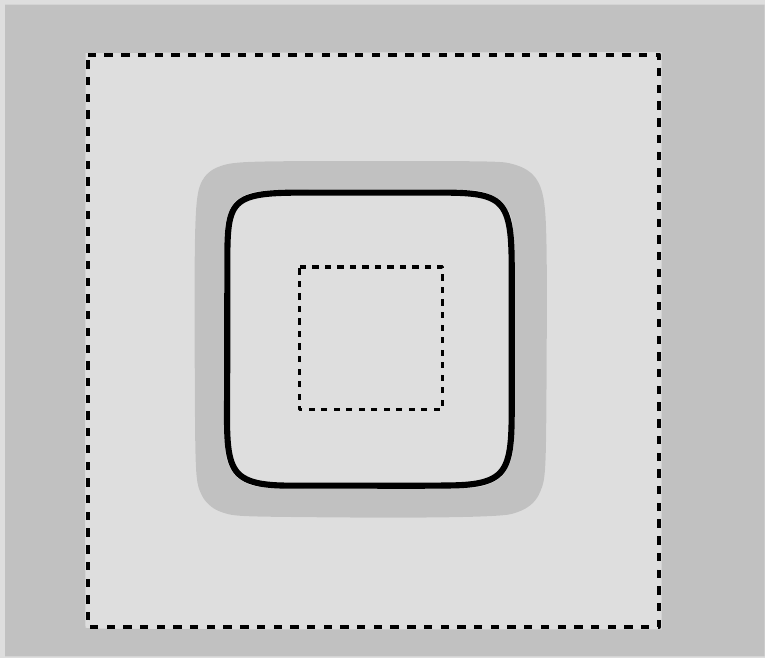}};
    \node at (3.1,2) {$U$};
    \node at (-.5,-1.2) {$V$};
    \node at (1.5,0) {$H$};

    \node at (0,0) {$\rho\cdot I^n$};
    \node at (1.5,-2.6) {$2\rho\cdot I^n$};

    \node at (0,3.1) {$\tilde g = g$};
    \node at (0,1.6) {$\tilde g = h+\dt^2$};
  \end{tikzpicture}
  \caption{The hypersurface $H\subset\bbR^n\setminus \rho\cdot I^n$ from \cref{lem:another-hypersurface-exists}.}
  \label{fig:another-hypersurface-lemma}
\end{figure}

\begin{proof}
  Let us explain the necessary modifications to the proof of \cref{lem:hypersurface-exists}.
  First, we take the hypersurface $H_0\coloneqq\partial[-2R,2R]^n$ and $H_1$ to be a smoothing thereof.
  We perform the same inductive construction to construct a metric $h_{\{1,\dots,n\}}$ satisfying
  \begin{enumerate}
    \item $h_{\{1,\dots,n\}} = g_H+\dt^2$ in a neighbourhood of $H_1$.
    \item $h_{\{1,\dots,n\}} = g_\eucl$ outside of $[-4R,4R]^n$.
    \item $h_{\{1,\dots,n\}}|_{(\bbR^n\setminus [-2R,2R]^n) \cap \{|x_j|\le 2R\}} = h_j + \dx_j^2$ for $j\in\{1,\dots,n \}$ and $h_j$ the metric induced by $h_{\{1,\dots,n\}}$ on $\{x_j=0\}$.
  \end{enumerate}
  Afterwards, the same modification of $g$ yields the desired metric $\tilde g$.
\end{proof}

With a little adjustment of the proof of \cref{lem:psc kan-fibration}, we can now prove that both $\concind{\bullet}(M)$ and $\bord_\bullet^{\theta,+}(d-1)$ in general have the Kan property.
In contrast to the proof of \cref{prop:res-is-a-kan-fibration}, we do not use the surgery theorem for positive scalar curvature here.
This explains why there is no dimension restriction in \cref{cor:pscbord is kan}.

\begin{proof}[Proof of \cref{cor:pscbord is kan}.]
  We again use \cref{lem:kan-criterion-element-wise}, that is, given a collection 
  \[(g_{j,\omega})_{(j,\omega)\not=(i,\eps)}\in\concind{n-1}(M)\]
  of psc metrics on $M\times\bbR^{n-1}$ satisfying ${\partial_j^\omega}g_{k,\eta} = \partial_{k-1}^\eta g_{j,\omega}$ for all $(j,\omega),(k,\eta)\not=(i,\eps)$ with $j<k$.
  For $R>0$ sufficiently large, this collection assembles to a psc metric $g$ on
  \[M\times\{-\eps\cdot x_i\ge R \text{ or } |x_j|\ge R \text{ for some }j\not=i\}.\]
  By \cref{lem:hypersurface-exists}, there exists a $\rho> R$ and a hypersurface $H\subset \bbR^n\setminus\{\eps\cdot x_i\ge \rho \text{ or } |x_j|\ge \rho \text{ for some }j\not=i\}$, which bounds a smooth manifold $U$ and a psc metric $\tilde g$ on $M\times U$ that is equal to the metric $g$ outside a large enough cube and is collared near $M\times H$.
  In the proof of \cref{lem:hypersurface-exists}, the hypersurface $H$ can be chosen diffeomorphic to $M\times\bbR^{n-1}$, since it is constructed as a smoothing of $M\times\bbR^n\cap \{\eps\cdot x_i= \rho \text{ or } |x_j|= \rho \text{ for some }j\not=i\}$.
  Furthermore, the modification of the metric in \cref{lem:hypersurface-exists} only happens in the $\bbR^n$-direction.
  Hence, if $M$ has boundary, the resulting metric $\tilde g$ will still be collared.

  \medskip
  
  We choose a diffeomorphism
  \[\phi\colon M\times\{\eps\cdot x_i\ge\rho\}\congarrow U,\]
  which is the identity outside a large enough cube and sends a geodesic collar of $H$ of some small length $\delta>0$ to $\{\eps\cdot x_i\in[\rho-\delta,\rho]\}$, see \cref{fig:diffeo-for-kan}.
  We define $\Phi\coloneqq\id_M\times\phi$ and observe that the cylindrical extension of the metric $\Phi^*\tilde g$ then gives the desired Kan filler.
  \begin{figure}[ht]
    \begin{tikzpicture}
      \node at (0,0) {\includegraphics[width=.5\textwidth]{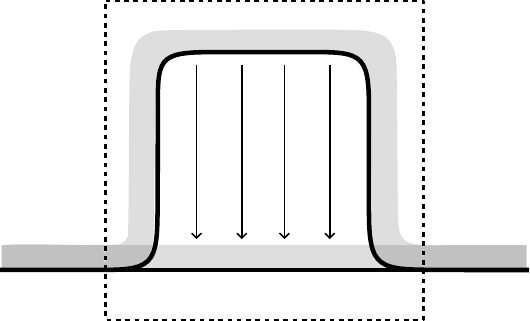}};
    \end{tikzpicture}
    \caption{The diffeomorphism $\Phi$.}
    \label{fig:diffeo-for-kan}
  \end{figure}
\end{proof}

\begin{lemma}\label{lem:bord-+-is-kan}
  $\bord_\bullet^{\theta,+}(d-1)$ is a Kan set.
\end{lemma}

\begin{proof}
  Let $\horn_{i,\eps}^n \to \bord_\bullet^{\theta,+}(d-1)$ be a cubical horn for which we need to find a filler.
  This map determines and is determined by a collection of psc manifolds $(W_{j,\omega},g_{j,\omega}) \in \bord^{\theta,+}_{n-1}(d-1)$ for $(j,\omega)\not=(i,\eps)$, that satisfies ${\partial_j^\omega}(W_{k,\eta},g_{k,\eta}) = \partial_{k-1}^\eta(W_{j,\omega},g_{j,\omega})$ whenever $j<k$.
  For all sufficiently large $R>0$, this collection gives rise to a psc submanifold $(\hat{W},\hat{g}) \subseteq \bbR^\infty \times (\bbR^n \setminus C_{i,\eps}(R))$, where 
  \begin{equation*}
      C_{i,\eps}(R) = [-R,R]^{i-1} \times \eps \cdot [-R,\infty) \times [-R,R]^{n-i}
  \end{equation*}
  is an infinite cuboid with ground surface $ R I^n$.
  Permutation of coordinates induces an isometry
  \begin{equation*}
      \bigl(\hat{W} \cap { \{\omega x_j\ge R\} },\hat{g} \bigr) \cong \bigl(W_{j,\omega} \times \omega \cdot [ R,\infty) , g_{j,\omega} + \dx_j^2\bigr)
  \end{equation*}
  for $(j,\omega)\not=(i,\eps)$.
  Furthermore, we observe that
  \begin{equation*}
      \bigl( \hat{W} \cap \{ \eps x_i\ge R \}  , \hat{g} \bigr) \cong ( \hat{W} \cap \{ x_i = \eps  R \} \times \eps \cdot [ R,\infty), \iota^\ast\hat{g} + \dx_i^2 )
  \end{equation*}
  where $\iota \colon \{ x_i = \eps  R \} \cap \hat{W} \rightarrow \hat{W}$ is the inclusion.
  
  \medskip

  Using Lemma \ref{lem:hypersurface-exists} we find, for a $\rho> R$ and a hypersurface $H \subseteq \bbR^n \setminus C_{i,\eps}( \rho)$ that separates $\bbR^n$ into two components $U \cup_{H} V$ such that $U$ contains the point $-4 \rho\eps\cdot e_i$ with $e_i \in \bbR^n$ the standard vector, and a psc metric $\tilde{g}$ on $\hat W \cap (\bbR^\infty \times U)$ that agrees with $\hat{g}$ on the complement of $4\cdot \rho \interval^n$ inside $W \cap (\bbR^\infty \times U)$ and that is collared near the boundary $\hat{W} \cap (\bbR^\infty\times H)$.
  Since $U$ is a smoothing of the manifold with acute corners,
  we find a diffeomorphism $\Phi \colon U \rightarrow \{\eps x_i \leq \rho\}$ that is the identity on the complement of $5\rho\interval^n$ inside $U$.

  \medskip

  Let $X = \id_W\times \Phi(\hat{W})$ and $h = (\id_W\times\Phi_{i,\eps})_{\ast}(\tilde {g})$.
  The metric $h$ is a psc metric on $X$ that is collared near the boundary $\partial X = X \cap \{x_i = \eps \rho\}$.
  At first, the (inward-pointing) unit normal vector need not be the standard vector (field) $-e_i$  near $\partial X$, but it agrees with it on the complement of $4\rho\cdot \interval^n$.
  However, since the space of all compactly supported vectorfields is contractible, we find a diffeomorphism $\Psi \colon X \rightarrow X$ that is the identity on the complement of $X\cap 5 \cdot \rho\interval^n$ and satisfies that $\Psi^\ast h$ has $-\eps e_i$ as its inward-pointing normal unit vector near $\partial X$, see \cite[Proposition 3.5]{Ebert-Frenck_The-GromovLawsonChernysh-surgery-theorem}.
  So we may assume, to ease the notation, that $h$ had $-e_i$ as unit normal vector to begin with.

  \medskip

  Define $Y := X \cup_{\partial X} \partial X \times \eps [ \rho,\infty)$ and $h_Y = h \, \cup \, h_\partial \oplus \dx_i^2$, where $h_\partial$ is the metric induced by $h$ on the boundary of $X$.
  By construction $(Y,h_Y) \in \bord_n^{\theta,+}(d-1)$ satisfying $\partial_j^\omega(Y,h_Y) = (W_{j,\omega},g_{j,\omega})$ because $(Y,h_Y)$ agrees with $(\hat{W},\hat{g})$ on the set $\{ (y,x) \in \bbR^\infty \times \bbR^n \, : \,  \eps x_i < -5\rho \text{ or } |x_j| > 5 \rho \text{ for some } j \neq i  \}$.
\end{proof}

Finally, let us present the proof of \cref{prop:res-is-a-kan-fibration}, stating that the restriction map $\res_\bullet\colon \concind{\bullet}(M)\to\concind{\bullet}(\partial M)$ is a Kan-fibration.
\begin{proof}
  Consider the following commutative square and the indicated lifting problem:
  \begin{equation*}
    \begin{tikzcd}
      \horn_{i,\eps}^n \ar[rr,"g"] \ar[d] && \concind{\bullet}(M) \ar[d] \\
      \Box^n \ar[rr,"h"] \ar[rru, dashed] && \concind{\bullet}(\partial M) 
    \end{tikzcd}
  \end{equation*}
  Since $\concind{\bullet}(M)$ is a Kan set, we find a filler $G$ for the map $g$, which we can restrict to $\concind{\bullet}(\partial M)$.
  Together with the initial metric $h$ and the isomorphism of cubical sets $\horn_{i,\eps}^{n+1} =  (\horn_{i,\eps}^n \otimes \Box^1) \cup (\Box^n \otimes \{1\}) \cup (\Box^n \otimes \{-1\})$, this gives a cubical map
  \begin{equation*}
      (\res(g) + \dx_{n+1}^2) \cup \res(G) \cup h \colon \horn_{i,\eps}^{n+1} \rightarrow \concind{\bullet}(\partial M) 
  \end{equation*}
  which admits a filler because the target satisfies the Kan condition.

  \medskip

  Let $H \in \concind{n+1}(\partial M)$ be such a filler, so that there is an $R>0$ such that $H = \res(G) + \dx_{n+1}^2$ on $\partial M \times \bbR^n \times \bbR_{\geq R}$ and $H = h + \dx_{n+1}^2$ on $\partial M \times \bbR^n \times \bbR_{\leq -R}$.
  Using $x_{n+1}$ as the collar coordinate of the boundary, the metric $\mathsf{G} := G \cup H|_{M \times \bbR^n \times [-R,R]}$ is an element of $\concind{n}\bigl((\partial M \times [-2R,0]) \cup M\bigr)$.
  An appropriate stretching of the collar neighborhood yields a diffeomorphism between $M$ and $\partial M \times [-2R,0] \cup M$.
  One might be tempted, to pull back the just constructed element with this diffeomorphism, but this will not yield the desired filler as this pulled-back element does not satisfy the required boundary conditions.

  \medskip
  
  Instead, we use the collar stretching diffeomorphism to construct the desired filler as follows: 
  Pick a sufficient large $ R > 0$ such that $\mathsf{G}$ decomposes on the complement of $(\partial M \times [-2R,\eta]) \cup M \times  R I^n$, for some small $\eta > 0$ that is smaller than the collar length of $G \in \concind{n}(M)$.
  By definition, the diffeomorphism we consider, $\kappa$, is the extension by identity of $\id_{\partial M \times \bbR^n}\times f$, where $f \colon [-2R,\eta] \rightarrow [0,\eta]$ is a bijection that restrict to the identity near $\eta$ and to a translation near $\{-2R\}$.
  Therefore, the push-forward $\kappa_\ast \mathsf{G}$ is a product metric near $\{0\} \times \partial M \times  \bbR^n$ and $\kappa_\ast \mathsf{G}$ restricts to $f'(t)^2\dt^2 + g_{j,\omega}$ in a neighbourhood of $[0,\eta] \times \partial M \times \{x_j = \omega  R\}$ for $(j,\omega) \neq (i,\eps)$.
  The psc metrics $f'(t)^2\dt^2 + g_{j,\omega}$ are isotopic to $\dt^2 + g_{j,\omega}$ (relative to $\{0\}\times \partial M \times \bbR^n$ and $\{\eta\}\times \partial M \times \bbR^n$), and we can use these isotopies to produce a metric on $[0,\eta] \times \partial M \times  R'I^n$ for some $R' \gg R$, which can be further elongated to a psc metric on $M \times \bbR^n$ that serves as the desired filler.  
\end{proof}

\section{Comparison to the Cobordism Category}\label{sec:comparison-to-cobordism-categories}
In this section we will give the proof of \cref{main:general-result}.
To this end, let us recall some results from \cite{erw_psc3}.
Here, Ebert--Randal-Williams construct the \emph{positive scalar curvature cobordism category}%
\footnote{
    The objects in $\Cob^{\theta,+}_{d}$ are $(d-1)$-dimensional closed $\theta$-manifolds and the morphisms are $d$-dimensional cobordisms, both endowed with $\theta$-structures and psc metrics which are collared.
    This explains the degree-shift compared to our setup.
    In \cite{erw_psc3}, this category is denoted by $\calP^\theta_{d}$.
    In order to stay consistent with our notation for $\bord^+$, we choose the notation $\Cob^+$ for the psc cobordism category.
}
$\Cob^{\theta,+}_{d}$.
This has a forgetful functor $\Cob^{\theta,+}_{d}\to\Cob_{d}^\theta$ to the ordinary cobordism category.
Under additional connectivity and stability conditions\footnote{See \cite[Definition 2.3.1]{erw_psc3}.}, the loop space of the homotopy fiber of the induced map on classifying spaces over a closed, Riemannian $\theta$-manifold $(N^{d-1},h_0)$ with $2$-connected $\theta$-structure is weakly equivalent to the space of (stable) psc metrics on $N\times[0,1]$ restricting to $h_0$ on both boundary components:
\begin{equation}\label{eq:homotopy-fiber-identification-from-erw}
    \Omega_{h_0}\hofib(B\Cob^{\theta,2,1,+,\st}_{d}\to B\Cob_{d}^{\theta,2,1})\simarrow\calR^+(N\times[0,1])^{\st}_{h_0,h_0},
\end{equation}
where $\Cob^{\theta,2,1,+,\st}_{d}$ and $\Cob_{d}^{\theta,2,1}$ are certain subcategories of $\Cob_{d}^{\theta,+}$ and $\Cob_{d}^{\theta}$.\footnote{See \cite[Definition 3.1.1 and 3.2.2]{erw_psc3}.}
We note that the space $\calR^+(N\times[0,1])^{\st}_{h_0,h_0}$ is a collection of path-components of $\calR^+(N\times[0,1])_{h_0,h_0}$.
The inclusion functor $\Cob^{\theta,2,1}_{d}\to\Cob^{\theta}_{d}$ induces a weak equivalence of classifying spaces.\footnote{See \cite[Theorems 3.1 and 4.1]{grw_stable_moduli_spaces}.}

\medskip

In this section we will construct a square of maps
\begin{equation}\label{eq:map-of-fiber-squences}
    \begin{tikzcd}
          \Omega B\Cob_{d}^{\theta,2,1,+,\st} \arrow[rr] \arrow[d]
            && \Omega B\Cob_{d}^{\theta,2,1} \arrow[d] \\
          {\Omega|\bord^{\theta,+}_\bullet(d-1)|} \arrow[rr]
            && {\Omega|\bord^{\theta}_\bullet(d-1)|}
    \end{tikzcd}
\end{equation}
where the homotopy fibers of the horizontal maps are weakly equivalent to  $\calR^+(N\times[0,1])_{h_0,h_0}^{\st}$ and $\conc(N\times[0,1])_{h_0,h_0}$, respectively.
This construction is carried out in \cref{subsec:pathcats,subsect: Comp Map Cob Cat to Cob Space,subsect: Comp Map psc Cat to psc cob Space}.
Considering the respective fiber transports, we obtain the diagram
\begin{equation}
    \begin{tikzcd}
        \Omega^2 B\Cob_{d}^{\theta,2,1} \arrow[rr] \arrow[d]
          & & \Omega^2|\bord_\bullet^\theta(d-1)| \arrow[d] \\
        \calR^+(N\times[0,1])_{h_0,h_0}^{\st}\arrow[rr]
          & & \conc(N\times[0,1])_{h_0,h_0}
    \end{tikzcd}
\end{equation}
In \cref{subsec:additivity-for-the-concordance-space}, we prove an additivity result for the concordance space and the map $\calR^+(N\times[0,1])_{h_0,h_0}\to\conc(N\times[0,1])_{h_0,h_0}$.
More precisely, for each psc metric $g$ on $N\times[1,2]$ that equals $h_0+\dt^2$ and $h_1+\dt^2$ near the respective boundary components, we construct a homotopy commutative square
\begin{equation*}
    \begin{tikzcd}
        \calR^+(N\times[0,1])_{h_0,h_0} \arrow[rr, "\_\cup g"]\arrow[d]
          && \calR^+(N\times[0,2])_{h_0,h_1}\arrow[d]  \\
        \conc(N\times[0,1])_{h_0,h_0} \arrow[rr, "\_\cup g"]
          && \conc(N\times[0,2])_{h_0,h_1}
    \end{tikzcd}
\end{equation*}
where the horizontal maps are given by gluing in metric $g$ and the left-hand vertical map is the induced map on homotopy fibers from \eqref{eq:map-of-fiber-squences}.
This finishes the proof up to analysing the map $B\Cob^{\theta,2,1}_{d}\to |\bord_\bullet^\theta(d-1)|$ on homotopy groups, which we will do in \cref{sec:mtt-to-mt-on-homotopy-groups}.

\begin{remark}\label{rem:concordance-vs-stable-concordance}
    The necessity of this additivity principle remains even upon replacing the loop space at $h_0$ by the space of paths from $h_0$ to $h_1$.
    In this case, there is an identification analogous to \eqref{eq:homotopy-fiber-identification-from-erw} of the homotopy fiber of the forgetful functor with $\calR^+(N\times[0,1])_{h_0,h_1}^{\st}$.
    As explained above, for every closed manifold $M^d$, there exists a closed manifold $N^{d-1}$ and psc metrics $h_0$, $h_1$ on $N$ such that $\calR^+(M)\simeq\calR^+(N\times[0,1])_{h_0,h_1}$.
    However, it is not known if the existence of a concordance from $h_0$ to $h_1$ implies the existence of a \emph{stable concordance} from $h_0$ to $h_1$.
    Thus, the space $\calR^+(N\times[0,1])_{h_0,h_1}^{\st}$ might be empty, while the space $\calR^+(N\times[0,1])_{h_0,h_1}$ might not.
    In fact, if non-emptiness of $\calR^+(N\times[0,1])_{h_0,h_1}$ would imply non-emptyness of $\calR^+(N\times[0,1])_{h_0,h_1}$, this would confirm  \cite[Conjecture C]{ebertwiemeler}, which states that the homotopy type of the space $\calR^+(M)$ only depends on the tangential $2$-type of the underlying manifold $M$; see \cref{sec:cii-conjecture}.
\end{remark}

\subsection{The path category associated to the cubical cobordism sets}\label{subsec:pathcats}
In order to define the maps $B\Cob_{d}^\theta\to |\bord_\bullet^\theta(d-1)|$ and the respective psc version thereof, we need auxiliary spaces, which will be the classifying spaces of the \emph{path-category associated to} $\bord_\bullet^\theta(d-1)$ and $\bord_\bullet^{\theta,+}(d-1)$.
In order to describe these spaces, let us use the following notation from \cite{erw_psc3}:
For two continuous maps $t_0, t_1 \colon X \rightarrow \bbR$ with $t_0 \le t_1$ pointwise, we define the set
\begin{equation*}
    [t_0,t_1] \times \bbR^\infty \times X := \{ (s,p,x) \in \bbR \times \bbR^\infty \times X \, : \, t_0(x) \leq s \leq t_1(x) \}.
\end{equation*}
The sets $\bbR_{\leq t_0} \times \bbR^\infty \times X$ and $\bbR_{\geq t_1} \times \bbR^\infty \times X$ are defined analogously, and we abbreviate $[t_0,t_0] \times \bbR^\infty \times X$ simply as $\{t_0\}\times \bbR^\infty \times X$.
Note that $\{t_0\}\times \bbR^\infty \times X$ is homeomorphic to $\bbR^\infty \times X$, as it is a graph and diffeomorphic if $t_0$ is smooth.
Furthermore, we define a \emph{block map} $f \colon \bbR^n \rightarrow X$ into some space $X$ to be a  continuous map for which there is an $R>0$ such that for all $j \in \{1,\dots,n\}$ and all $x=(x_1,\dots,x_n)$ satisfying $|x_j|\ge R$, we have
\begin{equation*}
    f(x_1,\dots, x_{j-1},x_j,x_{j+1},\dots,x_n) = f(x_1,\dots,x_{j-1},\mathrm{sgn}(x_j)R, x_{j+1},\dots,x_n).
\end{equation*}
With these notations we can now define the cubical path-categories associated to the (psc-)bordism sets.
A quick recollection of the theory of cubical categories can be found in Appendix \ref{sec:cubical-categories}.

\begin{defn}\label{def:pathcat-for-bord}
    The cubical category $\pathcat(\bord^\theta_\bullet(d-1))$ is defined as follows:
    The set of $n$-cubes of objects consists of triples $(M,{\ell}_M,t)$ satisfying the following.
    \begin{enumerate}
        \item $(M,{\ell}_M) \in \bord_n^\theta(d-1)$.
        \item $t \colon \bbR^n \rightarrow \bbR$ is a smooth block map.
    \end{enumerate}
    The set of $n$-cubes of morphisms consists of the set of all tuples $(W,\ell_W,t_0,t_1)$, where 
    \begin{enumerate}
        \item $(W,{\ell}_W) \in \bord_{n+1}^\theta(d-1)$.
        \item $t_0,t_1 \colon \bbR^n \rightarrow \bbR$ are smooth block maps with $t_0 \leq t_1$.
        \item The projection $W \subseteq \bbR \times \bbR^\infty \times \bbR^n\to \bbR^n$ is \emph{of product form outside of} $[t_0,t_1]\times \bbR^\infty \times \bbR^n$, which means that there exists an $\eps>0$ such that
        \begin{align*}
            W \cap (\bbR_{\leq t_0+\eps} \times \bbR^\infty \times \bbR^n) &= \bbR_{\leq t_0+\eps} \times M_0 \subseteq \bbR \times \bbR^\infty \times \bbR^n, \\
            W \cap (\bbR_{\geq t_1-\eps} \times \bbR^\infty \times \bbR^n) &= \bbR_{\geq t_1-\eps} \times M_1 \subseteq \bbR \times \bbR^\infty \times \bbR^n, 
        \end{align*}
        as $\theta$-manifolds.
    \end{enumerate}
    Face and degeneracy maps are those induced by $\bord_\bullet^\theta(d-1)$ and those of $\SingularSet_\bullet^\Box(\bbR)$, where $\SingularSet_\bullet^\Box(X)$ denotes the singular cubical set associated to $X$.\footnote{See \cref{def:block-map} (ii) for the definition of $\SingularSet_\bullet^\Box$.}
    The source map is the cubical map 
    \[\morph(\pathcat(\bord^\theta_\bullet(d-1)))_\bullet \rightarrow \obj(\pathcat(\bord^\theta_\bullet(d-1)))_\bullet\]
    that sends an element $(W,\ell,t_0,t_1)$ to the triple $(M_0,\ell_0,t_0)$ consisting of the manifold
    $M_0\coloneqq \pr_{\bbR^\infty\times\bbR^n}(W \cap \{t_0\} \times \bbR^\infty \times \bbR^n)\subset \bbR^\infty\times\bbR^n$ with the induced $\theta$-structure.
    The target map is defined verbatim with $t_0$ replaced by $t_1$.
    Composition of the two morphisms $(W_1,{\ell}_{W_1},t_0,t_1)$ and $(W_2,{\ell}_{W_2},t_1,t_2)$ is given by $(W,\ell_W,t_0,t_2)$, where $W$ and $\ell_W$ are given as follows:
    \begin{align*}
         W &= (W_1 \cap \bbR_{\leq t_1}) \cup (W_2 \cap \bbR_{\geq t_1})\\
     \ell_W &= {\ell}_{W_1}|_{W_1 \cap \bbR_{\leq t_1}} \cup {\ell}_{W_2}|_{W_2 \cap \bbR_{\geq t_1}}.
    \end{align*}
    Furthermore, the unit of each object $(M,\ell,t)$ is given by $(\bbR \times M, \ell_M^\st = \ell\circ \mathrm{pr}_M,t,t)$.
\end{defn}

\begin{defn}\label{def:pathcat-for-bord+}
    The cubical category $\pathcat(\bord^{\theta,+}_\bullet(d-1))$ is defined as follows:
    The set of $n$-cubes of objects consists of triples $(M,{\ell}_M,t,g)$ satisfying
    \begin{enumerate}
        \item $(M,{\ell}_M,g) \in \bord_n^{\theta,+}(d-1)$.
        \item $(M,{\ell}_M,t) \in \obj(\pathcat(\bord_\bullet^\theta(d-1)))_n$.
    \end{enumerate}
    The set of $n$-cubes of morphisms consists of the set of all tuples $(W,\ell_W,t_0,t_1,G)$, where 
    \begin{enumerate}
        \item $(W,{\ell}_W,G) \in \bord_{n+1}^{\theta,+}(d-1)$.
        \item $(W,\ell_W,t_0,t_1)\in\morph(\pathcat(\bord_\bullet^\theta(d-1)))_n$.
        \item $G|_{W \cap (\bbR_{\leq t_0+\eps} \times \bbR^\infty \times \bbR^n)} = g_0+\dt^2$ and 
        $G|_{W \cap (\bbR_{\geq t_1-\eps} \times \bbR^\infty \times \bbR^n)} = g_1+\dt^2$.
    \end{enumerate}
    Face and degeneracy maps are ones induced by the face and degeneracy maps of $\pathcat(\bord_\bullet^\theta(d-1))$ and $\bord_\bullet^{\theta,+}(d-1)$, source and target maps are defined as in \cref{def:pathcat-for-bord}.
    Composition is also defined by composing the underlying $\theta$-manifold as in \cref{def:pathcat-for-bord} and equipping it with the psc metric 
    \begin{equation*}
        G_1|_{W_1 \cap \bbR_{\leq t_1}} \cup G_2|_{W_2 \cap \bbR_{\geq t_1}}.
    \end{equation*}
    Furthermore, the unit of each object $(M,\ell,t,g)$ is given by $(\bbR \times M, \ell^\st,t,t,\dt^2 + g)$.
\end{defn}

\begin{remark}\label{rem:notation-with-and-without-plus}
    Many definitions and results in this section will have versions for both $\bord^{\theta}_\bullet(d-1)$ and $\bord^{\theta,+}_\bullet(d-1)$.
    To avoid repetition, we will adopt the notation \enquote{${}^{(,+)}$} to mean both the versions with and without the \enquote{+}-superscript.
\end{remark}

\noindent We will now describe the classifying space $\|\pathcat(\bord_\bullet^{\theta(,+)}(d-1))\|$ associated to the cubical category $\pathcat(\bord_\bullet^{\theta(,+)}(d-1))$.
Given a cubical category $\calC$, we first take the nerve $\nerve_k\calC$ consisting of $k$-tuples of cubes of composable morphisms as defined in \cref{def:nerve-of-cubical-category}.
This constitutes a family of cubical sets indexed by $k\ge0$.
Then, for each $k$ we take the cubical geometric realisation $|\nerve|_k\calC\coloneqq |\nerve_k\calC|$ of the cubical set $\nerve_k\calC$ and we obtain a semi-simplicial space, see \cref{def:topological-nerve-of-cubical-category}.
The geometric realisation of the semi-simplicial space $|\nerve|_\bullet\calC$ is then defined to be the \emph{classifying space} $\|\calC\|$ of the cubical category $\calC$.

\medskip

To compare the classifying space of $\pathcat(\bord_\bullet^{\theta(,+)}(d-1))$ to the  $|\bord_\bullet^{\theta(,+)}(d-1)|$, we will consider $\bord_\bullet^{\theta(,+)}(d-1)$ as a cubical category with identity morphisms only, that is, its cubical set of objects and morphisms are both given by $\bord_\bullet^{\theta(,+)}(d-1)$ with source and target maps given by the identity.
Consider the compositions
\begin{align}\label{eq:inclusion-bord-to-pathcat-bord}
    |\bord_\bullet^{\theta(,+)}(d-1)|\too \|\bord_\bullet^{\theta(,+)}(d-1)\| \too \|\pathcat(\bord_\bullet^{\theta(,+)}(d-1))\|
\end{align}
where the first map is induced by the inclusion into the $0$-nerve $|\nerve|_0\bord_\bullet^{\theta(,+)}(d-1)=|\bord_\bullet^{\theta(,+)}(d-1)|$ and the second map is the realisation of the inclusion functor $(M,\ell(, g))\mapsto (M,\ell,0(,g))$, where \enquote{$0$} denotes the constant maps to $0$.
The remainder of this subsection is devoted to the proof of the following proposition.

\begin{prop}\label{prop:bord-is-equivalent-to-pathcat(bord)}
    The compositions from \eqref{eq:inclusion-bord-to-pathcat-bord} are weak homotopy equivalences.
\end{prop}

\noindent Let us recall that every cubical set $X_\bullet$ has an associated cubical path set $PX_\bullet$, which is given by $PX_n = X_{n+1}$, see \cref{def:cubical-path-set} for details.
In the case of $X_\bullet = \bord_\bullet^\theta(d-1)$ (resp. $\bord_\bullet^{\theta,+}(d-1)$), we employ the convention that an element of $P\bord_n^\theta(d-1)$ (resp. $P\bord_n^{\theta,+}(d-1)$) is given by a submanifold of $\bbR \times \bbR^\infty \times \bbR^n$ instead of $\bbR^\infty \times \bbR^{n+1}$ in order to distinguish the extra direction.
We start the proof of \cref{prop:bord-is-equivalent-to-pathcat(bord)} with the following observation.

\begin{lemma}\label{lem:objects-and-morphisms-of-pathcat}
    The forgetful maps
    \begin{equation*}
        \begin{tikzcd}
            \obj\big(\pathcat(\bord^{\theta(,+)}_\bullet(d-1))\big) \arrow[r] & \bord_\bullet^{\theta(,+)}(d-1)\\ 
            [-1.8em]
            \morph(\pathcat(\bord^{\theta(,+)}_\bullet(d-1))) \arrow[r] & P\bord_\bullet^{\theta(,+)}(d-1)
        \end{tikzcd}%
    \end{equation*}
    are Kan fibrations and weak homotopy equivalences.
\end{lemma}
\begin{proof}
    Let us start by considering the map $\morph(\pathcat(\bord^\theta_\bullet(d-1))) \rightarrow P\bord_\bullet^\theta(d-1)$.
    By \cref{lem:acyclic-kan-implies-kan-and-whe}, it suffices to construct a lift in the following diagram
    \begin{equation*}
        \begin{tikzcd}
            \partial \Box^n \arrow[r] \arrow[d] & \morph(\pathcat(\bord_\bullet^{\theta}(d-1))) \ar[d] \\
        \Box^n \ar[r]\ar[ru, dashed] & P\bord_\bullet^\theta(d-1).
        \end{tikzcd}
    \end{equation*}
    This is equivalent to the following: Assume we are given a manifold $W \in P\bord_n^\theta(d-1) = \bord_{n+1}^\theta(d-1)$ that decomposes on the complement of $[-R,R] \times \bbR^\infty \times [-R,R]^n$ for some $R>0$ according to \cref{def:bordism-set-unstructured} and that we are given
    a collection of block maps $t_0^{j,\omega}, t_1^{j,\omega} \colon \bbR^{n-1} \rightarrow \bbR$, where $j,\omega\in\{1,\dots,n\}\times\{\pm1\}$ such that $(\partial_j^\omega W, t_0^{j,\omega},t_1^{j,\omega})$ is an element in $\morph(\pathcat(\bord_\bullet^\theta(d-1)))_{n-1}$ and that satisfy the relations
    \[\partial_j^\omega t_0^{k,\eta} = \partial_{k-1}^\eta t_0^{j,\omega}, \qquad \text{ and } \qquad \partial_j^\omega t_1^{k,\eta} = \partial_{k-1}^\eta t_1^{j,\omega}\text{ for }j<k\]
    Out of this given data, we need to construct smooth block maps $t_0, t_1\colon\bbR^n\to \bbR$, which extend all $t_0^{j,\omega}$ and $t_1^{j,\omega}$ simultaneously, where we regard those as maps
    \begin{align}\label{eq:extension-of-t_0}
        t_{0/1}^{j,-1}\colon \bbR^{j-1}\times(-\infty,-R]\times\bbR^{n-j}\to \bbR\text{ and }t_{0/1}^{j,1}\colon \bbR^{j-1}\times[R,\infty)\times\bbR^{n-j}\to\bbR,
    \end{align}
    which are extended cylindrically in $(-\infty, -R]$- or $[R,\infty)$-direction.

    \medskip

    Upon increasing $R$, we may assume that $t_0^{j,\omega}, t_1^{j,\omega}<R$.
    By the assumed compatibility conditions, we obtain maps ${t_0}, {t_1} \colon \bbR^n \setminus 2R I^n \to \bbR$.
    We extend $t_0$ and $t_1$ over the interior of $2R I^n$, such that
    \begin{equation*}
        t_0 \leq R, \  t_1 \leq R, \qquad t_0 \leq t_1 \quad\text{and}\quad t_0|_{RI^n} = -R, \ t_1|_{RI^n} = R. 
    \end{equation*}
    These are the desired extension and the proof is finished.

    \medskip

    Since this proof only consists of manipulations of block maps, the proofs for the objects and for the respective psc versions are verbatim.
\end{proof}

\begin{lemma}\label{lem:source-target-fibration}
    Both source and target maps 
    \[\morph\bigl(\pathcat\bord_\bullet^{\theta(,+)}(d-1)\bigr) \rightarrow \obj\bigl(\pathcat\bord_\bullet^{\theta(,+)}(d-1)\bigr)\]
    are Kan fibrations and weak homotopy equivalences.
\end{lemma}
\begin{proof}
    Let us first consider the source map of $\pathcat\bord_\bullet^{\theta,+}(d-1)$.
    By \cref{lem:acyclic-kan-implies-kan-and-whe} it suffices to verify the lifting criterion for acyclic Kan fibrations, see \cref{def: Kan Set}. Extending such a diagram to the right by the forgetful maps from \cref{lem:objects-and-morphisms-of-pathcat}, we obtain
    \begin{equation}\label{eq:diagram-extension-1}
        \begin{tikzcd}
            \partial \Box^n
            \arrow[rr, "{\{M_{j,\omega}\}}"]
            \arrow[d]
            && \morph(\pathcat(\bord^{\theta,+}(d-1)))_\bullet
                    \arrow[d, "s"]
                    \arrow[r]
            & P\bord_\bullet^{\theta,+}(d-1)
                    \arrow[d, "\mathrm{ev}_{-1}"] \\
            \Box^n
            \arrow[rr, "W"']\arrow[rru, dashed]
            && \obj(\pathcat(\bord^{\theta,+}(d-1)))_\bullet
                    \arrow[r]
            & \bord_\bullet^{\theta,+}(d-1)
            \end{tikzcd},
    \end{equation}
    where $\ev_{-1}$ is the \enquote{evaluation at $-\infty$} as defined in \cref{def:cubical-path-set}.
    Note, that $W$ is given by a tuple $(W,\ell^W,t^W,g^W)$ and similarly the collection $M_{j,\omega}$ is given by tuples $(M^{j,\omega}, \ell^{j,\omega}, t_0^{j,\omega}, t_1^{j,\omega},g^{j,\omega})$.
    Since $\bord_\bullet^{\theta,+}(d-1)$ is a Kan set, $\ev_{-1}$ is an acyclic Kan fibration by \cref{lem:Path Kan Fibration} and we can find a lift 
    \begin{equation*}
        \begin{tikzcd}
        \partial\Box^n
        \arrow[rr, "{\{M_{j,\omega}\}}"]
        \arrow[d]
        &&
        P\bord_\bullet^{\theta,+}(d-1)
            \arrow[d, "\mathrm{ev}_{-1}"] \\
        \Box^n
        \arrow[rr, "W"']
        \arrow[rru, dashed, "X"]
        &&
        \bord_\bullet^{\theta,+}(d-1)
        \end{tikzcd}
    \end{equation*}
    The lift $X \colon \Box^n \rightarrow P\bord_{\bullet}^{\theta}(d-1)$ is given by an element $(X,\ell_X,g_X) \in P\bord_{n}^{\theta,+}(d-1) = \bord_{n+1}^{\theta,+}(d-1)$ which extends $(W,\ell^W,g^W)$ as well as all $(M^{j,\omega}, \ell^{j,\omega},g^{j,\omega})$.
    We will modify the tuple $(X,\ell_X,g_X)$ to an element $(Y,\ell^Y,g^Y)$ and equip $Y$ with two block maps $t_0$, $t_1$ making the left-hand square of \eqref{eq:diagram-extension-1} commute.
    That is, we need $t_0 = t_0^W$ and $t_1$ has to be an extension of $t_1^{j,\omega}$ for all $(j,\omega)$ as in the previous proof, see \eqref{eq:extension-of-t_0}. 
    In order to achieve $t_0=t_0^W$, we need to shift $X$, so that it becomes cylindrical on $\bbR_{\le t_0}$.\footnote{We note that the right-hand-square of \eqref{eq:diagram-extension-1} will not commute after this modification.}
    We first observe that, by definition, there is a $R > n$ such that $X$ is cylindrical on the complement of $\bbR^\infty \times R I^{n+1}$.
    We may choose $R$ large enough so that $R > |t_0^W|, |t_1^{{j,\omega}}|$ holds pointwise for all $(j,\omega)$ and so that $t_0^W$ is the elongation of its restriction to $R I^n$ and all $t^{\{M_{j,\omega}\}}_1$, that is, both of these maps are cylindrical as well.
    Let $f \colon \bbR^n \rightarrow \bbR_{\geq 0}$ be a smooth function that satisfies
    \begin{equation*}
        f|_{R I^n} = t^W_0 + R \qquad \text{and} \qquad f|_{\bbR^n\setminus 2R I^n} = 0.
    \end{equation*}
    The map $f$ is obviously a block map.
    We denote by $\mathrm{sh}_f \colon \bbR^{n+1} \rightarrow \bbR^{n+1}$ the \emph{shift-diffeomorphism} that is given by
    \begin{equation*}
        (x_1,\dots,x_{n+1}) \mapsto \bigl(x_1 + f(x_2,\dots,x_{n+1}), x_2,\dots,x_{n+1}\bigr).
    \end{equation*}
    We denote its product $\bbR^\infty \times \bbR^{n+1}\to \bbR^\infty \times \bbR^{n+1}$ with the identity on $\bbR^\infty$ again by $\mathrm{sh}_f$.
    Since $X$ is cylindrical on the complement of $RI^{n+1}$, the manifold $Y := \mathrm{sh}_f(X)$ is cylindrical on the complement of $[t_0^W,2R+t^W_0]\times RI^{n}$.
    Thus, we can define $t_0\coloneqq t_0^W$ and we obtain
    \begin{align*}
        Y \cap \left(\bbR^\infty \times \bbR_{\leq t_0} \times \bbR^n\right) ={}& \bbR_{\leq t_0} \times \bigl( X \cap \left(\bbR^\infty \times \{-R\} \times \bbR^n\right) \bigr) \\
        ={}& \bbR_{\leq t_0} \times W.
    \end{align*}
    Together with the tangential structure $\ell_Y:= \mathrm{sh}_{f\, \ast}(\ell_X)$ and metric $g_Y := \mathrm{sh}_{f\, \ast}(g_X)$ we obtain an element in $\bord_{n+1}^{\theta,+}(d-1)$.
    Since $\mathrm{sh}_f = \id$ on $\bbR \times (\bbR^n \setminus 2 R I^n)$, we furthermore deduce that 
    \begin{equation*}
        \partial_j^\omega (Y,\ell_Y,g_Y) = \partial_j^\omega(X,\ell_X,g_X) = (M_{j,\omega},\ell_{M_{j,\omega}},g_{j,\omega}).
    \end{equation*}
    It remains to construct the target map $t_1$ extending $t_1^{j,\omega}$.
    We observe that $Y$ is cylindrical over the complement of $(2R + t_0)I^{n+1}$.

    \medskip

    In order to construct $t_1$, let $\chi \colon \bbR^{n+1} \rightarrow [0,1]$ be a smooth map that is identically $1$ on $R I^{n+1}$ and identically $0$ on the complement of $2RI^{n+1}$.
    The union of the cylindrical extension of functions $t_1^{\{M_{j,\omega}\}}$ (see \eqref{eq:extension-of-t_0}) gives a well defined smooth map $\tau$ on $\bbR^{n+1} \setminus R I^{n+1}$ and we define
    \begin{equation*}
        t_1^Y(x) = (1-\chi(x)) \cdot \tau(x)  + \chi(x) \cdot (2R + t_0).
    \end{equation*}
    This is a smooth block map that is equal to $2R + t_0$ on $2R I^{n+1}$ and agrees with $\tau$ on the complement of $2RI^{n+1}$.
    In particular, we conclude that
    \begin{equation*}
        Y \cap \bbR^\infty \times \bbR_{\geq t_1^Y} \times \bbR^n = \bbR_{\geq t_1^Y} \times \bigl( X \cap \bbR^\infty \times \{R\} \times \bbR^n \bigr)
    \end{equation*}
    and hence, $(Y,\ell^Y,t_0,t_1,g_Y)$ yields the desired lift of \eqref{eq:diagram-extension-1}.

    \medskip

    The proof for the target map only differs in notation and the respective proofs for the non-psc-versions is obtained verbatim by omitting all psc metrics.
\end{proof}

\begin{proof}[Proof of \cref{prop:bord-is-equivalent-to-pathcat(bord)}]
    If $\bord^{\theta(,+)}(d-1)$ is the cubical category with identity morphisms only, then it is easy to see that its (simplicial) nerve $N_\bullet \bord^{\theta(,+)}(d-1)$ is the constant semi-simplicial cubical set $N_k \bord^{\theta(,+)}(d-1) = \bord^{\theta(,+)}_\bullet(d-1)$ with (simplicial) face maps the identity of $\bord^{\theta(,+)}_\bullet(d-1)$.
    Consequently, $|N|_\bullet \bord^{\theta(,+)}(d-1)$ is the `constant' semi-simplicial space given by $|N|_k \bord^{\theta(,+)}(d-1) = |\bord^{\theta(,+)}_\bullet(d-1)|$ and (simplicial) face maps $d_i = \id$.
    By \cite[Corollary 2.10]{erw_semisimplicial}, we deduce that the first map in equation \ref{eq:inclusion-bord-to-pathcat-bord} is a weak homotopy equivalence.

    Regarding the second map, we consider the \emph{unit functor} $\bord^{\theta(,+)}(d-1) \rightarrow \pathcat(\bord^{\theta(,+)}_\bullet(d-1))$ that is given by
    \begin{align*}
        \obj(\bord^{\theta(,+)}(d-1))_\bullet = \bord^{\theta(,+)}_\bullet(d-1) &\rightarrow \obj(\pathcat(\bord^{\theta(,+)}(d-1)_\bullet))_\bullet,\\
        (M,\ell(,g)) &\mapsto (M,\ell,0(,g))
    \end{align*}
    on the level of objects and, on the level of morphisms, is given by
     \begin{align*}
        \morph(\bord^{\theta(,+)}(d-1))_\bullet = \bord^{\theta(,+)}_\bullet(d-1) &\rightarrow \morph(\pathcat(\bord^{\theta(,+)}(d-1)_\bullet))_\bullet,\\
        (M,\ell(,g)) &\mapsto (\bbR\times M,\ell,0,0(,\dt^2+g)).
    \end{align*}

    On the level of objects, the unit functor map is a section of the first Kan fibration of \cref{lem:objects-and-morphisms-of-pathcat}, so it induces a weak equivalence between the cubical sets of objects.

    On the level of morphisms, the unit functor is a section of the two acyclic Kan fibrations 
    \begin{equation*}
        \morph(\pathcat(\bord^{\theta(,+)}_\bullet(d-1))) \longrightarrow P\bord_\bullet^{\theta(,+)}(d-1) \xrightarrow{\mathrm{ev_{\pm 1}}} \bord_\bullet^{\theta(,+)}(d-1), 
    \end{equation*}
    so it induces a weak equivalence between the cubical sets of morphisms. 

    As the two cubical categories $\bord^{\theta(,+)}(d-1)$ and $\pathcat(\bord^{\theta(,+)}_\bullet(d-1))$ satisfy the assumptions of \cref{lem:criterion-for-weak-equivalence-of-realisations} by \cref{lem:source-target-fibration} and the previous argument, we conclude that the `unit functor' induces a weak equivalence $\|\bord^{\theta(,+)}(d-1)\| \rightarrow \| \pathcat(\bord^{\theta(,+)}_\bullet(d-1))\|$, as desired.
\end{proof}

\subsection{Models for \texorpdfstring{$\Cob_{d}^\theta$}{the cobordism category} and \texorpdfstring{$\Cob^{\theta,+}_{d}$}{the psc cobordism category}}\label{subsect: Comp Map Cob Cat to Cob Space}

In this section we construct models for the (psc) cobordism category used below.
The \emph{$\theta$-cobordism category} $\Cob^\theta_{d}$ is the (non-unital) topological category defined by
\begin{equation*}
    \obj(\Cob^\theta_{d}) = \bbR \times \bigsqcup_{[N]} B\Diff^\theta(N), \qquad \mathrm{Mor}(\Cob^\theta_{d}) = \bbR^2_{+}\times \bigsqcup_{[W]} B\Diff^\theta(W;\partial_0W, \partial_1 W), 
\end{equation*}
where the disjoint union runs over diffeomorphism classes of closed $(d-1)$-manifolds $N$ (resp. $d$-manifolds $W$ with boundary $\partial W = \partial_0W\amalg\partial_1W$), $B\diff^\theta(\_)$ denotes the respective classifying spaces for fiber bundles with $\theta$-structures on their vertical tangent bundles and $\bbR^2_+ = \{(x,y) \in \bbR^2 \, : \, x < y\}$.
We refer to \cite[Section 2 \& 5]{Galatius-Madsen-Tillmann-Weiss_The-homotopy-type-of-the-cobordism-category} for an introduction to cobordism categories.

In order to define its psc counterpart, consider the classifying space for fiber bundles with fiber $N$, a $\theta$-structure on the vertical tangent bundle and a bundle metric psc metric on the vertical tangent bundle of fiberwise psc, given by
\begin{equation*}
    \mathcal{M}^\theta_{\mathrm{psc}}(M) := \left(\mathrm{Emb}(M,\bbR^\infty) \times \mathrm{Bun}(\bbR \oplus TM,\gamma_\theta) \times \calR^+(M) \right)/\Diff(M).
\end{equation*}
Similarly, if $W$ has boundary and $\epsilon>0$, the analogous classifying space with $\eps$-collared psc metrics is given by
\begin{equation*}
    \mathcal{M}^\theta_{\mathrm{psc}}(W)_{\eps} := \left(\mathrm{Emb}_\epsilon(W,\bbR^\infty) \times \mathrm{Bun}_\epsilon(TW,\gamma_\theta) \times \calR^+(W)_\epsilon \right)/\Diff_\epsilon(W).
\end{equation*}
The \emph{positive scalar curvature $\theta$-cobordism category} introduced in \cite{erw_psc3} is then defined by 
\begin{equation*}
    \obj(\Cob^{\theta,+}_{d}) = \bbR \times \bigsqcup_{[M]} \mathcal{M}_{\mathrm{psc}}^\theta(M), \qquad \morph(\Cob^{\theta,+}_{d}) = \bbR^2_{+} \times \bigsqcup_{[W]} \underset{\epsilon \to 0}{\mathrm{colim}} \ \mathcal{M}_{\mathrm{psc}}^\theta(W)_{\epsilon},
\end{equation*}
where the disjoint unions are over the same classes as above. 

\medskip

In order to define the comparison maps, we will use cubical approximations of these categories.
In accordance with \cref{rem:notation-with-and-without-plus}, we will use the notation \enquote{$\Cob^+$} for the approximation of the psc cobordism category presented below.

\begin{defn}\label{defn - cubical cobordism category}
    We define $\Cob^{\Box,\theta}_{d}$ to be the (non-unital) cubical subcategory of $\pathcat(\bord_\bullet^{\theta}(d-1))$ as follows:
    \begin{enumerate}
        \item 
        $(M,{\ell}_M,t)$ is an object of $\Cob^{\Box,\theta}_{d}$ if $\pr_{\bbR^n} \colon M \subseteq \bbR^\infty \times \bbR^n \rightarrow \bbR^n$ is a proper submersion. 
        \item 
        $(W,\ell_W,t_0,t_1)$ is a morphism of $\Cob^{\Box,\theta}_{d}$ if $t_0<t_1$ pointwise and the projection $\mathrm{pr}_{\bbR^n} \colon W \subseteq \bbR \times \bbR^\infty \times \bbR^n \rightarrow \bbR^n$ is a proper submersion.
    \end{enumerate}
    We also define $\Cob^{\Box,\theta,+}_{d}$ to be the following cubical category:
    \begin{enumerate}
        \item 
        An object $(M,{\ell}_M,t,g)$ consists of an object $(M,\ell_M,t)$ of $\Cob^{\Box,\theta}_{d}$ and a bundle metric $g$ on the vertical tangent bundle of $\pr_{\bbR^n}$ which has fiberwise psc and is collared in every coordinate direction over the complement of $(-R,R)^n$ for some $R>0$, that is for every $i\in\{1,\dots,n\}$ the fiber metric $g$ over $\pr_{\bbR^n}^{-1}(\{\eps x_i\ge R\})$ is independent of $x_i$, that is 
        \[g|_{\pr_{\bbR^n}^{-1}(\{\eps x_i = R+r\})} = g|_{\pr_{\bbR^n}^{-1}(\{\eps x_i = R\})}\]
        for every $r\ge0$.
        \item 
        A morphism $(W,\ell_W,t_0,t_1,g_W)$ from $(M_0,\ell_0,t_0,g_0)$ to $(M_1,\ell_1,t_1,g_1)$ consists of a morphism of $\Cob^{\Box,\theta}_{d}$ and a bundle metric $g_W$ on the vertical tangent bundle of $W$ which has fiberwise psc and is collared over the complement of $(-R,R)^n$ for some $R>0$ and restricts to $\dt^2+g_0$ on $\bbR_{\le t_0}\times M_0$ and to $\dt^2+g_1$ on $\bbR_{\ge t_1}\times M_1$.
    \end{enumerate}
\end{defn}

Let us first explain why this gives models for the respective cobordism categories upon realization.
A smooth block map from $\bbR^n$ into the object or morphism space of $\Cob_{d}^{\theta(,+)}$ gives rise to an element in $\obj(\Cob^{\Box,\theta(,+)}_d)_{n}$ or $\mathrm{Mor}(\Cob^{\Box,\theta(,+)}_d)_{n}$ by considering the total space of the pullback of the universal bundle.
Conversely, an $n$-cube of objects or morphisms gives rise to a smooth map from $\bbR^n$ into the classifying space $B\diff^\theta(M)$ or $B\diff^\theta(W,\partial_0 W,\partial_1(W))$ (resp. $\mathcal{M}^\theta_{\mathrm{psc}}(M)$ or $\mathcal{M}^\theta_{\mathrm{psc}}(W)$).
These constructions are mutually inverse up to homotopy, see \cite[p.2293]{erw_psc3} for details.
We conclude that there are isomorphisms of cubical sets $\obj(\Cob_{d}^{\Box,\theta(,+)})_\bullet \cong \SingularSet_\bullet(\obj(\Cob_{d}^{\theta(,+)}))$ and $\morph(\Cob_{d}^{\Box,\theta(,+)})_\bullet \cong \SingularSet_\bullet(\morph(\Cob_{d}^{\theta(,+)}))$.
Hence, we obtain weak equivalences
\begin{align*}
     |\obj(\Cob_{d}^{\Box,\theta})_\bullet| &\xrightarrow{\simeq} \obj(\Cob_{d}^\theta) & |\morph(\Cob_{d}^{\Box,\theta})_\bullet| &\xrightarrow{\simeq} \morph(\Cob_{d}^\theta)\\
    |\obj(\Cob_{d}^{\Box,\theta,+})_\bullet| &\xrightarrow{\simeq} \obj(\Cob^{\theta,+}_{d}) & |\morph(\Cob_{d}^{\Box,\theta,+})_\bullet| &\xrightarrow{\simeq} \morph(\Cob^{\theta,+}_{d}).
\end{align*}
Furthermore, since source and target maps of the topological categories $\Cob^\theta_{d}$ and $\Cob^{\theta,+}_{d}$ are (Serre) fibrations \cite[Prop 3.2.4]{erw_psc3}, source and target maps of their cubical analogues $\Cob^{\theta,\Box}_{d}$ and $\Cob^{\theta,\Box,+}_{d}$ are Kan fibrations.
Since geometric realisation is a functor between the category of cubical sets and topological spaces, we deduce that it induces a map of semi-simplicial spaces between the nerves
\begin{align*}
    |\nerve|_\bullet \Cob^{\Box, \theta}_{d} &\coloneqq |\nerve_\bullet \Cob^{\Box, \theta}_{d}| \too \nerve_\bullet \Cob^\theta_{d}\\
    |\nerve|_\bullet \Cob^{\Box, \theta,+}_{d} &\coloneqq |\nerve_\bullet \Cob^{\Box, \theta,+}_{d}| \too \nerve_\bullet \Cob^{\theta,+}_{d},
\end{align*}
which is a levelwise weak homotopy equivalence.
Hence, we obtain weak equivalences between the geometric realisations of semi-simplicial spaces
\begin{align}\label{eq:model-for-bcob}
    \begin{split}
        \|\Cob^{\Box,\theta}_{d}\| &\simarrow B\Cob^{\theta}_{d},\\
        \|\Cob^{\Box,\theta,+}_{d}\| &\simarrow B\Cob^{\theta,+}_{d},
    \end{split}
\end{align}
see \cite[Theorem 2.2]{erw_semisimplicial}.

While the psc version bears an additional difficulty, we can readily define the comparison map from $B\Cob_{d}^\theta$ to $|\bord_\bullet^{\theta}(d-1)|$.
We define the \emph{suspension-functor}
\begin{equation*}
    \susp\colon\Cob^{\Box,\theta}_{d} \too \pathcat(\bord^\theta_\bullet(d-1)),
\end{equation*}
which is given by the inclusion of objects and morphisms.
Since cubical functors induce maps between their classifying spaces, we obtain a continuous map 
\begin{equation*}
    \|\mathrm{susp}\| \colon \|\Cob_{d}^{\Box,\theta}\| \rightarrow \|\pathcat (\bord^\theta_\bullet(d-1))\|.
\end{equation*}
Recall that inverses of homotopy equivalences are unique up to homotopy.
Thus, the following map gives a well-defined homotopy class of a map, which we call map by abuse of notation.
\begin{defn}\label{def:map-of-cobordism-categories}
    We define the $\Cob$-$\bord$-comparison map via
        \begin{equation*}
            \begin{tikzcd}
                \Xi\colon{B\Cob_{d}^\theta} \ar[r,"\simeq",dashed] & {\|\Cob_{d}^{\Box,\theta}\|} \ar[rr,"\|\susp\|"] && {\|\pathcat(\bord^{\theta}_\bullet(d-1))\|} \ar[r,"\simeq", dashed] & {|\bord_\bullet^\theta(d-1)|},
            \end{tikzcd}
        \end{equation*}
    where the dashed arrows are some homotopy inverses of the weak equivalences from \eqref{eq:model-for-bcob} and \cref{prop:bord-is-equivalent-to-pathcat(bord)}.
\end{defn}

\subsection{The map \texorpdfstring{$B\Cob^{\theta,+}_{d}\to|\bord^{\theta,+}_\bullet(d-1)|$}{from the psc cobordism category to the cubical psc bordism set}}\label{subsect: Comp Map psc Cat to psc cob Space}

In this section we describe the positive scalar curvature analogue of the map $\Xi$.
For an object $(M,\ell_M,t,g) \in \obj(\Cob_{d}^{\Box,\theta,+})_n$ we observe that there is a canonical decomposition $TM \cong T^\vertical M \oplus \underline\bbR^n$, which can be seen as follows:
The manifold $M$ is a submanifold of $\bbR^\infty\times\bbR^n$ and thus, the tangent bundle and the vertical tangent bundle of $M$ are subbundles of the tangent bundle of $\underline\bbR^\infty\oplus\underline{\bbR}^n$.
We can now choose the orthogonal complement $(T^\vertical M)^\perp\to M$ inside $TM$ with respect to the metric induced by the standard Euclidean scalar product on $\underline\bbR^\infty\oplus\underline{\bbR}^n$.
Since the projection $\pr_{\bbR^n}\colon M\to \bbR^n$ is a submersion, its differential induces a bundle isomorphism $(T^\vertical M)^\perp\cong\underline\bbR^n$.
The same construction applies to morphisms.

\medskip

We define \emph{suspension} $\susp(g)$ of the bundle metric $g$ as the unique Riemannian metric on $M$ (resp. on $W$) satisfying
\begin{itemize}
    \item[(i)] the decomposition $TM = T^\vertical M \oplus \underline \bbR^n$ is orthogonal with respect to $\mathrm{susp}(g)$,
    \item[(ii)] the projection $\mathrm{pr}_{\bbR^n} \colon (M,\susp(g)) \rightarrow (\bbR^n,g_{\mathrm{eucl}})$ is a Riemannian submersion.
    \item[(iii)] the induced metric on $T^\vertical M$ is given by $g$.
\end{itemize}
Note that we can explicitly describe $\susp(g)$ after choosing coordinates of $\bbR^n$ as
\[\susp(g)\coloneqq g+ \sum_{i=1}^{n} \dx_i^2,\]
where $\dx_i$ denotes the pullback of the euclidean coordinate $1$-forms along the composition $\underline\bbR^n\subset TM\overset{\pr_{\bbR^n}}{\too}\bbR^n$.

\medskip

The main difficulty when defining the analogue of the $\Cob$-$\bord$-comparison $\Xi$ map from \cref{def:map-of-cobordism-categories} for positive scalar curvature stems from the fact, that even if the scalar curvature of the induced metric on the fibers of $\pr_{\bbR^n}$ is positive, the metric $\susp(g)$ need not have positive scalar curvature.
For example, if $\scal g_0=d(d-1)$, then the scalar curvature of $\dx^2 + \sinh(x)^2g_0$ equals $-d(d+1)$.
Thus, we need to impose additional constraints on the bundle metric $g$.

\medskip

Since the map $\pr_{\bbR^n} \colon (M,\susp(g)) \to (\bbR^n,g_{eucl})$ is a Riemannian submersion, the scalar curvature of $\susp(g)$ can be expressed in terms of the scalar curvature of the fibre metric and of the O'Neill tensors:
\begin{equation*}
     \scal(\susp(g)) = \scal(g) - |A|^2  - |T|^2 - |N|^2 - 2\check{\delta} N;
\end{equation*}
see Appendix \ref{sec:Riemannian-Submersions} or \cite[Chapter 9]{Besse2008EinsteinManifolds} for the definitions.
In order to guarantee that $\scal(\susp(g))$ is positive, we need to control the following \emph{error term}:
\begin{align}\label{eq:def-of-err}
    \begin{split}
        \err(g) :={}& \scal(\susp(g)) - \scal(g) \\
    \end{split}
\end{align}
According to \eqref{eq: scal total space rescaled logfree}, the error term of a fibre metric exhibits the following behaviour under conformal change of the fibre metric by a map $\varphi \colon \bbR^n \rightarrow (0,\infty)$:
%

 \begin{equation}\label{eq: magic error formularv2}
     \begin{split}
         \err(\varphi^2g) 
             ={}& \scal(\susp(\varphi^2g)) - \scal(\varphi^2g)\\
             ={}& \scal(\susp(g)) + (\varphi^{-2}-1)\scal(g) + (1-\varphi^2)|A|^2 - 2 m\cdot \varphi^{-1}\Delta\varphi\\
                 & + 2 (m+1)\cdot \varphi^{-1}\scpr{\nabla\varphi,N} -  m(m-1)\cdot \varphi^{-2}|\nabla\varphi|^2 - \varphi^{-2}\scal(g)\\
             ={}& \err(g) + (1-\varphi^2)|A|_g^2 - 2 m\cdot \varphi^{-1}\Delta\varphi\\
                 & + 2 (m+1)\cdot \varphi^{-1} \langle\nabla\varphi,N\rangle -  m(m-1)\cdot \varphi^{-2}|\nabla\varphi|^2
     \end{split}
 \end{equation}
where $m$ is the dimension of the fibre, and $\nabla$ and $\Delta= {\rm div\circ grad}$ are the Euclidean gradient and Laplace operator.

\begin{defn}\label{def: slow psc cob cat}
    Let $\Cob_{d}^{\Box,\theta,+,\slow}$ be the following cubical subcategory of $\Cob_{d}^{\Box,\theta,+}$:
    Objects $(M,\ell_M,t,g)$ and morphisms $(W,\ell_W,t_{0},t_1,g)$ of $\Cob_{d}^{\Box,\theta,+}$ belong to the subcategory $\Cob_{d}^{\Box,\theta,+,\slow}$ if and only if the respective fiberwise metrics $g$ satisfy the following pointwise condition
    \begin{equation}\label{eq: slowness condition}
        \err(g) > - \scal(g).
    \end{equation}
\end{defn}

Since \eqref{eq: slowness condition} is a pointwise condition and since scalar curvature is additive under Riemannian products, we see that it is preserved under face and degeneracy maps.
Preservation under composition is obvious.

\begin{defn}\label{def:susp-functor-for-psc-cob}
    The \emph{suspension functor} 
    \[\susp^+ \colon \Cob_{d}^{\Box,\theta,+,\slow} \rightarrow \pathcat(\bord_{\bullet}^{\theta,+}(d-1))\]
    is defined via 
    \begin{equation*}
        (M,\ell_M,t,g)\mapsto (M,\ell_M,t,\susp(g)), \qquad (W,\ell_W,t_0,t_1,g) \mapsto (W,\ell_W,t_0,t_1,\susp(g)).
    \end{equation*}
\end{defn}

\begin{remark}
    \begin{enumerate}
        \item 
        Since $\scal(\susp(g)) = \scal(g) + \err(g)$, the suspension functor is well-defined.
        \item 
        The superscript \enquote{slow} is motivated by the following example.
        For a path $(g_x)_{x\in[0,1]}\subset\calR^+(M)$, the suspension metric $g_{\eps\cdot x}+\dx^2$ satisfies \eqref{eq: slowness condition} for $\eps>0$ small enough.
        The associated path $[0,\tfrac{1}{\eps}]\to\calR^+(M)$, $x\mapsto g_{\eps\cdot x}$ can be interpreted as a slow version of the path $x\mapsto g_x$.
        \item 
        We note that condition \eqref{eq: slowness condition} only restricts the derivatives of $g$ in the $\bbR^n$-direction, while the cobordism-direction of morphisms is not affected.
    \end{enumerate}
\end{remark}

The following lemma together with \cref{lem:criterion-for-weak-equivalence-of-realisations} implies that the inclusion functor $\Cob_{d}^{\Box,\theta,+,\slow}\to \Cob_{d}^{\Box,\theta,+}$ induces a weak equivalence of classifying spaces
\[\|\Cob_{d}^{\Box,\theta,+,\slow}\|\simarrow \|\Cob_{d}^{\Box,\theta,+}\|.\]

\begin{lemma}\label{lem:slow-psc-cat-weak-equivalent-to-psc-cat}\leavevmode
    \begin{enumerate}
        \item The cubical sets $\obj(\Cob_{d}^{\Box,\theta,+(,\slow)})_\bullet$ and $\morph(\Cob_{d}^{\Box,\theta,+(,\slow)})_\bullet$ are Kan sets.
        \item Source and target maps
        \[\morph\bigl(\Cob^{\Box,\theta,+(,\slow)}_{d}\bigr)_\bullet \rightarrow \obj\bigl(\Cob^{\Box,\theta,+(,\slow)}_{d}\bigr)_\bullet\]
        are Kan fibrations.
        \item
        The inclusion functor $\Cob_{d}^{\Box,\theta,+,\slow} \rightarrow \Cob_{d}^{\Box,\theta,+}$ induces weak equivalences of objects and morphisms.
    \end{enumerate}
\end{lemma}
\begin{proof}
    Object- and morphism-sets of $\Cob_{d}^{\Box,\theta,+}$ are equivalent to singular cubical sets as discussed above and hence they are Kan.
    For $\morph(\Cob^{\Box,\theta,+,\slow}_{d})_\bullet$, consider a cubical map $\sqcap^n_{i,\varepsilon} \rightarrow \morph(\Cob_{d}^{\Box,\theta,+,\slow})_\bullet$.
    Then, there exists a filler in $(W,\ell_W,g,t_0,t_1)\in\morph(\Cob_{d}^{\Box,\theta,+})_\bullet$ and it remains to adjust the metric $g$ to satisfy $\err(g) > -\scal(g)$. 
    We first observe that this inequality is already satisfied over the complement of 
    \[C_{i,\eps}\coloneqq\bigcap_{j\not=i}\{|x_j|\le R\}\cap\{\eps\cdot x_i \ge -R\}\]
    for some $R>0$.
    There exists a small $r_0>0$, a large $\rho>R$ and a smooth function $\varphi \colon \bbR^n \rightarrow (0,1]$ such that
    \begin{enumerate}[(a)]
        \item $\varphi = 1$ over the complement of $\tfrac{\rho}{R}\cdot C_{i,\eps}$,
        \item $\varphi \equiv r_0\in(0,1]$ over $C_{i,\eps}$ and
        \[\err(r_0^2g) = \err(g) > - r_0^{-2} \scal(g) = -\scal(r_0^2 g).\]
        \item $\max(|\nabla\varphi|,|\Delta\varphi|)$ is small enough so that we have
        \begin{align*}
            &2 d\cdot \varphi^{-1}|\Delta\varphi| + 2 (d+1)\cdot \varphi^{-1} |\langle\nabla\varphi,N\rangle| + d(d-1)\cdot \varphi^{-2}|\nabla\varphi|^2
                \\&\qquad\qquad<\inf_{W\cap(\bbR^{\infty}\times (\bbR^n\setminus C_{i,\eps}))}\bigl(\scal(g) + \err(g)\bigr)
        \end{align*}
    \end{enumerate}
    Concerning (c) we note that by assumption $\scal(\susp(g)) = \scal(g) + \err(g)$ is a positive function on $W\cap(\bbR^{\infty}\times (\bbR^n\setminus C_{i,\eps}))$.
    Since the metric is collared outside of $C_{i,\eps}$, the function $\scal(g) + \err(g)$ is determined by its restriction to $\partial C_{i,\eps}\cap [-R,R]^n$, and by compactness, the infimum is attained and positive.
    Therefore, such a function $\varphi$ exists.
    
    \medskip

    Over $ C_{i,\eps}$ we have $\varphi \equiv r_0$ and thus 
    \begin{equation*}
      \err(\varphi^2\cdot g) > - \scal(\varphi^2\cdot g)   
    \end{equation*}
    by property (b).
    Over the complement of $C_{i,\eps}$, (c) gives:
    \begin{align}\label{eq:error-of-rescaling}
        \begin{split}
            \err(\varphi^2\cdot g) 
                ={}& \err(g) + (1-\varphi^2)|A|_g^2 - 2 d\cdot \varphi^{-1}\Delta\varphi\\
                 & + 2 (d+1)\cdot \varphi^{-1} \langle\nabla\varphi,N\rangle -  d(d-1)\cdot \varphi^{-2}|\nabla\varphi|^2 \\
                >{}& \err(g) - (\scal(g) + \err(g)) = -\scal(g)\geq{} -\scal(\varphi^{-2}g)
        \end{split}
    \end{align}
    Therefore, $\varphi^2\cdot g$ satisfies \eqref{eq: slowness condition} and by property (a), the tuple $(W,\ell_W,\varphi^2 g,t_0,t_1)$ gives an element in $\morph(\Cob_{d}^{\Box,\theta,+,\slow})_n$ and hence the desired filler.
    Upon replacing $d$ by $(d-1)$, the proof for objects is verbatim.
    
    \medskip

    Concerning \textit{(ii)}, the source and target map of $\Cob_{d}^{\theta,+}$ are Serre fibrations by \cite[Proposition 3.2.4]{erw_psc3}.
    Hence, source and target maps of $\Cob_{d}^{\Box,\theta,+}$ are Kan fibrations since the singular cubical set functor maps Serre fibrations to Kan fibrations.
    For the subcategory $\Cob_{d}^{\Box,\theta,+,\slow}$, consider
    \[
        \begin{tikzcd}[row sep=large, column sep=large]
        \sqcap^n_{i,\varepsilon}
        \arrow[r]
        \arrow[d]
        & \morph(\Cob^{\Box,\theta,+,\slow}_{d})_\bullet
        \arrow[r]
        \arrow[d]
        & \morph(\Cob^{\Box,\theta,+}_{d})_\bullet
        \arrow[d] \\
        {\Box^n}
        \arrow[r]
        \arrow[rru, dashed]
        & \obj(\Cob^{\Box,\theta,+,\slow}_{d})_\bullet
        \arrow[r]
        & \obj(\Cob^{\Box,\theta,+}_{d})_\bullet
        \end{tikzcd}
    \]
    where we extended the horn-filling diagram by the inclusion functor.
    The vertical dashed arrow exists by the above and we need to modify the metric $g$ of the filler $(W,\ell,g,t_0,t_1)$ to give an element in $\morph(\Cob^{\Box,\theta,+,\slow}_{d})_n$.
    As before, the defining condition \eqref{eq: slowness condition} is satisfied on $ C_{i,\eps}$ and we can again multiply $g$ by the same shrinking function $\varphi$ as in the proof of (i) and by \eqref{eq:error-of-rescaling}, we have $\err(g) > -\scal(g)$.
    The proof for objects is verbatim, again.

    \medskip

    For \textit{(iii)} we first show that the inclusion of morphisms is a weak equivalence.
    Let us fix a base point $W_0\coloneqq (W_0,\ell_{W_0},g_0,t_0^{W_0},t_1^{W_0}) \in \morph(\Cob_d^{\Box,\theta,+,\slow})_0$.
    To prove surjectivity, we pick an element of $\pi_n(\morph(\Cob_d^{\Box,\theta,+})_\bullet,W_0)$ represented by $(W,\ell_W,g,t_0,t_1) \in \morph(\Cob_d^{\Box,\theta,+})_n$ that satisfies the boundary conditions
    \begin{align*}
        \partial_j^\omega(W,\ell_W,g,t_0,t_1)
        =& (W_0 \times \bbR^{n-1}, \ell_{W_0}\times \id, g_0 \oplus g_{\mathrm{eucl}},t_0^{W_0}\circ \mathrm{pr}_1,t_1^{W_0}\circ \mathrm{pr}_1)
    \end{align*}
    for all $(\omega, j)$.
    We observe that $\err(g)=0$ on the complement of $\bbR^\infty\times R I^n$ and thus $g$ satisfies \eqref{eq: slowness condition} here.
    We can again find a small $r_0>0$, a large $\rho>R$ and a smooth function $\varphi \colon \bbR^n \rightarrow (0,1]$ such that
    \begin{enumerate}[(a)]
        \item $\varphi = 1$ on the complement of $\rho\cdot I^n$,
        \item $\varphi \equiv r_0\in(0,1]$ over $RI^n$ and
        \[\err(r_0^2g) = \err(g) > - r_0^{-2} \scal(g) = -\scal(r_0^2 g).\]
        \item $\max(|\nabla\varphi|,|\Delta\varphi|)$ is small so that
        \begin{align*}
            &2d\varphi^{-1}|\Delta \varphi| + 2(d+1)\varphi^{-1}|\langle \nabla \varphi,N\rangle| + d(d-1) \varphi^{-2}|\nabla\varphi|^2 \\
            &\qquad\qquad<\inf_{W\cap(\bbR^{\infty}\times (\bbR^n\setminus RI^n))}\scal(g) 
        \end{align*}
    \end{enumerate}
    Since $\err(g)=0$ on the complement on $\bbR^\infty\times\rho I^n$, we obtain $\err(\varphi^2\cdot g) > -\scal(\varphi^2\cdot g)$ by the same computation as in \eqref{eq:error-of-rescaling}.
    Therefore, the tuple $(W,\ell_W,\varphi^2 g,t_0,t_1)$ lies in the image of the inclusion functor.
    A linear interpolation between $g$ and $\varphi^2\cdot g$ yields a cubical homotopy between the original and the modified element.
    More precisely, if $\chi \colon \bbR \rightarrow [0,1]$ denotes a smooth function that is identically $1$ on $\bbR_{\leq -1}$ and identically $0$ on $\bbR_{\geq 1}$, then $W\times \bbR$ with the obvious $\theta$-structure, source and target maps carries the fiberwise psc metric
    \begin{equation*}
    G\coloneqq \left(\chi(x_{n+1})\varphi^2 +(1 - \chi(x_{n+1}))\right) g,
    \end{equation*}
    which generates a cubical homotopy between (relative to the boundary).

    \medskip

    Injectivity is proven similarly.
    A pointed homotopy between elements in the image of the inclusion 
    \[\pi_n\morph(\Cob_d^{\theta,\Box,+,\slow})\to\pi_n\morph(\Cob_d^{\theta,\Box,+})\]
    is given by an element $(W,\ell_{W},g,t_{0},t_{1})\in\morph(\Cob_d^{\theta,\Box,+})_{n+1}$ with the following boundary restrictions
    \begin{align*}
        \partial_{n+1}^{\pm} (W,\ell_{W},g,t_{0},t_{1}) &\in \morph(\Cob_d^{\Box,\theta,+,\slow}), \\
        \partial_{j}^{\omega} (W,\ell_{W},g,t_{0},t_{1})  &= (W_0 \times \bbR^{n-1}, \ell_{W_0}\times \id, g_0 \oplus g_{\mathrm{eucl}},t_0^{W_0}\circ \mathrm{pr}_1,t_1^{W_0}\circ \mathrm{pr}_1).
    \end{align*}
    Hence, the metric $g$ satisfies \eqref{eq: slowness condition} on the complement of $R I^{n+1}$ for some $R>0$.
    We choose a function $\varphi\colon\bbR^{n+1}\to(0,1]$ as above to ensure that $\varphi^2\cdot g$ satisfies \eqref{eq: slowness condition}.
    Interpolating between $\varphi^2\cdot g$ and $g$ gives the desired homotopy.
    Finally, the proof for objects is verbatim.
\end{proof}

We can now define the positive scalar curvature analogue of the comparison map from \cref{def:map-of-cobordism-categories}.

\begin{defn}\label{def:map-of-cobordism-categories-with-psc}
    We define the (homotopy class of the) positive scalar curvature $\Cob$-$\bord$-comparison map 
    \begin{equation*}
        \begin{tikzcd}
            \Xi^+\colon{B\Cob^{\theta,+}_{d}} \ar[r,dashed] & {\|\Cob_{d}^{\Box,\theta,+}\|}\arrow[r, dashed] & {\|\Cob_{d}^{\Box,\theta,+,\slow}\|} \ar[d,"\|\susp\|"] & \\
            && {\|\pathcat(\bord^{\theta,+}_\bullet(d-1))\|} \ar[r, dashed] & {|\bord_\bullet^{\theta,+}(d-1)|},
        \end{tikzcd}
    \end{equation*}
    where the first two dashed arrows are the inverse of the weak homotopy equivalences from \eqref{eq:model-for-bcob} and \cref{lem:slow-psc-cat-weak-equivalent-to-psc-cat}, whereas the third one is the inverse to the weak homotopy equivalence from \cref{prop:bord-is-equivalent-to-pathcat(bord)}.
\end{defn}

The forgetful functors now induce the following commutative diagram.
\begin{equation}\label{eq: bordism suspension diagram}
\begin{tikzcd}
    B\Cob^{\theta,2,1,+,\rst}_{d}
    \arrow[rr]
    \arrow[d, hook]
        && B\Cob_{d}^{\theta,2,1}
        \arrow[d, hook, "\simeq"]
            \\
    B\Cob^{\theta,+}_{d}
    \arrow[rr]
    \arrow[d, dashed, "\simeq"]
        && B\Cob_{d}^{\theta}
        \arrow[d, dashed, "\simeq"]
            \\
    \|\Cob^{\Box,\theta,+}_{d}\|
    \arrow[rr]
    \arrow[d,dashed, "\simeq"]
        && \|\Cob_{d}^{\Box,\theta}\|
        \arrow[d,"="]
            \\
    \|\Cob_{d}^{\Box,\theta,+,\slow}\|
    \arrow[rr]
    \arrow[d, "\|\susp^+\|"]
        && \|\Cob_{d}^{\Box,\theta}\|
        \arrow[d, "\|\susp\|"]
            \\
    \|\pathcat(\bord_\bullet^{\theta,+}(d-1))\|
    \arrow[rr]
    \arrow[d, dashed, "\simeq"]
        && \|\pathcat(\bord_\bullet^{\theta}(d-1))\|
        \arrow[d, dashed, "\simeq"]
            \\
    {|\bord_\bullet^{\theta,+}(d-1)|}
    \arrow[rr]
        && {|\bord_\bullet^{\theta}(d-1)|}
\end{tikzcd}
\end{equation}
We note that the decorations in the top row encode connectivity restrictions on morphisms and objects\footnote{See \cite[Definitions 3.1.1 and 3.2.2]{erw_psc3}.} as well as a stability condition on the metrics involved.
The right-hand top-most vertical arrow is a weak equivalence by \cite[Theorem 3.1 and 4.1]{grw_stable_moduli_spaces}, see also \cite[Theorem 3.1.3 and 3.1.4]{erw_psc3}.
If $N$ is a manifold of dimension $d\ge5$ equipped with a $2$-connected $\theta$-structure, then the inclusion of $\calR^+(N\times[0,1])_{h_0,h_0}^{\st}$ into the homotopy fiber of the top horizontal map is a weak homotopy equivalence\footnote{See \cite[Theorem 4.1.4 and 4.1.6]{erw_psc3} for $W=\bbR\times M$}.
By the discussion in \cref{sec:cubical-psc-bordism-sets}, the inclusion of $\conc(N\times[0,1])_{h_0,h_0}$ into the homotopy fiber of the bottom-most horizontal map is a weak homotopy equivalence, too.
Therefore, we get an induced map
\begin{equation}\label{eq:comparison-map-on-fibers}
    \Xi^+\colon \calR^+(N\times[0,1]^{\st})_{h_0,h_0}\to \conc(N\times[0,1])_{h_0,h_0}.
\end{equation}

\subsection{An additivity theorem for the concordance space}\label{subsec:additivity-for-the-concordance-space}
Let $X$ be a closed, $(d+1)$-dimensional manifold admitting a psc metric. 
As described in \cite[Remark 2.11]{ebertwiemeler}, there exists a separating hypersurface $N\subset M$ and psc metrics $h_0,h_1$ on $M$, such that the extension by certain metrics yields a weak equivalence
\[\calR^+(M)\overset{\simeq}{\longleftarrow}\calR^+(N\times[0,1])_{h_0,h_1}.\]
Since $M$ admits a psc metric, there hence exists a collared psc metric $g$ on $N\times[0,1]$ restricting to $h_i$ on the respective boundary components.

\medskip

By gluing in the metric $g$, we obtain maps $\calR^+(N\times[0,1])_{h_0,h_0}\to\calR^+(N\times[0,2])_{h_0,h_1}$ and $\conc(N\times[0,1])_{h_0,h_0} \to \conc(N\times[0,2])_{h_0,h_1}$.
The goal of this section is twofold: We first show that the map $\conc(N\times[0,1])_{h_0,h_0} \to \conc(N\times[0,2])_{h_0,h_1}$ is a weak homotopy equivalence, and second we construct a map 
\[\calR^+(N\times[0,2])_{h_0,h_1}\too\conc(N\times[0,2])_{h_0,h_1}\]
such that the following diagram commutes up to homotopy
\begin{equation}\label{eq:propagation-dagram}
    \begin{tikzcd}
        \calR^+(N\times[0,1])_{h_0,h_0} \arrow[rr, "\_\cup g"]\arrow[d,"\Xi^+"]
          && \calR^+(N\times[0,2])_{h_0,h_1}\arrow[d,dashed]  \\
        \conc(N\times[0,1])_{h_0,h_0} \arrow[rr, "\_\cup g"]
          && \conc(N\times[0,2])_{h_0,h_1}
    \end{tikzcd}
\end{equation}
where the left-hand vertical map is from \eqref{eq:comparison-map-on-fibers}.
Then, any element in the image of the map induced by $\Xi^+$ on homotopy groups yields a nontrivial element in the image of the composition
\[\calR^+(N\times[0,1])_{h_0,h_0}\xrightarrow{\_\cup g}\calR^+(N\times[0,2])_{h_0,h_1} \dashrightarrow \conc(N\times[0,2])_{h_0,h_1}.\]
Hence, there has to be a preimage in the corresponding homotopy group of $\calR^+(N\times[0,2])_{h_0,h_1}$.
We begin with the observation that the map $\_\cup g$ is a weak homotopy equivalence.
\begin{prop}
    For each metric $g \in \widetilde{\mathcal{R}^+_0}(N \times [1,2])_{h_1,h_2}$, the map $\_\cup g \colon \conc(N\times[0,1])_{h_0,h_1}\to \conc(N\times[0,2])_{h_0,h_2}$ is a homotopy equivalence.
\end{prop}
\begin{proof}
    For $\mathrm{r} \colon [1,2] \rightarrow [1,2]$ the reflection at $3/2$, we write $g^{\op}\coloneqq \mathrm{r}^\ast g\in \widetilde{\mathcal{R}^+_0}(N \times [1,2])_{h_2,h_1}$.
    We claim that a homotopy inverse to $\_\cup g$ is given by $\_\cup g^{\op}$ followed by a rescaling $N\times[0,3]\cong N\times[0,1]$.
    To prove this claim, we show that the following constitute two pairs of homotopic maps:
    \begin{equation}\label{eq:homotopic-maps-in-additivity-proposition}
        \begin{tikzcd}
            \conc(N\times[0,1])_{h_0,h_1} \ar[rr, shift left=2pt,"\_\; \cup\; g\; \cup\; g^{\op}"] && \ar[ll, shift left=2pt,leftarrow, "\_\;\cup\; h_1+\dt^2"] \conc(N\times[0,3])_{h_0,h_1}\\
            \conc(N\times[0,2])_{h_0,h_2} \ar[rr, shift left=2pt,"\_\; \cup\; g^\op\; \cup\; g"] && \ar[ll, shift left=2pt,leftarrow, "\_\;\cup\; h_2+\dt^2 "] \conc(N\times[0,4])_{h_0,h_2}
        \end{tikzcd}
    \end{equation}
    The maps $\_\cup h_1+\dt^2$ and $\_\cup h_2+\dt^2$ are homotopy equivalences with homotopy-inverses given by suitable contractions which shortens the collar of $N\times[0,3]$ or $N\times[0,4]$.
    Hence, the map $\_\cup g^\op$ is injective and surjective on all homotopy groups and thus, so is the map $\_\cup g$.

    \medskip

    By symmetry, it suffices to show that the two maps in the top row of \eqref{eq:homotopic-maps-in-additivity-proposition} are homotopic.
    To this end, we construct a Riemannian metric $G_0 \in \conc(N)_{2} \subset \calR^+(N\times \bbR \times \bbR)$ such that there exists an $R>0$ and the following hold:
    \begin{itemize}
        \item[(i)] $G_0 = h_1 + \dt^2 + \ds^2$ on $N \times \bbR_{\leq 1} \times \bbR$ and on $N \times \bbR_{\geq R} \times \bbR$.
        \item[(ii)] $G_0 = g \cup g^{\op} + \ds^2$ on $N \times \bbR \times \bbR_{\leq 0}$.
        \item[(iii)] $G_0 = h_1 + \dt^2 + \ds^2$ on $N \times \bbR \times \bbR_{\geq R}$.
    \end{itemize}
    To do so, we begin by stretching the cylindrical part in between the collared metrics $g + \ds^2$ and $g^\op + \ds^2$ on $N\times[1,3] \times [0,1]$, so that we obtain a psc metric on $N \times [1,R] \times [0,1]$ for some large $R \geq 3$, to be chosen later.
    This stretched metric restricts to $g$ on $N\times [1,2]$, to a shift of $g^\mathrm{op}$ on $N \times [R-1,R] \times \{1\}$ and to $h_2 + \dt^2$ on $N \times [2,R-1]$, see \cref{fig:rotation-construction}.

    \medskip

    The idea is to rotate the metric $g$ with prolonged collar on $N\times[1,(R+1)/2]\times\{1\}$ to obtain a metric on $N\times[1,R]\times[1,R]$.
    To make this precise, let $\gamma\colon[0,\ell] \to \bbR \times \bbR_{\ge1}$ be a smooth curve parametrized by arc length that satisfies 
    \[
    \gamma(\varphi) = \begin{cases}
        (4,1+\varphi) &\text{ for } \varphi\in[0,1]\\
        (2,1+(\ell-\varphi)) &\text{ for } \varphi\in[\ell-1,\ell]        
    \end{cases}.
    \]
    We also assume that $\im\gamma\cup [2,4]\times\{1\}$ bounds a convex domain and $\gamma((1,\ell-1))\subset[2,4]\times(2,\infty)$, see \cref{fig:convex-domain}.
    Note that $\gamma$ intersects $[2,4]\times\{1\}$ orthogonally.
    \begin{figure}[ht]
        \begin{tikzpicture}
            \node at (0,0) {\includegraphics[width=.6\textwidth]{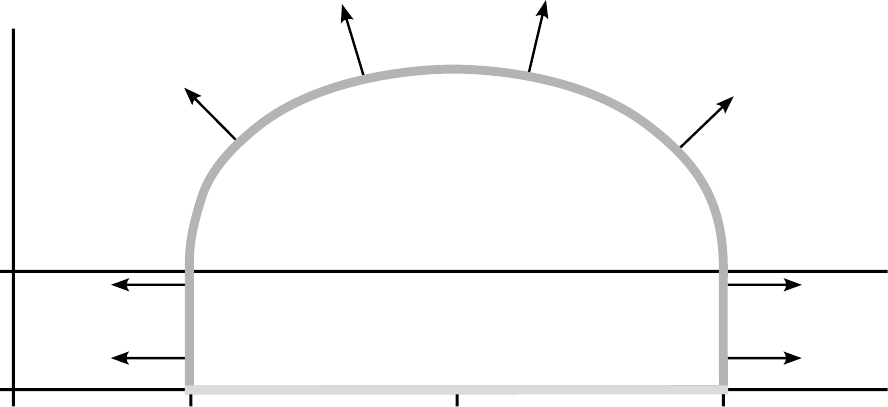}};
            \node at (-2.2,-2) {$2$};
            \node at (.1,-2) {$3$};
            \node at (2.4,-2) {$4$};
            \node at (-4.1,-1.6) {$1$};
            \node at (-4.1,-.5) {$2$};
            \node at (3,0.2) {$\im\gamma$};
            \node at (0,-1.2) {$[2,4]\times\{1\}$};
            \node at (-2.2,.4) {$v$};
        \end{tikzpicture}
        \caption{The image of the curve $\gamma$ used to rotate $g$.}
        \label{fig:convex-domain}
    \end{figure}
    Furthermore, let $v \colon [0,\ell] \rightarrow \bbR^2$ be a unit vector field such that $(v,\gamma')$ forms a positively oriented orthonormal basis of $\bbR^2$ (in particular, $v(0) =e_1)$.
    Let furthermore $\kappa \colon [0,\ell] \rightarrow \bbR_{\geq 0}$ be the curvature of $\gamma$, that is $\gamma''(\varphi) = - \kappa(\varphi)v(\varphi)$.
    For all $R \geq 3$ we set $S = S(R) = (R-3)/2$ and we consider the following stretching $\gamma_S$ of $\gamma$ defined by
    \[\gamma_S(\varphi) = S\gamma(S^{-1}\varphi)-(2S-2,S-1) \quad\text{ and }\quad v_S(\varphi) = v(S^{-1}\varphi).\]
    Noting that $\gamma_S(0) = (R-1,1)$ and $\gamma_S(S\cdot\ell) = (2,1)$, we define the map
    \begin{equation*}
        \Phi_R \colon [0,1] \times [0,S \cdot \ell] \rightarrow  \bbR^2, \qquad (\tau,\varphi) = \gamma_S(\varphi) + \tau \cdot v_S(\varphi)
    \end{equation*}
    which gives an embedded surface with boundary.
    From $|\gamma'|^2 = |v|^2 = 1$ and $\gamma' \perp v$ and a straightforward computation we derive that the differential of $\Phi_R$ is given by
    \begin{align*}
        D\Phi_R ={}& v_S(\varphi) \mathrm{d}\tau +  \left( \gamma_S'(\varphi) + \tau \cdot v_S'(\varphi) \right) \mathrm{d}\varphi \\
        ={}& v(S^{-1}\varphi) \mathrm{d}\tau + \left( \gamma'(S^{-1}\varphi) + \tau\cdot S^{-1} v'(S^{-1}\varphi) \right)\mathrm{d}\varphi. \\
        ={}& v(S^{-1}\varphi) \mathrm{d}\tau + \left( (1 + \tau\cdot S^{-1}\kappa(S^{-1}\varphi))\gamma'(S^{-1}\varphi) \right)\mathrm{d}\varphi. 
    \end{align*}
    By abbreviating $S^{-1}\kappa(S^{-1}\varphi)$ to $\kappa_S(\varphi)$, we derive
    \begin{equation*}
        \Phi_R^\ast(\mathrm{d}s^2 + \mathrm{d}t^2) = \mathrm{d}\tau^2 + (1+ \tau\cdot \kappa_S(\varphi) )^2 \mathrm{d}\varphi^2.
    \end{equation*}
    \medskip
    We define a metric $g_R^{\rm rot}$ on $N \times \mathrm{im}(\Phi_R)$ via
    \begin{equation*}
        (\id_N \times \Phi_R)^\ast g_R^{\rm rot} = g^\op + (1 + \tau \cdot \kappa_S(\varphi))^2 \mathrm{d}\varphi^2. 
    \end{equation*}
    Note, that the above implies
    \[
        (\id_N\times \Phi_R)^\ast g_R^{\rm rot}=\begin{cases}
            (\id_N \times \Phi_R)^\ast (h_2 + \ds^2 + \dt^2)&\text{ near } N\times\{0\}\times[0,S\cdot\ell] \\
            (\id_N \times \Phi_R)^\ast (h_1 + \ds^2 + \dt^2)&\text{ near } N\times\{1\}\times[0,S\cdot\ell].
        \end{cases}
    \]
    since the scalar curvature of a metric of the form $h+f^2\dt^2$ is given by $\scal(h)-2f^{-1}\Delta_h f$ (as one can deduce from the O'Neill formula of a Riemannian submersion \cref{eq: scalar curv riem submersion} in a straight-forward manner), we obtain:
    \begin{equation*}
        \scal\bigl(g^{\rm op} + (1 + \tau\kappa_S(\varphi))^2\mathrm{d}\varphi^2\bigr) = \scal(g^{\rm op}) - \frac{2 \kappa_S(\varphi) }{ 1 + \tau \kappa_S(\varphi) } \cdot \Delta_{g^{\rm op}} \tau.
    \end{equation*}
    Since $\kappa$ is bounded as a smooth function on a compact domain, we observe that $\kappa_S(\varphi) = S^{-1}\kappa(S^{-1}\varphi)$ tends to $0$ for $R\to\infty$.
    Hence, boundedness of $\Delta\tau$ implies that there exists an $R>5$ such that $\scal\bigl(g^{\rm op} + (1 + \tau\kappa_S(\varphi))^2\mathrm{d}\varphi^2\bigr)$ is uniformly positive.

    \medskip

    We extend $g_R^{\mathrm{rot}}$ to a psc block metric $G_0$ on $N \times \bbR^2$ as follows:
    The space $N \times \bigl(\bbR \times \bbR_{\geq 1} \setminus \mathrm{im}(\Phi_R)\bigr)$ has two path components, a bounded and an unbounded one.
    On the bounded component, we extend the metric by $h_2 + \ds^2+\mathrm{dt^2}$, and on the unbounded component, we extend it by $h_1 + \ds^2 + \mathrm{dt}^2$.
    Abusing notation, we call the resulting metric $G_0|_{N\times\bbR \times \bbR_{\geq 1}}$.
    In a second step, we extend this metric to $N \times \bbR \times \bbR$ via $G_0|_{N \times \bbR \times \{1\}} + \ds^2$. 

    \medskip
    
    Finally, we pull back along an appropriate diffeomorphism of $\bbR^2$ compressing the slices $\bbR\times\{c\}$ for $c\in\bbR$ as indicated in \cref{fig:rotation-construction}.
    The metrics
    \[G_n\coloneqq G_0 + \sum_{i=3}^n\dx_i^2\] 
    give rise to a cubical homotopy from $\_\cup g \cup g^{\op}$ to $\_ \cup h_1 + \dt^2$ via the following sequence of maps
    \begin{equation*}
       H_n\colon  \widetilde{\calR^+_n}(N \times [0,1])_{h_0,h_1} \too\widetilde{\calR^+_{n+1}}(N \times [0,3])_{h_0,h_1}; \qquad \qquad g \mapsto \sigma_{n+1}(g) \, \cup \, G_n, 
    \end{equation*}
    where $\sigma_{n+1}$ denotes the $(n+1)$-st degeneracy map.
    as a straightforward computation reveals that this sequence of maps satisfies the relations of \eqref{eq: cubical homotopy via elements}.
    \begin{figure}[ht]
        \begin{tikzpicture}
            \node at (-3,0) {\includegraphics[height=10em]{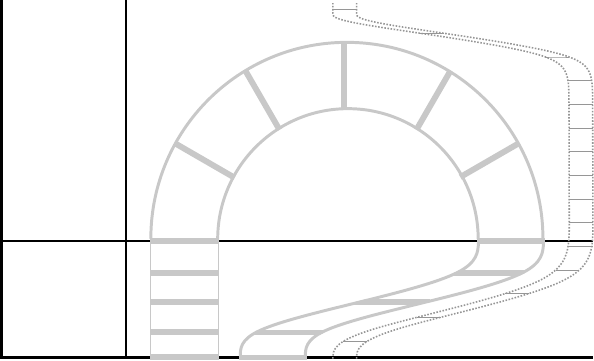}};
            \node at (3,0) {\includegraphics[height=10em]{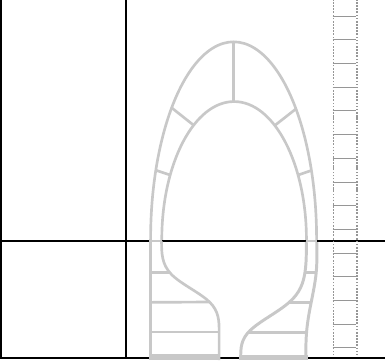}};

            \node at (-5.25,-2.1) {$\underbrace{\qquad\quad}_{N\times[0,1]\times\bbR}$};
            \node[rotate=270] at (-6.2,-1.15) {$\underbrace{\qquad\quad}_{N\times\bbR\times[0,1]}$};
            \node at (-3.5,-2.1) {$\underbrace{\qquad\qquad\qquad\;}_{N\times[1,3]\times\bbR}$};
            \node at (-.2,-2.1) {\small $N\times\{R\}\times\bbR$};
            \node at (-2.3,.9) {$\im(\Phi_R)$};
            \node at (-4.1,-.3) {\color{gray}$g$};
            \node at (-.9,-.3) {\color{gray}$g^\op$};

            \node at (3.3,-2.2) {\color{gray}$\_\;\cup\;g\;\cup\;g^\op$};
            \node at (3.3,2) {\color{gray}$\_\;\cup\;h_1+\dt^2$};

            \draw[-stealth] (-6.5,1) to node[auto,sloped]{$s$-direction} (-6.5,2);
            \draw[-stealth] (-5,2) to node[above,sloped]{$t$-direction} (-4 ,2);
            
            \draw[rectangle, fill=black, opacity=.06] (-5.86,-1.72) -- (-5.86,1.75) -- (-4.65,1.75) -- (-4.65,-1.72);
            \draw[rectangle, fill=black, opacity=.06] (-5.86,-1.72) -- (-5.86,-.6) -- (-.13,-.6) -- (-.13,-1.72);

            \draw[rectangle, fill=black, opacity=.06] (1.14,-1.72) -- (1.14,1.75) -- (2.35,1.75) -- (2.35,-1.72);
            \draw[rectangle, fill=black, opacity=.06] (1.14,-1.72) -- (4.87,-1.72) -- (4.87, -.6) -- (1.14,-.6);
        \end{tikzpicture}
        \centering
        \caption{The construction of $G_0$ by stretching the cylindrical region between $g$ and $g^\op$ followed by a rotation.
        Finally, a metric on $N\times[0,3]\times\bbR$ is obtained by rescaling in the $t$-direction.}
        \label{fig:rotation-construction}
    \end{figure}
\end{proof}

In order to construct the map $\calR^+(N\times[0,2])_{h_0,h_1}\to\conc(N\times[0,2])_{h_0,h_1}$, we need to trace through the induced maps on homotopy fibers of \eqref{eq: bordism suspension diagram}.
\begin{defn}\label{def: Singular Set of psc metric}\leavevmode
    \begin{enumerate}
        \item For a manifold with possibly nonempty boundary, we define $\SingularSet_\bullet(\calR^+(W)_h)$ to be the cubical set of all smooth block maps $\bbR^n \rightarrow \calR^+(W)_h$.
        \item We define the cubical subset $\SingularSet^{\slow}_\bullet(\calR^+(W)_h)\subset \SingularSet_\bullet(\calR^+(W)_h)$ by the condition that for $g\in \SingularSet^{\slow}_n(\calR^+(W)_h)$ the induced bundle metric on the vertical tangent bundle of the projection $W\times\bbR^n\to \bbR^n$ satisfies $|\err(g)|<\scal(g)$, see \eqref{eq: slowness condition}.
    \end{enumerate}
\end{defn}

We note that $|\SingularSet_\bullet(\calR^+(W)_h)|\simarrow \calR^+(W)_h$ and for fixed $h_0,h_1\in\calR^+(N)$ on a fixed $\theta$-manifold $N,\ell$ there are cubical maps
\begin{align*}
    \begin{split}
        \SingularSet_\bullet(\calR^+(N\times[0,1])_{h_0,h_1})&\too \morph(\Cob^{\Box,\theta,+}_{d+1})_\bullet\\
        \SingularSet^{\slow}_\bullet(\calR^+(N\times[0,1])_{h_0,h_1})&\too \morph(\Cob^{\Box,\theta,+,\slow}_{d+1})_\bullet\\
    \end{split}
\end{align*}
which are both given by $g\mapsto (N\times\bbR\times\bbR^n,\ell\oplus\ell_{\bbR^n}, 0,1,g)$.
We emphasize that the \eqref{eq: slowness condition} only restricts the derivatives of the metric in the cubical $\bbR^n$ direction, while there is no restriction in $[0,1]$-direction.
Recall that for any topological category $\calC$ there is a continuous map
\begin{equation}\label{eq:canonical-map-of-morphisms-into-loopspace}
    \morph_{c,c}\calC\to\Omega_{c}B\calC,\quad f\mapsto (t\mapsto (t,f)),
\end{equation}
where $(t,f)\in\Delta^1\times \nerve_1\calC$.
We furthermore observe that the respective compositions with the forgetful functors to $\Cob^{\Box,\theta,+(,\slow)}_{d+1}\to\Cob^{\Box,\theta}_{d+1}$ yield constant maps 
\begin{equation}\label{eq:constant-map-into-loop-of-base-1}
    |\SingularSet^{(\slow)}_\bullet(\calR^+(N\times[0,1])_{h_0,h_0})|\too |\morph(\Cob^{\Box,\theta}_{d+1})_\bullet|\too\Omega_N \|\Cob^{\Box,\theta}_{d+1}\|,
\end{equation}
where we abbreviate $N=(N,\ell,t)$ on the right-hand side.
Thus, we obtain maps 
\begin{align*}
    \begin{split}
        |\SingularSet_\bullet(\calR^+(N\times[0,1])_{h_0,h_0})|&\too \hofib\left(\Omega_{(N,h_0)}\|\Cob^{\Box,\theta,+}_{d+1}\|\to \Omega_N\|\Cob^{\Box,\theta}_{d+1}\|\right)\\
        |\SingularSet^{\slow}_\bullet(\calR^+(N\times[0,1])_{h_0,h_0})|&\too\hofib\left(\Omega_{(N,h_0)}\|\Cob^{\Box,\theta,+,\slow}_{d+1}\|\to \Omega_N\|\Cob^{\Box,\theta}_{d+1}\|\right)\\
    \end{split}
\end{align*}
In analogy with \cref{def:pathcat-for-bord+} we define for a fixed $\theta$-manifold $N$ the cubical subcategory $\pathcat(\concind{\bullet}(N))\subset \pathcat(\bord^{\theta,+}_\bullet(d))$ to have objects of the form $(N\times\bbR^n,\ell, g_N, t)$ and morphisms of the form $(N\times\bbR\times\bbR^n,\ell_{N\times\bbR}, g_{N\times\bbR},t_0,t_1)$.
We observe that upon fixing $h_0,h_1\in\calR^+(N)$, the composition of the inclusion, the forgetful functor to $\Cob^{\Box,\theta}_{d+1}$ and the canonical map \eqref{eq:canonical-map-of-morphisms-into-loopspace} induces the constant map 
\begin{equation}\label{eq:constant-map-into-loop-of-base-2}
    |\morph_{h_0,h_0}(\pathcat(\concind{\bullet}(N)))|\to \Omega_{N}\|\pathcat(\bord_\bullet^{\theta}(d))\|,
\end{equation}
compare \eqref{eq:constant-map-into-loop-of-base-1}.
Therefore, we obtain a map into the homotopy fiber of the respective loop spaces:
\begin{align}
    \begin{split}
        |\morph_{h_0,h_0}(\pathcat(\concind{\bullet}(N)))_\bullet| \to \hofib\Bigl(\Omega_{(N,h_0)}&\|\pathcat(\bord^{\theta,+}_\bullet(d))\|\\
            &\to\Omega_N\|\pathcat(\bord^\theta_\bullet(d))\|\Bigr)        
    \end{split}
\end{align}
It remains to construct the analogue of the suspension map from \cref{def:susp-functor-for-psc-cob}.
As before, a smooth block map $g\colon \bbR^n\to \calR^+(N\times[0,1])_{h_0,h_0}$ induces a bundle metric on the vertical tangent bundle of the projection $N\times[0,1]\times\bbR^n\to\bbR^n$ and we obtain a well-defined cubical suspension map
\begin{align*}
    \susp_n \colon \SingularSet^{\slow}_\bullet\calR^{+}(N\times[0,1])_{h_0,h_1} &\rightarrow \morph(\pathcat(\concind{\bullet}(N)))_n \\
    g &\mapsto \bigl(N\times\bbR \times \bbR^n, 0,1,\susp(g)\bigr),
\end{align*}
analogous to \cref{def:susp-functor-for-psc-cob}.
Therefore, 
we obtain the following (homotopy) commutative square
\begin{equation*}
    \begin{tikzcd}
        {|\SingularSet^{\slow}_\bullet(\calR^+(N\times[0,1])_{h_0,h_0})|} \arrow[r]\arrow[d, "|\susp_\bullet|"] & \hofib\left(\Omega \|\Cob^{\Box,\theta,+,\slow}_{d+1}\|\to \Omega\|\Cob^{\Box,\theta}_{d+1}\|\right)\arrow[d, "\|\susp_\bullet\|"]\\
       {|\morph_{h_0,h_0}(\pathcat(\concind{\bullet}(N)))_\bullet|} \arrow[r] & \Omega_{h_0, h_0}\|\pathcat(\bord_\bullet^{\theta,+}(d))\|
    \end{tikzcd}
\end{equation*}
Finally, we have the inclusion $\concind{n}(N\times[0,1])_{h_0,h_0} \to \morph(\pathcat(\concind{\bullet}(N)))_n$, which induces a weak equivalence of realisations by the same arguments as in \cref{subsec:pathcats}.
Note that the natural map from $|\concind{\bullet}(N\times[0,1])_{h_0,h_0}$ into the homotopy fiber of $|\bord^{\theta,+}_\bullet(d)|\to |\bord^{\theta}_\bullet(d)|$ is a weak equivalence  by the discussion in \cref{sec:cubical-psc-bordism-sets}.

Putting the pieces together, we obtain for a closed manifold $N$ with $2$-connected $\theta$-structure the following (homotopy) commutative diagram
\begin{equation*}
    \begin{tikzcd}
        \calR^+(N\times[0,1])_{h_0,h_0}^{\st} \arrow[r, "\simeq"]\arrow[d, hook] & \hofib\left(\Omega B\Cob^{\theta,2,1,+}_{d+1}\to \Omega B\Cob^{\theta,2,1}_{d+1}\right)\arrow[d]\\
        \calR^+(N\times[0,1])_{h_0,h_0} \arrow[r] & \hofib\left(\Omega B\Cob^{\theta,+}_{d+1}\to \Omega B\Cob^{\theta}_{d+1}\right)\\
        {|\SingularSet_\bullet(\calR^+(N\times[0,1])_{h_0,h_0})|} \arrow[r]\arrow[u,"\simeq"] & \hofib\left(\Omega \|\Cob^{\Box,\theta,+}_{d+1}\|\to \Omega\|\Cob^{\Box,\theta}_{d+1}\|\right)\arrow[u,"\simeq"]\\
        {|\SingularSet^{\slow}_\bullet(\calR^+(N\times[0,1])_{h_0,h_0})|} \arrow[r]\arrow[u,"\simeq"]\arrow[d, "|\susp_\bullet|"] & \hofib\left(\Omega \|\Cob^{\Box,\theta,+,\slow}_{d+1}\|\to \Omega\|\Cob^{\Box,\theta}_{d+1}\|\right)\arrow[u,"\simeq"]\arrow[d, "\|\susp_\bullet\|"]\\
       {|\morph_{h_0,h_0}(\pathcat(\concind{\bullet}(N)))_\bullet|} \arrow[r] & \hofib\Bigl(
       \begin{matrix}
        \Omega\|\pathcat(\bord_\bullet^{\theta,+}(d))\|\qquad\\
        \qquad\to\Omega\|\pathcat(\bord_\bullet^{\theta}(d))\|
       \end{matrix}
       \Bigr)\\
       {|\concind{\bullet}(N\times[0,1])_{h_0,h_0}|}\arrow[u,"\simeq"]\arrow[r,"\simeq"]& \hofib\left(\Omega|\bord^{\theta,+}_\bullet(d)|\to \Omega|\bord^{\theta}_\bullet(d)|\right)\arrow[u,"\simeq"]
    \end{tikzcd}
\end{equation*}
Note that inverting the vertical weak equivalences on the left-hand-side precisely yields the induced map $\Xi^+$ from \eqref{eq:comparison-map-on-fibers}.
We observe that none of the above constructions requires the boundary restrictions to be equal.
In fact, the only place where this was required is in the top-row identification from \cite{erw_psc3}.
Furthermore, we have maps induced by gluing on the fixed metric $g$ and we obtain
\begin{equation*}
    \begin{tikzcd}
        \calR^+(N\times[0,2])_{h_0,h_1} \arrow[d, "="]\arrow[r, leftarrow] & \calR^+(N\times[0,1])_{h_0,h_0}^{\st} \arrow[d, hook] \\
        \calR^+(N\times[0,2])_{h_0,h_1}\arrow[r, leftarrow] & \calR^+(N\times[0,1])_{h_0,h_0} \\
        {|\SingularSet_\bullet(\calR^+(N\times[0,2])_{h_0,h_1})|} \arrow[u,"\simeq"]\arrow[r, leftarrow] & {|\SingularSet_\bullet(\calR^+(N\times[0,1])_{h_0,h_0})|} \arrow[u,"\simeq"] \\
        {|\SingularSet^{\slow}_\bullet(\calR^+(N\times[0,2])_{h_0,h_1})|}\arrow[u,"\simeq"]\arrow[d, "|\susp_\bullet|"] \arrow[r, leftarrow] & {|\SingularSet^{\slow}_\bullet(\calR^+(N\times[0,1])_{h_0,h_0})|}\arrow[u,"\simeq"]\arrow[d, "|\susp_\bullet|"] \\
       {|\morph_{h_0,h_1}(\pathcat(\concind{\bullet}(N)))_\bullet|}\arrow[r, leftarrow] & {|\morph_{h_0,h_0}(\pathcat(\concind{\bullet}(M)))_\bullet|} \\
       {|\concind{\bullet}(N\times[0,2])_{h_0,h_1}|}\arrow[u,"\simeq"] \arrow[r, leftarrow,"\simeq"] & {|\concind{\bullet}(N\times[0,1])_{h_0,h_0}|}\arrow[u,"\simeq"]
    \end{tikzcd}
\end{equation*}
Upon inverting all weak homotopy equivalences, we obtain the (homotopy) commutative diagram \eqref{eq:propagation-dagram} as claimed.

\section{Detecting homotopy groups of the (concordance) space of psc-metrics}\label{sec:action}
\noindent For a closed manifold $N$ of dimension $d-1$ admitting a $2$-connected $\theta$-structure and a psc metric $h$, consider the following map of long exact sequences of homotopy groups induced by the (homotopy) commutative diagram of homotopy fiber sequences from \eqref{eq:map-of-fiber-squences}:
\begin{equation}\label{eq:induced-map-on-homotopy-groups}
    \begin{tikzcd}
      \pi_{k}\Omega B\Cob_{d+1}^{\theta,2,1,+,\st} \arrow[r] \arrow[d]
        &\pi_{k}\Omega B\Cob_{d+1}^{\theta,2,1} \arrow[d]\arrow[r]   
          &\pi_{k-1}\calR^+(N\times[0,1])^{\st}_{h_0,h_0} \arrow[d]\\
      {\pi_{k}\Omega|\bord^{\theta,+}_\bullet(d)|} \arrow[r]
        & {\pi_{k}\Omega|\bord^{\theta}_\bullet(d)|} \arrow[r]
          & \pi_{k-1}\conc(N\times[0,1])_{h_0,h_0} 
    \end{tikzcd}
\end{equation}
where all homotopy groups are based at $N$ or $(N,h_0)$.
As shown in \cref{prop:homotopy-groups-of-bord}, there is an isomorphism
\begin{equation}\label{eq:isomorphism-of-pi-k-bord-and-omega}
  \Omega_{d+k+1}^\theta\congarrow \pi_{k}(\Omega|\bord_\bullet^\theta(d)|, M),\qquad X\mapsto X\amalg (M\times\bbR^{k+1}
\end{equation}
with inverse given by restricting $W\subset\bbR^\infty\times\bbR^{k+1}$ to a $W_R = W\cap\bbR^\infty\times B_R(0)$ and then gluing in $M\times B_R(0)$.
Note that a psc metric $g_X$ on $X$ yields the psc metric $g_X\amalg (h=\sum\dx_i^2)$ on $X\times \bbR^{k+1}$.
Likewise, if $(W,g)$ represents an element in $\pi_{k+1}(|\bord_\bullet^{\theta,+}(d)|, (M,h))$, then the restriction of $g$ to the boundary of $W_R$ equals $h+g_{\circ,R}$ for $g_{\circ,R}$ the round metric of radius $R$, and it has positive mean curvature.
Thus, by the doubling trick of Gromov--Lawson \cite[Theorem 5.7]{Gromov-Lawson_spin-and-scalar-curvature-in-the-presence-of-a-fundamental-group}\cite[Corollary 4.3]{BH20}, one can glue in the metric $h+\sum\dx_i^2$ on $M\times B_R(0)$ and smooth this to a psc metric.
It follows that under the identification \eqref{eq:isomorphism-of-pi-k-bord-and-omega}, the image of $\pi_{k+1}(|\bord_\bullet^{\theta,+}(d)|, (M,h))\to \pi_{k+1}(|\bord_\bullet^\theta(d)|, M)$ corresponds to the subgroup $\Omega_{d+k+1}^{\theta,+}\subset\Omega_{d+k+1}^{\theta}$ of elements that contain a representative admitting positive scalar curvature.
Thus, under the isomorphism from \cref{eq:isomorphism-of-pi-k-bord-and-omega},the cokernel of the map $\pi_{k}\Omega|\bord^{\theta,+}_\bullet(d)|\to \pi_{k}\Omega|\bord^{\theta}_\bullet(d)|$ is isomorphic to the quotient
\[\Omega^{\theta,-}_{d+k+1}\coloneqq\faktor{\Omega^\theta_{d+k+1}}{\Omega^{\theta,+}_{d+k+1}},\]
where $\Omega^{\theta,+}_{d+k+1}$ denotes the subgroup of classes which are represented by a manifold admitting a psc metric.
\begin{defn}\label{def:psc-obstruction-group}
  We call $\Omega_{m}^{\theta,-}$ the \emph{group of psc obstructions} for $\theta$-manifolds of dimension $m$.  
\end{defn}
\noindent The name for $\Omega_m^{\theta,-}$ is motivated by the following observation.
\begin{lemma}\label{prop:omega_plus_vs_surgery}
  Let $m\ge5$ and let $X$ be a closed $m$-dimensional $\theta$-manifold.
  \begin{enumerate}
    \item If $[X]\not=0\in \Omega^{\theta,-}_m$, then $X$ does not admit a psc metric.
    \item If $[X]=0\in\Omega^{\theta,-}_m$ and the $\theta$-structure $\ell\colon X\to B$ is $2$-connected, then $X$ admits a psc metric.
  \end{enumerate}
\end{lemma}
\begin{proof}
  (i) follows from the definition, as no representative of a nonzero class in $\Omega^{\theta,-}_m$ can admit positive scalar curvature. 
  Concerning (ii), recall that, a manifold with $2$-connected $\theta$-structure has tangential $2$-type $\theta$.
  Thus, $X$ admits a psc metric if and only if the $\theta$-cobordism class $[X]\in\Omega^{\theta}_{m}$ contains a psc representative by \cref{thm:cobordism-theorem-for-psc} (ii). 
  If $[X]=0\in\Omega^{\theta,-}_m$, then $[X]\in\Omega^{\theta,+}_m$ and thus $X$ admits a psc metric.
\end{proof}
As it turns out, $\Omega^{\theta,-}_{d+k+1}$ is very amenable to computations.
For example, if $d+k+1\ge5$, then
\(\Omega^{\Spin,-}_{d+k+1}\cong \KO_{d+k+1}(\pt)\) and \(\Omega^{\so,-}_{d+k+1}\cong0\),
which follows from \cite[Corollary C]{Gromov-Lawson_The-classification-of-simply-connected-manifolds-of-positive-scalar-curvature} and \cite[Theorem A]{stolz_simplyconnected}.
The induced map 
\begin{equation}\label{eq:injective-fiber-transport}
  \Omega_{d+k+1}^{\theta,-}\too\pi_k(\conc(N\times[0,1])_{h_0,h_0})
\end{equation}
is injective by exactness and therefore, each nontrivial element in $\Omega^{\theta,-}_{d+k+1}$ determines a non-trivial element in $\conc(N\times[0,1])_{h_0,h_0}$.
We will now present a few example computations concerning $\Omega^{\theta,-}_m$ and exhibit cases where the composition
\[\pi_{k}\Omega B\Cob_{d+1}^{\theta,2,1}\simeq\pi_{k}\Omega B\Cob_{d+1}^{\theta}\to\Omega_{d+k+1}^\theta\to\Omega_{d+k+1}^{\theta,-}\]
is non-trivial.
This will complete the derivation of \cref{main:spin-totally-nonspin-application}, \cref{main:split-surjection-to-zn} and \cref{main:from-primary-obstructions} from \cref{main:general-result}.




\subsection{Turning primary into secondary obstructions}
The proof of \cref{main:from-primary-obstructions} is the most instructive one, so we will begin with this one.

Recall that there are natural maps homotopy groups $\pi_{k+1}(\mtt(d))$ into $\Omega_{d+k+1}^\theta$ by virtue of the Pontryagin--Thom construction, see \cref{sec:mtt-to-mt-on-homotopy-groups}.
This subgroup is given by representatives $[X,\ell]$ such that the tangent bundle $TX$ is stably isomorphic to a vector bundle $V\to X$  of rank $d$, equipped with a $\theta$-structure, see \cite[Proposition 1.2.3]{gollinger}.
That is, the tangent bundle of $X$ (stably) splits off a trivial bundle of rank $k+1$.
\begin{proof}[Proof of \cref{main:from-primary-obstructions}]
  Let $X$ and $M$ be as in \cref{main:from-primary-obstructions} and let $\theta$ be the stable tangential $2$-type of both $X$ and $M$.
  Since $X$ does not admit a psc metric, \cref{prop:omega_plus_vs_surgery} (ii) implies that the class $[X]\in\Omega^{\theta,-}_{m}$ is nontrivial.
  As the map $\Omega^{\theta,-}_{m}\to\pi_{m-d-1}(\conc(M))$ from \eqref{eq:injective-fiber-transport} is injective, the image of $[X]$ yields a nontrivial element in $\pi_{m-d-1}(\conc(M))$ by \cref{main:general-result}.
  If furthermore the tangent bundle of $X$ splits off a trivial bundle of rank $(m-d-1)$, then $[X]$ is in the image of the natural map from $\pi_{m-d}(\mtt(d))$ and the preimage maps to a non-trivial element in $\pi_{m-d-1}(\calR^+(M))$, again by \cref{main:general-result}.
\end{proof}

Let us highlight two examples.  

\begin{example}  
  Let $A$ be a $4$-dimensional aspherical manifold whose homology is isomorphic to the homology of the $4$-sphere and define for $k\in \{1,\dots,7\}$
  \[X\coloneqq (\cp^2\#A)\times \torus^k.\]
  If $X$ admitted a psc metric, then so would $(\cp^2\#A)\times S^1$ by the minimal hypersurface principle, see \cite{Chodosh-Mantoulidis-Schulze-Wang_generic-regularity-for-minimizing-hypersurfaces-in-dimension-11}.
  But this cannot admit a psc metric, as this would be a contradiction to the band-width estimate for manifolds with a map of nonzero degree to an aspherical manifold, see \cite[Theorem 2.8]{Rade_Scalar-and-mean-curvature-comparison-via-mububbles}.
  Therefore, $X$ constitutes a non-zero element in $\Omega_{4+k}^{\theta,-}$ for $\theta\colon \bso\times B(\pi_1(A)\times\bbZ^{k})\to\bo$ the composition of the projection and the nontrivial twofold cover $\bso\to\bo$.
  Furthermore, the tangent bundle of $T^k$ is trivial, so these classes are in the image of the forgetful map \cref{eq:forgetful-map-of-bordism-groups} and thus yield non-trivial elements in a homotopy group of the space of psc metrics on a suitable manifold $M$.
  
  We note that one cannot show that $X$ does not admit psc by either using spin-geometry (as it is nonspin) or by employing the hypersurface-method (as $b_1(X)=k\le \dim(X)-4)$ alone.
\end{example}

\begin{example}
  Let $m\in\{5,\dots,11\}$\footnote{Using the result from \cite{jia2026schoenyauschickobstructiondimensions}, this dimension restriction can be dropped.}.
  Performing $1$-surgery along a representative of the element $(3,0,0)\in\bbZ^3\cong\pi_1(\torus^3)$ on the $3$-torus, we obtain a manifold $X_3$ and we define
  \[X\coloneqq X_3\times\torus^{m-3}.\]
  This manifold has fundamental group $\faktor{\bbZ}{3}\times\bbZ^{m-1}$.
  As observed by Schick in \cite{Schick_counterexample}, $X$ does not admit positive scalar curvature\footnote{Using \cite{Chodosh-Mantoulidis-Schulze-Wang_generic-regularity-for-minimizing-hypersurfaces-in-dimension-11} (or \cite{jia2026schoenyauschickobstructiondimensions}) instead of the classical \cite{schoenyau_classical} in dimension above $8$.}, even though it is spin and its Rosenberg index vanishes.
  This gives counterexamples to the (unstable) Gromov--Lawson--Rosenberg conjecture.

  \medskip

  This implies that $X$ represents a nontrivial class in the kernel of the map 
  \[\Omega^{\Spin,-}_{d+k+1}(BG)\to \KO_{d+k+1}(C^*G),\]
  which is given as the composition of the ABS-orientation, the periodisation map and the assembly map.
  Therefore, this map has nontrivial kernel.
  Furthermore, as the torus is parallelizable, $TX$ splits off (at least) $m-3$ trivial directions and thus $X$ defines an element in the image of the forgetful map \eqref{eq:forgetful-map-of-bordism-groups}.
  Thus we obtain a nontrivial element in a homotopy group of the space of psc metrics on a suitable manifold $M$ with trivial index difference.
\end{example}

\subsection{Rational computations on spin and totally nonspin manifolds}\label{subsec:rational-computations}
If $M$ is a connected, $d$-dimensional spin manifold, then its tangential $2$-type is given by $\theta(d)\colon\bspin(d)\times BG\to\bo(d)$ for $G=\pi_1(M)$.
For $\theta\colon\bspin\times BG\to\bo$ its stable analogue and $X$ a connected $\theta$-manifold, the Atiyah--Bott-Shapiro orientation gives an element $\lambda_X\in \ko_m(BG)$ and by \cite[Theorem 1.2]{Fuhring_A-smooth-variation-of-BaasSullivan-theory-and-positive-scalar-curvature}, there is a subgroup $\ko_m^+(BG)\subset\ko_m(BG)$ with the property that $X$ admits a psc metric if and only if $\lambda_X\in\ko_m^+(BG)$.
Since every spectrum dissolves into a wedge-sum of Eilenberg--Maclane spectra upon rationalisation, the Atiyah--Hirzebruch spectral sequence collapses at the $E_2$ page and thus, surjectivity of the ABS-orientation (see e.g. \cite{anderson_brown_peterson_the-structure-of-the-spin-cobordism-ring}) yields a surjection $\Omega^{\Spin}_m(BG)\otimes \bbQ\to \ko_m(BG)\otimes\bbQ$.
The kernel of this surjection is contained in $\Omega^{\Spin,+}_m(BG)$ (see \cite[Theorem 1.3]{Fuhring_A-smooth-variation-of-BaasSullivan-theory-and-positive-scalar-curvature}) and therefore, if we define 
\[\ko^-_m(BG)\coloneqq\faktor{\ko_m(BG)}{\ko^+_m(BG)},\]
then the composition 
\[\Omega^{\Spin}_m(BG)\otimes\bbQ\to\ko_{m}(BG)\otimes\bbQ\to\ko_m^-(BG)\otimes\bbQ\]
is a surjection whose kernel is precisely given by $\Omega^{\Spin,+}_m(BG)\otimes\bbQ$.
Hence, we obtain an isomorphism
\begin{equation}\label{eq:rationa-isomorphism-omega-spin-minus-ko-minus}
  \Omega^{\Spin,-}_m(BG)\otimes\bbQ\congarrow \ko^-_m(BG)\otimes\bbQ.
\end{equation}
If $M$ is a connected totally nonspin manifold, that is its (stable) tangential $2$-type is given by $\theta\colon \bso\times BG\to \bo$ then the analogous statement is true if we replace the ABS-orientation with the ordinary orientation assigning a homology class in $H_m(BG)$ to $X$.
As above, we obtain an isomorphism
\begin{equation}\label{eq:rational-isomorphism-omega-so-minus-h-minus}
  \Omega^{\so,-}_m(BG)\otimes\bbQ\congarrow H^-_m(BG)\otimes\bbQ
\end{equation}
where $H_m^-(BG)\coloneqq\faktor{H_m(BG)}{H^+_m(BG)}$.

\medskip

These observations show that the rationalisation $\pi_{k}(\conc(M))\otimes\bbQ$ contains a subgroup isomorphic to
\[
\begin{cases}
  \ko^-_{d+k+1}(BG)\otimes\bbQ&\text{ if } M \text{ is spin},\\
  H^-_{d+k+1}(BG)\otimes\bbQ&\text{ if } M \text{ is totally nonspin}.\\
\end{cases}
\]
In order to prove \cref{main:spin-totally-nonspin-application}, recall that both the Atiyah--Bott--Shapiro (ABS) orientation of spin manifolds and the ordinary orientation induce maps of spectra
\begin{align*}
  &\lambda_{d}\colon \mtspin(d)\to\Sigma^{-d}\mspin\to\Sigma^{-d}\ko\\
  &\omega_{d}\colon\mtso(d)\to \Sigma^{-d}\mso\to \Sigma^{-d}H\bbZ
\end{align*} 
into the connective $\ko$-spectrum and the Eilenberg--Maclane spectrum $H\bbZ$ respectively.
Both of these maps are surjective on rational homotopy groups (assuming $d\ge2$ for $\lambda_{d}$):
For the ABS-orientation, this has been shown in \cite[Theorem 5.3]{berw} and for the ordinary orientation this can be seen by considering the composition
\[\Sigma^{-d}\mtso(0)\to\mtso(d)\to \Sigma^{-d}\mso\to \Sigma^{-d}H\bbZ.\]
Since $\mtso(0)$ is the sphere spectrum $\mathbb{S}$ whose rationalisation is equal to $H\bbQ$, this composition is rationally an isomorphism.
Hence, the orientation $\omega_{d}$ has to be rationally surjective.

\medskip

Furthermore, if $G$ is a group, we get maps of spectra
\begin{align*}
  &\lambda_{d,G}\colon \mtspin(d)\wedge BG_+\to\Sigma^{-d}\mspin\wedge BG_+\to\Sigma^{-d}\ko\wedge BG_+\\
  &\omega_{d,G}\colon \mtso(d)\wedge BG_+\to\Sigma^{-d}\mso\wedge BG_+\to\Sigma^{-d}H\bbZ\wedge BG_+, 
\end{align*}
which again induce surjections on rational homotopy groups.
Combining this with the above, we obtain the following theorem.
\begin{thm}
    For $k\in\bbN$ and $d\ge2$ the compositions
    \begin{align*}
      \pi_{k+1}(\mtspin(d)\wedge BG_+)\otimes\bbQ\twoheadrightarrow \pi_{d+k+1}(\mspin\wedge BG_+)\otimes\bbQ\twoheadrightarrow\ko^-_{d+k+1}(BG)\otimes\bbQ\\
      \pi_{k+1}(\mtso(d)\wedge BG_+)\otimes\bbQ\twoheadrightarrow \pi_{d+k+1}(\mso\wedge BG_+)\otimes\bbQ\twoheadrightarrow H^-_{d+k+1}(BG)\otimes\bbQ
    \end{align*}
    are surjective.
\end{thm}
\noindent An application of \cref{main:general-result} finishes the proof of \cref{main:spin-totally-nonspin-application}.

\begin{remark}\label{rem:compare-to-elements-from-erw_psc2}
  We remark that the composition of the map $\pi_{k}(\mtspin(d)\wedge BG_+)\to\ko^-_{d+k+1}(BG)$ with the periodisation map and the Novikov assembly map is precisely the map $\mu$ from the factorisation result \cite[Theorem 8.5.1]{erw_psc3}.
  Thus, the nontrivial elements detected in \cite{erw_psc2,erw_psc3} can also be detected using \cref{main:general-result}.
\end{remark}

\subsection{Orientable manifolds with \texorpdfstring{a split-surjection $\pi_1(M)\twoheadrightarrow \bbZ^m$}{large fundamental groups}}\label{subsec:split-surjection-on-pi-1}

Let $M$ be an orientable manifold whose fundamental group admits a split-surjection $p\colon \pi_1(M)\to\bbZ^m$ for some $m\ge d+k+1$.
Let $s\colon\bbZ^m\to\pi_1(M)$ be a splitting of this surjection, that is the composition $p\circ s$ gives the identity.
This induces a map $\torus^m = B\bbZ^m\to B\pi_1(M)$ of classifying spaces and the composition $\torus^m\to B\pi_1(M)\to \torus^m$ is (homotopic to) the identity.
Now, let $\theta\colon B\to\bo$ denote the tangential $2$-type of $M$.
We have the following lemma.
\begin{lemma}\label{lem:factoring-the-square-of-the-torus}
  If $M$ is orientable, then the map ${\rm sq}\colon \torus^m\to \torus^m$ given by $(z_1,\dots,z_m)\mapsto (z_1^2,\dots,z_m^2)$ factors through $B$ up to homotopy:
  \[
    \begin{tikzcd}
        \torus^m \arrow[rr,"\rm sq"] \arrow[rd, "s_B"]
          & & \torus^m \\
        & B \arrow[ru,"p_B", swap] 
    \end{tikzcd}
  \]
\end{lemma}
\begin{proof}
  Let us go through the cases of possible tangential $2$-types:
  Starting with the case that $M$ is spin, we have $B=\bspin\times B\pi_1(M)$.
  For a spin structure $v\colon T^m\to \bspin$ of the torus, we get the factorization 
  \[\torus^m\overset{\rm sq}{\too}\torus^m\overset{v\times Bs}\too \bspin\times B\pi_1(M) \xrightarrow{Bp\circ\pr_{B\pi_1(M)}} \torus^m.\]
  If the universal cover of $M$ is nonspin, then $B=\bso\times B\pi_1(M)$ and we have the same map with an orientation instead of a spin-structure.
  Since $s$ is a split of $p$, these compositions are both homotopic to $\rm sq$.

  Finally, let us consider the case that $M$ is non-spin but its universal is spin.
  Upon replacing $B\pi_1(M)$ up to homotopy equivalence, we may without loss of generality assume that $w$ is a fibration.
  Then, the tangential $2$-type of $M$ is given by the pullback of the following square
  \[\begin{tikzcd}
      B \arrow[r] \arrow[d]
          \arrow[dr, phantom, very near start, "{ \lrcorner }"]
        & B\pi_1(M) \arrow[d, "w"] \\
      \bso \arrow[r, "w_2"]
        & K(\bbZ/2,2)
  \end{tikzcd}\]
  where $w\in H^2(B\pi_1(M);\bbZ/2)$ is some cohomology class determined by $M$ and $w_2$ is the second Stiefel--Whitney class of the universal bundle see \cite[Proposition 2]{Kreck_surgery-and-duality}.
  In order to get a map $\torus^m\to B$ we thus need to specify maps $\torus^m\to B\pi_1(M)$ and an orientation $\torus^m\to\bso$ such that the respective compositions with $w$ and $w_2$ agree.
  Every orientation of the torus lifts to a spin structure, so the composition with $w_2$ will always be $0$.
  Considering the map $Bs\circ{\rm sq}\colon \torus^m\to B\pi_1(M)$ we observe that the composition with $w$ is homotopic to the constant map, since the map $\rm sq$ already induces the trivial map in $\bbZ/2$-cohomology.
  Thus, the map $(v,Bs\circ{\rm sq})$ consisting of an orientation $v$ of the torus and the map $Bs\circ{\rm sq}$ as defined above, gives a $\theta$-structure $s_B$ on the torus.
  The map $p_B\colon B\to \torus^m$ is then given by the composition of the projection $B\to B\pi_1(M)$ and $Bp$.
  By construction, the composition equals $\rm sq$.
\end{proof}
\begin{remark}
  If $M$ is spin or totally non-spin, the same statement is true for the identity of the $m$-torus instead of $\rm sq$.
\end{remark}
Since we assumed $M$ to be orientable, every manifold in $\Omega_{d+k+1}^{\theta}$ has a fundamental class and we can use the map $p_B$ from \cref{lem:factoring-the-square-of-the-torus} to get a well-defined Hurewicz-homomorphism 
\begin{equation}\label{eq:hurewicz-map-to-torus-homology}
  h\colon \Omega^\theta_{d+k+1}\too H_{d+k+1}(\torus^m;\bbZ),\quad [X,\ell]\mapsto (p_B\circ\ell)_*[X].
\end{equation}
Note that for every subset $I\subset\{1,\dots,m\}$ containing $d+k+1$ elements, there is a projection $\pr_I\colon \torus^m\twoheadrightarrow \torus^{d+k+1}$ onto the components indexed by an element of $I$.
The direct sum of the induced maps in homology of all of these gives an isomorphism
\[\bigoplus_{\scalebox{.6}{$\begin{matrix}
  I\subset\{1,\dots,m\}\\ |I|=d+k+1
\end{matrix}$}}(\pr_{I})_*\colon H_{d+k+1}(\torus^m;\bbZ)\to\bigoplus_{\scalebox{.6}{$\begin{matrix}
  I\subset\{1,\dots,m\}\\ |I|=d+k+1
\end{matrix}$}} H_{d+k+1}(\torus^{d+k+1};\bbZ)\cong\bbZ^{\binom{m}{d+k+1}}\]
Furthermore, for every such subset $I$, there also exists a coordinate-inclusion 
\[\iota_I\colon \torus^{d+k+1}\embeds \torus^m\] setting all other components to $0$.
Hence, we obtain that the composition $\pr_J\circ\iota_I$ induces the following map on the top homology group:
\[(\pr_J\circ\iota_I)_* =\begin{cases}
  \id_{H_{d+k+1}(\torus^{d+k+1})}&\text{ if } I=J\\
  0&\text{ if } I\not=J.
\end{cases}\]
We can now define for every $I\subset\{1,\dots,m\}$, $|I|=d+k+1$ a $\theta$-structure $\ell_I$ on $\torus^{d+k+1}$ given as the composition of $\iota_I$ and the map $s_B\colon \torus^m\to B$ from \cref{lem:factoring-the-square-of-the-torus} and we observe that $\pr_J\circ p_B\circ\ell_I = \pr_J\circ {\rm sq}\circ\iota_I$ which induces multiplication by $2^{d+k+1}$ on the top homology group.
Thus, we find that ${\pr_J}_\ast h([\torus^{d+k+1},\ell_I])$ is non-zero if and only if $I=J$ which implies that the image of the map $h$ from \eqref{eq:hurewicz-map-to-torus-homology} contains the subgroup $2^{d+k+1}\bbZ^{\binom{m}{d+k+1}}\cong \bbZ^{\binom{m}{d+k+1}}$.
Furthermore, every representative of $[\torus^{d+k+1},\ell_I]$ admits a map to $\torus^{d+k+1}$ of non-zero degree, and by \cite[Theorem A]{bi-zhu_positive-scalar-curvature-obstructions-via-singular-dimension-descent}, no representative can admit positive scalar curvature.
Therefore we deduce the following lower bound on the size of $\Omega^{\theta,-}_\ast$.
Finally, the torus is parallelizable and thus, its tangent bundle (stably) splits off $k+1$ directions.
We obtain the following theorem.
\begin{thm}\label{thm:omega-minus-contains-large-subgroup}
  The image $\pi_{k+1}(\mtt(d))\to\Omega_{d+k+1}^{\theta,-}$ contains a free abelian group of rank $\binom{m}{d+k+1}$.
\end{thm}
\noindent Again, an application of \cref{main:general-result} finishes the proof of \cref{main:split-surjection-to-zn}.

\subsection{Non-orientable manifolds}
Finally, let us also derive a result about non-orientable manifolds, which we did not feature in the introduction.
We first need to identify the tangential $2$-type.
We distinguish two cases, depending on the existence of a spin-structure on the universal cover $\widetilde{M}$ of $M$.
If $\widetilde{M}$ admits a spin structure, then the tangential $2$-type of $M$ is given as the following pullback-square:
\[
\begin{tikzcd}
    B \arrow[rr] \arrow[d]
        \arrow[drr, phantom, very near start, "{ \lrcorner }"]
      && B\pi_1(M) \arrow[d, "a\times b"] \\
    \bo \arrow[rr, "w_1\times  w_2"]
      && K(\bbZ/2,1) \times K(\bbZ/2,2)
\end{tikzcd}
\]
where $w_1$ and $w_2$ are the universal first and second Stiefel--Whitney classes and $a,b$ are cohomology classes in $H^{\ast}(B\pi_1(M);\bbZ/2)$ that satisfy the following:
If $u\colon M\to B\pi_1(M)$ is the classifying map for the universal cover of $M$, then $u^*a = w_1(TM)$ and $u^* b = w_2(TM)$, see \cite[Proposition 2.1]{Kreck_surgery-and-duality}.
If $\widetilde{M}$ does not admit a spin structure, then the tangential $2$-type of $M$ is given as the following pullback-square:
\[
\begin{tikzcd}
    B \arrow[r] \arrow[d]
        \arrow[dr, phantom, very near start, "{ \lrcorner }"]
      & B\pi_1(M) \arrow[d, "a"] \\
    \bo \arrow[r, "w_1"]
      & K(\bbZ/2,1)
\end{tikzcd}
\]
where $a$ and $w_1$ are as above.
Noting that $B(G\ast H) \simeq BG \vee BH$, we obtain the following theorem.

\begin{thm}\label{thm:unoriented-omega-minus}
  Let $M^d$ be a non-orientable manifold such that $\pi_1(M) \cong G\ast\bbZ^{d+k+1}$ for some $k\ge 0$.
  Furthermore, assume that the map $a|_{B\bbZ^{d+k+1}}$ from above is trivial.
  If the universal cover of $M$ is spin, assume further that $b|_{B\bbZ^{d+k+1}}$ is trivial, too.
  Then there exists a $(d+k+1)$-manifold $X$ of tangential $2$-type $\theta$ that does not support a metric of positive scalar curvature.
  In particular, $[X]\not=0\in\Omega^{\theta,-}_{d+k+1}$.
\end{thm}
\begin{proof}
  Let us first handle the case that the universal cover of $M$ admits a spin-structure.
  Since $\pi_1(M)\cong G\ast \bbZ^{d+k+1}$ we have $B\pi_1(M) \simeq BG\vee B\bbZ^{d+k+1}$.
  Let $\bar X$ be an $({d+k+1})$-manifold of tangential $2$-type given by the pullback diagram
  \[
  \begin{tikzcd}
      \tilde B \arrow[r] \arrow[d]
          \arrow[dr, phantom, very near start, "{ \lrcorner }"]
        & BG \arrow[d, "a_G\times b_G"] \\
      \bo \arrow[r, "w_1\times  w_2"]
        & K(\bbZ/2,1) \times K(\bbZ/2,2)
  \end{tikzcd}
  \]
  where $a_G$ and $b_G$ are the respective compositions of $a$ and $b$ with the map induced by the inclusion $G\embeds G\ast \bbZ^{d+k+1}$.
  Furthermore, consider the inclusion $\torus^{d+k+1}\cong B\bbZ^{d+k+1}\embeds BG\vee B\bbZ^{d+k+1}$.
  Since $w_1(\torus^{d+k+1}) = 0 = w_2(\torus^{d+k+1})$ and since the two maps $a|_{B\bbZ^{d+k+1}} $ and $ b|_{B\bbZ^{d+k+1}}$ are nullhomotopic, this map yields a $\theta$-structure on $\torus^{d+k+1}$ and we thus obtain a $\theta$-structure on $X\coloneqq \bar X\# \torus^{d+k+1}$ and we note that this $\theta$-structure is $2$-connected by excision of homotopy groups.
  Therefore, $\theta$ is the tangential $2$-type of $X$.
  
  It remains to show that $X$ does not admit positive scalar curvature.
  In order to do so, let us consider the orientation double cover $X^{\orient}$ of $X$.
  Note that any psc metric on $X$ induces one on $X^{\orient}$.
  However, $X^{\orient}$ is the connected sum of some closed orientable manifold and two copies of $\torus^{d+k+1}$ and thus cannot support a metric of positive scalar curvature.

  If the universal cover of $M$ is nonspin, one performs the same construction with the only difference being that one constructs $X$ to have tangential $2$-type given by 
  \[
  \begin{tikzcd}
      \tilde B \arrow[r] \arrow[d]
          \arrow[dr, phantom, very near start, "{ \lrcorner }"]
        & BG \arrow[d, "a_G"] \\
      \bo \arrow[r, "w_1"]
        & K(\bbZ/2,1)
  \end{tikzcd}
  \]
  The rest of the argument goes through verbatim.
\end{proof}


\begin{example}
  Let $d\ge 6$, $m\ge0$ and let $M'$ be a stably parallelizable ${d}$-manifold with a psc metric and fundamental group is isomorphic to $\bbZ^{d+1}\ast\bbZ^{d+2}\ast\dots\ast\bbZ^{d+m}\ast\bbZ^{d+m+1}$.%
  \footnote{Such a manifold can be obtained by performing appropriate $1$-surgeries on the $(\tfrac{1}{2}(d+m+1)(d+m+2)-\tfrac{1}{2}(d+1)(d+2))$-fold connected sum of $S^1\times S^{d-1}$.}
  Then, for $M\coloneqq (\rp^{2}\times S^{d-2})\# M'$ and for $\theta$ the tangential $2$-type of $M$, \cref{thm:unoriented-omega-minus} implies that $\Omega^{-}_{d+k+1}\not=\{0\}$ if $d+1\le d+k+1\le d+m+1$.
  Furthermore, the manifold $X$ from \cref{thm:unoriented-omega-minus} can be constructed as the connected sum of $\torus^{d+k+1}$, $\rp^2\times S^{d+k-1}$ and a stably parallelizable manifold like above, leaving out $\bbZ^{d+k+1}$.
  The tangent bundle of this connected sum stably splits off $d+k+1$ directions, thus we obtain, by the same reasoning as before:
  \[\pi_k\Bigl(\calR^+\bigl((\rp^{2}\times S^{d-2})\# N\bigr)\Bigr)\not=0\text{ for all }k\le  m.\]
\end{example}

\section{The fiber transport and Stolz's exact sequence}\label{sec:stolz-exact-sequence}
\noindent The purpose of this section is twofold: 
We first give an explicit geometric description of the induced map on homotopy groups of the fiber transport map of the Kan-fibration 
\[\bord_\bullet^{\theta,2,+}(d) \too \bord_\bullet^{\theta,2}(d)\]
from \cref{lem:psc kan-fibration}.
While the translation relies on the surgery theorem for positive scalar curvature (see \cref{thm:cobordism-theorem-for-psc}), the resulting description is solely based on existence of positive scalar curvature on representatives of $\theta$-cobordism classes.
Second, we compare the corresponding long exact sequence of homotopy groups to the sequence introduced by Stolz in his unpublished preprint \cite{stolz_concordance}.\footnote{We remark that at the time of writing of this article (\today), Stolz's preprint is not available to the public.}

\subsection{The fiber transport}\label{subsec:fiber-transport}
Let $\theta\colon B\to\bo$ be a tangential structure and let $M$ be a compact manifold of dimension $d\ge5$ of tangential $2$-type $\theta$.
In order to identify the fiber transport, we first define an action
\[\Omega_{d+k+1}^\theta\actson \pi_k(\conc(M)).\]
\begin{defn}\label{def:cobordism-action-on-concordance-space}
  Let $g\in \pi_k(\conc(M),g_0)$ and let $R>0$ be such that $g|_{\{|x_i|\ge R\}} = g_0+\sum\dx_j^2$ for all $i\in\{1,\dots,k\}$.
  Let $[X]\in \Omega_{d+k+1}^\theta$ be represented by a closed $\theta$-manifold $X$.
  We define 
  \[
    \calS_X(g)\coloneqq \tilde g
  \]
  if there is some $\theta$-self-cobordism $W$ of $M\times[-R,R]^k$ such that 
  \begin{itemize}
    \item[-] $W$ is collared near the boundary (and the corners) of $M\times[-R,R]^k$
    \item[-] $W$ is $\theta$-cobordant to $(M\times[-1,1]\times[-R,R]^k)\amalg X$ relative to the boundary (and the corners)
    \item[-] $W$ admits a psc metric $G$ such that $G|_{\{|x_i|\ge R\}} = h_i+\dt^2+\dx_i^2$, is collared near $M\times\{\pm1\}\times [-R,R]^k$ and satisfies $\iota_{-1}^*G = g$ and $\iota_1^\ast G=\tilde g$ for $\iota_i\colon M\times[-R,R]^k\times\{i\}\embeds W$ the inclusions of the respective boundary components.
  \end{itemize}
\end{defn}

This definition, of course, raises a few questions about its well-definedness, which we will address in the following.
First, we note that for every $g$ and $X$, there is a $\theta$-cobordism $W$ admitting a psc metric extending $g$.
This follows from \cref{thm:cobordism-theorem-for-psc} and the fact that self-cobordism $W$ can be perturbed by performing $\theta$-surgery on the interior so that the inclusion of the outgoing boundary is $2$-connected.

\medskip

Next, we show, that the $\calS_X(g)$ is independent of the representative $W$ of the $\theta$-cobordism class of $((M\times[-1,1])\times[-1,1]^k)\amalg X$, of the extension $G$ of $g$ (see \cref{prop:independence-of-G-and-W}) and of the representative $g$ the class from $\pi_k(\conc(M))$ (see \cref{prop:independent-of-represenative}).

\begin{lemma}\label{prop:independence-of-G-and-W}
	Let $g$, $X$ as in \cref{def:cobordism-action-on-concordance-space}.
  If $W,W'$ are two representatives of $(M\times[-1,1]\times [-R,R]^k)\amalg X$ and $G,G'$ are respective extensions of $g$ to $W$ and $W'$, then $\iota_1^*G$ and $\iota_1^*G'$ represent the same element in $\pi_k(\conc(M))$.
\end{lemma}

\begin{proof}
  Consider the metric $G^\op\cup G'$ on $W^\op\cup W'$.
  This restricts to $\iota_1^*G$ and $\iota_1^*G'$ on the respective boundary components.
  We observe that $W^\op\cup W'$ is $\theta$-cobordant to $(M\times[-1,1])\times [-R,R]^k\amalg X^\op\amalg X$ by the choice of $W$ and $W'$.
  This is in turn $\theta$-cobordant to $(M\times[-1,1])\times[-R,R]^k$, because $X^\op\amalg X$ is $\theta$-nullcobordant.
  Since $M\embeds (M\times[-1,1])\times[-R,R]^k$ is a homotopy equivalence, $\theta$ is also the stable tangential $2$-type of $M\times[-1,1]\times[-R,R]^k$.
  Applying \cref{thm:cobordism-theorem-for-psc} for $M_0 = W^\op\cup W'$ and $M_1=M\times[-1,1]\times[-R,R]^k$, we obtain a psc metric on $M\times[-1,1]\times[-R,R]^k$ that restricts to $\iota_1^*G$ and $\iota_1^*G'$.
  Hence, $\iota_1^*G$ and $\iota_1^*G'$ are concordant and represent the same element in $\pi_k(\conc(M))$.
\end{proof}

\begin{lemma}\label{prop:independent-of-represenative}
  If $g$ and $g'$ represent the same element in $\pi_k(\conc(M))$, then $\calS_X(g) = \calS_X(g')$.
\end{lemma}

\begin{proof}
  This simply follows by gluing a concordance from $g'$ to $g$ onto the psc metric $G$ on $W$.
\end{proof}

\begin{lemma}\label{prop:this-is-an-action}
	The map $\calS\colon \Omega_{d+k+1}^\theta\to\aut(\pi_k(\conc(M)))$ given by $[X]\mapsto \calS_X$ is a homomorphism.
\end{lemma}

\begin{proof}
  Obviously, $\calS_\varnothing=\id$.
  For the composition rule, let $X$ and $X'$ be closed $\theta$-manifolds and let $W$ and $W'$ be representatives of the $\theta$-bordism class of $X\amalg (M\times[-1,1]\times[-R,R]^k)$ and $X'\amalg (M\times[-1,1]\times[-R,R]^k)$.
  The claim now follows since $W\cup W'$ is a representative of $X\amalg X'\amalg(M\times[-1,1]\times[-R,R]^k)$.
\end{proof}

\begin{remark}
  In \cite[Corollary 3.32]{Frenck_The-action-of-the-mapping-class-group-on-metrics-of-positive-scalar-curvature} the first-named author constructed a homomorphism \[\calS\calE\colon\Omega^\theta_{d+1}\to\pi_0(\haut(\calR^+(M)))\] if $M$ is a closed manifold of dimension at least $6$ and $\theta$ is its tangential $2$-type.
  This map induces the map $\calS\colon\Omega_{d+1}^\theta\to\pi_0(\conc(M))$ from \cref{def:cobordism-action-on-concordance-space} on concordance classes (see \cite[Proposition 4.4]{Frenck_Hspace-structures-on-spaces-of-metrics-of-positive-scalar-curvature}).
  Working with $\conc(M)$ instead of $\calR^+(M)$ has several advantages.
  First, the construction is explicit and does not require the (parametrised) surgery theorem.
  Second, the proofs are more direct, since they only use the classical surgery theorem for well-definedness instead of its parametrised version due to Chernysh \cite{Chernysh_On-the-homotopy-type-of-the-space-mathcalRM} (see also \cite{Ebert-Frenck_The-GromovLawsonChernysh-surgery-theorem}).
  Third, it readily generalizes to higher homotopy groups.
\end{remark}

\noindent Let us now identify the kernel of the action from \cref{def:cobordism-action-on-concordance-space}.
In the following lemma it is important that the $\theta$-structure on $X$ is $2$-connected.

\begin{lemma}\label{prop:kernel-of-action}
	Let $X$ be a closed $(d+k+1)$-manifold with a $2$-connected $\theta$-structure.
  Then we have
	\begin{align*}
		\calS_X =\id \quad&\iff\quad\calS_X(g) = g \text{ for some g.} \\
		&\iff\quad X \text{ admits positive scalar curvature}.
	\end{align*}	
\end{lemma}

\begin{proof} 
	Let us first assume that $\calS_X(g) = g$ for some psc metric $g\in\pi_k(\conc(M))$, that is, there is a self-cobordism $W$ of $M\times([0,1]^k)$ and a psc metric $G$ on $W$ that restricts to $g$ on $M\times([0,1]^k)\times\{i\}$ for $i=0,1$.
  Then $g+\dt^2$ is a psc metric on $M\times([0,1]^k)\times [0,1]$ and we can glue this onto $G$.
  We note, that $\tilde W\coloneqq W\cup_\partial M\times([0,1]^k)\times [0,1]$ is $\theta$-cobordant to $X\amalg M\times S^{k+1}$ which in turn is $\theta$-cobordant to $X$.
  Since $\theta$ is the tangential $2$-type of $X$ and $\tilde W$ admits a psc metric, we deduce that $X$ also has a psc metric from \cref{thm:cobordism-theorem-for-psc} (ii).

  \medskip
  
  If on the other hand $X$ admits a psc metric, then we can choose $W=X\amalg M\times([0,1]^k)\times [0,1]$ which admits a psc metric restricting to the same metric on both the incoming and the outgoing boundary.
  The final implication is trivial.
\end{proof}

Thus, we can identify kernel of the orbit map of the action from \cref{def:cobordism-action-on-concordance-space} as the subset $\Omega^{\theta,+}_{d+k+1}\subset \Omega^\theta_{d+k+1}$ of classes containing a representative of positive scalar curvature by \cref{prop:omega_plus_vs_surgery}.
Likewise, its image is given as the quotient
\[\Omega^{\theta,-}_{d+k+1} = \faktor{\Omega^{\theta}_{d+k+1}}{\Omega^{\theta,+}_{d+k+1}},\]
as defined in \cref{sec:action}.

\medskip

We can now state and prove the following result identifying the fiber transport of the Kan fibration from \cref{lem:psc kan-fibration}.
\begin{prop}\label{lem:fiber-transport-identification}
  Let $M$ be a closed manifold of dimension $d\ge 5$ and let $\ell$ be a $2$-connected $\theta$-structure on $M$.
  The fiber transport for the fibration from \cref{lem:psc kan-fibration} on homotopy groups $T\colon\pi_{k+1}(\bord^{\theta,2}_\bullet(d))\to \pi_k(\conc(M))$ factors as follows
  \[\begin{tikzcd}
      \pi_{k+1}\left(\bord_\bullet^{\theta,2}(d), (M,\ell)\right) \arrow[rr,"T"] \arrow[rd, "\cong"]
        & & \pi_k\left(\conc(M), g\right) \\
      & \Omega_{d+k+1}^\theta \arrow[ru,] 
  \end{tikzcd}\]
  where the left diagonal map is given by the composition of inverses of the isomorphisms from \cref{lem:bord-connectivity-equivalence} and \cref{prop:homotopy-groups-of-bord} and the right diagonal map is given by the orbit map of the action $\Omega_{d+k+1}^\theta\actson\pi_k(\conc(M))$
\end{prop}
\begin{proof}
  Let $W\in\pi_{k+1}(\bord_\bullet^{\theta,2}(d))$.
  Then $T(W)$ is given as follows: The Element $W$ is an $(k+1)$-cube in $\bord_\bullet^{\theta,2}(d)$ with all faces equal to  $M\times[0,1]^k$.
  Now, we can endow all but one of these faces with the psc metric $g+\sum\dx_i^2$, and the restriction to these faces is a cubical $(k+1)$-horn in $\bord_{\bullet}^{\theta,2,+}(d)$.
  Since the map $\bord_\bullet^{\theta,2,+}(d)\to \bord_\bullet^{\theta,2}(d)$ is a Kan-fibration, there exists a filling of this horn, that is, there is a psc metric $G$ on $W$ extending $g+\sum\dx_i^2$.
  Then, $T(W)$ is given by the  of this filling to the remaining face, which is precisely a psc metric on $M\times\bbR^k$.

  \medskip

  Concerning the lower composition in the above triangle, we note that the left-hand diagonal map is given by gluing $M\times B_{R}(0)$ onto $W_R = W\cap \bbR^\infty\times B_R(0)$ to obtain a closed manifold $W'$.
  The right-hand diagonal map is given by the assignment $g+\sum\dx_i^2\mapsto \calS_{W'}(g+\sum\dx_i^2)$.
  The manifold $W'\amalg(M\times\bbR^{k+1})$ is bordant to $W$ relative to all faces by the argument presented in \cref{prop:homotopy-groups-of-bord}.
  Since the psc metric $G$ from above is an extension of $g+\sum\dx_i^2$ on $M\times\bbR^k$ and is collared near all but one of the faces, $\calS_{W'}(g+\sum\dx_i^2)$ is given by the restriction of $G$ to the remaining face.
\end{proof}

\subsection{Comparison to Stolz's exact sequence}\label{sec:fiber-transport-identification}
\begin{remark}
  Since this preprint is not available to the public, we choose to be more detailed here.
  Whenever we reference \cite{stolz_concordance}, there is no claim of originality on our part.
\end{remark}

In order to compare the induced long exact sequence on homotopy groups with Stolz's exact sequence, we begin by recalling the definition of $R$-groups.
In contrast to Stolz's original definition, we do not employ the notion of supergroups, but we stick to working with tangential structures, which is an equivalent but more modern notion. 

\begin{defn}[{\cite{stolz_concordance}}] 
  Let $\theta\colon B\to\bo$ be a (stable) tangential structure. We define
  \[R_m(\theta)\coloneqq\faktor{\left\{(W,\ell,h)\right\}}{\sim}\]
  where $W$ is a $m$-dimensional manifold, possibly with boundary, $\ell$ is a $\theta$-structure on $W$ and $h$ is a psc metric on $\partial W$.
  The equivalence relation is given as follows:
  \begin{align*}
    (W,\ell,h)\sim (W',\ell',h') \iff {}&\left\{\begin{matrix}
      \exists\theta\text{-bordism }(V,\ell_V)\colon \partial W\to -\partial W'\\
      \exists H\text{ psc metric on $V$ with } \\H=h+\dt^2\text{ and }H=(h\amalg h')+\dt^2\text{ near }\partial V\\
      \exists X\text{ $\theta$-manifold with }\partial X=W\cup_{\partial W} V\cup_{\partial W'} -W'
    \end{matrix}\right.
  \end{align*}
\end{defn}
\begin{figure}
  \begin{tikzpicture}
    \node at (0,0) {\includegraphics[width=.6\textwidth]{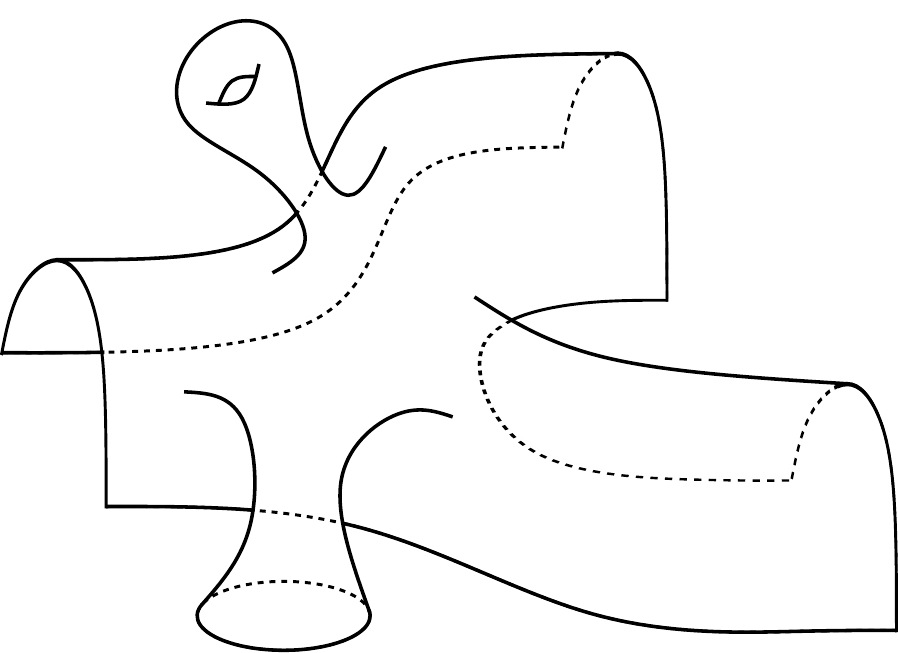}};
    \node at (-.5,0) {$X$};
    \node at (-3.8,-1) {$W$};
    \node at (4.3,-1.9) {$W'$};
    \node at (0,-3.1) {$V$ with collared psc metric $H$};
  \end{tikzpicture}
\end{figure}
\noindent For $\theta=\theta_\so\colon \bso\to\bo$ (resp. $\theta=\theta_\Spin\colon \bspin\to \bo$) we will simply write $R_m(\theta_\so) = R_m$ (resp. $R_m(\theta_\Spin)=R_m^\Spin$).
For every $m\ge0$, $R_m(\theta)$ forms a group with the group operation given by disjoint union. 
We define $\pos_m(\theta)$ as the cobordism group of closed $\theta$-manifolds of dimension $m$ together with psc metrics with the equivalence relation given by $\theta$-cobordisms together with collared psc metrics.
We have obvious homomorphisms
\[
  \pos_m(\theta)\to \Omega_m^\theta\qquad\qquad \Omega_m^\theta\to R_m(\theta )\qquad\qquad R_m(\theta)\to \pos_{m-1}(\theta)
\]
which assemble into long exact sequence (\cite{stolz_concordance}):
\begin{align}\label{eq:stolz-exact-sequence}
  \ldots\too R_{m+1}(\theta)\too \pos_m(\theta)\too\Omega_m^\theta\too R_m(\theta)\too\dots
\end{align}
Indeed, if $[M,h]\in \ker(R_{m+1}(\theta)\to \pos_m(\theta))$, then there exists a psc nullcobordism $(Y,g)$ of $(\partial M,h)$. We have 
\[[M,h] = [M\cup_{\partial M}Y^\op, h_\varnothing]\in R_{m+1}(\theta)\]
which follows as $X = M\cup Y^\op\times [0,1]$ with $V=Y^\op\times\{0\}$ and $H=g$ is a cobordism as required in the definition of the $R$-groups.
Since $M\cup_{\partial M}Y$ is closed, $[M,h]=[M\cup Y^\op,h_\varnothing]$ is in the image of the map $\Omega_{m+1}^\theta\to R_{m+1}(\theta)$.
Exactness at the other terms is immediate.
We have the following relative analogue of \cref{prop:omega_plus_vs_surgery}, which classifies existence of psc with prescribed metric at the boundary.

\begin{lemma}[{\cite{stolz_concordance}}]\label{prop:stolz-obstruction} 
  Let $W$ be a $\theta$-manifold and $h$ be a psc metric on $\partial W$. 
  \begin{enumerate}
    \item If there exists an extension $g$ of $h$ to $M$ of product type, then $[W,h]=0\in R_m(\theta)$.
    \item If $\theta$ is the tangential $2$-type of $W$, then $h$ can be extended to a psc metric on $W$ if and only if $[W,h]=0\in R_m(\theta)$.
  \end{enumerate}
\end{lemma}
\begin{proof}\leavevmode
  \begin{enumerate}
    \item We let $V=W^\op$, $H=h^\op$. Since $M\cup_{\partial M} M^\op$ is $\theta$-nullcobordant, $[M,h]=0$.
    \item Let $[W,h]=0$. Hence, there is a $\theta$-cobordism $V\colon \partial W\leadsto \varnothing$ with a psc metric $H$ extending $h$ and a $\theta$-cobordism $X\colon W\cup_{\partial W}V\leadsto \varnothing$. Since $W\cup_{\partial W} V \cong W\cup_{\partial W\times\{0\}} \partial W\times[0,1]\cup_{\partial W\times\{1\}} V$, we can introduce corners in $X$ to turn it into a cobordism $X'\colon W\leadsto V$ which is trivial on $\partial W$. Since $\theta$ is the tangential $2$-type of $W$ and $V$ admits a psc metric, \cref{thm:cobordism-theorem-for-psc} yields a psc metric on $W$ which equals the one on $V$ near $\partial W$, hence extends $h$.\qedhere 
  \end{enumerate}  
\end{proof}
\begin{remark}
  Note that (ii) from \cref{prop:stolz-obstruction} is false without the assumption on the connectivity: There is a $\theta$-structure on $T^m$ such that the class $[T^m,h_\varnothing]$ vanishes in both $R_m$ and $R_m^\Spin$, but the torus never admits positive scalar curvature.
\end{remark}

We can now identify the long exact sequence of homotopy groups induced by the Kan-fibration from \cref{lem:psc kan-fibration} with the exact sequence of Stolz in \eqref{eq:stolz-exact-sequence}.
Let $M$ be a closed manifold of dimension $d\ge5$ with tangential $2$-type $\theta$ and let $h$ be a psc metric on $M$.
The pair $(M,h)$ will give the respective base points for homotopy groups from now on.
In the following, we construct, for each $k\in\bbN$, an isomorphism of long exact sequences
\begin{align}\label{eq:iso-of-long-exact-sequences}
  \begin{tikzcd}[ampersand replacement=\&]
    \vdots\arrow[d] \&\vdots\arrow[d]\\
    \Omega_{d+k+1}^\theta \arrow[r]\arrow[d]
      \&\pi_{k+1}(|\bord^{\theta,2}_\bullet(d)|)\arrow[d]\\
    R_{d+k+1}(\theta) \arrow[r]\arrow[d]
      \&\pi_{k}(\conc(M)) \arrow[d]\\
    \pos_{d+k}(\theta)\arrow[r]\arrow[d]
      \&\pi_k(|\bord^{\theta,2,+}_\bullet(d)|)\arrow[d]\\
    \Omega_{d+k}^\theta\arrow[d] \arrow[r]
      \& \pi_k(|\bord^{\theta,2}_\bullet(d)|)\arrow[d]\\
    \vdots \& \vdots
  \end{tikzcd}
\end{align}
The maps 
\begin{align}\label{eq:comparison-maps-from-stolz-sequence}
   \Omega_{d+k}^\theta &\to \pi_k(|\bord^{\theta,2}_\bullet(d)|) \quad \text{and} \quad \pos_{d+k}(\theta) \to \pi_k(|\bord^{\theta,2,+}_\bullet(d)|)
\end{align}
are given by disjoint union of a representative $X$ and $M\times\bbR^k$.
We perform finitely many $\theta$-surgeries on this disjoint union to turn it into a manifold $X^\Box$ with $2$-connected $\theta$-structure.
Furthermore, if $g$ was the psc metric on $X$, then by \cref{thm:cobordism-theorem-for-psc}, there is an extension of $g\amalg h+\sum\dx_i^2$ over the traces of these surgeries, and in particular we obtain an induced psc metric $g^\Box$ on the resulting manifold $X^\Box$.
We define the above maps by $X\mapsto X^\Box$ and $(X,g)\mapsto (X^\Box,g^\Box)$
With this choice of maps, the bottom-most square obviously commutes.

\medskip

\begin{figure}[ht]
  \scalebox{.8}{
    \begin{tikzpicture}
      \node at (0,0) {\includegraphics[width=.7\textwidth]{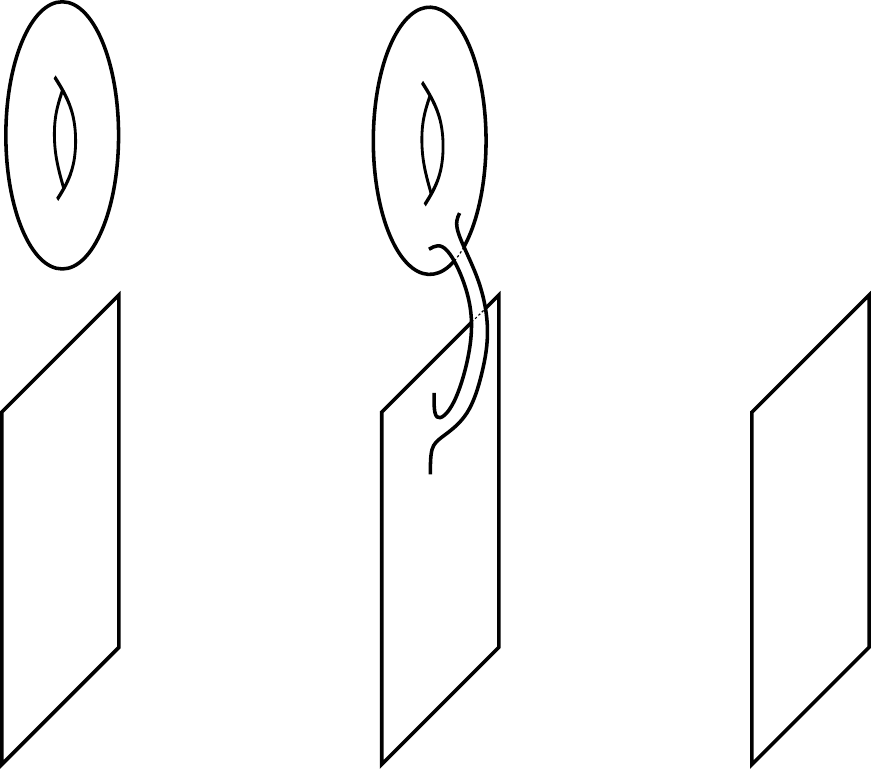}};
      \node at (-4,-4.2) {$X\amalg (M\times\bbR^k)$};
      \node at (-2,-1) {$\begin{matrix}
        \text{traces of}\\ \theta\text{-surgeries}
      \end{matrix}$};
      \node at (-2,-1.7) {$\leadsto$};
      \node at (0,-4.2) {$X^\Box$};
      \node at (2,-1) {$V$};
      \node at (2,-1.7) {$\leadsto$};
      \node at (4,-4.2) {$M\times\bbR^k$};
    \end{tikzpicture}
  }
  \caption{The bordisms from $X\amalg (M\times\bbR^k)$ to $M\times\bbR^k$, which carries a psc metric equal to $h+\sum\dx_i^2$ outside of a large enough cube.}
  \label{fig:injectivity-of-pos}
\end{figure}

By \cref{lem:bord-connectivity-equivalence} and \cref{prop:homotopy-groups-of-bord}, the map $\Omega_{d+k}^\theta \to \pi_k(|\bord^{\theta,2}_\bullet(d)|)$ is an isomorphism.
Furthermore, we note that the map $\pos_{d+k}(\theta) \to \pi_k(|\bord^{\theta,2,+}_\bullet(d)|)$ is injective, which can be seen as follows.
Let $(X,g_X)$ be a closed psc manifold such that $(X^\Box, g^\Box)$ represents the same class as $(M\times\bbR^k, h+\sum\dx_i^2)$ in $\pi_k(|\bord^{\theta,2,+}_\bullet(d)|)$. 
Thus, there is a relative cobordism $V$ from $X^\Box$ equipped with a psc metric $G_V$ which is collared in every coordinate direction of $\bbR^k$ and near the boundaries and which equals $g^\Box$ on the incoming and $h+\sum\dx_i^2$ on the outgoing boundary, see \cref{fig:injectivity-of-pos}.
We can glue together $V$ and the traces of the $\theta$-surgeries from the construction of $X^\Box$ and the psc metric on the union of these traces, to obtain a relative psc cobordism $V'$ from $(X\amalg M\times\bbR^k,g\amalg h+\sum\dx_i^2)$ to $(M\times\bbR^k,h+\sum\dx_i^2)$.
Identifying opposing faces of the $V$ gives a cobordism $\hat V\colon X\amalg M\times T^k\leadsto M\times T^k$, and since the metric $G_V$ is collared in every coordinate direction, there is an induced psc metric on $\hat V$ extending $g_X\amalg h+\sum\dx_i^2$ on the incoming boundary and $h+\sum\dx_i^2$ on the outgoing boundary.
Therefore, 
\[[X\amalg M\times T^k, g_X\amalg h+\sum\dx_i^2] = [M\times T^k,h+\sum\dx_i^2]\]
and hence $(X,g_X)$ represents the neutral element in $\pos_{d+k}(\theta)$.

\medskip

It remains to specify the map $R_{d+k+1}(\theta)\to\pi_k(\conc(M))$.
The construction is similar to the construction in \cref{subsec:fiber-transport} and we will throughout assume that $d+k\ge 5$.
Let $(W,\ell,g_W)\in R_{d+k+1}(\theta)$ and let $h$ be the base point of $\conc(M)$.
Consider the cobordism
\[V\coloneqq W\amalg M\times[-R,R]^k\times [-R,R]\colon \partial W\amalg M\times[-R,R]^k\leadsto M\times[-R,R]^k\]
which is cylindrical over the boundary.
Let $V^\Box$ be $\theta$-cobordant to $V$ relative to the boundary such that there exists a psc extension $G$ of the psc metric $g_W\amalg h+\sum\dx_i^2$ on the incoming boundary to $V^\Box$.
We denote the metric on the outgoing boundary by $g_1$.
Noting that $g_1$ represents an element in $\pi_k(\conc(M))$, we define
\[\Psi\colon R_{d+k+1}(\theta)\to \pi_{k}(\conc(M)),\quad (W,\ell,g_W)\mapsto [g_1].\]
We note that by performing $\theta$-surgeries on the interior $V$ to make the inclusion of the outgoing boundary $2$-connected and by \cref{thm:cobordism-theorem-for-psc} (iii), such a Riemannian manifold $(V^\Box,G)$ always exists.
By the same argument as in proofs of \cref{prop:independence-of-G-and-W}, \cref{prop:independent-of-represenative} and \cref{prop:this-is-an-action}, this map is well-defined and a homomorphism.

\medskip

With this map, the top-most and middle squares in \eqref{eq:iso-of-long-exact-sequences} commute by the following argument:
Commutativity of the left-hand square follows from the identification of the fiber transport in \cref{lem:fiber-transport-identification} and the construction of $\Psi$.
Concerning the middle square we observe that the composition $R_{d+k+1}(\theta)\to\pi_{k}(\conc(M))\to\pi_{k}(\bord^{\theta,+}(d))$ is given by mapping $(W,\ell,h)$ to $(M\times\bbR^{k},\ell_M, g_1)$, whereas the other composition $R_{d+k+1}(\theta)\to\pos_{d+k}(\theta)\to\pi_{k}(\bord^{\theta,+}(d))$ sends $(W,\ell,h)$ to $(\partial W\amalg M\times\bbR^{k},\ell\amalg \ell_M,h\amalg g+\sum\dx_i)$.
By construction, these two elements are bordant and thus represent the same element.

\begin{lemma}\label{lem:stolz-group-to-conc-space-isomorphism}
  If $d+k\ge5$, the map $\Psi$ is an isomorphism.
\end{lemma}

\begin{proof}
  To prove injectivity, let $(W,\ell,g_W)\in R_{d+k+1}(\theta)$ be such that $\Psi(W,\ell,g_W)$ is concordant to $h+\sum\dx_i^2$ in $\pi_{k}(\conc(M))$.
  If $V^\Box\colon \partial W\amalg M\times[-R,R]^k\leadsto M\times[-R,R]^k$ and $G$ are as above, we can glue a concordance connecting $\Psi(W,\ell,g_W)$ and $h+\sum\dx_i^2$ onto $G$ to obtain a psc metric on $V^\Box$ which equals $g_W\amalg h+\sum\dx_i^2$ near the incoming boundary and induces $h+\sum\dx_i^2$ on the outgoing boundary.
  We can again glue in the manifold $M\times[-R,R]^k\times[-1,1]$ identifying faces of $M\times[-R,R]^{j-1}\times\{\pm R\}\times[-1,1]\subset V^\Box$ with the corresponding faces of $M\times[-R,R]^k\times[-1,1]$.
  Equipping $V^\Box \amalg M\times[-R,R]^k\times[-1,1]$ with the psc metric $g^\Box\amalg (h+\sum\dx_i^2) + \dt^2$, we obtain a psc metric on the cobordism 
  \[V'\coloneqq V^\Box\amalg M\times \torus^k\times[-1,1]\colon \partial W\amalg M\times \torus^k\leadsto M\times\torus^k.\]
  This metric is equal to $(g_W\amalg h+\sum\dx_i^2) + \dt^2$ near the incoming boundary and equal to $(h+\sum\dx_i^2)+\dt^2$ near the outgoing boundary. 
  Finally, we choose a $\theta$-structure opposite to the original $\theta$-structure on $M\times[-R,R]^k\times[-1,1]$.
  Therefore, upon further gluing of the torus portions of the $\pm1$-boundary components yields a manifold $V''$ which is $\theta$-cobordant to $W$.
  This is possible, because $V''$ is $\theta$-cobordant to $W\amalg (M\times\torus^{k+1})$, relative to the boundary, and the chosen $\theta$-structure turns $M\times\torus^{k+1}$ into a double and is hence $\theta$-nullbordant.
  Therefore, $(W,\ell,g_W)$ represents the trivial element in $R_{d+k+1}(\theta)$.
  
  \medskip

  For surjectivity, let $g\in\pi_k(\conc(M))$, which equals $h+\sum\dx_i^2$ on the complement of $[-R,R]^k$ for some $R>0$. We thus obtain a psc metric $\hat g$ (see \cref{fig:g-hat}) on the complement of $M\times(-R,R)^k\times(-R,R)$ in $M\times\bbR^k\times\bbR$ given by 
  \begin{itemize}
    \item [-] $g+\dt^2$ on $M\times\bbR^k\times(-\infty,-R]$,
    \item [-] $h+\sum\dx_i^2+\dt^2$ on $M\times\bbR^k\times[R,\infty)$ and
    \item [-] $h+\sum\dx_i^2+\dt^2$ on $M\times(\bbR^k\setminus[-R,R]^k)\times[-R,R]$.
  \end{itemize}
  \begin{figure}[ht]
    \begin{tikzpicture}
      \node at (0,0) {\includegraphics[width=.4\textwidth]{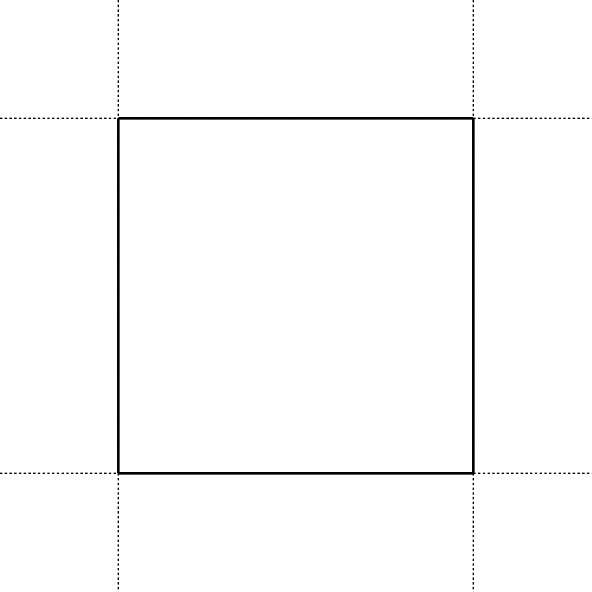}};
      \node at (3,-1.5) {$x_i$};
      \draw[-stealth] (3.3,-2) to (3.3,-1);
      \node at (3.8,-2.3) {$t$};
      \draw[-stealth] (3.3,-2) to (4.3,-2);
      \node at (-2.5,.7) {$g+\dt^2$};
      \node at (3.1,.7) {$(h+\sum\dx_i^2)+\dt^2$};
      \node at (0,1.9) {$(h+\sum\dx_i^2)+\dt^2$};
      \node at (0,-1.9) {$(h+\sum\dx_i^2)+\dt^2$};
    \end{tikzpicture}
    \caption{The metric $\hat g$ on the complement of a cube.}
    \label{fig:g-hat}
  \end{figure}
  By \cref{lem:another-hypersurface-exists}, there exists a $\rho>0$, a hypersurface $H\subset[-\rho,\rho]^{k+1}$ dividing $\bbR^{k+1}$ into $U\cup_H V$, where $V$ is diffeomorphic to the $k+1$-disk and contains $\{0\}$.
  Furthermore, there is a psc metric $\tilde g$ on $M\times U$ such that $\tilde g = \hat g$ on $M\times(\bbR^{k+1}\setminus (-2\rho,2\rho)^{k+1})$ and $\tilde g = g_H+\dt^2$ near $M\times H$, see \cref{fig:another-hypersurface-lemma}.

  \medskip

  We claim that for the stabilisation $\ell^\st$ of $\ell$, the triple $(M\times V,\ell^\st, g_H)$ is a preimage of $g$.
  To see this, we observe that $V\#\bbR^{k+1}\cong U$ (see \cref{fig:stolz-uv}), therefore, $M\times V\amalg M\times\bbR^{k+1}$ is $\theta$-cobordant to $M\times U$.
  \begin{figure}
    \begin{tikzpicture}
      \node at (0,0) {\includegraphics[width=.5\textwidth]{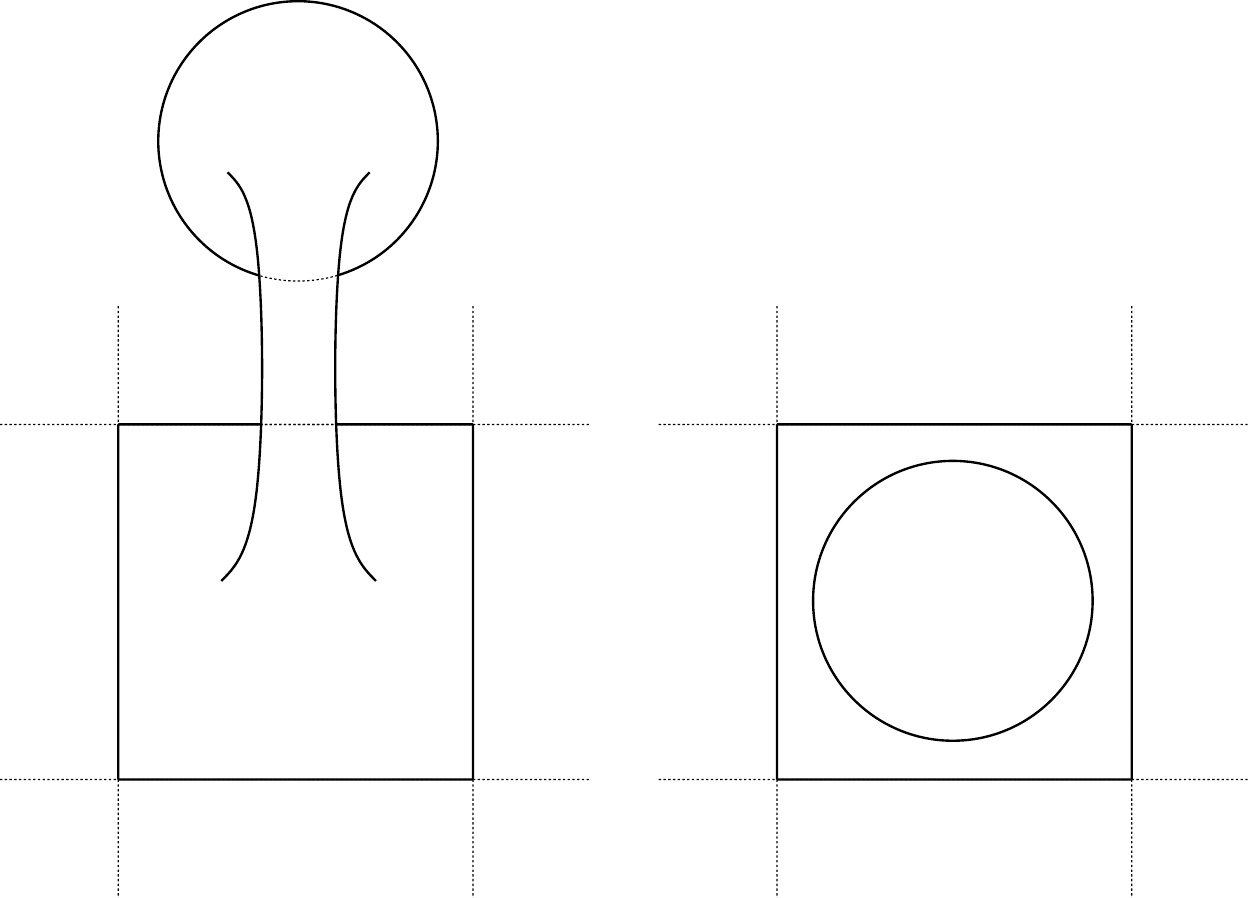}};
    \end{tikzpicture}
    \caption{}
    \label{fig:stolz-uv}
  \end{figure}
  The metric $g_H$ can be extended by $\tilde g$ over $M\times U$ and we have $\tilde g = \hat g$ outside of the cube $[-2\rho,2\rho]^{k+1}$, see \cref{fig:stolz-surj}.
  Thus, we can choose $(M\times V)^\Box \coloneqq M\times U$ and we obtain an extension of $g_H\amalg h+\sum\dx_i^2$ on the incoming boundary onto $(M\times V)^\Box$
  This extension restricts to $g$ on the outgoing boundary, proving that $\Psi(M\times V, \ell^\st,g_H) = g$ as claimed. 
  \begin{figure}
    \scalebox{.8}{
      \begin{tikzpicture}
        \node at (0,0) {\includegraphics[width=.7\textwidth]{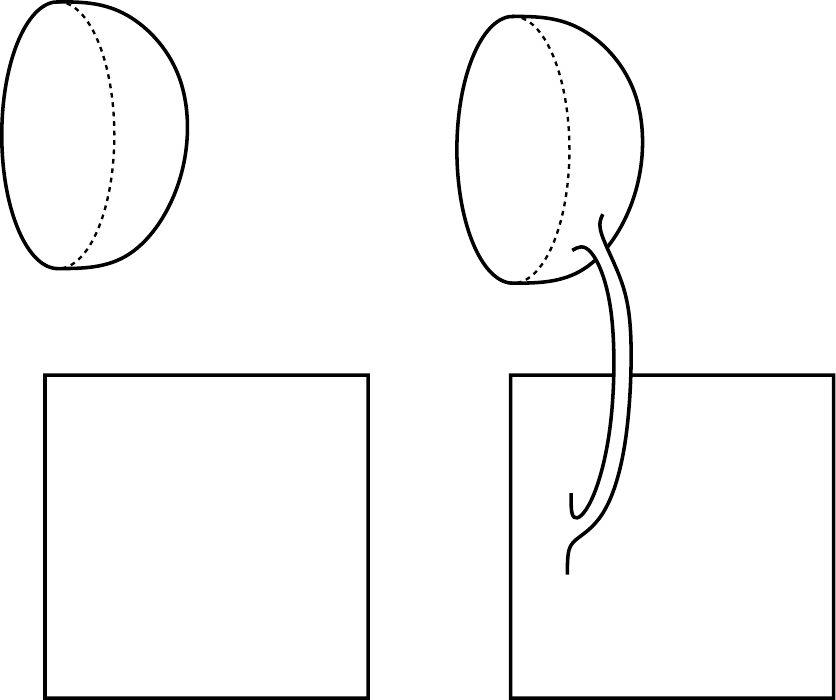}};
        \node at (-2,-4.5) {$M\times V\amalg M\times\bbR^k\times\bbR$};
        \node at (3,-4.5) {$(M\times V)^\Box\cong M\times U$};
        \node at (0,0.2) {$h+\sum\dx_i^2$};
        \draw[-stealth, bend right=20] (0,-0.1) to (.9,-2);
        \node at (0,3) {$g_H$};
        \node at (3,-2) {\large$\hat g$};
        \node at (5,-3) {$g$};
      \end{tikzpicture}
    }
    \caption{}
    \label{fig:stolz-surj}
  \end{figure}
\end{proof}

An application of the $5$-lemma now gives the desired result
\begin{prop}
  The vertical maps in \eqref{eq:iso-of-long-exact-sequences} are isomorphisms.
\end{prop}

\begin{remark}
  Showing that $R_{d+1}(\theta)\cong\pi_0(\conc(M))$ is one of the main results of \cite{stolz_concordance}.
  In order to prove it, Stolz constructs a pairing $\pi_0(\conc(M))\times\pi_0(\conc(M))\to R_{d+1}(\theta)$ with certain properties which yields a free and transitive action $R_{k+1}(\theta)\actson\pi_0(\conc(M))$.
  The construction of this pairing is not based on the surgery theorem, however the proof of transitivity is.
  Our construction of the isomorphism on the other hand is more direct but based on the surgery theorem.
  We expect both constructions to yield the same isomorphism.
\end{remark}

\appendix
\crefalias{section}{appendix}

\section{Recollection on cubical sets}\label{sec:cubical-sets}
We write $I=[-1,1]$.

\begin{defn}
  We define the category $\Box$ whose objects are cubes $I^n$ and whose morphisms are generated by the following:
  \begin{itemize}
    \item[-] for $i\in\{1,\dots,n\}$ and $\eps\in \{-1,1\}$ we denote by $\delta_i^\eps\colon I^{n-1}\to I^n$ the map obtained by inserting $\epsilon$ at the $i$-th position.
    \item[-] for $i\in\{1,\dots,n\}$ we denote by $p_i\colon I^{n}\to I^{n-1}$ the projection omitting the $i$-th factor.
  \end{itemize}
  A cubical set is a functor $\bfX_\bullet\colon\Box^\op\to\set$. A \emph{cubical map} is a natural transformation $f_\bullet\colon\bfX_\bullet\to\bfY_\bullet$.
\end{defn}

\begin{remark}
  Equivalently, a cubical set $\bfX$ is given by a collection $\bfX_n$ of sets together with maps
  \begin{enumerate}
    \item[-] $\partial_i^\eps\colon \bfX_n\to\bfX_{n-1}$ for $i\in\{1,\dots,n\}$ and $\eps\in\{\pm1\}$.
    \item[-] $\sigma_i\colon\bfX_{n-1}\to\bfX_n$ for $i\in\{1,\dots,n\}$.
  \end{enumerate}
  which satisfy the following identities:
  \begin{align}\label{eq:cubical-identities}
    \begin{split}
        \partial_i^\eps\circ\partial_j^\omega&=\partial_{j-1}^\omega\circ\partial_i^\eps,\!\quad\qquad\text{for } i< j,\\
        \sigma_i\circ\sigma_j&=\sigma_{j+1}\circ\sigma_i,\qquad\text{for } i\le j,\\
        \partial_i^\eps\circ\sigma_j&=\begin{cases}
            \sigma_{j-1}\circ\partial_i^\eps, &\text{if }i<j,\\
            \id,&\text{if }i=j,\\
            \sigma_j\circ\partial_{i-1}^\eps,&\text{if }i>j.
        \end{cases}
    \end{split}
  \end{align}
  A cubical map consists of maps $f_n\colon\bfX_n\to\bfY_n$ that commute with all structure maps.
  An $n$-cube $x \in X_n$ is called \emph{degenerate} if there is a $y \in X_{n-1}$ and a $j\in \{1, \dots, n\}$ such that $x = \sigma_j y$; otherwise it is called non-degenerate.
\end{remark}

Given a cubical set $X_\bullet$ its \emph{geometric realisation} is defined to be the topological space
\begin{equation*}
    |X_\bullet| = \faktor{\bigl(\amalg_{n\ge0}X_n\times I^n\bigr)\ }{\ \sim}, \qquad 
\end{equation*}
with the equivalence relation generated by
\begin{equation*}
    (\partial_i^\varepsilon x, t) \sim ( x, \delta_i^\varepsilon t) \quad \text{ and } \quad (\sigma_jx,t) \sim (x,p_jt).
\end{equation*}
%

We will now discuss a few examples of cubical sets which are used throughout this article.
\begin{example}
    \begin{enumerate}
        \item The \emph{singular set} $\SingularSet_\bullet(X)$ of a topological space $X$ is the cubical set whose set of $n$-cubes $\SingularSet_n(X)$ consists of all continuous maps $I^n \rightarrow X$. 
        Face and degeneracy maps are given by precomposition with the morphisms of the box category $\Box$.
        $\SingularSet_\bullet(\placeholder)$ is a functor from the category of topological spaces into the category of cubical sets, which is right-adjoint to the geometric realisation $|\placeholder|$. 
        Moreover, the counit $|\SingularSet_\bullet(X)| \rightarrow X$ is a weak homotopy equivalence as in the case of simplicial sets.
        \item The \emph{combinatorial $q$-cube} $\Box^q$ is the cubical set whose set of $n$-cubes consists of $\mathrm{Hom}_{\Box}(I^n,I^q)$, the set of morphisms between $I^n$ and $I^q$ in the box category.
        Face and degeneracy maps are given by precomposition with morphisms of the box category.
        Furthermore, a morphism $\psi \in \mathrm{Hom}(I^q,I^r)$ induces by postcomposition a cubical map $\psi_\ast \colon \Box^q \rightarrow \Box^r$.
        
        It is not hard to prove that $|\Box^q| = I^q$.
        The combinatorial $0$-cube $\Box^0 = \ast$ is the cubical set whose set of $n$-cubes consists of exactly one element, the terminal object in the category of cubical sets.

        The Yoneda lemma implies that $\mathrm{Hom}_{\mathbf{cSet}}(\Box^q,X_\bullet) \cong X_q$, and the bijection is given by evaluating a cubical map $f_\bullet \colon \Box^q \rightarrow X_\bullet$ on the identity $\id \in \mathrm{Hom}_\Box(I^q,I^q) = (\Box^q)_q$, which should be thought of as the unique $q$-dimensional cell.  
        
        \item The \emph{cubical $n$-horn} $\horn_{i,\eps}^n$ for $i \in \{1,\dots,n\}$ and $\varepsilon \in \{\pm 1\}$ is the union of the cubical subsets $\delta^\omega_{j\, \ast}(\Box^{n-1}) \subseteq \Box^n$ with $(j,\omega) \neq (i,\varepsilon)$.

        In view of the Yoneda lemma, a cubical map $\horn_{i,\eps}^n \rightarrow X_\bullet$ is uniquely determined by (and uniquely determines) a collection of elements 
        \begin{equation*}
            \{ x_{j,\omega} \in X_{n-1} \, : \, (j,\omega) \in \{1, \dots,n\} \times \bbZ_2 \setminus \{(i,\varepsilon)\}\}
        \end{equation*} 
        that satisfy $\partial_j^\omega x_{k,\eta} = \partial_{k-1}^\eta x_{j,\omega}$ whenever $j < k$.

        \item The \emph{boundary} $\partial \Box^n$ is the union of the cubical subsets $\delta^\omega_{j\, \ast}(\Box^{n-1}) \subseteq \Box^n$ with $(j,\omega) \in \{1,\dots,n\} \times \{\pm 1\}$.

        In view of the Yoneda lemma, a cubical map $\partial \Box^n \rightarrow X_\bullet$ is uniquely determined by (and uniquely determines) a collection of elements 
        \begin{equation*}
            \{ x_{j,\omega} \in X_{n-1} \, : \, (j,\omega) \in \{1, \dots,n\} \times \bbZ_2 \}
        \end{equation*} 
        that satisfy $\partial_j^\omega x_{k,\eta} = \partial_{k-1}^\eta x_{j,\omega}$ whenever $j < k$.
        \item If $X$ and $Y$ are two cubical sets, then their product $(X \times Y)_\bullet$ is the cubical set with $(X \times Y)_n = X_n \times Y_n$, and with face and degeneracy maps defined component-wise.
        \item The $n$\emph{-skeleton} $\mathrm{sk}_n(X)_\bullet$ is the cubical subset of $X_\bullet$ generated by all cubes of dimension at most $n$. 
        More formally, it is the smallest cubical subset of $X_\bullet$ that contains $X_k$ for all $k \leq n$.
        It is constructed inductively as follows
        \begin{equation*}
            \begin{tikzcd}
                \underset{ x \in NX_{n} }{\bigsqcup} \partial \Box^{n} \ar[d] \ar[rr] && \mathrm{sk}_{n-1}(X) \ar[d] \\
                \underset{ x \in NX_{n} }{\bigsqcup} \Box^{n} \ar[rr] && \mathrm{sk}_{n}(X)
            \end{tikzcd}
        \end{equation*}
        where $NX_n \subseteq X_n$ denotes the subset of all non-degenerate $n$-cubes.
        This description implies that $|\mathrm{sk}_nX| =|X|^{(n)}$, that is the geometric realisation of the (cubical) $n$-skeleton yields the $n$-skeleton of the geometric realisation.
    \end{enumerate}
\end{example}

We emphasise that the geometric realisation does \emph{not} preserve products.
It was observed by Jardine in the unpublished preprint \cite{Jardine2002CubicalHomotopyTheory} that $|\Box^1 \times \Box^1| \simeq S^1$.
Daniel Kan therefore introduced in \cite{KanAbstractHomotopyI} a reduced product that is compatible with the geometric realisation.

\begin{defn}
    For two cubical sets $X_\bullet$ and $Y_\bullet$ we define the reduced product $(X\otimes Y)_\bullet$ to be the cubical set whose set of $n$-cubes is the set of equivalence classes
    \begin{equation*}
        (X \otimes Y)_n = \faktor{\amalg_{k=0}^n (X_k \times Y_{n-k})\ }{\ \sim}
    \end{equation*}
    subject to the equivalence relation\footnote{This is an equivalence relation on the set $\amalg_{k=0}^{n+1} (X_k \times Y_{n-k+1})$. In particular, $(X \otimes Y)_0 = X_0 \times Y_0$.} generated by $(\sigma_{k+1} x,y) \sim (x,\sigma_1y)$ for $(x,y) \in X_{k} \times Y_{n-k}$.
    Face and degeneracy maps are defined as follows: If $[x,y] \in (X \otimes Y)_n$ is represented by a tuple $(x,y) \in X_k\times Y_{n-k}$, then face and degeneracy are given by:
    \begin{equation*}
        \partial_i^\varepsilon([x,y]) = \begin{cases}
            [\partial_i^\varepsilon x,y], & \text{if } i \leq k, \\
            [x,\partial^\eps_{i-k} y], & \text{if } i > k,
        \end{cases} \quad \text{ and } \quad 
        \sigma_i([x,y]) = \begin{cases}
            [\sigma_i x,y], & \text{if } i \leq k, \\
            [x,\sigma_{i-k} y], & \text{if } i > k.
        \end{cases}
    \end{equation*}
\end{defn}\

In contrast to the (categorical) product in the category of cubical sets, Kan's reduced product behaves well with respect to geometric realisation, as shown in \cite{Jardine2002CubicalHomotopyTheory}. 

\begin{lemma}
    Let $X$ and $Y$ be two cubical sets, then there is a canonical homeomorphism $|(X \otimes Y)_\bullet| \cong |X_\bullet| \times |Y_\bullet|$ if the right hand side is equipped with the CW topology.
\end{lemma}
\begin{defn}\label{def: cubical homotopy}
    A cubical homotopy between two cubical maps $f^1_\bullet$ and $f^{-1}_\bullet \colon X_\bullet \rightarrow Y_\bullet$ is a cubical map $H_\bullet \colon (X \otimes \Box^1)_\bullet \rightarrow Y_\bullet$ such that it restricts to the given maps under the inclusions 
    \[\begin{tikzcd}
        \id_X \otimes \delta^\varepsilon_1 \colon (X \otimes \Box^0)_\bullet \arrow[r, yshift=2pt]\arrow[r, yshift=-2pt] & (X \otimes \Box^1)_\bullet,
        \end{tikzcd}
    \]
    where we implicitly use the identification $(X \otimes \Box^0)_\bullet \cong X_\bullet$.
\end{defn}
In terms of elements, a cubical homotopy between two cubical maps $f^\varepsilon_\bullet \colon X_\bullet \rightarrow Y_\bullet$ consists of sequence of maps $h_n \colon X_n \rightarrow Y_{n+1}$ that satisfies the identities
\begin{align}\label{eq: cubical homotopy via elements}
    h_{n} \partial_j^\varepsilon &= \partial_j^\varepsilon h_{n+1} \quad \text{ if } j\leq n,\nonumber \\
    \partial_{n+1}^\varepsilon h_n &= f_n^\varepsilon \\
    \sigma_j h_n &= h_{n+1} \sigma_j \quad \text{ for } j\leq n+1.\nonumber
\end{align}

Clearly, the geometric realisation of a homotopy of cubical maps induces a homotopy between their geometric realisations. 
However, it turns out that being homotopic does not form an equivalence relation on the set $\mathrm{Hom}_{\mathbf{cSet}}(X_\bullet,Y_\bullet)$ unless the target $Y_\bullet$ is a Kan set in the following sense.  
\begin{defn}\label{def: Kan Set}
  A cubical set $\bfX_\bullet$ is called \emph{Kan}-set if it satisfies the following \emph{horn-filling property}, for every $n\ge1$ and every cubical $n$-horn $\horn_{i,\varepsilon}^n$ in $\bfX_\bullet$.
  That is, there exists a diagonal lift in every diagram of the following form: 
  \[
    \begin{tikzcd}
        \horn_{i,\eps}^n \arrow[r] \arrow[d] 
          & \bfX_\bullet \arrow[d] \\
        \Box^n \arrow[r]\ar[ru, dashed]
          & \ast
    \end{tikzcd}
  \]
  If we replace the cubical $n$-horns with the boundaries $\partial \Box^n$ in the definition, then the cubical set $\bfX_\bullet$ is called \emph{combinatorially contractible}.
  
  More generally, a cubical map $f_\bullet\colon\bfX_\bullet\to\bfY_\bullet$ is called \emph{Kan fibration} if there exists the diagonal lift in every lifting diagram of the following form:
  \[
    \begin{tikzcd}
        \horn_{i,\eps}^n \arrow[r] \arrow[d] 
          & \bfX_\bullet \arrow[d] \\
        \Box^n \arrow[r]\ar[ru, dashed]
          & \bfY_\bullet
    \end{tikzcd}
  \]

  If we replace the cubical $n$-horns with the boundaries $\partial \Box^n$ in the definition require the lifts to exist for all $n \geq 0$ (instead of $n\geq 1)$, then $f_\bullet$ is called an \emph{acyclic Kan fibration}. 
\end{defn}

We have the following description for Kan sets/-fibrations:
\begin{lemma}\label{lem:kan-criterion-element-wise}
  A cubical set $\bfX_\bullet$ is Kan if and only if, for all $n\ge1$, $(i,\eps)\in\{1,\dots,n\}\times\{\pm1\}$ and for each collection
  \[
    (x_{j,\omega})_{(j,\omega)\in (\{1,\dots,n\}\times\{\pm1\})\setminus\{(i,\eps)\}}\subset \bfX_{n-1}
  \]
  that satisfies $\partial_{j}^\omega x_{k,\eta} = \partial_{k-1}^\eta x_{j,\omega}$ whenever $j<k$, there exists an element $x\in\bfX_n$ such that $\partial_j^\omega x = x_{j,\omega}$.
  The cubical set $\bfX_\bullet$ is combinatorially contractible if and only if the same statement holds without the assumption $(j,\omega) \neq (i,\varepsilon)$.

  Likewise, a cubical map  $f_\bullet\colon\bfX_\bullet\to\bfY_\bullet$ is a Kan fibration if and only if for all $n\in\bbN$, $(i,\eps)\in\{1,\dots,n\}\times\{\pm1\}$ and for each collection
  \[
    (x_{j,\omega})_{(j,\omega)\in (\{1,\dots,n\}\times\{\pm1\})\setminus\{(i,\eps)\}}\subset \bfX_{n-1}
  \]
  subject to the condition $\partial_{j}^\omega x_{k,\eta} = \partial_{k-1}^\eta x_{j,\omega}$ and for each $y\in \bfY_n$ with $f_{n-1}(x_{j,\omega}) = \partial_{j}^\omega y$, there exists an $x\in\bfX_n$ with $\partial_j^\omega x = x_{j,\omega}$ and $f_n(x)=y$.
  The map $f_\bullet$ is an acyclic Kan fibration if and only if the same statement holds without the condition $(j,\omega) \neq (i,\varepsilon)$. 
\end{lemma}

We have the following inheritance properties of the Kan property for cubical sets showing up in a Kan fibration.
\begin{lemma}\label{lem:kan-fibration-Kan sets}
   Let $p_\bullet \colon E_\bullet \rightarrow B_\bullet$ be a Kan fibration.
   \begin{enumerate}
       \item If the base space $B_\bullet$ is a Kan set, then the total space $E_\bullet$ is also Kan.
       \item For each $b_0 \in B_0$, the fibre $F_\bullet$ of $\{b_0\}$ is also Kan.
       \item If $p_\bullet$ is an acyclic Kan fibration, then $F_\bullet$ is combinatorially contractible.
   \end{enumerate}
\end{lemma}
\begin{proof}
    For the first statement consider the following given outer diagram:
    \begin{equation*}
        \begin{tikzcd}
            \sqcap^n_{i,\varepsilon} \ar[r] \ar[d] & E_\bullet \ar[r,"p_\bullet"] \ar[d] & B_\bullet \ar[d] \\
            \Box^n \ar[r] \ar[rru,dashed] \ar[ru,dotted] & \ast \ar[r,"="] & \,\ast. 
        \end{tikzcd} 
    \end{equation*}
    Since $B_\bullet$ is Kan, there is a lift indicated by the dashed arrow.
    As $p_\bullet \colon E_\bullet \rightarrow B_\bullet$ is Kan, the dashed arrow can be lifted to $E_\bullet$ yielding the dotted arrow.

    For the second statement consider the following given outer diagram:
    \begin{equation*}
        \begin{tikzcd}
            \sqcap^n_{i,\varepsilon} \ar[r] \ar[d] & F_\bullet \ar[r,hook] \ar[d] & E_\bullet \ar[d] \\
            \Box^n \ar[r] \ar[rru,dashed] \ar[ru,dotted] & \ast \ar[r,"{b_0}"] &  B_\bullet.
        \end{tikzcd} 
    \end{equation*}
    Since $p_\bullet \colon E_\bullet \rightarrow B_\bullet$ is a Kan fibration, the dashed arrow exists.
    By the universal property of the fibre, which is a pullback, the dashed arrow factors through the fibre yielding the dotted arrow.

    For the third statement, replace $\horn_{i,\varepsilon}^n$ by $\partial \Box^n$ and argue analogously.
\end{proof}
For each cubical set $X_\bullet$, we define the \emph{set of path-components} $\pi_0(X)$ as the set
\begin{equation*}
    \pi_0(X_\bullet) = \faktor{X_0}{\sim} \quad 
\end{equation*}
where $\sim$ is the equivalence relation generated\footnote{If $X_\bullet$ is a Kan set, then this is already an equivalence.} by $x_{-1} \sim x_1$ if and only if there is a $y \in X_1$ such that $x_{-1} = \partial_1^{-1}y$ and $x_1 = \partial_1^1y$.
The Kan property was used by Kan in \cite{KanAbstractHomotopyI} to give a combinatorial definition of homotopy groups for cubical (Kan) sets.
\begin{defn}\label{defn: compbinatorial homotopy groups}
   Let $X_\bullet$ be a Kan set and let $x_0 \in X_0$. 
   For $n\geq 1$, the \emph{combinatorial homotopy groups} are defined by 
  \[\pi_n(X_\bullet,x_0)= [\Box^n,\partial \Box^n; X_\bullet,x_0] = \faktor{\{x\in X_n\ |\ \partial_{i}^\eps x =x_0 \text{ for all }(i,\eps)\}\ }{\ \sim},\]
  where $[\Box^n,\partial \Box^n; X_\bullet,x_0]$ denotes the set of homotopy classes of cubical maps.
  The equivalence relation is given by:
  \[
    x\sim y :\iff \exists X\in X_{n+1}\text{ with }\quad \begin{matrix}
        \partial_{n+1}^+ X = x,\ \partial_{n+1}^- X = y\text{ and }\\
        \partial_i^\eps X = x_0\text{ for all }i\le n,\ \eps=\pm1.\ 
    \end{matrix}
  \] 
\end{defn}
\noindent As is to be expected, we have the following long exact sequence for a Kan fibration:
\begin{lemma}\label{lem:long-exact-sequence}
  Let $F_\bullet \xrightarrow{i_\bullet} E_\bullet \xrightarrow{p_\bullet} B_\bullet$ be a Kan fibration, and let $B_\bullet$ be a cubical Kan set.
  Then, for each $b_0 \in B_0$ and each $f_0 \in p_{0}^{-1}(\{b_0\}) \subset F_0$, there is a long exact sequence
  \begin{equation*}
      \dots \pi_{n+1}(B_\bullet,b_0) \xrightarrow{\partial_{n+1}} \pi_n(F_\bullet,f_0) \xrightarrow{\pi_n(\iota_\bullet)} \pi_n(E_\bullet,f_0) \xrightarrow{\pi_n(p_\bullet)} \pi_n(B_\bullet,b_0) \xrightarrow{\partial_n} \dots
  \end{equation*}
  ending at $\pi_0(B_\bullet,b_0)$. For $n \geq 1$ the sequence is exact in the category of groups, while for $n=0$ it is exact in the category of pointed sets.
\end{lemma}
\begin{proof}
    We will not spell out all of the details as the proof is completely analogous to the simplicial case, and a proof can be found in \cite{May1992SimplicialObjects}, see in particular the proof of Theorem 7.6 in conjunction with Theorem 3.7 therein.
    However, we would like to emphasise that the three cubical sets are Kan sets by \cref{lem:kan-fibration-Kan sets}, and that we are going to give the definition of the boundary operators and show that it is indeed well defined:

    An element $[b] \in \pi_{n+1}(B_\bullet,b_0)$ is given by a cubical map $b \colon \Box^{n+1} \rightarrow B_\bullet$ that restricts on $\partial \Box^{n+1}$ to the constant map $b_0$.
    Under the isomorphism $\Box^{n+1} = \Box^n \otimes \Box^1$, we can interpret $b$ as a (self-)homotopy between $\partial_{k+1}^{-1} b = b_0$ and $\partial_{k+1}^1 b = b_0$.
    Thus, we get a commutative diagram
    \begin{equation}\label{eq: boundary LES definition}
        \begin{tikzcd}
            \horn^{n+1}_{n+1,1} \ar[rr,"{f_0}"] \ar[d] && E_\bullet \ar[d,"{p_\bullet}"] \\
            \Box^{n+1} \ar[rr,"{b}"] \ar[rr] \ar[rru,dashed,"H"] && B_\bullet, 
        \end{tikzcd} 
    \end{equation}
    which has a dashed lift since $E_\bullet \rightarrow B_\bullet$ is a Kan fibration.
    The boundary map is now defined by $\partial_{n+1}([b]) = [\partial_{n+1}^1H] \in \pi_n(F_\bullet,f_0)$.

    Although, a priori, $\partial_{n+1}^1H \in E_n$ we deduce from $\partial_{n+1}^1 b = b_0$ that $\partial_{n+1}^1H \in(p_{n})^{-1}(\{b_0\})\subset F_{n}$.
    The cubical identities for boundary operators further implies that $\partial_i^\varepsilon \partial_{n+1}^1 H = \partial_{n}^1\partial_i^\eps H = \partial_n^1 f_0 = f_0$,
    so $\partial_{n+1}^1H$ indeed represents an element of $\pi_n(F_\bullet,f_0)$.

    In the definition of $\partial_{n+1}^1([b]) := [\partial_{n+1}^1H]$ we chose a representative $b$ and a lift $H$, so we need to prove that different choices lead to homotopic maps $(\Box^n,\partial \Box^n) \rightarrow (F_\bullet,b_0)$.
    Luckily, we can treat these two choices at once:
    Assume that $\beta \colon \Box^{n+2} = \Box^{n+1} \otimes \Box^1 \rightarrow B_\bullet$ is a homotopy relative to $\partial \Box^{n+1}$ between two representatives $b$ and $b'$, and assume $H$ and $H'$ are  lifts for $b$ and $b'$ as in \cref{eq: boundary LES definition}.
    From this data, we obtain a commutative diagram of the form
    \begin{equation*}
        \begin{tikzcd}
            \sqcap^{n+2}_{n+1,1} \ar[r,"="] \ar[d] & (\sqcap_{n+1,1}^{n+1} \otimes \Box^1) \cup \delta_{n+2}^1\Box^{n+1} \cup \delta_{n+2}^{-1} \Box^{n+1} \ar[rr,"{f_0 \cup H \cup H'}"] \ar[d] && E_\bullet \ar[d,"{p_\bullet}"] \\ 
            \Box^{n+2} \ar[r,=] \ar[rrru,dashed,"{\mathcal{H}}"] & \Box^{n+1} \otimes \Box^1 \ar[rr,"\beta"] && B_\bullet, \\
            & \partial \Box^{n+1} \otimes \Box^1 \ar[rr,hook] \ar[u] && \ast \ar[u,"{b_0}"']
        \end{tikzcd} 
    \end{equation*}
    for which we can find a dashed lift $\mathcal{H}$ as $E_\bullet \rightarrow B_\bullet$ is a Kan fibration.
    Using the cubical identities, it is straightforward to check that $\partial_{n+1}^1 \mathcal{H}$ is a (pointed) homotopy between $\partial_{n+1}^1H$ and $\partial_{n+1}^1H'$. 
\end{proof}

\noindent Let us also recall the following criterion.

\begin{lemma}\label{lem:acyclic-kan-implies-kan-and-whe}\leavevmode
    \begin{enumerate}
        \item 
        Let $K_\bullet$ be combinatorially contractible. 
        Then $K_\bullet$ is Kan and all of its combinatorial homotopy groups vanish.
        \item Each acyclic Kan fibration $p_\bullet \colon E_\bullet \rightarrow B_\bullet$ is a Kan fibration, a weak homotopy equivalence, and has a section $s_\bullet \colon B_\bullet \rightarrow E_\bullet$
    \end{enumerate}
\end{lemma}
\begin{proof}
    For statement (i), let $K_\bullet$ be combinatorially contractible, and let $\sqcap^n_{i,\varepsilon} \rightarrow K_\bullet$ be a given map, represented by the elements $\{x_{j,\omega}\, :\, (j,\omega) \neq (i,\varepsilon)\}$.
    The restriction of this map to $\sqcap^{n}_{i,\varepsilon} \cap \delta_i^{\varepsilon}(\Box^{n-1})$ yields a map $\partial \Box^{n-1} \rightarrow K_\bullet$, represented by $\{\partial_{i-1}^\varepsilon x_{j,\omega} \, : \, j < i\} \cup \{\partial_{i}^\varepsilon x_{j,\omega} \, : \, j > i\} $, which can be filled with $x_{i,\varepsilon}$.
    Including $x_{i,\eps}$ into the family $(x_{j,\omega})$ defines a map from $\partial \Box^n \rightarrow K_\bullet$.
    By contractibility, this can be extended to $\Box^{n}$, giving the desired filler of the horn $\sqcap^n_{i,\varepsilon} \rightarrow K_\bullet$.
    Thus, $K_\bullet$ is Kan.

    \medskip

    An element $[k] \in \pi_n(K_\bullet,k_0)$ is represented by an element  $k \in K_n$ with $\partial_i^\varepsilon k = k_0$ for all $(i,\varepsilon) \in \{1,\dots,n\} \times \{\pm1\}$.
    Consider the tuple $(x_{j,\omega})$ indexed by $j \in \{1,\dots,n+1\}$ and $\omega \in \{\pm1\}$ such that
    \[x_{j,\omega} = \begin{cases}
        k &\text{ for }j=n+1\text{ and }\omega=1\\
        k_0&\text{ otherwise.}
    \end{cases} \]
    This represents a map $\partial \Box^{n+1} \rightarrow K_\bullet$, which can be filled.
    Hence, there is an element $H \in K_{n+1}$ with $\partial_{n+1}^1 H = k$ and $\partial_j^\omega H = k_0$ for all $(j,\omega) \neq (i,\eps)$, which under the isomorphism $\Box^{n+1} \cong \Box^n \otimes \Box^1$ yields a homotopy between $k\in K_n$ and the constant element $k_0$ relative to the boundary. 
    Thus, $[k] = 0 \in \pi_n(K_\bullet,k_0)$.

    \medskip
    
    For statement (ii), let $p_\bullet \colon E_\bullet \rightarrow B_\bullet$ be an acyclic fibration, and let $\sqcap^n_{i,\varepsilon} \rightarrow E_\bullet$ be a map represented by elements $\{x_{j,\omega}\, :\, (j,\omega) \neq (i,\varepsilon)\}$ and $b \in B_n$ such that $\partial_j^\omega b = p(x_{j,\omega})$ for all $(j,\omega) \neq (i,\varepsilon)$.
    The restriction of this map to $\sqcap^{n}_{i,\varepsilon} \cap \delta_i^{\varepsilon}(\Box^{n-1})$ yields a map from $\partial \Box^{n-1} \rightarrow E_\bullet$, represented by $\{\partial_{i-}^\varepsilon x_{j,\omega} \, : \, j < i\} \cup \{\partial_{i}^\varepsilon x_{j,\omega} \, : \, j > i\}$, so we find a map $\Box^{n-1} \rightarrow E_\bullet$ represented by $x_{i,\varepsilon} \in E_{n-1}$ lifting $\partial_i^\varepsilon b \in B_{n-1}$.
    The new family $\{x_{j,\omega}\}$ in $E_{n-1}$ is a lift of the family $\{\partial_j^\omega b\}$, so we can fill this lift with an element $e \in E_n$ satisfying $p(e) = b$.
    Thus, $p_\bullet\colon E_\bullet \rightarrow B_\bullet$ is Kan fibration.

    \medskip

    To see that $p_\bullet$ is a weak equivalence, we note that its fibre is combinatorially contractible by \cref{lem:kan-fibration-Kan sets}.
    The statement follows now from the fact that Kan fibrations induce long exact sequences on homotopy groups.

    \medskip

    We will construct the section inductively over the {skeleton} of $B_\bullet$.
    The zero skeleton $\mathrm{sk}_0(B)_\bullet$ consists of points only in bijection to $B_0$.
    For each $b \in B_0$ choose a point $e_b \in E_0$ with $p_0(e_b) = b$, which gives a map $s^{(0)}_\bullet \colon \mathrm{sk}_0(B)_\bullet \rightarrow E_\bullet$ lifting $p_\bullet|_{\mathrm{sk}_0(B)_\bullet}$.

    To continue with the induction step, we note that the diagram
    \begin{equation*}
        \begin{tikzcd}
            \bigsqcup_{NB_n} \partial \Box^n \ar[d] \ar[r] & \mathrm{sk}_{n-1}(B)_\bullet \ar[d] \ar[r,"{s_\bullet^{(n-1)}}"] & E_\bullet \ar[d]^{p_\bullet}\\
            \bigsqcup_{NB_n} \Box^n \ar[r] \ar[rru,dashed] & \mathrm{sk}_n (B)_\bullet  \ar[r] \ar[ru,dotted] & B_\bullet 
        \end{tikzcd}
    \end{equation*}
    has the dashed lift as $p_\bullet$ is an acyclic fibration. 
    By the universal property of the pushout, the dotted lift also exists, which we use as the definition for $s_\bullet^{(n)}$.
\end{proof}

The important feature of Kan sets is that they have enough cubes to approximate any continuous map into their geometric realisation by a cubical map. 
The following \emph{cubical approximation theorem} was established by Antolini \cite{antolini_cubical_2000}.
\begin{thm}
    Let $X_\bullet, K_\bullet$ be cubical sets with cubical subsets $A_\bullet, L_\bullet $.
    Assume that $K_\bullet$ and $L_\bullet$ are both Kan sets.
    Let $F \colon |X_\bullet| \rightarrow |K_\bullet|$ be a continuous map such that $F(|A_\bullet|)\subset |L_\bullet|$ and that $F|_{|A_\bullet|} = |f_\bullet|$ is the geometric realisation of a cubical map $f_\bullet\colon A_\bullet\to L_\bullet$.
    Then $F$ is homotopic relative to $|A_\bullet|$ to the geometric realisation of a cubical map $F_\bullet$.
    In particular, the geometric realisation functor yields a bijection on homotopy classes
    \begin{equation*}
        [(X_\bullet,A_\bullet),(K_\bullet,L_\bullet)] \xrightarrow{\cong} [(|X_\bullet|,|A_\bullet|),(|K_\bullet|,|L_\bullet|)].
    \end{equation*}
\end{thm}
An important consequence is that the combinatorial homotopy groups are isomorphic to the `classical' homotopy groups of their geometric realisation. 
For $x_0\in X_0$, we observe that there is an element $\sigma_n\circ\dots\circ\sigma_1x_0\in X_n$ for all cubical sets and we will by abuse of notation also call this element $x_0$.
\begin{cor}\label{cor:homotopy-groups-of-a-Kan set}
  Let $X_\bullet$ be a Kan set. 
  For each $x_0\in X_0$, we have isomorphisms $\pi_n(X_\bullet,x_0) \cong \pi_n(|X_\bullet|,|x_0|)$.
\end{cor}

In contrast to simplicial sets, the geometric realisation functor on cubical sets does not commute with finite products as mentioned above.
However, for Kan sets, the geometric realisation commutes with products up to homotopy.
\begin{lemma}
  Let $X_\bullet$ and $Y_\bullet$ be two Kan sets.
    \begin{enumerate}
        \item There is a canonical cubical map $(X \otimes Y)_\bullet \rightarrow (X \times Y)_\bullet$ given as follows: If $[(x,y)] \in (X \otimes Y)_n$ is represented by an element $(x,y) \in X_k \times Y_{n-k}$, then we set 
        \begin{equation*}
            [(x,y)] \mapsto \bigl(\sigma_n \circ \dots \circ \sigma_{k+1}(x),\sigma_1^{k}(y)\bigr).
        \end{equation*}
        \item The following diagram commutes:
        \begin{equation*}
            \begin{tikzcd}
                {|X_\bullet|} \ar[r, "="] & {|X_\bullet \otimes \Box^0|} \ar[r, "="] & {|X_\bullet|} \\
                {|X_\bullet| \times |Y_\bullet|} \ar[u] \ar[r] \ar[d] & {|(X \otimes Y)_\bullet|}  \ar[u, "\id \otimes\mathrm{const}"] \ar[r] \ar[d, "\mathrm{const} \otimes\id"] & {|(X \times Y)_\bullet|} \ar[u] \ar[d] \\
                {|Y_\bullet|} \ar[r,"="] & {|\Box^0 \otimes Y_\bullet|} \ar[r, "="] & {|Y_\bullet|.}
            \end{tikzcd}    
        \end{equation*}
       \item If $X$ and $Y$ are Kan sets, then the map $(X \otimes Y)_\bullet \rightarrow (X \times Y)_\bullet$ is a weak homotopy equivalence.
    \end{enumerate}
\end{lemma}
\begin{proof}
    It is straightforwardly calculated that the proposed map $(X \otimes Y)_\bullet \rightarrow (X \times Y)_\bullet$ is compatible with face and degeneracy maps, which shows (i).
    Statement (ii) follows from the fact that the isomorphism $|X_\bullet| \times |Y_\bullet| \cong |(X \otimes Y)_\bullet|$ is natural in $X_\bullet$ and $Y_\bullet$.
    For products of CW complexes, we have the isomorphism $\pi_n(|X_\bullet| \times |Y_\bullet|,(|x_0|,|y_0|)) \cong \pi_n(|X_\bullet|,|x_0|) \times \pi_n(|Y_\bullet|,|y_0|)$ induced by projections the factors.
    Similarly, using the natural identification of \cref{cor:homotopy-groups-of-a-Kan set} and the fact that $(X\times Y)_\bullet$ is Kan, we deduce that the projections induce the isomorphism $\pi_n( |(X \times Y)_\bullet| ,|(x_0,y_0)|) \cong \pi_n(|X_\bullet|,|x_0|) \times \pi_n(|Y_\bullet|,|y_0|)$.
    The diagram in statement (ii) now yields that the map from statement (i) induces an isomorphism on homotopy groups as it induces the identity on $\pi_n(|X_\bullet|,|x_0|) \times \pi_n(|Y_\bullet|,|y_0|)$ under these identifications.
\end{proof}

\subsection{Special Cubical Sets}
For the purpose of this article, it will be more convenient to replace the singular set by a variant where the size of the cubes is not fixed.
\begin{defn}\label{def:block-map}\leavevmode
    \begin{enumerate}
        \item 
        Let $X$ be a topological space. A \emph{block map} $f \colon \bbR^n \rightarrow X$ is a continuous map for which there is an $R>0$ such that, for all $j \in \{1,\dots,n\}$ we have
        \begin{equation*}
            f(x_1,\dots, x_{j-1},x_j,x_{j+1},\dots,x_n) = f(x_1,\dots,x_{j-1},\mathrm{sgn}(x_j)R, x_{j+1},\dots,x_n),
        \end{equation*}
        provided $|x_j|\ge R$.
        \item 
        Let $X$ be a topological space. 
        We denote by $\SingularSet_\bullet^\Box(X)$ the cubical set whose set of $n$-cubes is given by
        \begin{equation*}
            \SingularSet_n^\Box(X) = \{ f \colon \bbR^n \rightarrow X \, : \, f \text{ is a block map} \}
        \end{equation*}
        and whose face and degeneracy maps are given by
        \begin{align*}
            (\partial_i^\varepsilon f)(x_1,\dots,x_{n-1}) =& \lim_{R \to \infty} f(x_1,\dots,x_{i-1},\varepsilon R, x_i, \dots, x_{n-1}) \\
            \sigma_i(f)(x_1,\dots,x_{n+1}) =& f(x_1,\dots, x_{i-1},x_{i+1},\dots,x_{n+1})
        \end{align*}
        If $X$ is a smooth manifold, then $\SingularSet^{\Box,\infty}_\bullet(X)$ denotes the cubical subset of all smooth block maps.
    \end{enumerate}
\end{defn}

It is easy to see that $\SingularSet^{\Box}_\bullet(X)$ and $\SingularSet^{\Box,\infty}_\bullet(X)$ are cubical Kan sets (see \cref{def: Kan Set}) and that the canonical inclusions 
\begin{equation*}
    \SingularSet^{\Box,\infty}_\bullet(X) \rightarrow \SingularSet_\bullet^\Box(X) \leftarrow \SingularSet_\bullet(X) 
\end{equation*}
are weak equivalences on geometric realisations.
\begin{defn}\label{def:cubical-path-set}
    Let $X_\bullet$ be a cubical set. 
    Its \emph{path set} $P_\bullet X$ is the cubical set given by
    \begin{equation*}
        P_n X = X_{n+1}, \quad \text{with maps} \quad   {}^{P_\bullet X}\partial_i^\varepsilon = {}^{X_\bullet}\partial_{i+1}^\varepsilon, \quad {}^{P_\bullet X}\sigma_i = {}^{X_\bullet}\sigma_{i+1}. 
    \end{equation*}
\end{defn}
The cubical path set comes with two cubical maps given by
\begin{equation*}
    \mathrm{ev}_{\varepsilon} \colon P_\bullet \rightarrow X_\bullet \quad \text{ given by } \quad \mathrm{ev}_\varepsilon = \partial_1^\varepsilon \colon P_n X = X_{n+1} \rightarrow X_n, 
\end{equation*}
which should be thought of as evaluation maps, and a map
\begin{equation*}
    c \colon X_\bullet \rightarrow P_\bullet X \quad \text{ given by } \quad c_n = \sigma_1 \colon X_n \rightarrow X_{n+1} = P_n X,
\end{equation*}
which should be thought of as sending an element to its constant path.
The reader readily checks that these are indeed cubical maps.

\begin{lemma}\label{lem:Path Kan Fibration}
    Let $K_\bullet$ be a Kan set.
    The path space $P_\bullet K$ has the following properties:
    \begin{enumerate}
        \item The map $(\mathrm{ev}_{-1},\mathrm{ev}_1) \colon P_\bullet K \rightarrow (K \times K)_\bullet$ is a Kan fibration, and so are the individual maps $\mathrm{ev}_\eps\colon P_\bullet K \rightarrow K_\bullet$ for $\eps=\pm1$.
        \item  The fibre of $\mathrm{ev}_\eps \colon P_\bullet K \rightarrow K_\bullet$ is (combinatorially) contractible for $\eps=\pm1$.
    \end{enumerate}
\end{lemma}
\begin{proof}
    According to \cref{lem:kan-criterion-element-wise}, the diagram
    \begin{equation*}
        \begin{tikzcd}
            \sqcap^n_{i,\varepsilon} \ar[r]\ar[d]  & P_\bullet K \ar[d] \\
            \Box^n \ar[r] & (K \times K)_\bullet
        \end{tikzcd}
    \end{equation*}
    is determined by a collection of elements $f_{\pm 1} \in K_{n}$ (the image of the lower horizontal map) and a collection of elements $(x_{j,\omega})$ with $x_{j,\omega} \in P_{n-1} K = K_n$ that satisfy $\partial_j^\omega f_{\pm 1} = \partial_1^{\pm 1} x_{j,\omega}$ for all $(j,\omega) \neq (i,\varepsilon)$.
    It is not hard to see that the family $( f_{-1}, f_1, x_{j,\omega} )$ now gives rise to a $\sqcap^{n+1}_{i+1,\varepsilon}$-horn in $K_\bullet$, which can be filled as $K_\bullet$ is Kan.
    Any filler $y \in K_{n+1} = P_nK$ gives rise to a cubical map $\Box^n \rightarrow P_\bullet K$ that satisfies the required lifting properties.
    It is easy to prove that the projections $(K \times K)_\bullet \rightarrow K_\bullet$ are Kan fibrations and that compositions of Kan fibrations are Kan fibrations.

    \medskip

    For statement (ii), the fibre $F^{\pm 1}_\bullet$ of $k_0$ under $\mathrm{ev}_{\pm 1} \colon P_\bullet K\rightarrow K_\bullet$ is the cubical subset that is given by $F^{\pm 1}_n = \{x \in K_{n+1} \, : \partial_1^{\pm 1} x = \sigma_{n} \dots \sigma_1 k_0\}$.
    In the following, we will abbreviate $ \sigma_{n} \dots \sigma_1 k_0$ to $k_0$ for better readability.

    \medskip
    
    A diagram of the form
    \begin{equation*}
        \begin{tikzcd}
            \partial \Box^n \ar[r] \ar[d] & F_\bullet^{\pm 1} \ar[d] \\ \Box^n \ar[r] & \ast
        \end{tikzcd} 
    \end{equation*}
    is given by a collection of elements $(x_{j,\omega})$ with $x_{j,\omega} \in F_{n-1} = K_n$ such that $\partial_1^{\pm 1} x_{j,\omega} = k_0$ and that satisfy the matching conditions of $\partial_j^\omega x_{k,\eta} = \partial_{k-1}^\eta x_{j,\omega}$ for $2 \leq j<k\leq n$.
    Thus, the collection $(k_0,x_{j,\omega})$ forms an $\sqcap^{n+1}_{1,\mp1}$-horn in $K_\bullet$, which can be filled by some $y \in K_{n+1}$.
    It is easy to see that under $K_{n+1} = P_nK$, the element $y$ provides the required filler.
\end{proof}
%
%
\begin{lemma}
    If $p_\bullet \colon E_\bullet \rightarrow B_\bullet$ is a Kan fibration, then $P_\bullet p \colon P_\bullet E \rightarrow P_\bullet B$ is also a Kan fibration. 
\end{lemma}
\begin{proof}
    Finding a filler of the left hand side in the following diagram
    \begin{equation*}
        \begin{tikzcd}
            \sqcap^n_{i,\varepsilon} \ar[r] \ar[d] & P_\bullet E \ar[d,"{P_\bullet p}"] & \Box^1 \otimes \sqcap^n_{i,\varepsilon} \ar[r] \ar[d] & E_\bullet \ar[d, "p_\bullet"] \\
            \Box^n \ar[r] & P_\bullet & \Box^1 \otimes \Box^n \ar[r] & B_\bullet
        \end{tikzcd}
    \end{equation*}
    is tantamount to finding a filler on the right hand side.
    The restriction of the right diagram to $\delta_1^1(\Box^0) \otimes \Box^n$ and $\delta_1^{-1}(\Box^0) \otimes \Box^n$ gives rise to diagrams of the form
    \begin{equation*}
        \begin{tikzcd} \sqcap^n_{i,\varepsilon} \ar[r] \ar[d] & E_\bullet \ar[d] \\ \Box^n \ar[r] & B_\bullet.
        \end{tikzcd}
    \end{equation*}
    The isomorphism 
    \[(\Box^1 \otimes \sqcap^n_{i,\varepsilon} )\cup (\delta_1^1(\Box^0) \otimes \Box^{n}) \cup (\delta_1^{-1}(\Box^0) \otimes \Box^{n}) \cong \sqcap_{i+1,\varepsilon}^{n+1}\] together with the constructed fillers on the `top' and `bottom' yields a diagram
    \begin{equation*}
        \begin{tikzcd}
            \sqcap^{n+1}_{i+1,\varepsilon} \ar[r] \ar[d] & E_\bullet \ar[d] \\ \Box^{n+1} \ar[r] & B_\bullet,
        \end{tikzcd}
    \end{equation*}
    which can be filled again yielding the desired lift.
\end{proof}
\begin{defn}
    Let $f_\bullet \colon X_\bullet \rightarrow K_\bullet$ be a cubical map, and let $k_0 \in K_0$. 
    The \emph{mapping-path space} and the \emph{homotopy fibre} of $f$ at $k_0$ are defined as the pullbacks
    \begin{equation*}
        \begin{tikzcd}
            {\mathrm{hofib}_\bullet(f_\bullet, k_0)} \ar[r] \ar[d]\arrow[dr, phantom, very near start, "{ \lrcorner }"] & P^f_\bullet K \ar[r] \ar[d] \arrow[dr, phantom, very near start, "{ \lrcorner }"]& P_\bullet K \ar[d,"{(\mathrm{ev}_{-1},\mathrm{ev}_1)}"] \\
            X_\bullet \ar[r,"{(\id_{X_\bullet},k_0)}"'] &  (X \times K)_\bullet \ar[r,"{(f_\bullet,\id_{K_\bullet})}"'] & {(K \times K)_\bullet}.
        \end{tikzcd} 
    \end{equation*}
    As pullback squares splice together, $\mathrm{hofib}_\bullet(f_\bullet, k_0)$ can be explicitly described as the cubical set
    \begin{equation*}
        \mathrm{hofib}_n(f_\bullet,k_0) = \{ (x,k) \in X_n \times K_{n+1} \, : \, \partial_1^1 k = k_0, \partial_1^{-1}k = f_n(x) \}.
    \end{equation*}
\end{defn}
\begin{cor}\label{cor:cubical homotopy fibres}
    Let $K_\bullet$ be a Kan set and $f \colon L_\bullet \rightarrow K_\bullet$ a map between Kan sets.
    \begin{enumerate}
        \item The maps $\mathrm{ev}_{\pm1} \colon P_\bullet K \rightarrow K_\bullet$ are weak homotopy equivalences. The same is true for $c \colon K_\bullet \rightarrow P_\bullet K$.
        \item The canonical projection $\pi_{1,\bullet} \colon P^f_\bullet K \rightarrow L_\bullet$ and $\pi_{2,\bullet} \colon P^f_\bullet K \rightarrow K_\bullet$ are Kan fibrations.
        Moreover, $\pi_{1,\bullet}$ is a weak-homotopy equivalence.
        \item The canonical map $|\mathrm{hofib}_\bullet(f_\bullet,k_0)| \rightarrow \mathrm{hofib}(|f_\bullet|,|k_0|)$ is a weak homotopy equivalence.
    \end{enumerate}
\end{cor}
\begin{proof}
    The first statement is an immediate consequence of the Kan fibration
    \begin{equation*}
        \begin{tikzcd}
            \ast \simeq F^{\pm1}_\bullet \ar[r] & P_\bullet K \ar[r,"{\mathrm{ev}_{\pm1}}"] & K_\bullet.
        \end{tikzcd}
    \end{equation*}
    The second statement follows from the fact that Kan fibrations pull back to Kan fibrations, and that compositions of Kan fibrations are Kan fibrations.
    To see that the $\pi_{1,\bullet}$ is a weak-equivalence, observe that the fibre of $\pi_{1,\bullet}$ at $\ell_0 \in L_0$ agrees with the fibre of $\mathrm{ev}_{-1}$ at $f_0(\ell_0) \in K_0$, which is contractible by the first statement.
    
    \medskip
    
    The third statement follows from the fact that the natural comparison map fits into a diagram of continuous maps
    \begin{equation*}
        \begin{tikzcd}
            {|\mathrm{hofib}_\bullet(f_\bullet,k_0)|} \arrow[r] \arrow[d,"="] & {|P^f_\bullet K|} \arrow[r,"{|\pi_{2,\bullet}|}"] \arrow[d,"\simeq"] & {|K_\bullet|} \arrow[d,"="]\\
            {|\mathrm{hofib}_\bullet(f_\bullet,k_0)|} \arrow[r] \arrow[d] & {|L_{\bullet}|} \arrow[r,"{|f_\bullet|}"] \arrow[d,"="] & {|K_\bullet|} \arrow[d,"="] \\
            {\mathrm{hofib}({|f_\bullet|},{|k_0|})} \ar[r] & {|L_\bullet|} \ar[r,"{|f_\bullet|}"] & {|K_\bullet|.}
        \end{tikzcd} 
    \end{equation*}
    As the upper horizontal line is the geometric realisation of a Kan fibration, all horizontal lines induce long exact sequences on homotopy groups.
    The statement is now a consequence of the five lemma.
\end{proof}

\section{Topological and Cubical Categories}\label{sec:cubical-categories}

In this section, the category of topological spaces is understood to be the category of compactly generated weak Hausdorff spaces.

\begin{defn}
    A \emph{non-unital topological category} $\calC$ consists of a (topological) space of objects $\calC_0$ and a space of morphisms $\calC_1$ together with continuous maps $s,t \colon \calC_1 \rightrightarrows \calC_0$, called source and target maps, and a continuous map
    \begin{equation*}
        m \colon \calC_1 \times_{\calC_0} \calC_1 = \mathrm{eq}\bigl[\calC_1 \times \calC_1 \rightrightarrows \calC_0 \bigr] := \{ (f,g) \in \calC_1 \times \calC_1 \, : \, t(f) = s(g) \} \rightarrow \calC_1, 
    \end{equation*}
    called the composition, such that
    \begin{equation*}
        m(m(f,g),h) = m(f,m(g,h)); \qquad t(m(f,g)) = t(g); \qquad s(m(f,g)) = s(f)
    \end{equation*}
    hold for all $f,g,h$ whenever these expressions are defined.

    A \emph{unital topological category} is a non-unital topological category together with the choice of a \emph{unit}, which is a continuous map $u \colon \calC_0 \rightarrow \calC_1$ satisfying $s \circ u = t \circ u = \id_{\calC_0}$ and $m \circ (\id \times u\circ t) \circ \Delta = m \circ (u \circ s \times \id) \circ \Delta = \id_{\calC_1}$.
\end{defn}    
    
We note that the final identity concretely gives \(m(f,u(t(f))) = f = m(u(s(f)),f),\) for all $f\in\calC_1$. 
Analogously we can define cubical categories:

\begin{defn}
    A \emph{non-unital cubical category} $\calC$ consists of a cubical set $\calC_{0, \bullet}$ of objects and a cubical set of morphisms $\calC_{1,\bullet}$ together with cubical maps $s_\bullet,t_\bullet \colon \calC_{1,\bullet} \rightrightarrows \calC_{0,\bullet}$, called source and target maps, and a cubical map
    \begin{equation*}
        m_\bullet \colon (\calC_1 \times_{\calC_0} \calC_1)_\bullet := \mathrm{eq}\bigl[\calC_{1,\bullet} \times \calC_{1,\bullet} \rightrightarrows \calC_{0,\bullet} \bigr] \rightarrow \calC_{1,\bullet}, 
    \end{equation*}
    such that the following diagrams commute
    \begin{equation*}
        \begin{tikzcd}
            (\calC_{1} \times_{\calC_0} \calC_{1} \times_{\calC_0} \calC_{1})_\bullet \ar[r,"{m_\bullet \times \id}"] \ar[d,"{\id \times m_\bullet}"] & (\calC_{1} \times_{\calC_0} \calC_{1})_\bullet \ar[d,"m_\bullet"] &&   (\calC_{1} \times_{\calC_0} \calC_{1})_\bullet \ar[d,"m_\bullet"] \ar[dl,"{s_\bullet \circ \pr_1}"'] \ar[dr,"{t_\bullet \circ \pr_2}"] &  \\ 
            (\calC_{1} \times_{\calC_0} \calC_{1})_\bullet \ar[r,"m_\bullet"] & \calC_{1,\bullet} & \calC_{0,\bullet} & \calC_{1,\bullet} \ar[l,"{s_\bullet}"] \ar[r,"t_\bullet"'] & \calC_{0,\bullet}. 
        \end{tikzcd}
    \end{equation*}
    A \emph{unital cubical category} is a non-unital cubical category together with the choice of a \emph{unit}, which is a cubical map $u \colon \calC_{0,\bullet} \rightarrow \calC_{1,\bullet}$ satisfying $s \circ u = t \circ u = \id_{\calC_{0,\bullet}}$ and $m \circ (\id \times u\circ t) \circ \Delta = m \circ (u \circ s \times \id) \circ \Delta = \id_{\calC_{1,\bullet}}$.

    A \emph{(cubical) functor} $F$ between cubical categories $\calC$ and $\calD$ is a pair of cubical maps $F_{0,\bullet} \colon \calC_{0,\bullet} \rightarrow \calD_{0,\bullet}$ and $F_{1,\bullet} \colon \calC_{1,\bullet} \rightarrow \calD_{1,\bullet}$ that commute with multiplication, source map and target map. 
    We call a functor between unital categories \emph{unital} if it sends units to units.
    Moreover, a \emph{natural transformation} $\eta\colon F \Rightarrow G$ between two cubical functors $F, G \colon \calC \rightarrow \calD$ is a cubical map $\eta_\bullet \colon \obj(\calC)_\bullet \rightarrow \morph(\calD)_\bullet$ such that $s^\mathcal{D}_\bullet \circ \eta_\bullet = F_{0,\bullet}$,  $t^\mathcal{D}_\bullet \circ \eta_\bullet = G_{0,\bullet}$,  and  $m_\bullet^{\calD}( F_{1,\bullet}, \eta_\bullet \circ t^{\calC}_\bullet ) = m_\bullet^{\calD}( \eta_\bullet \circ s^{\calC}_\bullet , G_{1,\bullet})$ considered as cubical maps $\calC_{1,\bullet}\rightarrow \calD_{1,\bullet}$.
\end{defn}

\begin{lemma}
    For a topological category $\calC$, the cubical sets 
    \[\SingularSet\calC_{0,\bullet}\coloneqq\SingularSet^{\Box}_\bullet(\obj(\calC))\text{ and }\SingularSet\calC_{1,\bullet}\coloneqq\SingularSet^{\Box}_\bullet(\morph(\calC))\] form a cubical category $\SingularSet\calC$.
\end{lemma}

\begin{proof}
    Since the functor $\SingularSet^{\Box}_\bullet(\placeholder)$ commutes with products, we have an isomorphism $\SingularSet^{\Box}_\bullet(X) \times \SingularSet^{\Box}_\bullet(Y) \cong \SingularSet^{\Box}_\bullet(X \times Y)$ that is natural in $X$ and $Y$.
    It thus maps the cubical subset $\SingularSet^{\Box}_\bullet(\calC_1) \times_{\SingularSet^{\Box}_\bullet(\calC_0)} \SingularSet^{\Box}_\bullet(\calC_1)$ into $\SingularSet^{\Box}_\bullet(\calC_1 \times_{ \calC_0 } \calC_1)$.
    This implies that
    \begin{equation*}
        \begin{tikzcd}
            m_\bullet \colon \SingularSet^{\Box}_\bullet(\calC_1) \times_{\SingularSet^{\Box}_\bullet(\calC_0)} \SingularSet^{\Box}_\bullet(\calC_1) \ar[r,hook]  & \SingularSet^{\Box}_\bullet(\calC_1 \times_{ \calC_0 } \calC_1) \ar[r,"{\SingularSet^{\Box}_\bullet(m)}"] & \SingularSet^{\Box}_\bullet(\calC_1) 
        \end{tikzcd}
    \end{equation*}
    satisfies the defining compatibility conditions.
\end{proof}
Following the convention that the cubical sets of objects and morphisms are denoted with the subscript $(\placeholder)_\bullet$, but not the category itself, we denote the singular cubical category of a topological category $\calC$ simply by $\SingularSet\calC$.

Recall from \cite[Def 3.3]{erw_semisimplicial} that a topological category gives rise to a semi-simplicial space via the nerve construction.
In the same fashion, a cubical category gives rise to a semi-simplicial cubical set.

\begin{defn}\label{def:nerve-of-cubical-category}
    Let $\calC$ be a cubical category with cubical set of objects $\calC_0$ and cubical set of morphisms $\calC_1$.
    The nerve $\nerve_\bullet \calC$ is defined as 
    \begin{align*}
        &\nerve_0 \calC = \calC_0, \quad \ \  \nerve_1\calC = \calC_1,\\
        &\nerve_k \calC = \calC_1 \times_{\calC_0} \dots \times_{\calC_0} \calC_1,
    \end{align*}
    with (simplicial) face maps given by $d_0 = t$ and $d_1 = s$ if $k=1$ and, for $k\geq 2$, by the cubical maps
    \begin{equation*}
        d_i(c_1,\dots,c_k) = \begin{cases}
            (c_2,\dots,c_k), & \text{if } i=0, \\
            (c_1,\dots, c_{i-1}, m(c_i,c_{i+1}),c_{i+2},\dots,c_k), & \text{if } 0 < i < k, \\
            (c_1,\dots,c_{k-1}), & \text{if } i=k.
        \end{cases}
    \end{equation*}
\end{defn}

Note that $\nerve_k\calC$ is a cubical set and that all simplicial face maps $d_i$ are cubical maps. 
Hence, we can apply the (cubical) geometric realisation functor to obtain a semi-simplicial space.

\begin{defn}\label{def:topological-nerve-of-cubical-category}
    Let $\calC$ be a cubical category. The \emph{topological nerve} $|\nerve|_\bullet \calC$ is the semi-simplicial space given by
    \begin{equation*}
        |\nerve|_k\calC := |\nerve_k\calC| \quad \text{with face maps} \quad d_i = |d_i| \colon |\nerve_k\calC| \rightarrow |\nerve_{k-1}\calC|.
    \end{equation*}
    The \emph{classifying space} $\|\calC\|$ is the (fat) geometric realisation of the semi-simplicial space $|\nerve|_\bullet\calC$.
\end{defn}

The following lemma gives a criterion for a functor to induce a weak equivalence of classifying spaces.

\begin{lemma}\label{lem:criterion-for-weak-equivalence-of-realisations}
    Let $\calC$ and $\calD$ be cubical categories and let $F\colon \calC\to\calD$ be a cubical functor.
    If 
    \begin{enumerate}
        \item the source maps for both $\calC$ and $\calD$ or the target maps for both $\calC$ and $\calD$ are Kan fibrations, and
        \item $F$ induces a weak equivalence between the cubical sets of objects and morphisms, respectively,
    \end{enumerate}
    then the induced map $\|F\|\colon \|\calC\|\to\|\calD\|$ on classifying spaces is a weak equivalence.
\end{lemma}

\begin{proof}
    We start by showing that $F$ induces weak equivalences ${|\nerve|}_k \calC\simarrow {|\nerve|}_k\calD$ for all $k\in\bbN$.
    For $k=0,1$ this is guaranteed by assumption (ii) on $F$.
    For $k\geq 2$, we prove the statement by induction for the case that the source maps are Kan fibrations.
    By definition, $\nerve_k\calC$ is given as the following pullback 
    \begin{equation*}
        \begin{tikzcd}
            \nerve_k\calC \arrow[r] \arrow[d]
                \arrow[dr, phantom, very near start, "{ \lrcorner }"]
              & \calC_1 = \nerve_{1}\calC \arrow[d, xshift=-1.5em] \\
            \nerve_{k-1}\calC \arrow[r,"t \circ \pr_{k-1}"']
              & \calC_0 = \nerve_0\calC
        \end{tikzcd}
        \qquad
        \begin{tikzcd}
            \nerve_k\calD \arrow[r] \arrow[d]
                \arrow[dr, phantom, very near start, "{ \lrcorner }"]
              & \calD_1 = \nerve_{1}\calD \arrow[d, xshift=-1.5em] \\
            \nerve_{k-1}\calD \arrow[r,"t \circ \pr_{k-1}"']
              & \calD_0 = \nerve_0\calD
        \end{tikzcd}
    \end{equation*}
    where the right-hand vertical maps are the source maps of $\calC$ and $\calD$ and the bottom horizontal maps are given by the target map of the final morphism.
    Since the source maps are Kan fibrations, the left vertical arrows are Kan fibrations whose fibre at any point $x \in (\nerve_{k-1}\calC)_0$ agrees with the fibre of $t(\mathrm{pr_k}(x)) \in \calC_{0,0}$, which we denote $\fib^\calC(s)$ and likewise with $\fib^\calD(s)$.
    Condition (ii) of $F$ implies that the induced map $F \colon \fib^\calC(s) \rightarrow \fib^\calD(s)$ is a weak equivalence by the long exact sequence of homotopy groups and the 5-lemma.
    Considering the following commutative diagrams of Kan fibrations
    \begin{equation*}
        \begin{tikzcd}
            \fib^\calC(s) \ar[r]\ar[d, "F"', "\simeq"] & \nerve_k\calC \ar[d,"\nerve_kF"'] \ar[r]& \nerve_{k-1}\calC \ar[d, "\nerve_{k-1}F"', "\simeq"] \\ 
            \fib^\calD(s) \ar[r] & \nerve_k\calD \ar[r] & \nerve_{k-1}\calD
        \end{tikzcd} 
    \end{equation*}
    we deduce by induction that $\nerve_kF$ is a weak equivalence, and thus, so is $|\nerve|_kF = |\nerve_kF|$.

    Since maps of semi-simplicial spaces that are levelwise weak homotopy equivalence induce a weak homotopy equivalence between their (simplicial) geometric realisation, see \cite[Theorem 2.2]{erw_semisimplicial}, the map $\|F\| \colon \|\calC\| \rightarrow \|\calD\|$ is a weak homotopy equivalence as claimed.
\end{proof}

If $\calC$ is a topological category, then $\SingularSet \calC$ is a cubical category and we would like to compare $B\calC$ to $\|\SingularSet \calC\|$.

\begin{lemma}
    If $\calC$ is a topological category whose source or target map is a  Serre fibration, then 
    \begin{equation*}
        |\nerve|_k\SingularSet(\calC) = \bigl|\bigl((\SingularSet\calC_1) \times_{(\SingularSet\calC_0)} \dots \times_{(\SingularSet\calC_0)} (\SingularSet\calC_1)\bigr)_\bullet\bigr| \rightarrow \calC_1 \times_{{\calC_0}} \dots \times_{{\calC_0}} \calC_1 = \nerve_k\calC
    \end{equation*}
    is a weak homotopy equivalence.
    In particular, the natural map $\|(\SingularSet\calC)\| \rightarrow B \calC$ is a weak homotopy equivalence.
\end{lemma}

\begin{proof}
    We prove the statement in the case that the source map is a fibration - the proof for the target map is entirely analogous.
    For $k = 0,1$, the statement holds because the counit $ |(\SingularSet\calC)_k| = |\SingularSet^{\Box}_\bullet(\calC_k)| \rightarrow \calC_k$ is a weak homotopy equivalence.

    For $k\geq 2$, we prove the statement inductively.
    First observe that since the source map $s \colon \calC_1 \rightarrow \calC_0$ is a Serre fibration with fibre $\fib^{\calC}$, the map $s^{\SingularSet\calC} =  \SingularSet^{\Box}_\bullet(s)$ is a Kan fibration with fibre $\SingularSet^{\Box}_\bullet(\fib^\calC)$, and $|\SingularSet^{\Box}_\bullet(\fib^\calC(s))| \rightarrow \fib^{\calC}(s)$ is a weak homotopy equivalence.

    By definition, the higher nerves are defined as pullbacks
    \begin{equation*}
        \begin{tikzcd} 
            \nerve_k\SingularSet\calC \ar[r] \ar[d,"d_k"] & (\SingularSet\calC)_1 \ar[d,"s^{\SingularSet\calC}"] \ar[r,"="] & \SingularSet^{\Box}_\bullet(\calC_1) \ar[d,"\SingularSet^{\Box}_\bullet(s)"] & \nerve_k\calC \ar[r] \ar[d, "d_k"] & \calC_1 \ar[d,"s"] \\
            \nerve_{k-1}\SingularSet\calC \ar[r] & (\SingularSet\calC)_0 \ar[r,"="] & \SingularSet^{\Box}_\bullet(\calC_0) & \nerve_{k-1}\calC \ar[r] & \calC_0  
        \end{tikzcd}
    \end{equation*}
    so the respective left vertical arrows are a Kan fibration and a Serre fibration, with the same respective fibre as the right vertical arrow.

    Since the geometric realisation of the fibre of a Kan fibration is weakly homotopy equivalent to the homotopy fibre, the following commutative diagram 
    \begin{equation*}
        \begin{tikzcd} {|\SingularSet^{\Box}_\bullet(\fib^\calC)(s)|} \ar[r] \ar[d,"\simeq"] & {|\nerve_k\SingularSet\calC|} \ar[r] \ar[d] & {|\nerve_{k-1}\SingularSet\calC|} \ar[d,"\simeq"] \\ 
        \fib^\calC(s) \ar[r] & \nerve_k\calC \ar[r] & \nerve_{k-1}\calC 
        \end{tikzcd}
    \end{equation*}
    and the induction hypothesis ensure that the vertical arrow in the middle is a weak equivalence, too.
    Therefore, the map $|\nerve_k\SingularSet\calC|\to |\nerve_k\calC|$ is a weak equivalence for every $k$ and by \cite[Theorem 2.2]{erw_semisimplicial}, the induced map $\|\SingularSet \calC\| \rightarrow B\calC$ is a weak equivalence, too.
\end{proof}

The next result is entirely analogous to \cite[Lemma 3.4]{erw_semisimplicial} and proved in the same way.

\begin{lemma}
    If $\eta \colon F \Rightarrow G$ is a (cubical) natural transformation between the two cubical functors $F,G \colon \calC \rightarrow \calD$, then $\|F\| \simeq \|G\| \colon \|\calC\| \rightarrow \|\calD\|$ are homotopic maps.
\end{lemma}
\begin{proof}
    As in \cite{erw_semisimplicial}, we use the natural transformation to construct a semi-simplicial homotopy between $\|F\|$ and $\|G\|$ making use of \cite[Lemma 1.15]{erw_semisimplicial}.
    For $p\ge0$ and $i=0,\dots,p$ we have cubical maps $h_{p+1,i} \colon \nerve_p \calC = \calC_{1} \times_{\calC_{0}} \dots \times_{\calC_0} \calC_1 \rightarrow \nerve_{p+1} \calD$ given by
    \begin{align*}
        &h_{p+1,i} = \begin{cases}
            \eta &\text{ for } p=0\\
            (\eta\circ s\circ\pr_1,G,\dots,G) &\text{ for } p\ge1 \text{ and }i=0\\
            (\underbrace{F,\dots,F}_{i\text{-times}},\eta\circ t\circ\pr_i,\underbrace{G,\dots,G}_{(p-i)\text{-times}})& \text{ for }p\ge1 \text{ and }i\ge1
        \end{cases}
    \end{align*}
    As in \cite{erw_semisimplicial}, it is immediately verified that they satisfy the required identities of \cite[Lemma 1.15]{erw_semisimplicial}.
    Thus their geometric realisations $|h_{p+1,i}| \colon |\nerve|_{p}\calC \rightarrow |\nerve|_{p+1}\calD$ satisfy the hypotheses of \cite[Lemma 1.15]{erw_semisimplicial}, which now yields a homotopy between $\|F\|$ and $\|G\|$.
\end{proof}

\old{
\begin{defn}
    A \emph{non-unital cubical category} $\calC$ consists of a cubical set $\calC_{0, \bullet}$ of objects and cubical set of morphisms $\calC_{1,\bullet}$ together with cubical maps $s_\bullet,t_\bullet \colon \calC_{1,\bullet} \rightrightarrows \calC_{0,\bullet}$, called source and target map, and a continuous map
    \begin{equation*}
        m_\bullet \colon \calC_1 \otimes_{\calC_0} \calC_1 := \mathrm{eq}\bigl[\calC_1 \otimes \calC_1 \rightrightarrows \calC_0 \bigr] \rightarrow \calC_{1,\bullet}, 
    \end{equation*}
    such that the following diagrams commutes
    \begin{equation*}
        \begin{tikzcd} \calC_{1} \otimes_{\calC_0} \calC_{1} \otimes_{\calC_0} \calC_{1} \ar[r]^-{m \otimes \id} \ar[d]_{\id \otimes m} & \calC_{1} \otimes_{\calC_0} \calC_{1} \ar[d]^m &&   \calC_{1} \otimes_{\calC_0} \calC_{1} \ar[d]^m \ar[dl]_{s \circ \pr_2} \ar[dr]^{t \circ \pr_1} &  \\ 
        \calC_{1} \otimes_{\calC_0} \calC_{1} \ar[r]_m & \calC_1 & \calC_0 & \calC_1 \ar[l]^{s} \ar[r]_t & \calC_0. 

        \end{tikzcd}
    \end{equation*}

    A \emph{functor} between cubical categories $\calC$ and $\calD$ is a pair of two cubical maps $F_{0,\bullet} \colon \calC_{0,\bullet} \rightarrow \calD_{0,\bullet}$ and $F_{1,\bullet} \colon \calC_{1,\bullet} \rightarrow \calD_{1,\bullet}$ that commute with multiplication, source, and target map.
\end{defn}
The geometric realisation and the singular set functor allow us to convert a topological category into a cubical category and vice versa without loosing information "up to homotopy".

\begin{lemma}
    The geometric realisation and the singular set functor form an adjunction between the category of cubical categories and the category of topolgical categories, such that the counit $|\SingularSet^{\Box}_\bullet(\calC)| \rightarrow \calC$ and the unit $\calC_\bullet \rightarrow \SingularSet^{\Box}_\bullet(|\calC_\bullet|)$ are weak equivalences.
\end{lemma}
\begin{proof}
    It suffices to show that the geometric realisation of cubical category is a topological category and that the singular set of a topological category is a cubical category. 
    The rest follows from the fact that $|\placeholder|$ and $\SingularSet^{\Box}_\bullet(\placeholder)$ form an adjunction between the category of cubical sets and topological spaces.

    In the first case, we use that left adjoints commute with finite limits \textcolor{blue}{Nice reference?} to deduce that we have natural isomorphisms
    \begin{equation*}
        |\calC_1 \otimes_{\calC_0} \calC_1| = |\mathrm{eq}\bigl[\calC_1 \otimes \calC_1 \rightrightarrows \calC_0 \bigr]| \cong \mathrm{eq}\bigl[|\calC_1 \otimes \calC_1| \rightrightarrows |\calC_0| \bigr] \cong |\calC_1| \times_{|\calC_0|} |\calC_1|. 
    \end{equation*}
    Since $|\placeholder|$ is a functor, $|m|$, $|s|$, and $|t|$ satisfy the required compatibility conditions. 

     For the converse, note that there is a canonical inclusion $\SingularSet^{\Box}_\bullet(X) \otimes \SingularSet^{\Box}_\bullet(Y) \hookrightarrow \SingularSet^{\Box}_\bullet(X \times Y)$, namely $\sigma \otimes \tau \mapsto (\sigma \circ \pr_{I^k}, \tau \circ \pr_{I^l})$, which is natural in $X$ and $Y$, and that maps $\SingularSet^{\Box}_\bullet(\calC_1) \otimes_{\SingularSet^{\Box}_\bullet(\calC_0)} \SingularSet^{\Box}_\bullet(\calC_1)$ into $\SingularSet^{\Box}_\bullet(\calC_1 \times_{ \calC_0 } \calC_1)$.
    This implies that
    \begin{equation*}
        \begin{tikzcd}m_\bullet \colon \SingularSet^{\Box}_\bullet(\calC_1) \otimes_{\SingularSet^{\Box}_\bullet(\calC_0)} \SingularSet^{\Box}_\bullet(\calC_1) \ar@{^{(}->}[r]  & \SingularSet^{\Box}_\bullet(\calC_1 \times_{ \calC_0 } \calC_1) \ar[r]^-{\SingularSet^{\Box}_\bullet(m)} & \SingularSet^{\Box}_\bullet(\calC_1) 
        \end{tikzcd} 
    \end{equation*}
    satisfies the defining compatibility condition.
\end{proof}
}

\section{Fiberwise rescaling of Riemannian submersions}\label{sec:Riemannian-Submersions}
Let $\pi \colon (E,g) \to (B,g_B)$ be a Riemannian submersion with $n$-dimensional base and $m$-dimensional fiber, that is the differential $D \pi \colon TE\to TB$ induces an isometry $((T^\vertical E)^\perp, g|_{(T^\vertical E)^\perp}) \to (\pi^\ast TB,\pi^\ast g_B)$.
We refer to elements in $\mathrm{ker} D\pi = T^\vertical E$ as \emph{vertical vectors} and to elements in the orthogonal complement $(T^\vertical E)^\perp$ as \emph{horizontal vectors}.
The (orthogonal) projections to the vertical and horizontal subbundles are denoted by $\calV $ and $\calH $, respectively. 

\medskip

For any choice of a smooth function $\varphi \colon B \to (0,\infty)$ there is a unique Riemannian metric $g_\varphi$ on $E$ that satisfies
\begin{enumerate}
    \item the restriction of $g_\varphi$ on $T^\vertical  E$ is $(\varphi \circ \pi)^2 \cdot g$,
    \item the horizontal subspaces with respect to $g$ and $g_\varphi$ agree and $g_\varphi = g$ on the horizontal subspaces.
\end{enumerate}
In particular, $\pi$ is still a Riemannian submersion for $g_\varphi$ and, in addition, the vertical and horizontal projections remain unchanged.

We wish to investigate the difference of the scalar curvature of $g_\varphi$ and $g$.
As a first step, we are going to express the Levi-Civita connection ${\nabla^\varphi} \coloneqq \nabla^{g_{\varphi}}$ in terms of $\nabla \coloneqq \nabla^g$ and $\varphi$ and then use O'Neill's formula.
Recall that two vector fields $X \in \mathfrak{X}(E)$ and $X_\ast \in \mathfrak{X}(B)$ are \emph{$\pi$-related} if $D_e\pi(X(e)) = X_\ast(\pi(e))$ for all $e \in E$. 
A vector field $X$ is called \emph{basic} if it takes values in horizontal vectors and if it is $\pi$-related to a vector-field $X_\ast \in \mathfrak{X}(B)$, which is uniquely determined on the open set $\pi(E) \subseteq B$. 
Furthermore, recall that every vector field $X_\ast \in \mathfrak{X}(\pi(E))$ has a (unique) horizontal lift, that is, a basic vector field $X$ that is $\pi$-related to the given $X_\ast$.
We further recall that if $X$ and $Y$ are $\pi$-related to $X_\ast$ and $Y_\ast$, respectively, then $[X,Y]$ is $\pi$-related to $[X_\ast,Y_\ast]$.
In particular, if $U$ is a vertical vector field, then $U$ is $\pi$-related to the $0$ vector field and hence so is $[U,X]$ for any vertical or basic $X$, in particular, $[U,X]$ is vertical in this case.

\begin{lemma}\label{lem:error-terms-horizontal-vertical}
    For vertical vector fields $U,V$ and basic vector fields $X,Y$ we have
    \begin{align*}
        &\calV  \nabla^\varphi_U V = \calV\nabla_UV
        && \calH  \nabla^\varphi_U V = \varphi^2\calH \nabla_UV - g(U,V) \cdot \varphi \cdot \nabla_g(\varphi) \\
        &\calV \nabla^\varphi_XU = \calV\nabla_XU + \varphi^{-1}X(\varphi) \cdot U 
        && \calH  \nabla^\varphi_XU  = {\varphi^2}\calH \nabla_XU\\
        & \calV  \nabla^\varphi_UX = \calV \nabla_UX + \varphi^{-1}X(\varphi) \cdot U 
        && \calH\nabla^\varphi_UX =  {\varphi^2}\calH \nabla_UX \\
        &\nabla^\varphi_X Y = \nabla_X Y.
    \end{align*}
\end{lemma}

\begin{proof}

    All claimed equalities follow from the Koszul formula for the Levi-Civita connection together with the fact that $\varphi$ is constant in the vertical direction.
    Indeed, if $W$ is vertical, then we obtain
    \begin{align*}
        2g_\varphi(\nabla^\varphi_UV,W)
        %
        %
        %
        %
        ={}& 2g_\varphi(\nabla_UV,W),\\
        2g_\varphi(\nabla^\varphi_UX,W)
        %
        %
        %
        %
        ={}& 2 \varphi^2 g(\nabla_UX,W) + 2 \varphi X(\varphi) g(W,U)\\
        2g_\varphi(\nabla^\varphi_XU,W) 
        ={}& 2 g_\varphi(\nabla_UX,W) + 2 \varphi^{-1} X(\varphi) g_\varphi(W,U)\\
        %
        %
        %
        %
        2g_\varphi(\nabla^\varphi_XY,W) 
        %
        %
        %
        %
        ={}& 2g_\varphi(\nabla_XY,W),
    \end{align*}
    which implies all vertical identities.
    Likewise, if $Z$ is basic, then:
    \begin{align*}
        2g_\varphi(\nabla^\varphi_UV,Z) 
            %
            %
            %
            %
            ={}& 2 \varphi^2 g_\varphi(\nabla_UV,Z) - 2\varphi^{-1} Z(\varphi) g_\varphi(U,V).\\  
        2 g(\nabla^\varphi_UX,Z)
            %
            %
            %
            %
            ={}& - g_\varphi(U,[X,Z]) = -\varphi^2 g(U,[X,Z]) = 2 \varphi^2 g(\nabla_UX,Z),\\
        2g_\varphi(\nabla^\varphi_XY,Z)
            %
            %
            %
            %
            ={}& 2g_\varphi(\nabla_XY,Z),
    \end{align*}
    which gives all horizontal identities.
\end{proof}

We are now recalling various tensors that are used to relate the curvatures of fibre, the total space, and the base space of a Riemannian submersion to each other. 
For details we refer to \cite[Section 9.C]{Besse2008EinsteinManifolds} or \cite{ONeill1966Submersions}.
For two vector fields $E$ and $F$, we consider the tensors
\begin{equation*}
    T_EF = \calV \nabla_{\calV E}\calH F + \calH \nabla_{\calV E}\calV F \quad \text{and} \quad A_EF = \calV \nabla_{\calH E}\calH F + \calH \nabla_{\calH E}\calV F.
\end{equation*}

For $\{U_j\}_{j=1,\dots, m}$ a local $g$-orthonormal frame of $T^\vertical E$ and $\{X_i\}_{i=1,\dots,n}$ a local orthonormal frame of $(T^\vertical E)^\perp$, the \emph{mean curvature vector} is given by
\begin{equation*}
    N=\sum_{j=1}^{ m} T_{U_j}U_j = \sum_{j=1}^{ m} \calH \nabla_{U_j}U_{j},
\end{equation*}
see \cite[(9.34)]{Besse2008EinsteinManifolds}.
We denote its \emph{horizontal divergence} by
\begin{equation*}
    \check{\delta} N := - \sum_{i=1}^n g( \nabla_{X_i}N,X_i).
\end{equation*}
According to \cite[Corollary 9.37]{Besse2008EinsteinManifolds}, the scalar curvature of a Riemannian submersion is given by
\begin{equation}\label{eq: scalar curv riem submersion}
    \scal(g) = \scal(g_F) + \scal(g_B)\circ \pi - |A|^2 - |T|^2 - |N|^2 -2\check{\delta}N, 
\end{equation}
where $\scal(g_F)$ is the scalar curvature of the fibre and the norms are defined by
\begin{align*}
    |A|^2 := \sum_{i=1}^n\sum_{j=1}^{ m} g(A_{X_i}U_j,A_{X_i}U_j) \quad \text{ and } \quad |T|^2 := \sum_{i=1}^n\sum_{j=1}^{ m} g(T_{U_j}X_i,T_{U_j}X_i).
\end{align*}
We note that \cref{lem:error-terms-horizontal-vertical} directly gives:
\begin{align*}
    T^\varphi_{U_j}X_i ={}& T_{U_j}X_i + \varphi^{-1}X_i(\varphi)\cdot U_j\\  
    T^\varphi_{U_j}U_i ={}& \varphi^2T_{U_j}U_i - \varphi g(U_i,U_j) \nabla\varphi \\
    A^\varphi_{X_i}U_j ={}& \varphi^2A_{X_i}U_j
\end{align*}
Since $U_i^\varphi\coloneqq \varphi^{-1}U_i$ forms a $g_\varphi$-orthonormal frame of $T^\vertical E$, we furthermore obtain:
\begin{align*}
    N^\varphi
    %
    %
    %
    %
    %
    %
    %
    %
    ={}& N -  m\cdot \varphi^{-1}\nabla\varphi\\ 
    \check\delta^\varphi N^\varphi
    %
    %
    %
    %
    %
    %
    %
    %
     ={}& \check\delta N +  m\cdot\varphi^{-1}\Delta\varphi -  m\cdot\varphi^{-2}|\nabla\varphi|^2
\end{align*}
Hence, we obtain the following identities for the norms:
\begin{align*}
    %
    %
    %
    %
    |T^\varphi|_{g_\varphi}^2
    %
    %
    %
    %
        ={}& |T|_g^2 - 2 \varphi^{-1}g(N,\nabla\varphi)  +  m\cdot \varphi^{-2}|\nabla\varphi|_g^2.\\ 
    |{A}^\varphi|_{g_\varphi}^2 
        %
        %
        %
        %
        ={}& \varphi^2|A|_g^2.\\
    %
    %
    %
    %
    %
    %
    |N^\varphi|_{g_\varphi}^2
    %
    %
        ={}& |N|_g^2 +2 m\cdot \varphi^{-1}g(\nabla\varphi,N) -  m^2\cdot \varphi^{-2}|\nabla\varphi|_g^2. 
\end{align*}
Plugging all of these into \eqref{eq: scalar curv riem submersion}, we obtain
\begin{align}\label{eq: scal total space rescaled logfree}
    \begin{split}
         \scal(g_\varphi)
            %
            %
            %
            %
            ={}& \scal(g) + (\varphi^{-2}-1)\scal(g_F) + (1-\varphi^2)|A|_g^2 - 2 m\cdot \varphi^{-1}\Delta\varphi\\
                & + 2 (m+1)\cdot \varphi^{-1}g_B(\nabla\varphi,N) -  m(m-1)\cdot \varphi^{-2}|\nabla\varphi|_{g_B}^2 \\
    \end{split}
\end{align}

\section{The map \texorpdfstring{$\Xi\colon B\Cob\to|\bord_\bullet|$}{from the cobordism category to the bordism cubical set} on homotopy groups.}\label{sec:mtt-to-mt-on-homotopy-groups}
\noindent In this appendix, we study the effect of the (well-defined homotopy class of the) $\Cob$-$\bord$ comparison map 
\begin{equation}\label{eq:map-from-cob-to-bord}
    \begin{tikzcd}
        \Xi\colon{B\Cob_{d}^\theta} \ar[r,"\simeq",dashed] & {\|\Cob_{d}^{\Box,\theta}\|} \ar[rr,"\|\susp\|"] && {\|\pathcat(\bord^{\theta}_\bullet(d-1))\|} \ar[r,"\simeq", dashed] & {|\bord_\bullet^\theta(d-1)|}
    \end{tikzcd}
\end{equation}
on homotopy groups by comparing it with a map of spectra $\mtt(d) \to \mt^\perp$.
More precisely, we construct spaces $\bfA $ and $\bfB$ and a (homotopy) commutative diagram
\begin{equation}\label{eq:square-of-pt-maps}
    \begin{tikzcd}
        {B\Cob_{d}^\theta} \ar[r]\ar[d,"\simeq",dashed] 
            &   {\Omega^{\infty-1}\mtt(d)} \ar[d,"\simeq"]\\
        {\|\Cob_{d}^{\Box,\theta}\|} \ar[r]\ar[d,"\|\susp\|"] 
            &   \bfA  \ar[d]\\
        {\|\pathcat(\bord^{\theta}_\bullet(d-1))\|} \ar[r]\ar[d,"\simeq", dashed] 
            &   \bfB\ar[d,"\simeq"]\\
        {|\bord_\bullet^\theta(d-1)|}\ar[r]      
            &   {\Omega^{\infty+d-1}\mt^\perp}
    \end{tikzcd}
\end{equation}
where the left-hand composition is the map induced by \eqref{eq:map-from-cob-to-bord} on infinite loop spaces.
To do so, we give cubical models for the infinite loop spaces of these spectra and turn the Pontryagin-Thom constructions into functors of cubical categories.

\medskip

Recall that the \emph{(normal) Thom spectrum} $\mt^\perp$ associated to a fibration $\theta^\perp\colon B\to\bo\coloneqq \colim\bo(m)$, is defined as follows:
Denote by $\theta^\perp_m \colon B^\perp(m) \rightarrow \bo(m)$ the pullback along the canonical map
\begin{equation*}
    \begin{tikzcd}
        {B^\perp(m)} \arrow[r] \arrow[d]
            \arrow[dr, phantom, very near start, "{ \lrcorner }"]
            & {B^\perp} \arrow[d] \\
        {\bo(m)} \arrow[r]
            & {\bo}
    \end{tikzcd}
\end{equation*}
If $U_m\rightarrow \bo(m)$ is the universal vector bundle and $(\theta^\perp_m)^\ast U_m$ its pullback to $B^\perp_m$, then $\mt^\perp$ is defined by the sequence of maps 
\[\Sigma\mt^\perp_m = \Sigma\Th((\theta^\perp_m)^\ast U_m)\cong\Th(\underline\bbR\oplus(\theta^\perp_m)^\ast U_m) \to \Th((\theta^\perp_{m+1})^\ast U_{m+1}).\]

\medskip

The Madsen--Tillmann--Weiss spectrum $\mtt(d)$ associated to the tangential structure 
\(\theta(d)\colon B(d) = \mathrm{colim}\bigl( B_{d,m} \rightarrow B_{d,m+1}\bigr) \rightarrow \bo(d),\)
was introduced in \cite{Galatius-Madsen-Tillmann-Weiss_The-homotopy-type-of-the-cobordism-category}.
We note that $\theta(d)$ is a Serre fibration, as $\theta$ is one.
To describe it, consider the pullback $U_{m,d} := \iota^\ast_{m,d}U_m$ along the inclusion 
\(\iota_{m,d} \colon \mathrm{Gr}_{m}(\bbR^{m+d}) \to \mathrm{Gr}_m(\bbR^\infty) = \bo(m)\).
Note that $U_{m,d}$ a subbundle of the trivial bundle $\underline{\bbR}^{m+d}$ over $\mathrm{Gr}_m(\bbR^{m+d})$ and we denote its orthogonal complement by $U^\perp_{m,d}$.
If $\perp \colon \mathrm{Gr}_m(\bbR^{m+d}) \rightarrow \mathrm{Gr}_{d}(\bbR^{m+d})$ denotes the diffeomorphism that assigns to a vector space $V\subset\bbR^{m+d}$ its orthogonal complement $V^\perp\subset\bbR^{m+d}$, then we define fibrations 
\[\theta_{d,m}\colon B_{d,m}\to\Gr_{d}(\bbR^{m+d})\qquad\text{and}\qquad\theta^\perp_{m,d}\colon B_{m,d}^\perp\to\Gr_{m}(\bbR^{m+d})\]
as the following pullbacks:
\begin{equation}\label{eq:pullback-and-perp}
    \begin{tikzcd}
        B_{d,m} \arrow[r,"\perp"] \arrow[d,"\theta_{d,m}"']
              \arrow[dr, phantom, very near start, "{ \lrcorner }"]
          & B_{m,d}^\perp \arrow[r] \arrow[d, "\theta_{m,d}^\perp"']
              \arrow[dr, phantom, very near start, "{ \lrcorner }"]
            & B^\perp(m) \arrow[d] \\
        \mathrm{Gr}_{d}(\bbR^{m+d}) \arrow[r,"\perp"]
          & \mathrm{Gr}_m(\bbR^{m+d}) \arrow[r]
            & \mathrm{Gr}_m(\bbR^\infty) 
    \end{tikzcd}
\end{equation}
Then, $\mtt(d)$ is defined to consist of the space $\mtt(d)_{d+m}\coloneqq \Th(\theta_{d,m}^\ast U_{d,m}^\perp)$ and the following sequence of maps
\[\Sigma \Th(\theta_{d,m}^\ast U_{d,m}^\perp) \cong \Th(\underline\bbR\oplus\theta_{d,m}^\ast U_{d,m}^\perp) \to \Th(\theta_{d,m+1}^\ast U_{d,m+1}^\perp) = \mtt(d)_{d+m+1}.\]


Since there are canonical vector bundle isomorphisms $U^\perp_{d,m} \cong U_{m,d}$ over the diffeomorphisms $\perp \colon \mathrm{Gr}_{d}(\bbR^{m+d}) \xrightarrow{\cong} \mathrm{Gr}_{m}(\bbR^{m+d})$, we obtain a sequence of maps
\begin{equation}\label{eq:map-of-thom-spaces}
   \Th(\theta^\ast_{d,m} U^\perp_{d,m} ) \xrightarrow{\cong} \Th((\theta^\perp_{m,d})^\ast U_{m,d})  \rightarrow \Th((\theta^\perp_{m})^\ast U_{m}),
\end{equation}
which assembles to a map of spectra
\begin{equation}\label{eq:map-from-mtt-to-mt}
    \mtt(d)\to \Sigma^{-d}\mt^\perp \quad\text{ or equivalently }\quad \Sigma^d\mtt(d)\to\mt^\perp.
\end{equation}
We start by defining $\bfA $ and $\bfB$, using appropriate path-categories.
\begin{defn}
    For a topological space $X$ let $\SingularSet_\bullet^\Box(X)$ be the cubical set of all continuous block maps into $X$.
    Its \emph{path category} is the following cubical category:
    The cubical set of objects $\obj(\pathcat(\SingularSet^\Box(X)))_\bullet$ is the cubical set $\SingularSet^\Box_\bullet(X) \times \SingularSet^\Box_\bullet(\bbR)$.
    The cubical set of morphisms $\morph(\pathcat(\SingularSet^\Box(X)))_\bullet$ has as $n$-cubes the tuples $(f,t_0,t_1)$, where
    \begin{itemize}
        \item[(i)]  $f \colon \bbR \times \bbR^n \rightarrow X$ is a block map.
        \item[(ii)] $t_0, t_1 \colon \bbR^n \rightarrow \bbR$ are block maps with $t_0 \leq t_1$ pointwise.
        \item[(iii)] $f(s,x) = f(t_0(x),x)$ on $\bbR_{\leq t_0} \times \bbR^n$ and $f(s,x) = f(t_1(x),x)$ on $\bbR_{\geq t_1} \times \bbR^n$.
    \end{itemize}
    Source and  target maps are given by
    \[(f,t_0,t_1)\mapsto (x\mapsto (f(t_0(x),x)),t_0(x))\qquad\text{and}\qquad x\mapsto (f(t_1(x),x),t_1(x)).\]
    Composition is given by 
    \[
    (f,t_0,t_1)\circ(g,t_1,t_2) = (f\cup_{t_1}g, t_0,t_2),\qquad f\cup_{t_1}g(s,x) = \begin{cases}
        f(s,x) &\text{ if } s\le t_1(x),\\
        g(s,x) &\text{ if } s\ge t_1(x).
    \end{cases}
    \]
\end{defn}
We now define
\begin{align*}
    \bfA \coloneqq{}& \|\pathcat\left(\SingularSet^\Box (\Omega^{\infty-1} \mtt(d))\right)\|=\|\pathcat\left(\SingularSet^\Box (\Omega^{\infty+d-1} \Sigma^d\mtt(d))\right)\|,\\
    \bfB \coloneqq{}& \|\pathcat\left(\SingularSet^\Box( \Omega^{\infty + d-1}\mt^\perp) \right)\|.
\end{align*}
We observe that source and target maps are Kan fibrations, and the cubical maps
\begin{equation*}
    \obj\bigl( \pathcat(\SingularSet^\Box(X)) \bigr)_\bullet \rightarrow \SingularSet_\bullet^\Box(X) \quad \text{ and } \quad \morph\bigl( \pathcat(\SingularSet^\Box(X)) \bigr)_\bullet \rightarrow P\SingularSet_\bullet^\Box(X)
\end{equation*}
are acyclic Kan fibrations, which follows by a similar manipulation as performed in the proof of \cref{lem:objects-and-morphisms-of-pathcat}.
Thus the induced map on realisations are weak equivalences by \cref{lem:criterion-for-weak-equivalence-of-realisations}.
Furthermore, the map $\Omega^{\infty-1}\mtt(d)\to\Omega^{\infty+d-1}\mt^\perp$ induced by \eqref{eq:map-from-mtt-to-mt} yields a map 
\[
\|\pathcat\left(\SingularSet^\Box (\Omega^{\infty-1} \mtt(d))\right)\|\too\|\pathcat\left(\SingularSet^\Box( \Omega^{\infty + d-1}\mt^\perp) \right)\|.
\]
The horizontal maps into $\bfA $ and $\bfB$ will be given by respective Pontryagin--Thom constructions.
In order to rigorously define them, we need appropriate enrichments of $\Cob^{\Box,\theta}_{d}$ and $\pathcat(\bord^\theta_\bullet(d-1))$ by normal data.
For every submanifold $M\subset\bbR^\infty\times\bbR^{n}$ giving an element in $\obj( \pathcat(\bord^{\theta}(d-1)) )_n$, let $\nu(M)\subset M\times (\bbR^\infty\times\bbR^n)$ denote the stable normal bundle defined by the orthogonal complement of $TM$ inside $\bbR^\infty \times \bbR^n$ (with respect to the Euclidean metric); the projection of the normal bundle of $M$ is denoted by $\pi\colon\nu(M) \rightarrow M$.
By compactness, here exists a smooth block map $\rho\colon\bbR^n\to(0,\infty)$ such that the assignment
\begin{align}\label{eq:diffeo-on-d_rho}
    \begin{split}
        D_\rho(\nu(M))\coloneqq\{(v,x)\in\nu(M)\colon\|(v,x)\|<\rho(\pr_{\bbR^n}(\pi(v,x)))\} & \to\bbR^\infty\times\bbR^n,\\
        (v,x) & \mapsto \pi(v,x) + (v,x)
    \end{split}
\end{align}
is a diffeomorphism onto its open image.
Similarly, such a map exists for the respective morphism sets, where we deal with submanifolds of $\bbR \times \bbR^\infty \times \bbR^n$.

\medskip

For a manifold $M \subseteq \bbR^\infty \times \bbR^n$ that defines an element in $\obj( \Cob_{d}^{\Box,\theta} )_n$, there exists a \emph{stable fibrewise normal bundle} $\nu^{\fib}(M)$.
At a point $(p,x) \in M \subseteq \bbR^\infty \times \bbR^n$, this bundle is given by the orthogonal complement of the fibrewise tangent bundle $T_pM_x \subseteq \bbR^\infty$, where $M_x = M \cap (\bbR^\infty \times\{x\})$ is the fibre over $x \in \bbR^n$.
We denote the bundle projection $\nu^{\fib}(M) \rightarrow M$ by $\pi^{\fib}$.
Again, there exists a smooth block map $\rho\colon\bbR^n\to(0,\infty)$ such that 
\begin{align}\label{eq:diffeo-on-d_rho-fib}
    \begin{split}
        D_\rho(\nu^{\fib}(M))\coloneqq\{v\in\nu^{\fib}(M)\colon\|v\|<\rho(\pr_{\bbR^n}(\pi^\fib(v)))\} & \to\bbR^\infty\times\bbR^n,\\
        v & \mapsto \pi^\fib(v) + v
    \end{split}
\end{align}
yields a diffeomorphism onto its image.
Similarly, such a map exists for the respective morphism sets, where we deal with submanifolds in $\bbR \times \bbR^\infty \times \bbR^n$ whose projection to $\bbR^n$ are proper submersions.

\medskip

\begin{figure}
    \includegraphics[width=.6\textwidth]{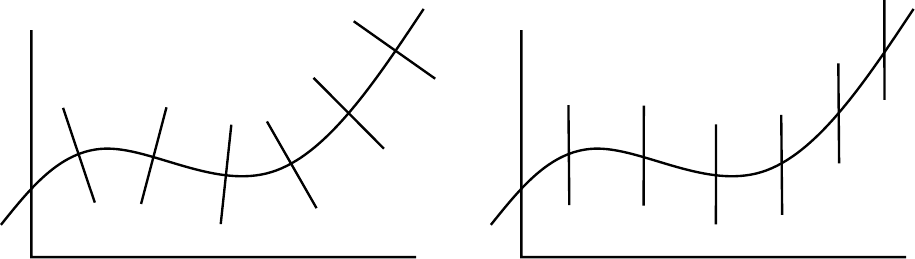}
    \caption{The normal bundle (left) and the fibrewise normal bundle of the projection onto the horizontal axis (right).}
    \label{fig:normal-bundles}
\end{figure}

Note that, although $\nu(M)$ and $\nu^{\fib}(M)$ are canonically isomorphic, their identifying isomorphism is not the identity but rather given by orthogonally projecting one normal space to the other, see \cref{fig:normal-bundles}.
If we denote this linear vector bundle isomorphism by $v \mapsto \hat{v}$, then
\begin{equation*}
    D_\rho(\nu(M)) \rightarrow D_\rho(\nu^{\fib}(M)), \quad v \mapsto \begin{cases}
        \frac{\hat{v}\cdot \|v\|\cdot\|\hat{v}\|}{|\langle v,\hat{v}\rangle|} & \text{ if } v\not=0\\
        0 & \text{ otherwise }        
    \end{cases}
\end{equation*}
is a homeomorphism.
Since $\|\hat v\|^2 = |\scpr{v,\hat v}|$, we observe that the sphere bundle of radius $\rho$ in $D_\rho(\nu(M))$ is mapped to the sphere bundles of radius $\rho$ in $D_\rho(\nu^{\fib}(M))$.
Hence, upon rescaling, this gives an induced a map of the respective Thom spaces
\begin{equation}\label{eq: thom space identification}
    \Phi\colon\Th(\nu(M))\to \Th(\nu^\fib(M)).
\end{equation}

In order to turn the classical Pontryagin-Thom construction into a functor between cubical categories, we need to enrich the cobordism categories and the path space of the bordism spaces with the data of a tubular neighbourhood.

\begin{defn}
    We define $\Cob_{d}^{\Box,\theta,\tub}$ to be the following cubical category.
    The cubical set of objects has as $n$-cubes the tuples $(M,\ell,t,\rho)$, where 
    \begin{itemize}
        \item[(i)] $(M,\ell,t) \in \obj( \Cob_{d}^{\Box,\theta} )_n$
        \item[(ii)] $\rho \colon \bbR^n \rightarrow (0,\infty)$ is a continuous block map such that the map \eqref{eq:diffeo-on-d_rho-fib} is a diffeomorphism onto its open image.
    \end{itemize}

    The cubical set of morphisms has as $n$-cubes the tuples $(W,\ell,t_0,t_1,\rho)$, where 
    \begin{itemize}
        \item[(i)] $(W,\ell,t_0,t_1) \in \morph( \Cob_{d}^{\Box,\theta} )_n$
        \item[(ii)] $\rho \colon \bbR \times \bbR^n \rightarrow (0,\infty)$ is a continuous block map such that the map \eqref{eq:diffeo-on-d_rho-fib} is  a diffeomorphism onto its open image.
        Moreover, we require that $\rho(s,x) = \rho(t_0(x),x)$ if $s\leq t_0(x)$ and $\rho(s,x) = \rho(t_1(x),x)$ if $s \geq t_1(x)$.
    \end{itemize}
    Face and degeneracy maps are given by the corresponding maps of $\obj(\Cob_{d}^{\Box,\theta})_\bullet \times \SingularSet^{\Box}_\bullet((0,\infty))$ and $\morph(\Cob_{d}^{\Box,\theta})_\bullet \times P\SingularSet^{\Box}_\bullet((0,\infty))$, respectively.
    Source, target, and composition are defined as for $\Cob_{d}^{\Box,\theta}$.

    \medskip

    Similarly, we defined $\pathcat(\bord_\bullet^{\theta,\tub}(d-1))$ to be the following cubical category.
    The cubical set of objects has as $n$-cubes the tuples $(M,\ell,t,\rho)$, where 
    \begin{itemize}
        \item[(i)] $(M,\ell,t) \in \obj( \pathcat(\bord^{\theta}(d-1)) )_n$
        \item[(ii)] $\rho \colon \bbR^n \rightarrow (0,\infty)$ is a continuous block map such that the map \eqref{eq:diffeo-on-d_rho} is  a diffeomorphism onto its open image.
    \end{itemize}
    The cubical set of morphism has as $n$-cubes the tuples $(W,\ell,t_0,t_1,\rho)$, where 
    \begin{itemize}
        \item[(i)] $(W,\ell,t_0,t_1) \in \morph( \pathcat(\bord^{\theta}(d-1)) )_n$
        \item[(ii)] $\rho \colon \bbR \times \bbR^n \rightarrow (0,\infty)$ is a continuous block map such that the map \eqref{eq:diffeo-on-d_rho} is  a diffeomorphism onto its open image.
        Moreover, we require that $\rho(s,x) = \rho(t_0(x),x)$ if $s\leq t_0(x)$ and $\rho(s,x) = \rho(t_1(x),x)$ if $s \geq t_1(x)$.
    \end{itemize}
    Face and degeneracy are given such that cubical set of objects and morphisms are cubical subsets of $\obj( \pathcat(\bord^{\theta}(d-1)) )_\bullet \times \SingularSet^{\Box}_\bullet((0,\infty))$ and $\morph( \pathcat(\bord^{\theta}(d-1)) )_\bullet \times P\SingularSet^{\Box}_\bullet((0,\infty))$, respectively.
    Source, target, and composition are defined as for $\pathcat(\bord^{\theta}(d-1))$.
\end{defn}
We wish to point out that an argument, similar to the argument given in the proof of \cref{lem:source-target-fibration}, shows that source and target maps of $\Cob^{\theta,\Box,\mathrm{tub}}$ and $\pathcat(\bord_\bullet^{\theta,\mathrm{tub}}(d-1))$ are also Kan fibrations. 
Consider the forgetful cubical functors 
\begin{align*}
    \Cob_{d}^{\Box,\theta,\tub} &\to \Cob_{d}^{\Box,\theta},\\
    \pathcat(\bord^{\theta,\tub}_\bullet(d-1)) &\to \pathcat(\bord^{\theta}_\bullet(d-1)).
\end{align*}
These functors induce acyclic Kan fibrations between the respective cubical sets of objects and morphisms.
This is because a given fill-in diagram as in \cref{def: Kan Set} can be filled as follows:
After choosing $\rho_0\colon[-2R,2R]^n\to\bbR$ sufficiently small inside a large cube we linearly interpolate to the given function $\rho$ in the cylindrical region of $[-2R,2R]^n\setminus [-R,R]^n$.
In particular, these functors induce weak homotopy equivalences between their classifying spaces by \cref{lem:criterion-for-weak-equivalence-of-realisations}.

\medskip

We can now define the parametrised Pontryagin-Thom constructions that will yield cubical functors
\begin{equation*}
    \begin{tikzcd}
        \Cob_{d}^{\Box,\theta,\tub} \ar[r, "\mathrm{PT}^{\Cob}"] 
            & \pathcat(\SingularSet^\Box (\Omega^{\infty+d-1} \Sigma^d\mtt(d)))\\
            [-.5cm]
         \pathcat(\bord^{\theta,\tub}_\bullet(d-1))\ar[r,"\mathrm{PT}^{\bord}"]
            & \pathcat(\SingularSet^\Box( \Omega^{\infty + d-1}\mt^\perp) ).
    \end{tikzcd}
\end{equation*}
For an object $(M,\ell,t,\rho)\in\obj(\Cob_{d}^{\Box,\theta,\tub})_n$, we define 
\[\mathrm{PT}^{\Cob}(M,\ell,t,\rho)\coloneqq (f^{\Cob}_M,t),\]
where the map $f^{\Cob}_M\colon\bbR^n\to\Omega^{N+d-1} \mtt(d)_{d+N}$ is defined as the adjoint of the map 
\[F^{\Cob}_M\colon \bbR^{N+d-1}\times\bbR^n\too \mtt(d)_{d+N} = \Th\left(\theta_{d,N}^\ast U^\perp_{d,N}\right)\] given as follows:
Choose $N\ge1$ large enough so that the fibrewise normal bundle $\nu^{\fib}(M)$ is a subbundle of $\underline\bbR^{N+d-1}$.
Since $B_{d,N}$ is the pullback of $B(d)\to\bo(d)\leftarrow\Gr_d(\bbR^{N+d})$, the tangential structure $\ell$ of $M$ yields a map $M\to B_{d,N}$, which is well-defined up to homotopy if $N$ is large enough.
By abuse of notation, we call this map $\ell$ again.
The inclusion $\bbR^{N+d-1}\embeds\bbR^{N+d}$ induces a bundle map $U_{d,N-1}^\perp\to U_{d,N}^\perp$ and the map $F^{\Cob}_M$ is defined as the Pontryagin--Thom collapse map on the subbundle of radius $\rho$:
\[F^{\Cob}_M(v,x)\coloneqq\begin{cases}
    \left(\ell(\pi^{\fib}(v,x)), \frac{(v,x) - \pi^{\fib}(v,x)}{\rho(x)}\right) &\text{ if } (v,x) \in D_\rho(\nu^{\fib}(M)),\\
    \infty &\text{ else.} 
\end{cases}\]
For ${\rm PT}^{\bord}$, the map $f^\bord_M\colon\bbR^n\to\Omega^{N+d-1} \mt^\perp_{N}$ is again defined as the adjoint of a map 
\[F^{\bord}_M\colon \bbR^{N+d-1}\times\bbR^n\too \mt^\perp_{N} = \Th\left((\theta_{N}^\perp)^*U_{N}\right).\]
We again choose $N$ large enough so that the normal bundle $\nu_M$ is a subbundle of $\underline\bbR^{N+d-1}\oplus\underline\bbR^n$ and the map $F_M^\bord$ is then defined as
\[F^\bord_M(v,x)\coloneqq\begin{cases}
    \left(\perp\!\circ\;\ell(\pi(v,x)), \frac{(v,x) - \pi(v,x)}{\rho(x)}\right) &\text{ if } (v,x) \in D_\rho(\nu(M)),\\
    \infty &\text{ else,} 
\end{cases}\]
where $\perp\colon B_{n+d-1,N} \to B_{N,n+d-1}^\perp$ is the map from the pullback diagram \eqref{eq:pullback-and-perp}.
The respective maps on morphisms are defined by similar formulas.

\medskip

We observe that the middle square from \eqref{eq:square-of-pt-maps} commutes up to homotopy because the map $\Phi\colon \Th(\nu(M))\to \Th(\nu^\fib(M))$ from \eqref{eq: thom space identification} gives rise to a natural transformation 
\[\mathrm{PT}^{\bord} \circ \susp\ \Rightarrow\  Q \circ \mathrm{PT}^{\Cob},\]
where $Q$ is the functor 
\[\pathcat\left( \SingularSet^\Box\Omega^{\infty+d-1}\Sigma^d\mtt(d)\right) \to \pathcat\left(\SingularSet^\Box\Omega^{\infty + d-1}\mt^\perp\right),\]
induced by the map $\Sigma^d\mtt(d)\to \mt^\perp$ of spectra from \eqref{eq:map-from-mtt-to-mt}.
The left-hand square commutes, because the above constructed map is precisely the singular approximation of the leftmost map constructed in \cite{Galatius-Madsen-Tillmann-Weiss_The-homotopy-type-of-the-cobordism-category}.
Similarly, the right-hand square commutes, as the rightmost map is given by an appropriate Pontryagin--Thom construction, too.

\section{On the concordance-implies-isotopy conjecture}\label{sec:cii-conjecture}
It has been observed in \cite[Remark 2.11]{ebertwiemeler} that an affirmative resolution of the concordance-implies-isotopy conjecture would imply the following:
If $M$ and $M'$ are closed $d$-manifolds that both
\begin{enumerate}
    \item [-] carry a psc metric and
    \item [-] have the same stable tangential $2$-type $\theta$,
\end{enumerate} 
then the spaces $\calR^+(M)$ and $\calR^+(M')$ are homotopy equivalent; see \cite[Conjecture C]{ebertwiemeler}.
In fact, the argument provided in \cite{ebertwiemeler} requires a weaker form of this conjecture.
In order to state this, recall that a concordance $g\in\calR^+(N\times[0,1])_{h_0,h_1}$ is called \emph{(right) stable}, if the gluing map 
\begin{equation}
    \label{eq:stability-of-concordance}
    g \cup \_\colon \calR^+(N\times[1,2])_{h_1,h_2}\to\calR^+(N\times[0,2])_{h_0,h_2}
\end{equation}
is a (weak) homotopy equivalence for every psc metric $h_2$ on $N$.
If $h_0$ and $h_1$ are isotopic, there exists a stable concordance from $h_0$ to $h_1$.
Therefore, the following is implied by the concordance-implies-isotopy conjecture and is therefore weaker.
\begin{bigconjecture}\label{conj:weak-cii-conjecture}
    Let $N$ be a closed manifold and let $h_0,h_1$ be psc metrics on $N$.
    If there exists a concordance from $h_0$ to $h_1$, then there exists a stable concordance from $h_0$ to $h_1$. 
\end{bigconjecture}
In dimensions at most $3$ this conjecture is correct, as every pair of psc metrics is isotopic by \cite{Rosenberg-Stolz_Metrics-of-positive-scalar-curvature-and-connections-with-surgery,bamler-kleiner_Ricci-flow-and-contractibility-of-spaces-of-metrics} and hence stably concordant.
We also remark that this conjecture would also render the additivity property for the concordance space proven in \cref{subsec:additivity-for-the-concordance-space} obsolete, see \cref{rem:concordance-vs-stable-concordance}.

\medskip

Let us finish by explaining how this conjecture implies \cite[Conjecture C]{ebertwiemeler}.
\begin{cthm}[Assuming \cref{conj:weak-cii-conjecture}]
    If $M$ and $M'$ are manifolds of dimension at least $5$ that both admit psc metrics and have the same stable tangential $2$-type $\theta$, then $\calR^+(M)\simeq\calR^+(M')$.
\end{cthm}

\begin{proof}
    As explained in the proof of \cite[Theorem 2.6]{ebertwiemeler} there exist decompositions 
    \[M = M_0\cup_N M_1\qquad\text{and}\qquad M' = M_0\cup_N\cup M_1',\]
    where the inclusions of $N$ into $M_0$, $M_1$ and $M_1'$ are all $2$-connected, possibly after changing the manifold $M'$ up to $\theta$-cobordism, which does not alter the homotopy type of $\calR^+(M')$ by the parametrised surgery theorem for psc \cite[Theorem 1.5]{Ebert-Frenck_The-GromovLawsonChernysh-surgery-theorem}.
    By \cite[Theorem D]{erw_psc2}, there exists a left-stable metric $g_0$ on $M_0$, as well as right-stable metrics $g_1$ and $g_1'$ on $M_1$ and $M_1'$ respectively.
    This implies that the following gluing maps are all weak equivalences:
    \begin{align*}
        g_0\cup\_\cup g_1\colon &\calR^+(N\times[0,2])_{h_0,h_1}\simarrow\calR^+(M)\\
        g_0\cup\_\cup g_1'\colon &\calR^+(N\times[0,2])_{h_0,h_1'}\simarrow\calR^+(M')
    \end{align*}
    Since both $M$ and $M'$ admit psc metrics, there exist concordances $H_0\in \calR^+(N\times[0,2])_{h_0,h_1}$ and $H_0'\in \calR^+(N\times[0,2])_{h_0,h_1'}$.
    \cref{conj:weak-cii-conjecture} implies the existence of stable concordances $H_0^{\rm st}\in \calR^+(N\times[1,2])_{h_0,h_1}^{\st}$ and $H_0'^{\rm st}\in \calR^+(N\times[1,2])_{h_0,h_1'}^\st$.
    By stability, the gluing maps
    \begin{align*}
        \_\cup H_0^{\rm st}\colon &\calR^+(N\times[0,1])_{h_0,h_0}\simarrow\calR^+(N\times[0,2])_{h_0,h_1},\\
        \_\cup H_0'^{\rm st}\colon &\calR^+(N\times[0,1])_{h_0,h_0}\simarrow\calR^+(N\times[0,2])_{h_0,h_1'}.
    \end{align*}
    are weak equivalences.
    Hence, we obtain the following zig-zag of weak equivalences:
    \[
        \begin{tikzcd}
            \calR^+(M) & \calR^+(N\times[0,1])_{h_0,h_0}\arrow[dl, "\_\cup H_0^{\rm st}", "\simeq"']\arrow[dr, "\_\cup H_0'^{\rm st}"', "\simeq"] & \calR^+(M')\\
            \calR^+(N\times[0,2])_{h_0,h_1}\arrow[u,"g_0\cup\_\cup g_1", "\simeq"'] && \calR^+(N\times[0,2])_{h_0,h_1'}\arrow[u,"g_0\cup\_\cup g_1'"', "\simeq"]
        \end{tikzcd}
    \]
    This finishes the proof.
\end{proof}

\bigskip
\printbibliography
\bigskip

\end{document}